\documentclass[11pt]{article}
\usepackage{amsmath,amsfonts,amssymb,graphicx,empheq,physics,float,esint,mathrsfs,enumitem}
\usepackage{svg,amsthm,array}
\usepackage{graphicx}
\usepackage{tikz-cd}
\usepackage{hyperref}
\usepackage{amsthm}
\usepackage{thmtools}
\usepackage{comment}
\usepackage{bbold}

\graphicspath{ {Images/} }
\newcolumntype{C}{>{$}c<{$}}

\usepackage[rightcaption]{sidecap}

\usepackage{wrapfig}
\usepackage[title]{appendix}
\usepackage{accents}

\usepackage[
backend=biber,
style=alphabetic,
sorting=nyt, 
language=american,
maxnames=5,
]{biblatex}
\renewbibmacro{in:}{}

\DefineBibliographyExtras{american}{%
  \uspunctuation%
}

\DeclareMathOperator{\im}{im}

\newcommand{\w}{\wedge}
\newcommand{\om}{\omega}
\newcommand{\Om}{\Omega}
\newcommand{\dC}{d_{\mathcal{C}}}
\newcommand{\DC}{D_{\mathcal{C}}}

\newcommand{\di}{d_\iota}
\newcommand{\tm}{r}
\newcommand{\tn}{s}
\newcommand{\R}{\mathbb{R}}

\newcommand{\C}{\mathbb{C}}

\newcommand{\CA}{\mathcal{A}}
\newcommand{\CB}{\mathcal{B}}
\newcommand{\CC}{\bar{\mathcal{C}}}
\newcommand{\CK}{\mathcal{C}K}

\newcommand{\CKb}{\mathcal{C}K_{\bar{\psi}}}

\newcommand{\CP}[1]{\mathbb{C}P^{#1}}
\newcommand{\del}{\partial}
\newcommand{\da}{\delta}
\newcommand{\db}{d}
\newcommand{\daC}{\delta_{\mathcal{C}}}
\newcommand{\dbC}{d_{\mathcal{C}}}
\renewcommand{\bar}[1]{\overline{#1}}
\newcommand{\euler}{e}
\newcommand{\ctheta}{\check{\theta}}

\newcommand{\iden}{\operatorname{id}}
\DeclareMathOperator*{\coker}{coker}
\DeclareMathOperator*{\img}{im}

\DeclareMathOperator*{\Diff}{Diff}

\newcommand{\cone}[3]{\mathcal{C}^{#1}_{#2}(#3)}
\newcommand{\coneF}[4]{\mathcal{C}^{#1}_{#2}(#3,#4)}
\newcommand{\conecoh}[3]{H^{#1}\mathcal{C}_{#2}(#3)}
\newcommand{\conecohF}[4]{H^{#1}\mathcal{C}_{#2}(#3,#4)}

\newcommand{\coneccoh}[3]{H^{#1}_c\mathcal{C}_{#2}(#3)}

\newcommand{\cech}[3]{\check{C}^{#1}(#2,#3)}

\newcommand{\catname}[1]{\text{\normalfont\sffamily{#1}}}
\newcommand{\vectR}{\catname{Vect}_\R}

\newcommand{\man}{\catname{Man}^\infty}
\newcommand{\manform}[1]{(\catname{Man}^\infty,Z^{#1})}
\newcommand{\manformc}[1]{(\catname{Man}^\infty,Z^{#1})_C}
\newcommand{\manformh}[1]{(\catname{Man}^\infty,Z^{#1})_H}

\newcommand{\symp}{\catname{Symp}}

\newcommand{\cdgaR}{\catname{cdga}_\mathbb{R}}
\newcommand{\cgaR}{\catname{cga}_\mathbb{R}}

\newcommand{\lla}{\ell_1}
\newcommand{\llb}{\ell_2}
\newcommand{\rr}{r}
\newcommand{\tts}{s}
\newcommand{\kk}{q}
\newcommand{\pp}{p}

\newcommand{\ppal}{p_\alpha}
\newcommand{\EE}{X}
\newcommand{\Ua}{U_1}
\newcommand{\Ub}{U_2}
\newcommand{\Ual}{U_\alpha}
\newcommand{\Ube}{U_\beta}
\newcommand{\Uab}{U_{12}}
\newcommand{\Va}{\pi^{-1}(U_1)}
\newcommand{\Vb}{\pi^{-1}(U_2)}
\newcommand{\Val}{\pi^{-1}(U_\alpha)}
\newcommand{\Vab}{\pi^{-1}(U_{12})}
\newcommand{\Pa}{\Phi_1}
\newcommand{\Pb}{\Phi_2}
\newcommand{\Pab}{\Phi_{12}}
\newcommand{\Pal}{\Phi_\alpha}
\newcommand{\Pbe}{\Phi_\beta}
\newcommand{\psia}{\psi_1}
\newcommand{\psib}{\psi_2}
\newcommand{\psiab}{\psi_{12}}
\newcommand{\psial}{\psi_{\alpha}}
\newcommand{\psiF}{\psi_F}
\newcommand{\khat}{\widehat{\kappa}}
\newcommand{\khata}{\widehat{\kappa}_1}
\newcommand{\khatb}{\widehat{\kappa}_2}

\newcommand{\tpsi}{\tilde{\psi}}

\theoremstyle{plain}
\newtheorem{thm}{Theorem}[section]
\newtheorem{theorem}[thm]{Theorem}
\newtheorem{lemma}[thm]{Lemma}
\newtheorem{corollary}[thm]{Corollary}
\newtheorem{remark}[thm]{Remark}
\newtheorem{proposition}[thm]{Proposition}

\theoremstyle{definition}
\newtheorem{rem}[thm]{Remark}
\newtheorem{definition}[thm]{Definition}
\newtheorem{exple}[thm]{Example}

\newtheorem*{acknowledgements}{Acknowledgements}

\numberwithin{equation}{section}

\def\temp{&} \catcode`&=\active \let&=\temp

\title{Mapping Cone Cohomology and Fibrations}
\author{Poom Lertpinyowong, Daniel Morrison, Chung-Jun Tsai, \\Li-Sheng Tseng, and Shing-Tung Yau}

\date{}

\begin{document}

\maketitle
\begin{abstract}
Mapping cone cohomology of differential forms is an invariant of smooth manifolds defined with respect to a closed differential form. In this context, we define natural cone maps between smooth manifolds together with their specified closed forms and also present basic properties of the mapping cone cohomology analogous to those known for the standard de Rham cohomology, including Poincar\'e lemmas, Poincar\'e duality, and the Mayer-Vietoris method. Moreover, we study the mapping cone cohomology on product manifolds and obtain formulas dependent on the choice of the closed form on the product space.  We further introduce novel classes of fibrations where the specified closed form satisfies certain compatibility conditions.  For such fibrations, we establish methods to compute the mapping cone cohomology including using mapping cones of double complexes and proving mapping cone versions of the Leray-Serre spectral sequence.%%
\end{abstract}
\tableofcontents

\section{Introduction}\label{SecIntro}

We begin first by relating the initial motivation for this work.  The de Rham cohomology detects only the topological structure of a manifold and not any additional geometrical structure. On symplectic manifolds, Tsai-Tseng-Yau (TTY) introduced in \cite{TTY} 
a new family of cohomologies of differential forms that depend explicitly on the symplectic structure (see also \cite{TY1, TY2}). 

As the construction of the TTY cohomologies is somewhat novel, for instance, they involve second-order differential operators, a question that arose was how computable are the TTY cohomologies?  More specifically, with symplectic manifolds having a description in terms of Lefschetz pencils \cite{don96}, can we explicitly calculate the TTY cohomologies for any symplectic Lefschetz fibration, and also under symplectic operations such as blow-ups and fiber sums?

In the decade following the work of \cite{TTY}, two notable advances in our understanding of the TTY cohomologies took place.  The first was the result of Tanaka-Tseng
in \cite{TT} that the TTY cohomologies, which we shall denote by $H^\bullet\mathcal{F}_p(M^{2n},\omega)$ for $p=0, 1, \ldots, n-1$, are isomorphic to a special family of mapping cone cohomologies, constructed from the de Rham complex $(\Omega^\bullet(M), d)$ mapping to itself by the wedge product  $\omega^{p+1}\wedge: \Omega^\bullet \to \Omega^{\bullet + 2(p+1)}$.    The second was the subsequent realization by Clausen-Tang-Tseng in \cite{CTT} that the Tanaka-Tseng symplectic mapping cone cohomologies are in fact special cases of a very general class of mapping cone cohomologies, which can be defined for any smooth manifold, odd- or even-dimensional, and with respect to any specified closed differential form on the manifold.  
With these two insights, it became worthwhile to ask not just how to calculate the TTY cohomologies for a symplectic manifold, but instead, to build up the machinery to calculate the more general mapping cone cohomology with respect to any specified closed differential form on an arbitrary smooth manifold.  And addressing this broad question is the main aim of this paper, where we lay out the foundational properties that will allow us to calculate mapping cone cohomologies in many standard constructions of smooth manifolds.  

In a separate forthcoming paper \cite{LMTTY2}, we will return to our initial motivation and apply the results of this paper to symplectic manifolds and calculate the TTY cohomologies in various contexts such as blow-ups, symplectic sums, and Lefschetz fibrations.

Let us turn to describe the general mapping cone complex and its associated cohomology as presented in \cite{CTT}. On a manifold $M$ with respect to a specified closed $\ell$-form $\psi$, the \textit{mapping cone complex} $(\coneF{\bullet}{}{M}{\psi},d_{\mathcal{C}})$ involves two copies of the de Rham complex and is defined with elements
\[\coneF{j}{}{M}{\psi} :=\Omega^j(M)\oplus \Omega^{j-\ell+1}(M)\]
for $j\in\mathbb{Z}$ (and non-trivial for $j=0, 1, \ldots, m+\ell-1$).  The differential  is given by 
\begin{align*}
\dC: ~~~ \coneF{j}{}{M}{\psi}~~&\longrightarrow~~~\quad\quad\coneF{j+1}{}{M}{\psi}\\
\begin{pmatrix} A_j \\ B_{j-\ell+1} \end{pmatrix} ~&\longmapsto ~\begin{pmatrix} d & \psi \w \\ 0 & (-1)^{\ell-1} d \end{pmatrix}  \begin{pmatrix} A_j \\ B_{j-\ell+1} \end{pmatrix} 
\end{align*}
which consists of the usual exterior derivative acting on both de Rham forms in addition to a mixing term, $\psi\w$, which encodes the data of the specified closed form.  In particular, we have
\[d_{\mathcal{C}}(A_j,B_{j-\ell+1})=(d A_j+\psi\wedge B_{j-\ell+1},(-1)^{\ell-1}dB_{j-\ell+1})\,.\]  
It is straightforward to check that $d_{\mathcal{C}} d_{\mathcal{C}} = 0$, and this leads to the mapping cone cohomology:
\begin{align*}
\conecohF{j}{}{M}{\psi} 
= \dfrac{\ker d_C \cap \coneF{j}{}{M}{\psi}}{\im d_C \cap \coneF{j}{}{M}{\psi}}.
\end{align*}
To be concise, we shall often refer to the mapping cone cohomology as just the \textit{cone cohomology} and denote it by $\conecoh{\bullet}{}{M}$ if the specified form is evident from the context. On a symplectic manifold $(M^{2n}, \om)$, the mapping cone cohomology with respect to $\psi=\om^{p+1}$ is isomorphic to the TTY cohomology, that is, $\conecohF{\bullet}{}{M}{\om^{p+1}} \cong H^\bullet\mathcal{F}_p(M^{2n},\omega)$ \cite{TT}.

The mapping cone cohomology has a simple algebraic description.  Notice that the cone complex sits inside a short exact sequence of chain complexes,
\[0\to (\Omega^j(M), d) \xrightarrow{\bar\pi} (\cone{j}{}{M, \psi}, \dC) \xrightarrow{\underline{\pi}} (\Omega^{j-\ell+1}(M), (-1)^{\ell-1}d)\to 0\]
where $\bar\pi$ denotes the inclusion to the first component of $\cone{j}{}{M, \psi}=\Omega^j(M)\oplus \Omega^{j-\ell+1}(M)$ and $\underline{\pi}$ the projection to the second component.  The resulting long exact sequence of cohomologies then implies the following:
\begin{align*}
    \conecoh{j}{}{M,\psi}& \cong \ker ([\psi]\wedge:H^{j-\ell+1}(M)\to H^{j+1}(M))\\ & \qquad\qquad \oplus ~\operatorname{coker}([\psi]\wedge:H^{j-\ell}(M)\to H^j(M))\,.
\end{align*}
It is evident from this algebraic relation that the cone cohomology is explicitly dependent on the cohomology class $[\psi]\in H^\ell(M)$.  Essentially, the cone cohomology captures the information of the product structure of the de Rham cohomology ring with respect to $[\psi]\w$.    

In a sense, the cone cohomology is a relatively simple geometrical invariant to consider on any manifold $M$ with a specified closed form $\psi$ picked out, which we will denote by $(M, \psi)$.  In Sections  \ref{SecPrelim}, \ref{SecPullbacks} and \ref{SecAnalog}, we start by laying out the foundational properties of the cone cohomology $\conecoh{\bullet}{}{M, \psi}$.  It turns out for certain choices of the form $\psi$, many well-known properties of the de Rham cohomology, such as Mayer-Vietoris, Poincar\'e Duality, and Leray-Hirsch Theorem, have cone cohomology counterparts.  Of note, a novelty arises when considering maps between pairs of  $(M, \psi_M) \to (N, \psi_N)$, where $\psi_M$ and $\psi_N$ are the specified closed $\ell$-forms on $M$ and $N$, respectively.  Standardly, we should consider smooth maps from $f: M \to N$ and use the induced pullback $f^*$ to map the closed form $\psi_N$ on $N$ to $f^*\psi_N$ on $M$.  However, the cone cohomology suggests a much broader class of maps to consider.  Being only able to detect the $[\psi]$-cohomology class, it is natural to consider what we shall call a \textit{cone map}, $f_\mu: (M, \psi_M) \to (N, \psi_N)$, consisting of the pair $f_\mu:= (f, \mu)$ such that 
\begin{align*} 
(1)~& f: M\to N ~\text{is~a~smooth~map};  \\
(2)~&f^*\psi_N = \psi_M + d\mu\,, ~{\text{for some}}~ \mu \in \Om^{\ell-1}(M).
\end{align*}
Any cone map $f_\mu=(f, \mu)$ where $f$ is a diffeomorphism would clearly preserve the cone cohomology groups, i.e. $\conecoh{\bullet}{}{M, \psi_M}\cong \conecoh{\bullet}{}{N, \psi_N}$. 

A main aim of this paper is to consider the calculation of the cone cohomology on manifolds that can be described as fibrations.  For the de Rham cohomology, the general computational tool on fibrations is the Leray-Serre spectral sequence. We may ask whether there are analogous methods for the cone cohomology. Of course,  a main difference in the cone case is that we now carry a specified closed form, and hence, different choices of the specified form may require the use of different computational methods.

The simplest fibrations are the trivial bundles, i.e. the product manifolds. For such manifolds, the well-known K\"unneth formula provides the description of  the de Rham cohomology on the product space:
\[H^j(M\times N)\cong\bigoplus_{i=0}^j H^i(M)\otimes H^{j-i}(N)\,.\] 
An immediate question would be whether there is a K\"unneth-type formula for cone cohomologies.  In general, a K\"unneth-type formula is not natural for cone cohomologies.  This can be seen clearly from the geometrical description of the cone cohomology described in \cite{TT,CTT}.  When $\psi$ is an even degree integral closed form, i.e. $[\psi]\in H^{2r}(M, \mathbb{Z})$,  then there exists an $S^{2r-1}$ sphere bundle $E\to M$ with Euler class $e(E)= 2N[\psi]$, for some positive integer $N$ \cite{GSW}.  Importantly, the cone cohomology of $(M, \psi)$ becomes equivalent to the de Rham cohomology of $E$, that is, we have the simple interpretation, $ \conecoh{\bullet}{}{M,\psi}\cong  H^{\bullet}(E)$.  From this perspective of the cone cohomology as the de Rham cohomology of a higher dimensional sphere bundle, 
we can consider the product of $(M_1, \psi_1)$ and $(M_2, \psi_2)$, where  for $i=1,2$, $[\psi_i] \in H^{2r}(M_i, \mathbb{Z})$ and we also define the projection $\pi_i: M_1 \times M_2 \to M_i$.  Let $E_1\to (M_1, \psi_1)$ and $E_2 \to (M_2, \psi_2)$ be the associated $S^{2r-1}$ sphere bundles. Clearly, we would expect the cone cohomology of the product $(M_1\times M_2, \pi_1^*\psi_1 + \pi_2^*\psi_2)$ to be equivalent to the de Rham cohomology of an $S^{2r-1}$ sphere bundle $E_{12}\to (M_1\times M_2)$ and not the de Rham cohomology of the product of $E_1 \times E_2$.

Yet, the cone cohomology on the manifold $M_1\times M_2$, as we have emphasized, is dependent on the choice of the closed $\ell$-form, $\psi\in \Om^\ell(M_1\times M_2)$.  For if we choose $[\psi]=\pi_1^*[\psi_1]$, then we have the following:
\begin{theorem}[A Cone Product Formula]
    Suppose $M_1$ and $M_2$ are smooth manifolds such that at least one of them has a finite good cover. Let both $M_1$ and $M_1\times M_2$ be equipped with a closed $\ell$-form, $\psi_1\in\Om^\ell(M_1)$ and $\psi\in\Om^\ell(M_1\times M_2)$, respectively. When $[\psi]=\pi_1^*[\psi_1]$, we have the following relation between the cone cohomologies:
    \begin{align}%\label{conepf}
    \conecoh{j}{}{M_1\times M_2,\psi}\cong\bigoplus_{i=0}^j \conecoh{i}{}{M_1,\psi_1}\otimes H^{j-i}(M_2)\,.
    \end{align}
\end{theorem}

We will prove this theorem and consider other choices of $\psi\in\Om^\ell(M_1\times M_2)$ for the cone cohomology of $M_1\times M_2$ in Section \ref{SubSecKun}. We point out that this cone product formula is asymmetrical, and in fact, we have a natural cone map projection $\pi_{1,\mu}: (M_1\times M_2, \psi) \to (M_1, \psi_1)$, where $\pi^*_1 \psi_1=\psi + d\mu$ for some $\mu\in \Om^{\ell-1}(M_1\times M_2)$.  Here, $(M_1, \psi_1)$ plays the role of the base space while $M_2$ acts as a fiber.  The theorem is suggestive that we can obtain good formulas for the cone cohomology of fiber bundles of the type, $F\hookrightarrow  (X, \psi_X) \to (M, \psi_M)$ if we specify the closed form $\psi_X\in\Om^\ell(X)$ to be the cone pullback of a closed form $\psi_M\in \Om^\ell(M)$.

In Section \ref{SecGysin}, we will investigate this type of fiber bundle in the special case where the fiber is a sphere.  We recall that in the de Rham case, the cohomology of a sphere bundle,  $S^{\kk-1}\hookrightarrow X\xrightarrow{\pi} M$, for $\kk\geq 2$ is described by what is called the Gysin sequence:
\[\cdots\xrightarrow{} H^{j-1}(M)\xrightarrow{\pi^*}H^{j-1}(X)\xrightarrow{\pi_*} H^{j-\kk}(M)\xrightarrow{e(X) \wedge} H^{j}(M)\xrightarrow{}\cdots\,,\]
where $e(X)$ is the Euler class of $X$ and $\pi_*$ is the integration along the fibers.  In the cone case, we find an analogous statement:
\begin{theorem}[Cone Gysin Sequence]\label{CGSIntro}
For a sphere bundle $S^{\kk-1}\hookrightarrow (X,\psi_X)\xrightarrow{\pi}(M, \psi_M)$ for $q\geq 2$ with structure group in $SO(\kk)$ and the closed $\ell$-forms, $\{\psi_M, \psi_X\}$, related by $\pi^*\psi_M=\psi_\EE + d\mu$ for some $\mu\in \Om^{\ell-1}(X)$, we have the following long exact sequence:
\begin{align*}
\cdots 
\xrightarrow{} \conecoh{j-1}{}{M,\psi_M}\xrightarrow{\pi^*_\mu}\conecoh{j-1}{}{\EE,\psi_\EE}\xrightarrow{\widehat\pi^S_*} \conecoh{j-\kk}{}{M,\psi_M}\xrightarrow{e(\EE)\w} \conecoh{j}{}{M,\psi_M}\xrightarrow{}\cdots
\end{align*}
where $e(X)$ is the Euler class, $\pi^*_\mu$ is the cone pullback map with respect to $\mu$, and $\widehat\pi^S_*$ is the cone integration along the fiber.
\end{theorem}
Our proof of this cone Gysin sequence makes use of the relative version of the cone cohomology and also requires us to define the notion of integrating cone forms along sphere fibers.  As part of the proof, we also obtain a cone version of the Thom isomorphism in Section \ref{thom}.

It is also interesting to consider the case where the specified closed form $\psi_X\in\Om^\ell(X)$ relates to a closed form on the fiber, $\psi_F\in \Om^\ell(F)$.  An example would be a symplectic fibration where the fiber $(F, \om)$ is a symplectic manifold, the transition functions take values in Symp$(F, \om)$, and there is a compatible symplectic form $\psi_X$ on $X$.  We can easily generalize this notion for an arbitrary closed $\ell$-form on the fiber to define an $(F, \psi_F)$-bundle.  To relax the condition, we more generally define an $(F,[\psi_F])$-bundle whose structure group is $\big\{\varphi\in\operatorname{Diff}(F):\varphi^*[\psi_F]=[\psi_F]\big\}$ instead of $\big\{\varphi\in\operatorname{Diff}(F):\varphi^*\psi_F=\psi_F\big\}$. The precise definition of an $(F, \psi_F)$-bundle and an $(F, [\psi_F])$-bundle will be given in Section \ref{SecWang}, see Definition \ref{def:bundlewithform} and Definition \ref{def:bundlewithclass}, respectively.  

We will work out explicitly the cone cohomology of the $(F, [\psi_F])$ bundles over spheres.  The computations have similarities to the de Rham case where 
the cohomology of an $F$-bundle, $F\hookrightarrow E\xrightarrow{\pi} S^\kk$, is given by the Wang exact sequence:
\[\cdots\to H^j(E)\to H^j(F)\to H^{j-\kk+1}(F)\to H^{j+1}(E)\to \cdots\,.\]
In the cone case, by a careful use of the Mayer-Vietoris sequence for cone cohomology given in Theorem \ref{CMV}, we obtain the following:
\begin{theorem}[Cone Wang Sequence]
Let  $(E,\psi)$ be an $(F,[\psi_F])$-bundle over $S^\kk$ for $\kk\geq 1$. Then there is a long exact sequence
\begin{align*}
\begin{tikzcd}
% \,\!\!\!& 
\!\!\cdots & \conecohF{j}{}{E}{\psi}&  \conecohF{j}{}{F}{\psi_F} & \conecohF{j-\kk+1}{}{F}{\psi_F}  & \conecohF{j+1}{}{E}{\psi} & \cdots
 %& \,\!
	   \arrow[from=1-1, to=1-2]
	   \arrow["\mathbb{d}_1", from=1-2, to=1-3]
	   \arrow["\mathbb{d}_2", from=1-3, to=1-4]
	   \arrow["\mathbb{d}_3", from=1-4, to=1-5]
	   \arrow[from=1-5, to=1-6]
\end{tikzcd}
\end{align*}
where the homomorphisms $\{ \mathbb{d}_1,\mathbb{d}_2,\mathbb{d}_3\}$ are given in \eqref{CWSq1} for $q=1$ and \eqref{CWSq2} for $q\geq 2$.  
\end{theorem}
Of note, the homomorphisms  $\{ \mathbb{d}_1,\mathbb{d}_2,\mathbb{d}_3\}$ of the above cone Wang sequence have highly non-trivial expressions involving cone pullbacks, projections, and Mayer-Vietoris connecting homomorphisms.  To exhibit its various subtleties, we apply the cone Wang sequence to compute various examples in Section \ref{SecWangEx}. 

The cone Gysin sequence and cone Wang sequence represent two types of fibrations equipped with a specified closed form: one where the specified closed form relates to the base space and the other where the closed form relates to the fiber space. Just as in the de Rham case where the cohomology of a fibration can be computed by the Leray-Serre spectral sequence, it is also possible to derive both exact sequences from cone versions of the Leray-Serre spectral sequence.  In Section \ref{SecLeray}, we present this perspective by considering different versions of the mapping cone of the \v{C}ech-de Rham double complex.  Two distinct cone Leray-Serre spectral sequences are highlighted in the two theorems below.  The first, Theorem \ref{FCLSSS}, can be used to obtain the cone Wang sequence and actually allows for a more general type of fibration, which we call a $Z^\ell$-fibration.  This is a Serre-type fibration defined in the context of smooth manifolds with a specified closed form (see Definition \ref{Zellfibration}). It is defined by utilizing a notion of form-preserving homotopy given in \cite{TT} described in Section \ref{homotopy}. The second cone Leray-Serre spectral sequence, Theorem \ref{SCLSSS}, on the other hand, is better suited for deriving the cone Gysin sequence.  
\begin{theorem}[First Cone Leray-Serre Spectral Sequence]\label{FCLSSS}
    Let $(E,\psi_E)$ and $(F,\psi_F)$ be smooth manifolds equipped with a closed $\ell$-form. Suppose $M$ is a smooth connected manifold such that
    \vspace{-.25cm}
    \begin{enumerate}
        \item[(a)] $\pi:E\to M$ is an $(F,\psi_F)$-bundle, or
        \item[(b)] $\pi:E\to M$ is an $(F,[\psi_F])$-bundle, or
        \item[(c)] $\pi:E\to M$ is a $Z^\ell$-fibration with generic fiber $(F,\psi_F)$.
    \end{enumerate}
    \vspace{-.25cm}
    For a good cover $\mathfrak{U}$ of $M$, there is a spectral sequence $\{E_\rr\}$ converging to $\conecoh{\bullet}{}{E}$ whose second page is
    \[E^{j,k}_2=\check{H}^j(\mathfrak{U},\mathscr{H}^k\mathscr{C})\,,\]
    where $\mathscr{H}^k\mathscr{C}$ is the locally constant presheaf $\mathscr{H}^k\mathscr{C}(U)=\conecoh{k}{}{\pi^{-1}U}$ on $\mathfrak{U}$. If $M$ is simply connected and $\conecoh{k}{}{F}$ is finite-dimensional, then
    \[E^{j,k}_2=H^j(M)\otimes\conecoh{k}{}{F}\,.\]
\end{theorem} 
\begin{theorem}[Second Cone Leray-Serre Spectral Sequence]\label{SCLSSS}
Let $(M,\psi_M)$ be a smooth connected manifold with a closed $\ell$-form and $F$ be a smooth manifold. Suppose $\pi:E\to M$ is a smooth Serre fibration with generic fiber $F$ and $E$ is equipped with a closed $\ell$-form $\psi_E$ such that $\pi^*[\psi_M]=[\psi_E]$.

For a good cover $\mathfrak{U}$ of $M$, there is a spectral sequence $\{E_\rr\}$ converging to $\conecoh{\bullet}{}{E}$ whose second page is
    \[E^{j,k}_2=\conecoh{j}{}{\mathfrak{U},\mathscr{H}^k}\,,\]
    where $\mathscr{H}^k$ is the locally constant presheaf $\mathscr{H}^k(U)=H^k(\pi^{-1}U)$ on $\mathfrak{U}$. If $M$ is simply connected and $H^k(F)$ is finite-dimensional, then
    \[E^{j,k}_2=\conecoh{j}{}{M}\otimes H^k(F)\,.\]
\end{theorem}

\medskip

\begin{acknowledgements}
    We thank David Clausen, Si Li, Xiang Tang, and Jiawei Zhou for many helpful discussions. The first author would like to acknowledge the support of The Queen Sirikit Scholarship. The third author would like to acknowledge the support of the Taiwan NSTC grant 112-2628-M-002-004-MY4. 
\end{acknowledgements}

\section{Preliminaries}\label{SecPrelim}

\subsection{Cone Cohomology}\label{PrelimCone}
Let $M$ be a smooth manifold of dimension $m$ and $\psi\in \Omega^\ell(M)$ a closed $\ell$-form. We define $(\coneF{\bullet}{}{M}{\psi},d_{\mathcal{C}})$, the mapping cone complex with respect to $\psi$, as
\begin{align*}
\cdots\to \coneF{j-1}{}{M}{\psi}\xrightarrow{ d_{\mathcal{C}}} \coneF{j}{}{M}{\psi}\xrightarrow{ d_{\mathcal{C}}} \coneF{j+1}{}{M}{\psi}\to\cdots
\end{align*}
where for all $j\in\mathbb{Z}$,
\begin{align}\label{conedef}
\coneF{j}{}{M}{\psi} :=\Omega^j(M)\oplus \Omega^{j-\ell+1}(M)\,,
\end{align}
and the differential is given by
\begin{align}\label{conedC}
d_{\mathcal{C}} :~ \coneF{j}{}{M}{\psi}\quad&\longrightarrow\qquad\quad \coneF{j+1}{}{M}{\psi}\\
(A_j,B_{j_\ell}) \quad &\longmapsto ~~ (d A_j+\psi\wedge B_{j_\ell},(-1)^{\ell-1}dB_{j_\ell})\,.\nonumber
\end{align}
Here and throughout, we will use a shorthand notation where $j_\ell:=j-\ell+1$. Since $\psi$ is $d$-closed, we have
\[\begin{split}
    d_{\mathcal{C}} d_{\mathcal{C}}(A_j,B_{j_\ell})&= d_{\mathcal{C}}(d A_j+\psi\wedge B_{j_\ell},(-1)^{\ell-1}dB_{j_\ell})\\
    &=(ddA_j+(-1)^\ell\psi\wedge dB_{j_\ell}+(-1)^{\ell-1}\psi\wedge dB_{j_\ell},ddB_{j_\ell})=0
\end{split}\]
i.e. $(\coneF{\bullet}{}{M}{\psi}, d_{\mathcal{C}})$ is a cochain complex. To be brief, we will often refer to the complex as just the $\textit{cone complex}$ and use the simplified notation  $\cone{j}{}{M}$  for $\coneF{j}{}{M}{\psi}$ if the choice of $\psi$ is either self-evident or not important.  The cohomology of this cochain complex is called the \textit{mapping cone cohomology} or simply the \textit{cone cohomology}, and we shall denote it by 
$\conecohF{j}{}{M}{\psi}$ or simply, $\conecoh{j}{}{M}$.

We will also commonly write the cone form pair $(A_j,B_{j_\ell})$ as \begin{align}
A_j+\theta B_{j_\ell}\in \cone{j}{}{M, \psi}\,,
\end{align} 
where $\theta$ is a formal $(\ell-1)$-form satisfying $d\theta =\psi$. At times, we may denote $(\theta, \psi)$ by  $(\theta_{\psi}, \psi_M)$ if it is helpful to specify the manifold and the specified closed form. Under this notation, the differential $ d_{\mathcal{C}}$ can be seen as just the usual exterior derivative $d$,
\begin{align*} 
d_{\mathcal{C}}(A_j+\theta B_{j_\ell})&=dA_j+(d\theta)\wedge B_{j_\ell}+(-1)^{\ell-1}\theta(dB_{j_\ell})\\
&=(dA_j+\psi\wedge B_{j_\ell})+\theta \left((-1)^{\ell-1}(dB_{j_\ell})\right).
\end{align*}
Since the $d_\mathcal{C}$ operator is effectively  equivalent to $d$, we will also just write $d$ for $d_{\mathcal{C}}$ when the cone form is expressed as $A_j+\theta B_{j_\ell}$.

Let us point out that our cone complex is a special case of a general mapping cone construction in homological algebra (see for example \cite{weibel})  whenever there is a chain map between two chain complexes. In our case, the chain
map is given by $\eta\mapsto \psi\wedge \eta$ which is actually a closed element of $(\Omega^*(M),d,\wedge)$, the de Rham commutative differential graded algebra (cdga).   In fact, given any cdga $(A,d,\times)$, we can define a mapping cone complex with respect to any closed element of $A$. Algebraically, the mapping cone complex is an extension of the original de Rham complex making the chosen closed element exact. Indeed, much of our discussions in this section on the cone complex can be applied to any cdga.

\begin{rem}
    For a symplectic manifold $(M^{2n}, \omega)$, the $p$-filtered cone complex associated to a symplectic form studied in \cite{TT}  is  a special case of the cone complex $(\coneF{\bullet}{}{M}{\psi}, d_{\mathcal{C}})$ for the choice $\psi=\omega^{p+1}$ where $p=0, 1,\ldots,n-1$.
\end{rem}

The following maps $\bar\pi:A_j\mapsto A_j+\theta(0)$ and $\underline{\pi}:A_j+\theta B_{j_\ell}\mapsto B_{j_\ell}$ lead to the following short exact sequence of chain complexes,
\[0\to \Omega^j(M) \xrightarrow{\bar\pi} \cone{j}{}{M, \psi}\xrightarrow{\underline{\pi}} \Omega^{j-\ell+1}(M)\to 0\]
which results in a long exact sequence of cohomologies,
\begin{align}\label{coneseq}
\cdots \longrightarrow H^{j-\ell}(M)\xrightarrow{[\psi]\w} H^j(M)\xrightarrow{\bar\pi} \conecoh{j}{}{M,
\psi}\xrightarrow{\underline{\pi}} H^{j-\ell+1}(M)\xrightarrow{[\psi]\w} H^{j+1}(M)\longrightarrow\cdots
\end{align}
where the connecting homomorphism is precisely $[\psi]\wedge\,$. We shall call this exact sequence the \textit{cone exact sequence}.  It can be expressed concisely as a triangle diagram
\[
\begin{tikzcd}[row sep=large, column sep=small]
H^*(M) \arrow[rr, "\text{[}\psi\text{]}\wedge"] && H^*(M) \arrow[dl, "\bar\pi"] \\
& \conecoh{*}{}{M,\psi} \arrow[ul, "\underline{\pi}"] & 
\end{tikzcd}
\]
and implies the short exact sequence
\begin{align}\label{coneHseq}
0 \longrightarrow \coker \left([\psi]\w\right)|_{H^{j-\ell}(M)}\longrightarrow \conecoh{j}{}{M,
\psi}\longrightarrow \ker\left([\psi]\w\right)|_{H^{j-\ell+1}(M)}\longrightarrow 0
\end{align}
that gives the noncanonical isomorphism
\begin{equation}\label{coneformula}
    \conecoh{j}{}{M,\psi}\cong \ker ([\psi]\wedge:H^{j-\ell+1}(M)\to H^{j+1}(M))\oplus \operatorname{coker}([\psi]\wedge:H^{j-\ell}(M)\to H^j(M))\,.
\end{equation}

\begin{rem}\label{HCiso}
From \eqref{coneseq}-\eqref{coneformula}, we obtain the following statements:
\vspace{-.25cm}
    \begin{itemize}
        \item[(a)] For $\ell=0$ and $\psi\in\Omega^0(M)$ a non-zero constant, we have $\conecoh{j}{}{M,\psi}\cong 0$ for all $j$. Therefore, we shall from now on always assume $\ell>0$.
        \item[(b)] $\conecoh{j}{}{M,\psi}$ is only non-trivial for $j=0, 1, \ldots, (m+\ell-1)$. 
        \item[(c)] Generally, we have for $\ell\geq 2$, 
        \begin{align*}
        \conecoh{j}{}{M}\cong \begin{cases}
        H^j(M) &\text{ if }j=0,\ldots, \ell-2\\
         H^{j-\ell+1}(M)    &~\text{if } j=m+1, \ldots, (m+\ell-1)\,.
        \end{cases}
        \end{align*}
        \item[(d)] Although the construction of cone complex depends on $\psi$, the associated cone cohomology only depends on the de Rham class of $\psi$. In fact, if $\psi$ is exact, the cone cohomology depends only on the de Rham cohomology:
\begin{align}\label{tcoh}
\conecoh{j}{}{M,\psi}\cong H^{j}(M)\oplus H^{j-\ell+1}(M)\,,  \qquad \text{ when~}[\psi]=0\,.
\end{align}
In particular, for $U$ an open ball, we have the following:
\begin{align} \label{hconeU1}
\text{for~} \ell=1\,, \qquad &\conecoh{j}{}{U}\cong\begin{cases}
            \R^2 &\text{ if }j=0\\
            0 &\text{ otherwise}~,
        \end{cases}\\\label{hconeU2}
\text{for~} \ell\geq 2\,,\qquad  
         & \conecoh{j}{}{U}\cong\begin{cases}
            \R &\text{ if }j=0,\,\ell-1\\
            0 &\text{ otherwise}~.
        \end{cases}
\end{align}
        \item[(e)] For the Euler characteristic of the mapping cone complex, i.e. the alternating sum of the dimensions of $\conecoh{j}{}{M,\psi}$, we note that \eqref{coneseq} is an exact sequence of vector spaces.  Hence, the alternating sum of the dimensions of vector spaces must be equal to zero.   This implies the following:
\begin{align*}
\sum_{j=0}^{m+\ell-1} (-1)^j\dim \conecoh{j}{}{M,\psi}
&=\sum_{j=0}^{m+\ell-1} (-1)^j \dim H^j(M) +\sum_{j=0}^{m+\ell-1} (-1)^j \dim H^{j-\ell+1}(M)\\
&=\sum_{j=0}^{m} (-1)^jb_j(M)+\sum_{j=0}^{m} (-1)^{j+\ell-1}b_{j}(M)\\
&=\chi(M)+(-1)^{\ell-1}\chi(M)\\
&=\begin{cases}
0 & \text{ if } \ell\text{ is even}\\
2\chi(M) & \text{ if }\ell\text{ is odd}\,,
\end{cases}
\end{align*}
which is topological and only depends on the degree of $\psi$.  In particular, if $M$ is a closed manifold, then the Euler characteristic of the cone complex could only be non-zero if $M$ is even-dimensional and $\psi$ has odd degree.
    \end{itemize}
\end{rem}

\begin{exple}
    Suppose $M$ is a closed Riemann surface. By the classification, $M\cong \Sigma_g$, a surface of genus $g$, for some $g\geq 0$. So $H^0(M)\cong \R,H^1(M)\cong \R^{2g}$, and $H^2(M)\cong \R$. Any volume form $\omega$ on $M$ is closed (and symplectic). By (\ref{coneformula}), the cone cohomology groups of $(M,\omega)$ are the following:
\[\conecohF{j}{}{M}{\omega}\cong 
    \begin{cases}
        \R & j=0,3\\
        \R^{2g} & j=1,2\,.
    \end{cases}
\]
    More generally, let $\psi$ be a volume form of a closed, connected oriented manifold $M$ of arbitrary dimension $m$. We have
    \[\conecohF{j}{}{M}{\psi}\cong \begin{cases}
        H^j(M) & j<m\\
        H^{j-m+1}(M) & j\geq m\,.
    \end{cases}\]
\end{exple}

\begin{exple}
    Let $\{d\phi,d\lambda\}$ be generators of $H^1(\Sigma_1)$. Let $\psi=ad\phi+bd\lambda$ where $(0,0)\neq (a,b)\in \R^2$. We have $[\psi]\wedge:H^j(\Sigma_1)\to H^{j+1}(\Sigma_1)$ is of rank $1$ for $j=0,1$ and of rank $0$ otherwise. It follows that $\conecohF{j}{}{\Sigma_1}{\psi}\cong \R,\R^2,\R$ for $j=0,1,2$ and vanishes otherwise. Observe that $H^1(\Sigma_1)\cong \R^2$ is partitioned into $\{0\}\sqcup (\R^2\setminus\{0\})$ such that forms in the same set give the same cone cohomology. For a more complicated case, such a partition could be harder to describe.
\end{exple}
\begin{comment}
\begin{ques}
    It is not hard to see that non-zero scalar multiplication does not affect the cone cohomology. Let $H^\ell(M)=\{0\}\sqcup\coprod_{a\in\Lambda} P_a$ be a partition such that forms in $P_a$ give the same cone cohomology and forms in different sets give different cone cohomology. We may projectivized this partition $\R P^{b_\ell(M)-1}=\coprod_{a\in\Lambda}[P_a]$. Can we geometrically describe this partition?
\end{ques}
\end{comment}

\begin{exple}
    Let $N$ be a smooth manifold and let $M=T^*N$ be its cotangent bundle equipped with the canonical symplectic structure $\omega=-d\alpha$ where $\alpha$ is the tautological one-form. Since $\omega$ is exact, it immediately follows that its cone cohomology groups with respect to the symplectic structure are 
$\conecohF{j}{}{M}{\omega^{p+1}}\cong H^{j}(M)\oplus H^{j-2p-1}(M)$.
\end{exple}

\begin{exple}\label{expleCPn}
    Recall that the de Rham cohomology of the complex projective space $\CP{n}$ is generated by $\{1,\omega,\omega^2,\ldots,\omega^n\}$ where $\omega$ is the standard symplectic form. The map $[\psi]\wedge=[\omega]\wedge$ is an isomorphism on $H^0,H^1,\ldots,H^{2n-1}$. It follows that $\conecohF{j}{}{\CP{n}}{\omega}\cong \R$ for $j=0,2n+1$ and vanishes otherwise. This coincides with the de Rham cohomology of $S^{2n+1}$ which is a circle bundle over $\CP{n}$, see \cite{TT}. Similarly, it can be shown that
   \[\conecohF{j}{}{\CP{n}}{\omega^{p+1}}
   \cong\begin{cases}
        \R &  j=0,2,\dots, 2p,2n+1,2n+3,\dots, 2n+2p+1 \\
        0 &  \text{ otherwise}\,.
    \end{cases}\]
\end{exple}

\begin{rem}\label{geo-sphere-bundle}
    Generally, if $\psi$ is an integral even form, an odd sphere bundle $E$ over $M$ whose Euler class is $2N[\psi]$, for some positive integer $N$, serves as a geometric model for the cone cohomology associated to $\psi$, i.e. $H^j(E)\cong\conecohF{j}{}{M}{\psi}$  (see, for example, the discussion in \cite{TT}).  However, since the Euler class of an even sphere bundle over $\mathbb{R}$ always vanishes, this geometrical model does not extend to the case when $\psi$ is of odd degree.
\end{rem}

\begin{exple}\label{expleLefschetz}
    Suppose $(M^{2n},\omega)$ is a compact symplectic manifold satisfying the hard Lefschetz property, that is, $[\om]^k\wedge:H^{n-k}(M)\to H^{n+k}(M)$ is an isomorphism for $k=1,\dots,n$. We have $[\om]\wedge:H^{j}(M)\to H^{j+2}(M)$ is injective for $j\leq n-1$ and is surjective for $j\geq n-1$. It follows that
    \[\conecoh{j}{}{M, \om}\cong\begin{cases}
        \R^{b_j(M)-b_{j-2}(M)} &  j=0,\dots, n\\
        \R^{b_{j-1}(M)-b_{j+1}(M)} &  j=n+1,\dots, 2n+1,
    \end{cases}\]
    where $b_k(M)$ denotes the $k$-th Betti number of $M$. In particular, this holds for any compact K\"ahler manifold.
\end{exple}

\subsection{Product Structure on Cone Complexes}\label{PrelimProd}
Consider first the case where $\psi$ is an even degree form, i.e. $\ell$ is even. We equip $\cone{*}{}{M}$ with a product structure $\wedge:\cone{j}{}{M}\otimes \cone{k}{}{M}\to \cone{j+k}{}{M}$ defined by
\begin{align}\label{productdef}
(A_j+\theta B_{j_\ell})\wedge(A_k+\theta B_{k_\ell}):=A_j\wedge A_k+\theta(B_{j_\ell}\wedge A_k+(-1)^j A_j\wedge B_{k_\ell})\,.
\end{align}
Notice that $\theta$, being a formal $(\ell-1)$-form, is an odd degree form and so naturally satisfies $\theta\wedge \theta=0$.  The product defined in \eqref{productdef} is then just the usual wedge product. And so it is no surprise that this product would satisfy the Leibniz rule:
\[\begin{split}
    d_{\mathcal{C}}(C_j\wedge C_k)
    &= d(A_j\wedge A_k)+\psi\wedge(B_{j_\ell}\wedge A_k+(-1)^j A_j\wedge B_{k_\ell})-\theta d(B_{j_\ell}\wedge A_k+(-1)^j A_j\wedge B_{k_\ell})\\
    &=d A_j\wedge A_k+(-1)^j A_j\wedge dA_k+\psi\wedge B_{j_\ell}\wedge A_k+(-1)^j\psi\wedge A_j\wedge B_{k_\ell}\\
    &\qquad -\theta(d B_{j_\ell}\wedge A_k+ (-1)^{j+1}B_{j_\ell}\wedge d A_k+(-1)^j d A_j\wedge B_{k_\ell}+A_j\wedge dB_{k_\ell})\\
    &=(dA_j+\psi\wedge B_{j_\ell}-\theta d B_{j_\ell})\wedge(A_k+\theta B_{k_\ell})\\
    &\qquad  +(-1)^j(A_j+\theta B_{j_\ell})\wedge(d A_k+\psi\wedge B_{k_\ell}-\theta dB_{k_\ell})\\
    &=d_{\mathcal{C}}C_j\wedge C_k+(-1)^j C_j\wedge d_{\mathcal{C}}C_k\,.
\end{split}\]
It is also graded commutative:
\[\begin{split}
    C_j\wedge C_k &=(A_j+\theta B_{j_\ell})\wedge (A_k+\theta B_{k_\ell})\\
    &=A_j\wedge A_k+\theta(B_{j_\ell}\wedge A_k+(-1)^j A_j\wedge B_{k_\ell})\\
    &=(-1)^{jk}A_k\wedge A_j+\theta((-1)^{(j+1)k} A_k\wedge B_{j_\ell}+(-1)^{j(k+1)+j} B_{k_\ell}\wedge A_j)\\
    &=(-1)^{jk}\left(A_k\wedge A_j+\theta(B_{k_\ell}\wedge A_j+(-1)^k A_k\wedge B_{j_\ell})\right)\\
    &=(-1)^{jk}C_k\wedge C_j\,.
\end{split}\]
In fact, it is straightforward to check that $(\cone{*}{}{M},d_{\mathcal{C}},\wedge)$ forms a commutative differential graded algebra when $\psi$ is of even degree. 

Now for $\psi$ an odd degree form, $\theta$ would be a formal even degree form. The condition $\theta\wedge\theta=0$ no longer holds naturally.  We may still insist on formally imposing $\theta\w \theta =0$ and defining the product on $\cone{*}{}{M}$ as in \eqref{productdef} but without the $(-1)^j$ factor since $\theta$ now is even. However, such a product will not satisfy the Leibniz rule:
\begin{align}\label{oddLeibniz}
    d_{\mathcal{C}}C_j\wedge &C_k+(-1)^j C_j\wedge d_{\mathcal{C}}C_k \nonumber \\
    &=(dA_j+\psi\wedge B_{j_\ell}+\theta d B_{j_\ell})\wedge(A_k+\theta B_{k_\ell})+(-1)^j(A_j+\theta B_{j_\ell})\wedge(d A_k+\psi\wedge B_{k_\ell}+\theta dB_{k_\ell})\nonumber \\
    &= dA_j\wedge A_k+\psi\wedge B_{j_\ell}\wedge A_k+\theta(d A_j\wedge B_{k_\ell}+\psi\wedge B_{j_\ell}\wedge B_{k_\ell}+ d B_{j_\ell}\wedge A_k)\nonumber \\
    &\qquad +(-1)^jA_j\wedge dA_k+\psi\wedge A_j\wedge B_{k_\ell}+\theta\left(\psi \wedge B_{j_\ell}\wedge B_{k_\ell}+(-1)^j(B_{j_\ell}\wedge d A_k+ A_j\wedge dB_{k_\ell})\right)\nonumber \\
    &=d(A_j\wedge A_k)+\psi\wedge(B_{j_\ell}\wedge A_k+A_j\wedge B_{k_\ell})+\theta d(B_{j_\ell}\wedge A_k+ A_j\wedge B_{k_\ell})
    +2\theta(\psi\wedge B_{j_\ell}\wedge B_{k_\ell})\nonumber \\
    &=d_{\mathcal{C}}(C_j\wedge C_k)+2\theta(\psi\wedge B_{j_\ell}\wedge B_{k_\ell})\,.
\end{align}
The additional term on the right is due to the consistency requirement from $\theta \w \theta =0$ that $d(\theta\wedge\theta)= 2\,\theta\psi =0\,.$  It turns out that the cone complex can be modified such that a cdga structure can be defined when $\psi$ is an odd form \cite{CTT}. However, the resulting cohomology of this cdga is different from the cone cohomology and we shall leave the discussion of the modified cdga construction to Appendix \ref{AppOdd}.

\begin{rem}
    As mentioned in Remark \ref{geo-sphere-bundle}, when $\psi$ is an even form and also integral, the cone cohomology associated to $\psi$ has a geometric interpretation as the de Rham cohomology of an odd sphere bundle $E$ over $M$ \cite{TT}.  Hence, we can motivate the existence of a cone product structure when $\psi$ is an even form as representing the exterior product of the invariant differential forms on the odd sphere bundle $E$.  In contrast, when $\psi$ is of odd degree, the sphere bundle fails as a geometrical model and so there is no implication for the cone product structure. 
\end{rem}

Although the multiplication of two cone forms is not defined generally, we can always multiply a cone form by an ordinary differential form.  Specifically, we can define the left multiplication, $\Omega^j(M)\times\cone{k}{}{M}\to \cone{j+k}{}{M}$, by 
\begin{align}\label{weright}
\eta\wedge(A_k+\theta B_{k_\ell}):=\eta\wedge A_k+ (-1)^{j(\ell-1)}\,\theta \left(\eta\wedge B_{k_\ell}\right),
\end{align}
and also the right multiplication, $\cone{k}{}{M}\times\Omega^j(M)\to \cone{j+k}{}{M}$, by
\begin{align}\label{weleft}
(A_k+\theta B_{k_\ell})\wedge\eta:=A_k\wedge \eta+\theta (B_{k_\ell}\wedge\eta)\,.
\end{align}
From the above definitions, we have that $\eta\wedge C_k=(-1)^{jk} C_k\wedge\eta$. Moreover, $\cone{*}{}{M}$ is a $\Omega^*(M)$-module.

Now applying  $d_{\mathcal{C}}$ to \eqref{weright}, we find
\begin{align}\label{prodleft}
    d_{\mathcal{C}}(\eta\wedge C_k)&=d\eta \wedge A_k+(-1)^j\eta\wedge dA_k+(-1)^{(\ell-1)j}\psi\wedge \eta\wedge B_{k_\ell}\nonumber\\
    &\qquad +(-1)^{(\ell-1)(j+1)}\theta(d\eta \wedge B_{k_\ell}+(-1)^j \eta\wedge dB_{k_\ell})\nonumber\\
    &=d\eta\wedge C_k+(-1)^j\eta\wedge d_{\mathcal{C}}C_k\,.
\end{align}
And similarly to \eqref{weleft}, we have
\begin{align}\label{prodright}
    d_{\mathcal{C}}(C_k\wedge\eta)&=dA_k \wedge \eta+(-1)^k A_k\wedge d\eta+\psi\wedge B_{k_\ell}\wedge\eta+\theta((-1)^{\ell-1}dB_{k_\ell}\wedge \eta+(-1)^k B_{k_\ell}\wedge d\eta)\nonumber\\
    &=d_{\mathcal{C}}C_k\wedge \eta+(-1)^k C_k\wedge d\eta\,.
\end{align}
These Leibniz-type relations give rise to induced products on cohomology.  In particular, \eqref{prodleft} implies the product $H^j(M)\otimes \conecoh{k}{}{M}\to\conecoh{j+k}{}{M}$, and \eqref{prodright} implies the product $ \conecoh{j}{}{M}\otimes H^k(M)\to\conecoh{j+k}{}{M}$.  These products will have a useful role in later discussions. 

\subsection{Pullback Maps}\label{PrelimPull}
Any smooth map $f:M\to N$ between two smooth manifolds gives rise to a pullback of differential forms, $f^*:\Omega^j(N)\to \Omega^j(M)$, satisfying $d\,f^*=f^*d$.  Such is a chain map and induces a map on the de Rham cohomology, $f^*:H^j(N)\to H^j(M)$. Furthermore, we have for the pullback of the identity map, $\iden_M^*=\iden_{H^j(M)}$, and for the composition of two maps, $f:M\to N$ and $g:N\to L$,  $(g\circ f)^*=f^*\circ g^*$. This makes the $j$-th de Rham cohomology a contravariant functor from a category of smooth manifolds $\man$ to a category of real vector spaces $\vectR$. Since $f^*(A_j\wedge A_k)=f^*(A_j)\wedge f^*(A_k)$, we also have that the total space of forms $\Omega^*(-)$ is a contravariant functor from $\man$ to $\cdgaR$, the category of real commutative differential graded algebra, and the total de Rham cohomology $H^*(-)$ is a contravariant functor from $\man$ to $\cgaR$, the category of real commutative graded algebras.

The functorial property of the de Rham cohomology allows us to distinguish non-diffeomorphic spaces.  With the additional presence of a closed $\ell$-form, $\psi \in Z^\ell=\ker d \cap \Omega^\ell$, we introduce the category $\manform{\ell}$ whose objects are $(M,\psi)$ where $M$ is a smooth manifold and $\psi$ is a closed $\ell$-form on $M$, and the morphisms are smooth maps $f: (M, \psi_M) \to (N, \psi_N)$  preserving the specified closed $\ell$-forms, i.e. $f^*\psi_N=\psi_M$.  The cone cohomologies are then functors from 
$\manform{\ell}$ to $\vectR$.

Following \cite[Sec. 6.2]{TT}, given a smooth map $f:(M,\psi_M)\to (N,\psi_N)$ with $f^*\psi_N=\psi_M$, we define a pullback map on cone forms, $f^*:\cone{j}{}{N, \psi_N}\to \cone{j}{}{M, \psi_M}$ by
\begin{align}\label{conepull}
f^*(A_j+\theta_N B_{j_\ell})= f^* A_j+\theta_M f^* B_{j_\ell}\,.
\end{align}
Observe that
\[\begin{split}
    f^*(\dC(A_j+\theta_N B_{j_\ell}))&= f^* (dA_j+\psi_N\wedge B_{j_\ell}+(-1)^{\ell-1}\theta_N d B_{j_\ell})\\
    &=d(f^*A_j)+\psi_M\wedge f^*B_{j_\ell}+(-1)^{\ell-1} \theta_M d (f^*B_{j_\ell})\\
    &=\dC f^*(A_j+\theta_N B_{j_\ell})\,,
\end{split}\]
i.e. $f^*$ commutes with $\dC$. Thus, on the level of cohomology, we get an induced pullback map $f^*:\conecoh{j}{}{N}\to \conecoh{j}{}{M}$. It is not hard to see that this pullback map is functorial. Moreover for even $\ell$,
\[\begin{split}
    f^*(C_j\wedge C_k)&= f^*(A_j\wedge A_k+\theta_N(B_{j_\ell}\wedge A_k+(-1)^jA_j\wedge B_{k_\ell}))\\
    &=f^*(A_j\wedge A_k)+\theta_Mf^*(B_{j_\ell}\wedge A_k+(-1)^jA_j\wedge B_{k_\ell})\\
    &=(f^*(A_j)+\theta_Mf^*(B_{j_\ell}))\wedge (f^*(A_k)+\theta_Mf^*(B_{k_\ell}))\\
    &= f^*(C_j)\wedge f^*(C_k)\,.
\end{split}\]
Thus, when $\ell$ is even, $\cone{*}{}{-}$ gives a contravariant functor from $\manform{\ell}$ to $\cdgaR$ and $\conecoh{*}{}{-}$ is a contravariant functor from $\manform{\ell}$ to $\cgaR$.

\begin{rem}
On a symplectic manifold $(M^{2n}, \om)$, $\cone{*}{}{M, \om^{p+1}}$ for $p=0, 1, \ldots, n-1$, are contravariant functors from $\symp$ to $\cdgaR$, and $\conecoh{*}{}{M, \om^{p+1}}$ are contravariant functors from $\symp$ to $\cgaR$. Here, $\symp$ is the category of symplectic manifolds which is a full subcategory of $\manform{2}$.
\end{rem}

For odd $\ell$, we only have functors to the category of real cochain complex and $\vectR$. Note that for $\eta\in\Omega^j(M)$ and $C_k\in\cone{k}{}{M}$, we still have $f^*(\eta\wedge C_k)=f^*\eta\wedge f^*C_k$.

Since the cone exact sequence is central to  computing the cone cohomology from the de Rham cohomology, it is useful to point out that the pullback map is compatible with the cone exact sequence in the following sense:

\begin{proposition}\label{PropCommPull}
    If $f:(M,\psi_M)\to (N,\psi_N)$ is a smooth map such that $f^*\psi_N=\psi_M$, then the following diagram commutes:
    \small
    \[
    \begin{tikzcd}
    \cdots\arrow[r] & H^{j-\ell}(N)\arrow[d, "f^*"]\arrow[r,"\mathrm{[}\psi_N\mathrm{]}\wedge"] &H^j(N) \arrow[r, "\bar\pi"]\arrow[d, "f^*"] & \conecoh{j}{}{N, \psi_N} \arrow[d, "f^*"]\arrow[r,"\underline{\pi}"] & H^{j-\ell+1}(N) \arrow[d, "f^*"]\arrow[r,"\mathrm{[}\psi_N\mathrm{]}\wedge"] & H^{j+1}(N) \arrow[d,"f^*"] \arrow[r] &\cdots\\
    \cdots\arrow[r]& H^{j-\ell}(M)\arrow[r,"\mathrm{[}\psi_M\mathrm{]}\wedge"] &H^j(M) \arrow[r, "\bar\pi"] & \conecoh{j}{}{M, \psi_M} \arrow[r, "\underline{\pi}"] & H^{j-\ell+1}(M) \arrow[r,"\mathrm{[}\psi_M\mathrm{]}\wedge"] & H^{j+1}(M) \arrow[r] &\cdots
    \end{tikzcd}
    \]
    \normalsize
\end{proposition}
\begin{proof}
The commutativity of the two inner squares follows immediately from the fact that the pullback on cone forms acts on each term separately. The commutativity of the two outer squares follows from $f^*(\psi_N)=\psi_M$ and  $f^*(\eta\wedge \eta')=f^*(\eta)\wedge f^*(\eta')$ for $\eta, \eta' \in \Omega^*(N)$. 
\end{proof}

Applying the Five Lemma to the above diagram, we obtain the following:
\begin{corollary}
    Let $f:(M,\psi_M)\to (N,\psi_N)$ be a smooth map satisfying $f^*\psi_N=\psi_M$. Suppose $f^*$ is an isomorphism of the de Rham cohomology groups. Then $f^*$
    is also an isomorphism of the cone cohomology groups.
\end{corollary}

More generally, for quasi-isomorphic maps between two cdgas, we also have the following:
\begin{proposition}\label{cdgaf}
    Let $(A^\bullet,d_A,\times_A)$ and $(B^\bullet,d_B,\times_B)$ be cdgas and $f:A^\bullet\to B^\bullet$ be a map of cdgas which is a quasi-isomorphism. Suppose $\psi\in A$ is a closed element of degree $\ell$. Then
    \[\begin{split}
        f_\mathcal{C}:\coneF{\bullet}{}{A}{\psi}&\to\coneF{\bullet}{}{B}{f\psi}\\ \alpha+\theta_A\beta&\mapsto f(\alpha)+\theta_B f(\beta)
    \end{split}\]
    is a quasi-isomorphism.
\end{proposition}

\subsection{Reducing Maps}\label{PrelimRed}
Suppose $\psi$ can be expressed as $\psi=\psi_r\w\psi_s$, that is, the wedge product of two closed forms, $\psi_r,\psi_s$ on $M$ of degree $r$ and $s$, respectively. In this case, we can write down three different cone complexes $\coneF{\bullet}{}{M}{\psi_r},\coneF{\bullet}{}{M}{\psi_s}$, and $\coneF{\bullet}{}{M}{\psi_r\wedge\psi_s}$. 
We can relate the three cone complexes by the following $reducing~maps$: 
\small
\begin{align} \label{Reducemap}
    q_{\psi_s}&\!:\; \coneF{j}{}{M}{\psi_r\wedge\psi_s}\quad\longrightarrow\quad\coneF{j}{}{M}{\psi_r}\,,\quad~~~~~
    q_{\psi_r}\!:\;\coneF{j}{}{M}{\psi_r\wedge\psi_s}~\;\longrightarrow\quad\quad\coneF{j}{}{M}{\psi_s}\,,\quad\\
    &~~ A_j+\theta_{\psi_r\wedge\psi_s} B_{j_{r+s}} ~\longmapsto\, A_j\!+\!\theta_{\psi_r}\psi_s \wedge B_{j_{r+s}}\,,\quad~
    A_j+\theta_{\psi_r\wedge\psi_s} B_{j_{r+s}}\;\longmapsto\, A_j\!+\!(-1)^{rs}\theta_{\psi_s}\psi_r \wedge B_{j_{r+s}}. \nonumber
\end{align} 
\normalsize
It is straightforward to check that both are chain maps.  They also reduce the length of the cone complex.  For instance, $q_{\psi_s}$ maps from a cone complex of length $(m+r+s-1)$ 
to one of length $(m+r-1)$, the difference being the degree of the form $\psi_s$. 
These reducing maps are generalizations of the filtered-reducing map on a symplectic manifold as discussed in \cite[Sec. 6]{TT}, reducing $\psi=\omega^{p+r+1}$ to $\psi=\omega^{p+1}$.

Now let $N$ be a smooth manifold with a closed $r$-form $\psi'_r$ and a closed $s$-form $\psi'_s$. Suppose $f:M\to N$ satisfies $f^*\psi'_r=\psi_r, f^*\psi'_s=\psi_s$, and hence $f^*(\psi'_r\wedge\psi'_s)=\psi_r\wedge\psi_s$. It is not hard to see that both $f^* q_{\psi'_r}=q_{\psi_r} f^*$ and $f^* q_{\psi'_s}=q_{\psi_s} f^*$. Moreover, if $r$ and $s$ are even, then $q_{\psi_r}$ and $q_{\psi_s}$ are maps between cone cdgas.

\section{Cone Maps}\label{SecPullbacks}

Let $(M,\psi_M)$ and $(N,\psi_N)$ be smooth manifolds equipped with a closed $\ell$-form. Let $f:M\to N$ be a smooth map. As mentioned in the last section, if $f$ satisfies $f^*\psi_N=\psi_M$, then $f^*(A+\theta_N B)=f^*A+\theta_M f^* B$ defines a pullback map on cone forms. However, it is clear from \eqref{HCiso} that the cone cohomology only depends on the de Rham class of the specified closed form.  This suggests that we should consider a broader set of maps between $(M,\psi_M)$ and $(N,\psi_N)$ that preserve the cone cohomology groups.  These would be smooth maps $f:M\to N$ such that $f^*[\psi_N]=[\psi_M]$ at the level of de Rham class, or more precisely, $f^*\psi_N=\psi_M+d\mu$ for some $\mu\in \Om^{\ell-1}(M)$.  Of note, the data of such maps now consist of the pair $(f, \mu)$.   Indeed, as we will show, this larger class of maps also naturally induces maps on cone forms.   We shall use the term \textit{cone maps} to refer to these more general maps between spaces with a specified closed form and \textit{cone pullbacks} to refer to their induced action on cone forms. 

\subsection{Definition}

\begin{definition}[Cone Map and its Cone Pullback]\label{cpulldef}
    Let $(M,\psi_M)$ and $(N,\psi_N)$ be smooth manifolds equipped with a closed $\ell$-form.   Given a smooth map $f:M\to N$ and an $(\ell-1)$-form$,\mu \in \Om^{\ell-1}(M)$, such that $f^*\psi_N=\psi_M+d\mu$, we call the pair $f_\mu:=(f, \mu)$, mapping $f_\mu:  (M, \psi_M) \to (N, \psi_N)$, a \textit{cone map}. We also define the induced \textit{cone pullback} map on cone forms,  $f^*_\mu:\cone{j}{}{N, \psi_N}\to \cone{j}{}{M, \psi_M}$, by
\begin{align}\label{conemapdef}
f^*_\mu(A_j+\theta_N B_{j_\ell})=f^*A_j+\mu\wedge f^*B_{j_\ell}+\theta_M f^*B_{j_\ell}\,.
\end{align}
\end{definition}

\begin{proposition}\label{PropPullbackCDGA}
    The above $f^*_\mu$ is a linear map satisfying the following:
    \vspace{-.25cm}
    \begin{enumerate}
        \item[(1)] $\dC f^*_\mu=f^*_\mu \dC$;
        \item[(2)] if $f=\operatorname{id}_M:(M,\psi_M)\to (M,\psi_M)$, then $f^*_0$ is the identity map;
        \item[(3)] $f^*_\mu(C_j\wedge A_k)=f^*_\mu C_j\wedge f^*A_k$ for all $C_j\in \cone{j}{}{N, \psi_N}$ and $A_k\in\Omega^k(N)$;
        \item[(4)] if $\ell$ is even, then $f^*_\mu(C_j\wedge C_k)=f^*_\mu C_j\wedge f^*_\mu C_k$ for all $C_j\in \cone{j}{}{N, \psi_N}$ and $C_k\in\cone{k}{}{N, \psi_N}$.    
    \end{enumerate}
\end{proposition}
\begin{proof}
    Linearity is straightforward to show. Now, let $C_j=A_j+\theta_N B_{j_\ell}\in\cone{j}{}{N, \psi_N}$ and $C_k=A_k+\theta_N B_{k_\ell}\in\cone{k}{}{N, \psi_N}$.
    \begin{enumerate}
        \item[(1)] We have
        \[\begin{split}
            f^*_\mu(\dC C_j)&= f^*_\mu(dA_j+\psi_N\wedge B_{j_\ell}+(-1)^{\ell-1}\theta_N dB_{j_\ell})\\
            &=f^*(dA_j)+f^*\psi_N\wedge f^*B_{j_\ell}+(-1)^{\ell-1}\mu\wedge f^*d B_{j_\ell}+(-1)^{\ell-1}\theta_M f^*d B_{j_\ell}\\
            &=d(f^*A_j)+(\psi_M+d\mu )\wedge f^*B_{j_\ell}+(-1)^{\ell-1}\mu\wedge d(f^*B_{j_\ell})+(-1)^{\ell-1}\theta_Md(f^*B_{j_\ell})\\
            &=d(f^*A_j)+\psi_M\wedge f^*B_{j_\ell}+d(\mu\wedge f^*B_{j_\ell})+(-1)^{\ell-1}\theta_Md(f^*B_{j_\ell})\\
            &=\dC(f^*A_j+\mu\wedge f^*B_{j_\ell}+\theta_Mf^*B_{j_\ell})\\
            &=\dC ( f^*_\mu C_j )\,.
        \end{split}\]
        \item[(2)] Obvious.
        \item[(3)] We have
        \[\begin{split}
            f^*_\mu(C_j\wedge A_k)&= f^*_\mu\left(A_j\wedge A_k+\theta_N(B_{j_\ell}\wedge A_k)\right)\\
            &=f^*A_j\wedge f^*A_k+\mu\wedge f^*B_{j_\ell}\wedge f^*A_k+\theta_M(f^*B_{j_\ell}\wedge f^*A_k)\\
            &=(f^*A_j+\mu\wedge f^*B_{j_\ell}+\theta_M f^*B_{j_\ell})\wedge f^*A_k\\
            &=f^*_\mu C_j\wedge f^* A_k\,.
        \end{split}\]
        \item[(4)] When $\ell$ is even, $\mu$ has odd degree, and hence, $\mu\wedge\mu=0$.  It follows that
        \[\begin{split}
            f^*_\mu(C_j\wedge C_k)&= f^*_\mu\left(A_j\wedge A_k+\theta_N(B_{j_\ell}\wedge A_k+(-1)^jA_j\wedge B_{k_\ell})\right)\\
            &=f^*(A_j\wedge A_k)+(\theta_M+\mu)f^*\left(B_{j_\ell}\wedge A_k+(-1)^jA_j\wedge B_{k_\ell}\right)\\
            &=f^*A_j\wedge f^*A_k+(\theta_M+\mu)\left(f^*B_{j_\ell}\wedge f^*A_k+(-1)^jf^*A_j\wedge f^*B_{k_\ell}\right)\\
            &=(f^*A_j+\mu\wedge f^*B_{j_\ell}+\theta_M f^*B_{j_\ell})\wedge (f^*A_k+\mu\wedge f^*B_{k_\ell}+\theta_Mf^*B_{k_\ell})\\
            &=f^*_\mu C_j \wedge f^*_\mu C_k \,.
        \end{split}\]
    \end{enumerate}
\end{proof}
\begin{rem}\label{RemIsom}{~}
\vspace{-.25cm}
    \begin{enumerate}
        \item The definition of $f^*_0$ coincides with the definition of $f^*$ acting on cone forms in Section \ref{PrelimPull}. So we may use both notations interchangeably.
        \item By property (1), $f^*_\mu$ is a chain map. Hence, there is an induced map on the cohomology, $f^*_\mu:\conecoh{j}{}{N, \psi_N}\to\conecoh{j}{}{M, \psi_M}$. Moreover, if $\ell$ is even, it is a map of cdgas and the induced map on the cohomology is a map of algebras.
        \item Let $M$ be equipped with two closed $\ell$-forms, $\psi_M$ and $\tpsi_M$, such that $\tpsi_M=\psi_M+d\mu$ for some $\mu\in\Omega^{\ell-1}(M)$. Since $[\psi_M]=[\tpsi_M]$, we know that $\conecohF{j}{}{M}{\psi_M}\cong\conecohF{j}{}{M}{\tpsi_M}$. Previously, we do not have an explicit isomorphism mapping between two cone cohomologies with the specified closed forms in the same de Rham class. Now, we see that $(\iden_M)^*_{\mu}:\conecohF{j}{}{M}{\tpsi_M}\to\conecohF{j}{}{M}{\psi_M}$ provides the desired isomorphism with the inverse given by $(\iden_M)^*_{-\mu}$.
    \end{enumerate}
\end{rem}

\begin{rem}\label{murem}
We can express the cone pullback as
\[f^*_\mu(A_j+\theta_N B_{j_\ell})=f^*_\mu A_j+(f^*_\mu\theta_N) f^*_\mu B_{j_\ell}=f^*A_j+(f^*_\mu\theta_N) f^*B_{j_\ell}\]
where $f^*_\mu\theta_N=\mu+\theta_M$.  Written in this way, $f^*_\mu$ has a formal distributive property.  Moreover, it makes clear that the cone pullback map $f^*_\mu$ depends explicitly on the choice of $\mu$. For suppose we have two $(\ell-1)$-forms, $\mu, {\mu'}\in\Omega^{\ell-1}(M)$, such that $\mu\neq {\mu'}$ but $\psi_M+d\mu=\psi_M+d{\mu'}= f^*\psi_N$. Then $f^*_\mu$ and $f^*_{\mu'}$ represent two different cone pullbacks since $f^*_\mu(\theta_N)=\mu+\theta_M\neq {\mu'}+\theta_M=f^*_{\mu'}(\theta_N)$.
\end{rem}

Let us note another desirable property for the cone map.  Recall in Proposition \ref{PropCommPull} that there is a commutative diagram between the cone exact sequences of $M$ and $N$ when $f:(M,\psi_M)\to (N,\psi_N)$ such that $f^*\psi_N=\psi_M$.   For the proof of this proposition, actually only the weaker condition $f^*[\psi_N]=[\psi_M]$ is needed.  Therefore, Proposition \ref{PropCommPull} can be generalized as follows.

\begin{proposition}\label{PropCommGenPull}
Let $f_\mu=(f, \mu):(M,\psi_M)\to (N,\psi_N)$ be a cone map, i.e. $f:M\to N$ is a smooth map satisfying  $f^*\psi_N=\psi_M+d\mu$. Then, the following diagram commutes:
    \small
    \[
    \begin{tikzcd}
    \cdots\arrow[r]& H^{j-\ell}(N)\arrow[r,"\mathrm{[}\psi_N\mathrm{]}\wedge"] \arrow[d, "f^*"] &H^j(N) \arrow[r, "\bar\pi"]\arrow[d, "f^*"] & \conecoh{j}{}{N, \psi_N} \arrow[d, "f^*_\mu"]\arrow[r,"\underline{\pi}"] & H^{j-\ell+1}(N) \arrow[d, "f^*"]\arrow[r,"\mathrm{[}\psi_N\mathrm{]}\wedge"] & H^{j+1}(N) \arrow[d,"f^*"] \arrow[r] &\cdots\\
    \cdots\arrow[r] & H^{j-\ell}(M)\arrow[r,"\mathrm{[}\psi_M\mathrm{]}\wedge"] &H^j(M) \arrow[r, "\bar\pi"] & \conecoh{j}{}{M, \psi_M} \arrow[r, "\underline{\pi}"] & H^{j-\ell+1}(M) \arrow[r,"\mathrm{[}\psi_M\mathrm{]}\wedge"] & H^{j+1}(M) \arrow[r] &\cdots
    \end{tikzcd}
    \]
    \normalsize
\end{proposition}
Again, applying the Five Lemma, we obtain the following:
\begin{corollary}\label{CorIsom}
    Let $f_\mu=(f,\mu):(M,\psi_M)\to (N,\psi_N)$ be a cone map. Suppose $f^*$ is an isomorphism of the de Rham cohomology groups. Then, $f^*_\mu$ is an isomorphism of the corresponding cone cohomology groups.
\end{corollary}

\subsection{Functoriality}
The induced cone pullback, $f_\mu \mapsto f^*_\mu$, can be naturally incorporated into a functor between categories.  In Section \ref{PrelimPull}, we described the category $\manform{\ell}$ whose objects are pairs $(M,\psi_M)$, where $M$ is a smooth manifold and $\psi_M$ is a closed $\ell$-form on $M$, and the morphisms are smooth maps $f: M \to N$ satisfying the usual pullback condition $f^*\psi_N=\psi_M$.  We can now relax the definition so that the morphisms are cone maps instead.  We shall define a new category $\manformc{\ell}$, denoted with an additional subscript $C$, where the objects are $(M,\psi_M)$ as before, but the morphisms are now cone maps $f_\mu=(f,\mu)$. Furthermore, the composition of two morphisms, $(f,\mu):(M,\psi_M)\to (N,\psi_N)$ and $(g,\nu):(N,\psi_N)\to (L,\psi_L)$, is defined as follows:
\begin{align*}
    (g,\nu)\circ (f,\mu):=(g\circ f,f^*\nu+\mu):(M,\psi_M)\to (L,\psi_L)\,,
\end{align*}
which is consistent with $(g\circ f)^*\psi_L=f^*g^*\psi_L=f^*(\psi_N+d\nu)=\psi_M+d(f^*\nu+\mu)$. It is easy to see that $(f,\mu)\circ (\iden_M,0)=(f,\mu)$ and $(\iden_N,0)\circ(f,\mu)=(f,\mu)$. Hence, $(\iden_M,0)$ is the identity morphism of the category for $(M, \psi_M)$.  Also, the associativity of this composition can be straightforwardly checked.  For given three morphisms, $(f,\mu):(M,\psi_M)\to (N,\psi_N)$, $(g,\nu):(N,\psi_N)\to(L,\psi_L)$, and $(h,\lambda):(L,\psi_L)\to(K,\psi_K)$, clearly
\begin{align*}
(h, \lambda) \circ \left[ (g,\nu)\circ (f,\mu)\right] &= (h, \lambda) \circ (g\circ f,f^*\nu+\mu) = \left(h\circ g\circ f, (g\circ f )^* \lambda + f^*\nu+\mu\right)\\
\left[(h, \lambda) \circ (g,\nu) \right] \circ (f,\mu) &= (h\circ g , g^*\lambda + \nu) \circ (f, \mu) = \left(h\circ g\circ f, \,f^*(g^*\lambda + \nu)+\mu\right)
\end{align*}
are equal.

\begin{rem}\label{morphdiffeo}
    A morphism $(f,\mu):(M,\psi_M)\to (N,\psi_N)$ is an isomorphism, i.e. has an inverse,  if and only if $f$ is a diffeomorphism. In this case, its inverse is given by $(f^{-1}, -(f^{-1})^*\mu)$.
\end{rem}

Having defined $\manformc{\ell}$, the mapping cone complex can now be treated as a functor assigning $(M,\psi_M)$ to the real chain complex $ (\coneF{\bullet}{}{M}{\psi_M}, \dC)$.  (When $\ell$ is even, the functor maps to the mapping cone $\cdgaR$.)  The assignment of morphisms naturally corresponds to $f_\mu=(f,\mu)\mapsto f^*_\mu$.  That this functor preserves the identity $(\iden_M,0)$ follows directly from \eqref{conemapdef}.  The functor also preserves the composition contravariantly, i.e. $(g\circ f)^*_{f^*\nu+\mu}=f^*_\mu\circ g^*_\nu\,$.  This can be seen acting on $A+\theta_L B\in \coneF{j}{}{L}{\psi_L}$:
\[\begin{split}
    f^*_\mu\circ g^*_\nu(A+\theta_L B) &=f^*_\mu(g^*A+\nu\wedge g^* B+\theta_N g^* B)\\
    &=f^*g^* A+f^* \nu\wedge f^*g^* B+\mu\wedge f^*g^* B+\theta_M f^*g^* B\\
    &=(g\circ f)^* A+(f^*\nu+\mu)\wedge (g\circ f)^* B+\theta_M (g\circ f)^* B\\
    &=(g\circ f)^*_{f^*\nu+\mu} (A+\theta_L B)\,.
\end{split}\]

Let us point out that for $f_\mu$ and $f_{\mu'}$, where $\mu, \mu' \in \Om^{\ell-1}(M)$ differ by an exact form, i.e. $\mu'=\mu+d\xi$, the action of their cone maps are equivalent, $f_\mu = f_{\mu'}: (M, \psi_M) \to (N, \psi_N)$, since $f^*\psi_N=\psi_M + d\mu = \psi_M + d\mu'$.  However, their induced cone pullback maps on cone forms are not equivalent i.e.  $f^*_\mu\neq f^*_{\mu'}$ (see Remark \ref{murem}).  But, as we prove in the following lemma, their induced cone pullback maps on cone cohomology are again identical.

\begin{lemma}\label{LemEqualPull}
    Let $(M,\psi_M)$ and $(N,\psi_N)$ be manifolds with specified closed $\ell$-forms, and let  $f:M\to N$ be a smooth map. Suppose there are $\mu,\mu'\in \Omega^{\ell-1}(M)$ such that $\mu-\mu'=d\xi$ for some $\xi\in \Omega^{\ell-2}(M)$ and $f^*\psi_N=\psi_M+d\mu=\psi_M+d\mu'$. Then, the induced pullback maps on cone cohomology, $f^*_\mu:\conecoh{j}{}{N}\to\conecoh{j}{}{M}$ and $f^*_{\mu'}:\conecoh{j}{}{N}\to\conecoh{j}{}{M}$, coincide.
\end{lemma}
\begin{proof}
    Let $A+\theta_N B\in \conecoh{j}{}{N}$. Since $A+\theta_N B$ is closed, we must have $dB=0$. To show that $f^*_\mu(A+\theta_N B)=f^*_{\mu'}(A+\theta_N B)$ in $\conecoh{j}{}{M}$, we  show that their difference is exact:
    \[
        f^*_\mu(A+\theta_N B)-f^*_{\mu'}(A+\theta_N B)=(\mu-\mu')\wedge f^* B=d(\xi\wedge f^* B)=\dC(\xi\wedge f^* B)
    \]
\end{proof}
Lemma \ref{LemEqualPull} is suggestive that we should consider an equivalence class of cone maps such that $(f, \mu) \sim (f, \mu')$ if $\mu' = \mu + d\xi$, for some $\xi\in \Om^{\ell-2}(M)$.    
\begin{definition}
Let  $\widehat{\Om}^{\ell-1}(M)=\dfrac{\Omega^{\ell-1}(M)}{\img d}$ be the equivalence class of $(\ell-1)$-forms where $\mu, \mu'\in \Om^{\ell-1}(M)$ represent the same element if $\mu-\mu'=d\xi$. We shall denote this class by $\langle \mu\rangle=\langle\mu'\rangle$.  Correspondingly, we define the equivalence class of cone maps, $f_{\langle \mu\rangle}= (f, \langle \mu\rangle)$. 
\end{definition}

\begin{rem}{~}
\vspace{-.25cm}
    \begin{enumerate}
        \item We will use the notation $f^*_{\langle\mu\rangle}$ to denote the $\langle \mu\rangle$ class of cone pullback maps.  This is especially relevant at the level of cohomology since by Lemma \ref{LemEqualPull}, $f^*_\mu$ when acting on cohomology only depends on the class $\langle \mu\rangle$.
        \item A smooth map $f$ can be associated with different cone pullbacks $f^*_{\langle\mu\rangle}$. For example, consider $M$ such that $H^{\ell-1}(M)\neq 0$ and $f=\iden_M$. In this case,  there is a closed, non-exact $(\ell-1)$-form $\mu$ and $\iden_M^*\psi_M=\psi_M=\psi_M+d\mu$ with $\langle\mu\rangle\neq \langle0\rangle$. Notice that for the induced map, $(\iden_M)^*_{\langle\mu\rangle}\neq (\iden_M)^*_{\langle0\rangle}$, which holds not only acting on the cone space $\coneF{}{}{M}{\psi_M}$, but also generically on the cohomology $\conecoh{}{}{M, \psi_M}$.
    \end{enumerate}
\end{rem}

We now proceed to define a category whose morphisms are pairs $(f,\langle \mu\rangle)$. 

\begin{definition}
    We define the category $\manformh{\ell}$ to consist of the following data:
    \vspace{-.25cm}
    \begin{itemize}
        \item Objects: A pair $(M, \psi_M)$ where $M$ is a smooth manifold and $\psi_M$ is a closed $\ell$-form on $M$.
        \item Morphisms: A morphism from $(M, \psi_M)$ to $(N,\psi_N)$ is a pair $(f,\langle\mu\rangle)$ where $\mu$ is a $(\ell-1)$-form satisfying $f^*\psi_N=\psi_M+d\mu$.
        \item Composition: Let $(f,\langle\mu\rangle):(M,\psi_M)\to (N,\psi_N)$ and $(g,\langle\nu\rangle):(N,\psi_N)\to(L,\psi_L)$ be morphisms. The composition of these two morphisms is defined to be $(g,\langle\nu\rangle)\circ (f,\langle\mu\rangle)=(g\circ f,\langle f^*\nu+\mu\rangle)$.
        \item Identity morphism: The morphism $(\iden_M,\langle 0\rangle)$ is the identity morphism on $(M,\psi_M)$.
    \end{itemize}
\end{definition}
We can easily check that the above definition of composition is well-defined at the equivalence class level, i.e.  $g_{\langle\nu\rangle} \circ f_{\langle\mu\rangle} = (g \circ f)_{\langle f^*\nu+\mu\rangle}\,$. For $\langle \mu'\rangle=\langle \mu\rangle$ and $\langle\nu'\rangle=\langle\nu\rangle$, we have $\mu'=\mu+d\phi$ and $\nu'=\nu+d\xi$ for some $\phi \in \Om^{\ell-2}(M)$ and $\xi\in \Om^{\ell-2}(N)$, respectively. It follows that
    \[\begin{split}
       (f^*\nu'+\mu')&=(f^*\nu+\mu)+ d(f^*\xi+\phi)
    \end{split}\]
    and therefore, $\langle f^*\nu'+\mu'\rangle=\langle f^*\nu+\mu \rangle$. Having established that the composition is well-defined and independent of the choice of the cone map representative, the check for the associativity property of the composition and that $(\iden_M,\langle 0\rangle)$ is the identity morphism becomes exactly the same as that for $\manformc{\ell}$ described above.
\begin{rem}
    Analogous to Remark \ref{morphdiffeo}, a morphism $(f,\langle\mu\rangle):(M,\psi_M)\to (N,\psi_N)$ is an isomorphism if and only if $f$ is a diffeomorphism. Moreover, its inverse is $(f^{-1},\langle -(f^{-1})^*\mu\rangle)$.
\end{rem}

The following is immediate.
\begin{proposition}
    The cone cohomology $\conecoh{j}{}{-}$ is a contravariant functor from $\manformh{\ell}$ to $\vectR$. Moreover, for even $\ell$, the total cone cohomology $\conecoh{*}{}{-}$ is a contravariant functor from $\manformh{\ell}$ to $\cgaR$.
\end{proposition}

To conclude this section, we describe two instances where the cone pullback class $f^*_{\langle\mu\rangle}$ can be useful.  First, let us construct a cone map by taking the exterior product of two specified closed forms.
Explicitly, we start with two cone maps
\begin{align*}
f_\mu&:  (M, \psi_M) \to  (N, \psi_N)\,,  \qquad   f^*\psi_N = \psi_M + d\mu\,,\\  
f_\nu&: (M, \eta_M) \to  (N, \eta_N)\,,~\qquad  f^*\eta_N\,= \eta_M + d\nu \,,
\end{align*}
where $\{\psi_M, \psi_N\}$ are closed $\ell$-forms, $\{\eta_M, \eta_N\}$ are closed $s$-forms, and so $\mu\in \Om^{\ell-1}(M)$ and $\nu \in\Omega^{s-1}(M)$. With respect to $\psi_M\w \eta_M$, we can build the cone map
\begin{align*}
f_\chi: (M, \psi_M\w \eta_M) \to  (N, \psi_N\w \eta_N)\,, \qquad f^*(\psi_N\w\eta_N) = \psi_M\w \eta_M + d\chi
\end{align*}
There is however freedom in the choice of $\chi\in \Om^{\ell+s-1}(M)$ since
\begin{align}
    f^*(\psi_N\wedge\eta_N)
    &=f^*\psi_N \w f^*\eta_N=\left( \psi_M + d\mu\right)\w \left(  \eta_M + d\nu \right)\nonumber\\
    &=\psi_M\wedge\eta_M+d(\mu\wedge f^*\eta_N+(-1)^\ell \psi_M\wedge\nu)
    \label{EqChoicesOfForms}
\end{align}
Modulo a closed form, we can write $\chi = \mu\wedge f^*\eta_N+(-1)^\ell \psi_M\wedge\nu$, or more precisely, we choose the class
\begin{align} \label{lambdaclass}
\langle\chi \rangle = \langle \mu\wedge f^*\eta_N+(-1)^\ell \psi_M\wedge\nu\rangle\,.
\end{align}

For the second example, we consider the above exterior product of two specified closed forms at the cone form level.  We can compose the cone pullback map 
\begin{align*}
f^*_\chi:  \coneF{j}{}{N}{\psi_N\wedge\eta_N}\to\coneF{j}{}{M}{\psi_M\w \eta_M}
\end{align*}
with the reducing map of \eqref{Reducemap} 
\begin{align*}
q_{\eta_M}: \coneF{j}{}{M}{\psi_M\w \eta_M} \to \coneF{j}{}{M}{\psi_M}\,.
\end{align*}
In particular, we have the diagram
\[\begin{tikzcd}
    \coneF{j}{}{N}{\psi_N\wedge\eta_N}\arrow[r,"q_{\eta_N}"]\arrow[d,"f^*_{\chi}"] & \coneF{j}{}{N}{\psi_N}\arrow[d,"f^*_{\mu}"]\\
    \coneF{j}{}{M}{\psi_M\wedge\eta_M}\arrow[r,"q_{\eta_M}"] & \coneF{j}{}{M}{\psi_M}
\end{tikzcd}\]
Certainly, the diagram would commute if both $\mu$ and $\nu$ vanish. More generally, we have for $A+\theta_{\psi_N\wedge \eta_N}B \in \coneF{j}{}{N}{\psi_N\wedge\eta_N}$, 
\[\begin{split}
    q_{\eta_M}\circ f^*_\chi(A+\theta_{\psi_N\wedge \eta_N}B) &= q_{\eta_M} (f^*A+\chi\wedge f^*B+\theta_{\psi_M\wedge \eta_M}f^* B)\\
    &=f^*A+\chi\wedge f^*B+\theta_{\psi_M}\eta_M\wedge f^*B\,,\\
    f^*_\mu \circ q_{\eta_N}(A+\theta_{\psi_N\wedge \eta_N}B) &= f^*_\mu (A+\theta_{\psi_N}\eta_N \wedge B)\\
    &=f^*A+\mu\wedge f^*(\eta_N\wedge B)+\theta_{\psi_M}f^*(\eta_N\wedge B)\,.
\end{split}\]
If we set $\chi=\mu\wedge f^*\eta_N+(-1)^\ell\psi_M\wedge\nu$, then we find
\[\begin{split}
(q_{\eta_M}\circ f^*_\chi-f^*_\mu \circ q_{\eta_N})(A+\theta_{\psi_N\wedge \eta_N}B)&=(\chi-\mu\wedge f^*\eta_N)\wedge f^*B+\theta_{\psi_M}(\eta_M-f^*\eta_N) \wedge f^*B\\
&=(-1)^\ell\psi_M\wedge \nu\wedge f^* B-\theta_{\psi_M}d\nu \wedge f^*B\\
&=\dC((-1)^\ell\theta_{\psi_M}\nu\wedge f^*B) + (-1)^{s-1}\theta_{\psi_M} \nu \w f^*(dB)
\end{split}\]
Note that if $A+\theta_{\psi_N\wedge \eta_N}B$ is $\dC$-closed, then $dB=0$.  Hence, we can conclude, on the level of the cohomology, the cone pullback class commutes with the reducing maps:
\[\begin{tikzcd}
    \conecohF{j}{}{N}{\psi_N\wedge\eta_N}\arrow[r,"q_{\eta_N}"]\arrow[d,"f^*_{\langle\chi\rangle}"] & \conecohF{j}{}{N}{\psi_N}\arrow[d,"f^*_{\langle\mu\rangle}"]\\
    \conecohF{j}{}{M}{\psi_M\wedge\eta_M}\arrow[r,"q_{\eta_M}"] & \conecohF{j}{}{M}{\psi_M}
\end{tikzcd}\]

\section{Basic Analogous Theorems}\label{SecAnalog} 
In this section, we present for the cone cohomology several properties that have well-known analogues in de Rham cohomology.

\subsection{Poincar\'e Lemma and Mayer-Vietoris Sequence}
We start with the Poincar\'e lemma.  The proof of the Poincar\'e lemma for the cone cohomology below follows directly from the Poincar\'e lemma for the de Rham cohomology, the cone exact sequence \eqref{coneseq}, and Corollary \ref{CorIsom}.
\begin{theorem}[Cone Poincar\'e Lemma]
    Let $U$ be an open ball in $\R^m$ and $M$ be a manifold diffeomorphic to $U$ through $f:M\to U$. Equip $U$ and $M$ with closed $\ell$-forms $\psi_U$ and $\psi$ respectively. Note that $f^*[\psi_U]=0=[\psi]$. Assume $f^*\psi_U=\psi+d\mu$. Then $f^*_{\mu}:\conecoh{j}{}{U}\to \conecoh{j}{}{M}$ is an isomorphism and
    \[\begin{split}
        \text{for }\ell\geq 2\, ,\quad\conecoh{j}{}{M}&=\begin{cases}
        \R &\text{if } j=0,\ell-1\\
        0 &\text{ otherwise}\, ,
        \end{cases}\\
        \text{for }\ell=1\, ,\quad\conecoh{j}{}{M}&=\begin{cases}
            \R^2 &\text{if }j=0\\
            0 &\text{otherwise}\,.
        \end{cases}
    \end{split}
    \]
\end{theorem}

Using the Five Lemma and Proposition \ref{PropCommGenPull}, we also obtain the following:
\begin{proposition}[Cone Cohomology of Disjoint Union]
    Let $\iota_{\lambda}: M_\lambda\hookrightarrow M:=\coprod_{\lambda=1}^k M_\lambda$ be the disjoint union of smooth manifolds. Equip each $M_\lambda$ with a closed $\ell$-form $\psi_\lambda$ and let $\psi$ be a closed $\ell$-form on $M$ such that $\iota_\lambda^*[\psi]=[\psi_\lambda]$. Then $\conecoh{j}{}{\coprod_{\lambda=1}^k M_\lambda}\cong\bigoplus_{\lambda=1}^k \conecoh{j}{}{M_\lambda}$.
\end{proposition}
Therefore, in the following, we will mainly focus our attention to connected manifolds.

Next, we show that there is an analogous version of the Mayer-Vietoris sequence for the cone cohomology. Let $U,V$ be two open subsets of a smooth manifold $M$ such that $U\cup V=M$. Let $\iota_U:U\hookrightarrow M,\iota_V:V\hookrightarrow M$ and $\sigma_U:U\cap V\hookrightarrow U,\sigma_V:U\cap V\hookrightarrow V$ be the inclusion maps. For any $A\in \Omega^\bullet(U\cup V),B\in\Omega^\bullet(U)$, and $C\in \Omega^\bullet(V)$, let $\iota^*(A)=(\iota_U^*(A),\iota_V^*(A))$ and $\sigma^*(B,C)=\sigma_U^*(B)-\sigma_V^*(C)$.  The cone Mayer-Vietoris sequence is the result of taking the direct sum of the following short exact sequences:
\[\begin{tikzcd}
    0 \arrow[r] & \Omega^\bullet(U\cup V)\arrow[r,"\iota^*"]\arrow[d,"\oplus"{description}, draw=none] & \Omega^\bullet(U)\oplus \Omega^\bullet(V)\arrow[r,"\sigma^*"]\arrow[d,"\oplus"{description}, draw=none]  & \Omega^\bullet(U\cap V)\arrow[r]\arrow[d,"\oplus"{description}, draw=none]  &0\\
    0 \arrow[r] & \Omega^{\bullet -\ell+1}(U\cup V)\arrow[r,"\iota^*"] & \Omega^{\bullet -\ell+1}(U)\oplus \Omega^{\bullet -\ell+1}(V)\arrow[r,"\sigma^*"] & \Omega^{\bullet -\ell+1}(U\cap V)\arrow[r] &0
\end{tikzcd}\]
Given some closed $\ell$-form, $\psi\in \Om^\ell(M)$, and letting $\{\psi_U, \psi_V, \psi_{UV}\}$ be the restriction of $\psi$ to $\{U, V, U\cap V\}$, respectively, we then have the following cone short exact sequence:
\begin{align}
    0\to \cone{\bullet}{}{U\cup V, \psi}\to \cone{\bullet}{}{U, \psi_U}\oplus \cone{\bullet}{}{V, \psi_V}\to \cone{\bullet}{}{U\cap V, \psi_{UV}}\to 0\, .
\end{align}
This short exact sequence induces the desired long exact sequence of cone cohomology groups.
\begin{theorem}[Cone Mayer-Vietoris Sequence]\label{CMV}
    Let $\{U,V\}$ be two open subsets of a smooth manifold $M$ such that $U\cup V=M$.  Let $\psi\in \Om^\ell(M)$ be a closed form with restriction to open sets $\{U, V, U\cap V\}$ denoted by $\{\psi_U, \psi_V, \psi_{UV}\}$.  We have the following long exact sequence 
    \[\cdots\to \conecoh{\bullet}{}{M, \psi}\to \conecoh{\bullet}{}{U, \psi_U}\oplus \conecoh{\bullet}{}{V, \psi_V}\to \conecoh{\bullet}{}{U\cap V, \psi_{UV}}\xrightarrow{\delta}\conecoh{\bullet +1}{}{M, \psi}\to\cdots\]
where the connecting homomorphism $\delta$ is given by
\begin{align}\label{deltadef}
\delta[C]=\begin{cases}
        [\dC(\rho_V C)] &\text{ on } U\\
        [-\dC(\rho_U C)] &\text{ on } V\,.
    \end{cases}
\end{align}
    Here, $\{\rho_U,\rho_V\}$ is a partition of unity of $M$ subordinate to the open cover $\{U, V \}$.
\end{theorem}

\subsection{Compactly Supported Cone Cohomology and Cone Poincar\'e Duality}
Recall the complex of compactly supported differential forms $\Omega_c^*(M)$:
\[\cdots \to\Omega_c^{j-1}(M)\xrightarrow{d}\Omega_c^j(M)\xrightarrow{d}\Omega_c^{j+1}(M)\to\cdots\,.\] 
Let $\psi$ be a closed $\ell$-form on $M$ which is not necessarily compactly supported. Note that acting on a compactly supported form $A$, $\psi\wedge A$ is again compactly supported. So we have a chain map:
\[\Omega_c^\bullet(M)\xrightarrow{\psi\wedge}\Omega_c^{\bullet +\ell}(M)\,.\]
This gives rise to a compactly supported cone complex with elements
\[\cone{j}{c}{M}:=\Omega_c^j(M)\oplus\Omega_c^{j-\ell+1}(M) 
\]
and the same differential, $\dC: \cone{j}{c}{M}
\to \cone{j+1}{c}{M}$. The compactly supported version of the cone exact sequence \eqref{coneseq} follows as before.

\begin{theorem}[Compactly Supported Cone Exact Sequence] We have the following exact sequence:
    \begin{align}\label{csconeseq}
    \cdots \to H_c^{j-\ell}(M)\xrightarrow{[\psi]\wedge} H_c^j(M)\xrightarrow{\bar\pi} \coneccoh{j}{}{M}\xrightarrow{\underline{\pi}} H_c^{j-\ell+1}(M)\xrightarrow{[\psi]\wedge} H_c^{j+1}(M)\to\cdots\,.
    \end{align}
\end{theorem}

Recall that for an orientable smooth manifold $M^{m}$, there is an isomorphism $\mathbf{PD}:H^j(M)\to (H^{m-j}_c(M))^*$ defined by
\[(\mathbf{PD}(A))(A')=\int_MA\wedge A'\]
for all $A\in H^j(M)$ and $A'\in H^{m-j}_c(M)$. Now dualizing the compactly supported cone exact sequence \eqref{csconeseq} gives the dual exact sequence
\[\cdots \to (H_c^{j+1}(M))^*\xrightarrow{([\psi]\wedge)^*} (H_c^{j-\ell+1}(M))^*\xrightarrow{{\underline{\pi}}^*} (\coneccoh{j}{}{M})^*\xrightarrow{{{\bar\pi}^*}} (H_c^{j}(M))^*\xrightarrow{([\psi]\wedge)^*} (H_c^{j-\ell}(M))^*\to\cdots\]
where $\{([\psi]\wedge)^*,\, \underline{\pi}^*, \bar{\pi}^*\}$ denote the respective dual maps.
Using $\mathbf{PD}$, we have a map for the de Rham cohomology elements of the cone exact sequence to this dual exact sequence:
\footnotesize
\begin{equation}\label{pdconeseq}    
    \begin{tikzcd}
         \cdots\longrightarrow H^{m-j-1}(M)\arrow[r,"\text{[}\psi\text{]}\wedge"]\arrow[d,"\mathbf{PD}"] & H^{m+\ell-1-j}(M)\arrow[r, "\bar{\pi}"]\arrow[d,"\mathbf{PD}"] &\conecoh{m+\ell-1-j}{}{M}\arrow[r,"\underline{\pi}"] & H^{m-j}(M)\arrow[r,"\text{[}\psi\text{]}\wedge"]\arrow[d,"\mathbf{PD}"]  &H^{m+\ell-j}(M)\arrow[d,"\mathbf{PD}"] \longrightarrow \cdots\\
         \cdots\longrightarrow (H_c^{j+1}(M))^*\arrow[r,"(\text{[}\psi\text{]}\wedge)^*"] & (H_c^{j-\ell+1}(M))^*\arrow[r,"{\underline{\pi}}^*"]&(\coneccoh{j}{}{M})^*\arrow[r, "{\bar{\pi}}^*"] & (H_c^{j}(M))^*\arrow[r,"(\text{[}\psi\text{]}\wedge)^*"]  &(H_c^{j-\ell}(M))^*\longrightarrow \cdots\,.
    \end{tikzcd}
\end{equation}
\normalsize
We note that the outer squares commute (or anti-commute).  Specifically, for $A\in H^{m-\bullet}(M)$ and $A'\in H_c^{\bullet -\ell}(M)$, we have
\begin{align}\label{outercom}
    \left\{\left([\psi]\wedge\right)^*(\mathbf{PD}(A))\right\}(A')&=(\mathbf{PD}(A))([\psi]\wedge A')\nonumber\\    &=\int_MA\wedge[\psi]\wedge A'
    =(-1)^{\ell \deg A}\int_M[\psi]\wedge A\wedge A'\nonumber\\
    &=(-1)^{\ell \deg A}(\mathbf{PD}([\psi]\wedge A))(A')
\end{align}
Although there is no middle map, the above information is enough to conclude  that $\conecoh{m+\ell-1-j}{}{M}$ and $(\coneccoh{j}{}{M})^*$ are of the same dimension and hence isomorphic. (See, for example, Lemma \ref{5LemSub} in Appendix \ref{AppAlgFacts}.)

\begin{theorem}
    For an orientable smooth manifold $M^m$ with a closed $\ell$-form $\psi$, there is an isomorphism for all $j$, 
    \[\conecoh{m+\ell-1-j}{}{M}\cong(\coneccoh{j}{}{M})^*\,.\]
    
\end{theorem}
Further, restricting $M$ to be a closed manifold, we obtain the cone version of the Poincar\'e duality.
\begin{corollary}[Cone Poincar\'e Duality]\label{cor:conePoindual}
    For an oriented, closed manifold $M^{m}$ with a closed $\ell$-form $\psi$, we have for all $j$,
    \[\conecoh{m+\ell-1-j}{}{M}\cong (\coneccoh{j}{}{M})^*\cong \coneccoh{j}{}{M}\cong\conecoh{j}{}{M}\,.\]
\end{corollary}

In the case when $\ell$ is even, we can use the product structure on the cone forms to write down a vertical map for the middle of diagram \eqref{pdconeseq} such that the two inner squares of the diagram commute.  This also gives an explicit Poincar\'e dual isomorphism.

\begin{theorem}[Perfect Pairing]
    Suppose $\ell$ is even.  Let $M^{m}$ be an orientable smooth manifold with a closed $\ell$-form $\psi$. Define $\widehat I:\cone{j}{}{M}\otimes\cone{m+\ell-1-j}{c}{M}\to\R$ by
    \begin{align}\label{PPair}\widehat I((A+\theta B)\otimes (A'+\theta B'))=\int_M (B\wedge A'+(-1)^{j}A\wedge B')\,.\end{align}
    This map induces a pairing on cohomology, $\widehat I:\conecoh{j}{}{M}\otimes\coneccoh{m+\ell-1-j}{}{M}\to\R$. 
    Furthermore, define $\widehat{\mathbf{PD}}:\conecoh{j}{}{M}\to(\coneccoh{m+\ell-1-j}{}{M})^*$ by 
    \begin{align}\label{PDtilde}
    (\widehat{\mathbf{PD}}(C))(C')=\widehat I(C\otimes C')     
    \end{align}
    for any $C\in\conecoh{j}{}{M}$ and $C'\in \coneccoh{m+\ell-1-j}{}{M}$. Then, $\widehat{\mathbf{PD}}$ is an isomorphism.
\end{theorem}
\begin{proof}
    We first show that the induced map on cohomology by ${\widehat I}$  is well-defined, i.e. independent of the choice of  representative.  To do so, it is sufficient to check the following: (i) $\widehat I((A+\theta B)\otimes \dC(A'+\theta B'))=0$, when $A+\theta B\in \conecoh{j}{}{M}$ and $A'+\theta B'\in \cone{m+\ell-2-j}{c}{M}$;
    (ii) $\widehat I(\dC(A+\theta B)\otimes (A'+\theta B')=0$, when $A+\theta B\in \cone{j-1}{}{M}$ and $A'+\theta B'\in \coneccoh{m+\ell-1-j}{}{M}$.
    
    For (i), with $\dC(A'+\theta B')= dA'+\psi\wedge B'-\theta dB'$, we have 
    \[\begin{split}
        \widehat I((A+\theta B)\otimes \dC(A'+\theta B'))&=\int_M \left\{(B\wedge(dA'+\psi\wedge B')-(-1)^jA\wedge dB'\right\}\\
        &=\int_M (-1)^{j-1}d(B\wedge A')-d(A\wedge B') + (dA+\psi\w B)\w B' \\
        &=-\int_M d\left[A\w B' + (-1)^j B\w A'\right] \quad =\quad 0
    \end{split}\]
    where we have noted that the $\dC$-closedness of $(A+\theta B)$ implies that $d A=-\psi\wedge B$ and $dB=0$. Similarly for (ii), $(A'+\theta B')$ is now $\dC$-closed, i.e.  $dA'+\psi\w B'=0$ and $dB'=0$, and we have 
    \[\begin{split}
        \widehat I(\dC(A+\theta B)\otimes (A'+\theta B'))&=\int_M (-dB\wedge A'+(-1)^j(dA+\psi \wedge B)\wedge B')\\
        &=\int_M -d(B\w A') + (-1)^jd(A\w B') + (-1)^j B \w (dA' + \psi B')\\
        &=(-1)^j\int_M d\left[A\wedge B'+(-1)^{j-1} B\wedge A'\right]\quad=\quad0\,.
    \end{split}\]
    
We now assign $\widehat{\mathbf{PD}}:\conecoh{j}{}{M}\to(\coneccoh{m+\ell-1-j}{}{M})^*$ to be the middle map of \eqref{pdconeseq}.  
     \footnotesize
\begin{equation}\label{pdconeseq1}    
    \begin{tikzcd}
         \cdots\longrightarrow H^{m-j-1}(M)\arrow[r,"\text{[}\psi\text{]}\wedge"]\arrow[d,"\mathbf{PD}"] & H^{m+\ell-1-j}(M)\arrow[r, "\bar{\pi}"]\arrow[d,"\mathbf{PD}"] &\conecoh{m+\ell-1-j}{}{M}\arrow[r,"\underline{\pi}"]\arrow[d,"\widehat{\mathbf{PD}}"] & H^{m-j}(M)\arrow[r,"\text{[}\psi\text{]}\wedge"]\arrow[d,"\mathbf{PD}"]  &H^{m+\ell-j}(M)\arrow[d,"\mathbf{PD}"] \longrightarrow \cdots\\
         \cdots\longrightarrow (H_c^{j+1}(M))^*\arrow[r,"(\text{[}\psi\text{]}\wedge)^*"] & (H_c^{j-\ell+1}(M))^*\arrow[r,"{\underline{\pi}}^*"]&(\coneccoh{j}{}{M})^*\arrow[r, "{\bar{\pi}}^*"] & (H_c^{j}(M))^*\arrow[r,"(\text{[}\psi\text{]}\wedge)^*"]  &(H_c^{j-\ell}(M))^*\longrightarrow \cdots\,.
    \end{tikzcd}
\end{equation}
\normalsize
     In \eqref{outercom}, we have shown that the two outer squares of the diagram commute (or anti-commute).  We will now show that the two inner squares also commute  (or anti-commute). For the center left square, we have for $A\in H^{m+\ell-1-j}(M)$ and $(A'+\theta B')\in \coneccoh{j}{}{M}$, 
    \[\begin{split}
        \{{\underline{\pi}}^*(\mathbf{PD}(A))\}(A'+\theta B')&= (\mathbf{PD}(A))(\underline{\pi}(A'+\theta B'))
        %\\&
        =(\mathbf{PD}(A))(B')\\
        &=\int_M A\wedge B' \ 
        %\\&
        =\ (-1)^{m+\ell-1-j}\widehat I((A+\theta(0))\otimes (A'+\theta B'))\\
        &=(-1)^{m+\ell-1-j}(\widehat{\mathbf{PD}}(\bar\pi(A)))(A'+\theta B')
    \end{split}\]
    and for the center right square, we have for $(A+\theta B)\in \conecoh{m+\ell-1-j}{}{M}$ and $A'\in H_c^{j}(M)$,
    \[\begin{split}
        \{{\bar\pi}^*(\widehat{\mathbf{PD}}(A+\theta B))\}(A')&=\widehat{\mathbf{PD}}(A+\theta B)(\bar\pi A')\\
        &=\int_M B\wedge A' \  
        =\ (\mathbf{PD}(B))(A')\\
        &=(\mathbf{PD}(\underline{\pi}(A+\theta B)))(A')
    \end{split}\]
    With all the squares of the diagram \eqref{pdconeseq1} commuting (or anti-commuting), the Five Lemma (which holds even if certain squares anti-commute) can be applied and establishes the isomorphism of $\widehat{\mathbf{PD}}$.
\end{proof}

\subsection{Product Formula and the Leray-Hirsch Theorem}\label{SubSecKun}
Let $M$ and $N$ be smooth manifolds such that at least one of them has a finite good cover. Let $\pi_M$ and $\pi_N$ be the projection maps from the product manifold $M\times N$ onto $M$ and $N$, respectively. The K\"unneth formula states that the de Rham cohomology of the product manifold, $H^*(M\times N)$, is isomorphic as a graded algebra to $H^*(M)\otimes H^*(N)$. In particular, for each $j$,
\begin{align}\label{Kunneth}H^j(M\times N)\cong \bigoplus_{i=0}^j H^i(M)\otimes H^{j-i}(N)\,,\end{align}
where the isomorphism is given 
for $[A]\in H^i(M)$ and $[A'
]\in H^{j-i}(N)$ by the map:
\begin{align}\label{kappad}
 \kappa\;:\quad\bigoplus_{i=0}^j\, H^i(M)\otimes H^{j-i}(N)\quad &\longrightarrow \quad H^j(M\times N)
 \\
 [A]\quad \otimes \quad [A'] \quad \,\,\,\quad &\longmapsto \quad \pi_M^*[A]\wedge\pi_N^*[A']
 \,.   \nonumber
\end{align}
For the cone cohomology on $M\times N$, we need to specify a closed $\ell$-form, $\psi\in \Omega^\ell(M\times N)$. Certainly, different choices of $[\psi]\in H^\ell(M\times N)$ could lead to different cone cohomologies.  By the K\"unneth-formula above, the de Rham class of $\psi$ on $M\times N$ can be expressed as a linear combination
\[
[\psi]=\sum_{i=0}^{\ell}\left\{ \sum_{a=1}^{b_i(M)} \sum_{b=1}^{b_{\ell-i}(N)}c^i_{ab}\left( \pi_M^*[\vartheta_i^a]\wedge\pi_N^*[\zeta_{\ell-i}^b]\right)\right\}
\]
where $\{\vartheta_i^a\}_{a=1,\ldots, b_i(M)}$ and $\{\zeta_{\ell-i}^b\}_{b=1, \ldots, b_{\ell-i}(N)}$ are generators of $H^i(M)$ and $H^{\ell-i}(N)$, respectively, and $b_i(M)$ and $b_{\ell-i}(N)$ are the corresponding Betti numbers.   
In theory, we should be able to compute the cone cohomology groups $\conecoh{j}{}{M\times N, \psi}$ directly using the cone exact sequence \eqref{coneHseq} by evaluating the kernel and cokernel of the $[\psi]\wedge$ map acting on $H^j(M\times N)\cong \bigoplus_{i=0}^j H^i(M)\otimes H^{j-i}(N)$.

Let $M$ and $N$ be equipped with a closed $\tm$-form $\psi_M$ and a closed $\tn$-form $\psi_N$, respectively.
For a generic $\psi$ constructed from $\pi_M^*\psi_M\in \Omega^r(M\times N)$ and $\pi_N^*\psi_N\in\Omega^s(M\times N)$, the computation of the kernel and cokernel of the $[\psi]\wedge$ map is in general not straightforward and does not lead to a simple product formula.    
Below, we will demonstrate the computability of the cone cohomology $\conecoh{}{}{M\times N, \psi}$ for the following three choices of $\psi$: (i) $\psi=\pi_M^*\psi_M$ where $\ell=r$; (ii) $\psi=\pi_M^*\psi_M \w \pi_N^*\psi_N$ where $\ell=r+s$; (iii) $\psi=\pi_M^*\psi_M + \pi_N^*\psi_N$ when $\ell=r=s$.

\noindent{\bf (i) $\psi=\pi_M^*\psi_M$ 
}

In this case, we are ignoring the closed form $\psi_N\in \Omega^s(N)$.  In a sense, we are viewing $M\times N$ as an $N$-bundle over $M$ with $[\psi]$ given by the pullback of the specified closed form $\psi_M$ from the base.

\begin{remark}
If $r=s$, that is, $\psi_M$ and $\psi_N$ are of the same degree, we may also consider the stronger condition that $[\psi]=\pi_M^*[\psi_M]=\pi_N^*[\psi_N]$. However, this condition would imply that $[\psi]$ is a  trivial class.  For we would have
\[\pi_M^*[\psi_M]-\pi_N^*[\psi_N]=0\,.\]
But $\pi_M^*[\psi_M]$ and $\pi_N^*[\psi_N]$ are associated to different components on the right-hand-side of the K\"unneth formula \eqref{Kunneth}, and hence, they can only cancel if both $\psi_M$ and $\psi_N$ are exact. 
\end{remark}

We calculate the cone cohomology $\conecoh{}{}{M\times N, \psi}$ by explicitly computing the kernel and cokernel of the $[\psi]\wedge$ map as in \eqref{coneformula}. For the kernel term, we find 
\begin{align*}
    \ker([\psi]\wedge&: H^{j-\ell+1}(M\times N)\to H^{j+1}(M\times N))\\
    &= \bigoplus_{i=0}^{j-\ell+1} \ker\left([\psi_M]\wedge:H^i(M)\to H^{i+\ell}(M)\right)\otimes H^{j-\ell+1-i}(N)\,,\\
    &= \bigoplus_{\tts=\ell-1}^{j} \ker\left([\psi_M]\wedge:H^{\tts-\ell+1}(M)\to H^{\tts+1}(M)\right)\otimes H^{j-\tts}(N)\,,\\
    &= \bigoplus_{\tts=0}^{j} \ker\left([\psi_M]\wedge:H^{\tts-\ell+1}(M)\to H^{\tts+1}(M)\right)\otimes H^{j-\tts}(N)\,,
\end{align*}
where in the last line, we noted that $H^{\tts-\ell+1}(M)$ is trivial for $\tts=0,\dots, \ell-2$.
Similarly, for the cokernel term, we find
\begin{align*}
\coker([\psi]\wedge&: H^{j-\ell}(M\times N)\to H^{j}(M\times N))\\
    &= \bigoplus_{\tts=0}^{\ell-1} H^\tts(M)\otimes H^{j-\tts}(N)\, \oplus\, \bigoplus_{\tts=\ell}^{j} \coker\left([\psi_M]\wedge:H^{\tts-\ell}(M)\to H^{\tts}(M)\right)\otimes H^{j-\tts}(N)\\
    &=\bigoplus_{\tts=0}^{j} \coker\left([\psi_M]\wedge:H^{\tts-\ell}(M)\to H^{\tts}(M)\right)\otimes H^{j-\tts}(N)
\end{align*}
Combining these two terms and using \eqref{coneformula}, we obtain the following result for the cone cohomology:

\begin{theorem}[A Cone Product Formula]\label{kun}
    Suppose $M$ and $N$ are smooth manifolds such that at least one of them has a finite good cover. Let $M$ and $M\times N$ be equipped with closed $\ell$-forms $\psi_M$ and $\psi$, respectively. When $[\psi]=\pi_M^*[\psi_M]$, we have the following relation between the cone cohomologies:
    \begin{align}\label{conepf}
    \conecoh{j}{}{M\times N,\psi}\cong\bigoplus_{i=0}^j \conecoh{i}{}{M,\psi_M}\otimes H^{j-i}(N)\,.\end{align}
\end{theorem}

Notice that unlike the de Rham K\"unneth formula, the cone product formula above is not symmetrical. Thinking of $M\times N$ as an $N$-bundle over $M$, the roles of the base $M$ and the fiber $N$ are not interchangeable.

\noindent{\bf (ii) $\psi=\pi_M^*\psi_M \w \pi_N^*\psi_N$ 
}

We choose the closed $\ell$-form on the product space to be $\psi=\pi_M^*\psi_M\wedge \pi_N^*\psi_N$ where $\ell=r+s$ with  $\psi_M\in \Omega^r(M)$ and $\psi_N\in \Omega^s(N)$ being closed forms.  Since $[\psi]=\pi_M^*[\psi_M]\wedge \pi_N^*[\psi_N]$ is just a wedge product, we can compute the dimensions of the kernel and cokernel of the $[\psi]\wedge$ map directly and express them in terms of the Betti numbers,  $k_i(M):=\dim\left( \ker\left([\psi_M]\wedge:H^i(M)\to H^{i+r}(M)\right)\right)$, and $k_i(N)$, similarly defined. 
\begin{align}
        \dim &\left(\ker  \left([\psi]\wedge:H^j(M\times N)\to H^{j+\ell}(M\times N)\right)\right) \nonumber\\
        &\ \ \ =\sum_{i=0}^{j}\big(k_i(M)b_{j-i}(N)+b_i(M)k_{j-i}(N)-k_i(M)k_{j-i}(N)\big) \label{dimker}\\       
        \dim &\left(\img \left([\psi]\wedge:H^j(M\times N)\to H^{j+\ell}(M\times N)\right)\right)\nonumber\\ 
        &\ \ \ =\sum_{i=0}^{j}\big(b_i(M)b_{j-i}(N)-k_i(M)b_{j-i}(N)-b_i(M)k_{j-i}(N)+k_i(M)k_{j-i}(N)\big)\nonumber\\
        &\ \ \ =\sum_{i=0}^j\big(b_i(M)-k_i(M)\big)\big(b_{j-i}(N)-k_{j-i}(N)\big)\label{dimim}\\
        \dim &\left(\coker  \left([\psi]\wedge:H^j(M\times N)\to H^{j+\ell}(M\times N)\right)\right) \nonumber\\
        &\ \ \ =\sum_{i=0}^{j+\ell}b_i(M)b_{j+\ell-i}(N)-\sum_{i=0}^j\big(b_i(M)-k_i(M)\big)\big(b_{j-i}(N)-k_{j-i}(N)\big)\,.\label{dimcoker}
\end{align}
With \eqref{dimker} and \eqref{dimcoker}, the dimensions of the cone cohomology groups $\conecoh{j}{}{M\times N,\psi}$ are given explicitly in terms of the Betti numbers of $M$ and $N$ and the dimensions of the kernel of the $[\psi_M]\wedge$ and $[\psi_N]\wedge$ maps.

\noindent{\bf (iii) $\psi=\pi_M^*\psi_M+\pi_N^*\psi_N$ 
}

When $\tm=\tn$,  a choice for $\psi$ on $M\times N$ could be a linear combination of $\{\pi_M^*\psi_M,\pi_N^*\psi_N\}$. Let us take the closed $\ell$-form to be $\psi=\pi_M^*\psi_M+\pi_N^*\psi_N$.      
In this case, $\ell=r=s$ and we can express the action on the $[\psi]\wedge$ map  on a generic de Rham class 
$[\lambda]=\sum_{i=0}^{j} [\tau_i]\,$, where $[\tau_i]\in H^i(M)\otimes H^{j-i}(N)$, 
as follows:
\begin{align*}
    [\psi]\wedge[\lambda]=
    &\sum_{i=0}^j\left(\pi_M^*[\psi_M] \otimes \iden_{H(N)}\, +\, \iden_{H(M)} \otimes\, \pi_N^*[\psi_N] \right)\w  [\tau_i]\\
    &=\sum_{i=0}^{\ell-1} \left(\iden_{H(M)} \otimes\, \pi_N^*[\psi_N] \right)\w [\tau_i]\\
    &\quad+\sum_{i=\ell}^{j}\left(\iden_{H(M)} \otimes\, \pi_N^*[\psi_N] \right)\w [\tau_i] + \left(\pi_M^*[\psi_M] \otimes \iden_{H(N)}\right) \w [\tau_{i-\ell}]\\
    &\quad + \sum_{i=j+1}^{j+\ell}\left(\pi_M^*[\psi_M] \otimes \iden_{H(N)}\right) \w [\tau_{i-\ell}]
\end{align*}
    Therefore, in order for $[\psi]\wedge[\lambda]=0$, each of the above terms must vanish identically, that is, 
    \[\begin{cases}
        \left(\iden_{H(M)} \otimes\, \pi_N^*[\psi_N] \right)\w [\tau_i]
        =0 
        & \text{ for } 0\leq i\leq \ell-1\,\\
        \left(\iden_{H(M)} \otimes\, \pi_N^*[\psi_N] \right)\w [\tau_i] + \left(\pi_M^*[\psi_M] \otimes \iden_{H(N)}\right) \w [\tau_{i-\ell}]=0 \quad& \text{ for } \ell\leq i\leq j\,,\\
       \left(\pi_M^*[\psi_M] \otimes \iden_{H(N)}\right) \w [\tau_{i-\ell}]
        & \text{ for } j+1\leq i\leq j+\ell\,.
    \end{cases}\]
Clearly, $\ker ([\psi]\wedge)$  is not at all simple to compute in general, and likewise, for  $\coker ([\psi]\wedge)$ too. In Section \ref{SecLeray}, we will return to this case and organize the computation of the cone cohomology differently, in terms of a Leray-Serre-type spectral sequence.

\bigskip

Of the three choices of $\psi$ on $M\times N$ considered above, only the first, $\psi=\pi_M^* \psi_M$, gave us a simple product formula \eqref{conepf} for the cone cohomology.  It is useful to study this case a bit further and write down an explicit map such as the one for the K\"unneth formula in \eqref{kappad}. As for \eqref{conepf}, we will only require the weaker class condition $[\psi]=\pi_M^*[\psi_M]$, i.e. there exists a cone pullback map $(\pi_M)_\mu^*$ for some $\mu\in\Omega^{\ell-1}(M\times N)$ such that $\pi_M^*\psi_M=\psi+d\mu$.  We have the following statement:

\begin{theorem}\label{kappath}
    Let $(M,\psi_M)$ be a smooth manifold with a closed $\ell$-form and $N$ be a smooth manifold. We will assume at least one of the two, $M$ or $N$, has a finite good cover. Let $M\times N$ be equipped with a closed $\ell$-form $\psi$ satisfying $\pi_M^*\psi_M=\psi+d\mu$ for some $\mu\in \Omega^{\ell-1}(M\times N)$. Then, the map 
    \begin{align}\label{kappat}
     \widehat\kappa\;:\quad\bigoplus_{i=0}^j\; \conecoh{i}{}{M,\psi_M}\;\otimes \;H^{j-i}(N)\quad &\longrightarrow \quad \conecoh{j}{}{M\times N, \psi}\\
    [A+\theta_M B]\;\otimes \quad [A'] \quad \,\,\,\quad &\longmapsto \quad (\pi_M)_\mu^*[A+\theta_M B]\wedge \pi_N^*[A']\,.   \nonumber
\end{align}
is a linear isomorphism.
\end{theorem}
\begin{proof}
    Tensoring the cone exact sequence \eqref{coneseq} on $(M, \psi_M)$ by $H^{j-i}(N)$, we have
    \[\begin{split}
        \cdots\longrightarrow H^{i-\ell}(M)&\otimes H^{j-i}(N)\xrightarrow{([\psi_M]\wedge)\otimes \iden}H^{i}(M)\otimes H^{j-i}(N)\xrightarrow{\bar\pi\otimes \iden} \conecoh{i}{}{M, \psi_M}\otimes H^{j-i}(N)\\
        &\xrightarrow{\underline{\pi}\otimes \iden} H^{(i+1)-\ell}(M)\otimes H^{j-i}(N)\xrightarrow{([\psi_M]\wedge)\otimes \iden}H^{i+1}(M)\otimes H^{j-i}(N)\longrightarrow\cdots.
    \end{split}\]
    Summing the above exact sequence over all integers $i$ leads to the exact sequence
    \begin{align}\label{Kseq}
    \cdots\longrightarrow\bigoplus_{\tts=0}^{j-\ell} H^{\tts}(M)&\otimes H^{j-\ell-\tts}(N)\longrightarrow \bigoplus_{i=0}^j H^{i}(M)\otimes H^{j-i}(N)\longrightarrow \bigoplus_{i=0}^j \conecoh{i}{}{M, \psi_M}\otimes H^{j-i}(N)\nonumber\\
        &\longrightarrow \bigoplus_{\tts=0}^{j-\ell+1} H^{\tts}(M)\otimes H^{j-\ell+1-\tts}(N)\longrightarrow \bigoplus_{\tts=0}^{j+1}H^{\tts}(M)\otimes H^{j+1-\tts}(N)\longrightarrow\cdots. 
    \end{align}
With $\kappa:[A]\otimes [A']\mapsto \pi_M^*[A]\wedge \pi_N^*[A']$ defined in \eqref{kappad} the standard K\"unneth isomorphism, the five morphisms $\{\kappa,\kappa,\widehat\kappa,\kappa,\kappa\}$, with $\widehat\kappa$ defined in \eqref{kappat}, map the exact sequence in \eqref{Kseq} down to the cone exact sequence on $M\times N$:
    \begin{align}\label{Kseq1}
    \cdots\to H^{j-\ell}(M\times N)\to H^j(M\times N)\to \conecoh{j}{}{M\times N, \psi}\to H^{j-\ell+1}(M\times N)\to H^{j+1}(M\times N)\to\cdots\,.
    \end{align}
    This results in a diagram, consisting of \eqref{Kseq} and \eqref{Kseq1} linked by the five morphisms $\{\kappa,\kappa,\widehat\kappa,\kappa,\kappa\}$. The diagram is in fact commutative, and therefore, by the Five Lemma, the middle map $\widehat\kappa$ must be an isomorphism.  To check that the diagram commutes, note first that the commutativity of the outer two squares follows immediately from the relation $\pi_M^*\psi_M=\psi+d\mu$.  We check the commutativity of the inner two squares below:
    \[\begin{split}
    \widehat\kappa\circ(\bar\pi\otimes \iden)\left([A]\otimes [A']\right) &=\widehat\kappa\left([A+\theta_M(0)]\otimes [A']\right)
    \\&
    =(\pi_M)^*_{\mu}[A+\theta_M(0)]\wedge \pi_N^*[A']\\
    &=[\pi_M^*(A)\wedge\pi_N^*(A')+\theta_{M\times N} (0)]
    \\&=\bar\pi[\pi_M^*(A)\wedge\pi_N^*(A')]\\
    &=\bar\pi\circ \kappa\left([A]\otimes [A']\right)
    \end{split}\]
    and
    \[\begin{split}
        \kappa\circ(\underline{\pi}\otimes \iden)\left([A+\theta_M B]\otimes [A']\right) &=\kappa\left([B] \otimes [A']\right)\\
        &=\pi_M^* [B]\wedge \pi_N^*[A']\\
        &=\underline{\pi}([\pi_M^* A+\mu\wedge \pi_M^* B+\theta_{M\times N}\, \pi_M^* B]\wedge \pi_N^*[A'])\\
        &=\underline{\pi}((\pi_M)^*_{\mu}[A+\theta_M B]\wedge \pi_N^*[A'])\\
        &=\underline{\pi}\circ\widehat\kappa ([A+\theta_M B]\otimes [A'])\,
    \end{split}\]
\end{proof}

In the de Rham case, the K\"unneth formula on the product manifold $M\times N$ is still applicable for a fiber bundle $F \hookrightarrow E \longrightarrow M$ which has elements $\{e_1, \ldots, e_s\}\in H^*(E)$ that freely generate $H^*(F)$ when restricted to each fiber.  This extension is known as the Leray-Hirsch theorem and involves the map 
\begin{align*}
    \chi:    
    H^*(M) \otimes \mathbb{R}\{ e_1, \ldots, e_s\}  &\longrightarrow H^*(E) 
\end{align*}
For the cone cohomology, we consider the same type of fiber bundles  $F \hookrightarrow (E, \psi) \longrightarrow (M, \psi_M)$ where the specified closed forms are related by $[\psi]=\pi^*[\psi_M]$.
Then, arguments similar to the above proof of Theorem \ref{kappath} (using the cone exact sequence but with the map $\kappa$ replaced by $\chi$) will lead to an analogous Leray-Hirsch theorem.

\begin{theorem}[Cone Leray-Hirsch Theorem]\label{ConeLerayHirsch}
    Let $(M,\psi_M)$ be a finite good cover smooth manifold with a specified closed form $\psi_M\in \Omega^\ell(M)$, and $F$ a smooth manifold. Let $\pi:E\to M$ be an $F$-fiber bundle equipped with a closed form $\psi\in \Omega^\ell(E)$ satisfying $\pi^*\psi_M=\psi+d\mu$ for some $\mu\in \Omega^{\ell-1}(E)$. Suppose there exist global de Rham classes $\{e_1,\dots ,e_s\} \in H^*(E)$ which when restricted to each fiber freely generate the de Rham cohomology of the fiber, $H^*(F)$. Then, as vector spaces,
    \[\conecoh{*}{}{E, \psi}\cong \conecoh{*}{}{M,\psi_M}\otimes \R\{ e_1,\ldots ,e_s\}\cong \conecoh{*}{}{M,\psi_M}\otimes H^{*}(F)\,.\]
\end{theorem}

\section{Cone Gysin Sequence}\label{SecGysin}

In this section, we consider the cone cohomology for fiber bundles whose fibers are spheres, i.e. $S^{\kk-1}\hookrightarrow \EE\xrightarrow{\pi} M$. These bundles in general do not satisfy the Leray-Hirsch condition which would require the existence of 
a closed $(\kk-1)$-form on $\EE$ that becomes the volume form of $S^{\kk-1}$ when restricted to any fiber. The obstruction to the existence of such a global closed form is represented by what is called the Euler class of the sphere bundle. 

Recall the de Rham cohomology of sphere bundles can be computed by the Gysin sequence:   
\begin{align}\label{Gysinseq}
\cdots
\xrightarrow{\pi^*}H^{j-1}(\EE)\xrightarrow{\pi^S_*} H^{j-\kk}(M)\xrightarrow{e(\EE) \wedge} H^{j}(M)\xrightarrow{\pi^*}H^{j}(\EE)\xrightarrow{\pi^S_*} \cdots
\end{align}
where $\pi^*$ is the pullback map, $\pi^S_*$ represents the integration along the $S^{q-1}$ fiber, and  $e(\EE)$ is the Euler class.    
In the case of the cone cohomology, it turns out we can derive an analogous cone version of the above Gysin sequence \eqref{Gysinseq} 
if the chosen $\ell$-forms on $M$ and $X$, $\{\psi_M, \psi_X\}$, satisfy $\pi^*\psi_M=\psi_\EE + d\mu_X$:
\begin{align}\label{cGysinseq}
\cdots 
\xrightarrow{\pi^*_{\mu_X}}\conecoh{j-1}{}{\EE,\psi_\EE}\xrightarrow{\widehat\pi^S_*} \conecoh{j-\kk}{}{M,\psi_M}\xrightarrow{e(\EE)\w} \conecoh{j}{}{M,\psi_M}\xrightarrow{\pi^*_{\mu_X}}\conecoh{j}{}{\EE,\psi_\EE}\xrightarrow{\widehat\pi^S_*}\cdots
\end{align}
Here, $\pi^*_{\mu_X}$ is the cone pullback map with respect to $\mu_X$ (see Definition \ref{cpulldef}) and $\widehat\pi^S_*$ is the cone version of integrating along the $S^{q-1}$ fiber which we will define shortly in Definition \ref{cintfiber}.

The aim of this section is to derive this cone Gysin sequence \eqref{cGysinseq} in the case where $X$ is the unit sphere subbundle of an orientable, rank $\kk$ real vector bundle.  In other words, we will assume that the structure group of the sphere bundle $X$ is in  $SO(\kk)$.

To set up our notation, let $M^m$ be a finite good cover smooth manifold  without boundary and $\psi_M\in \Om^\ell(M)$ be the specified closed $\ell$-form.  Let $\pi:E\to M$ be a real orientable vector bundle of rank $\kk\geq 2$ over $M$.   We define $s:M\to E$ to be the zero section map.  Then, the complement of the zero section denoted by $E^0:=E\setminus \!s(M)$ is an $\R^\kk\setminus\!\{0\}\,$-bundle over $M$, and topologically, $E^0\simeq X$.

Acting on $E^0$, there are two natural maps.  The first is the obvious inclusion map $\iota: E^0\hookrightarrow E$.   For the second, we have a bundle projection map $\pi |_{E^0}: E^0\to M$, that is $\pi$ restricted to $E^0$.  Similarly for the unit sphere subbundle $X$, we can include it into $E$ (or $E^0$) and also project it down to $M$.  For notational simplicity, instead of writing $\pi |_{E^0}$ or $\pi |_{X}$, we will throughout this section just write $\pi$ to represent the projection of any of the bundles,  $E, E^0$, or $X$, onto $M$. The precise meaning of the projection $\pi$ 
will be clear from the context.

On $E$, we specify a closed form $\psi_E\in \Omega^\ell(E)$, which is assumed to satisfy the property $\pi^*\psi_M=\psi_E+d\mu$ for some $\mu\in \Omega^{\ell-1}(E)$.  By the inclusion maps, $\iota: E^0\hookrightarrow E$ and $\tilde \iota: X\hookrightarrow E$, the choice of $\psi_E$  specifies correspondingly the closed form $\psi_{E^0}=\iota^* \psi_E$ on $E^0$ and $\psi_X=\tilde\iota^* \psi_E$ on $X$.  Like $\psi_E$, $\psi_{E^0}$ and $\psi_X$ are also related to $\pi^*\psi_M$ by an exact term.  Specifically, on $E^0$, we have the relation, $\pi^*\psi_M = \psi_{E^0} + d\mu'$, where $\mu'= \iota^*\mu$, and on $X$, we have  $\pi^*\psi_M = \psi_{X} + d\mu_X$ where $\mu_X= \tilde\iota^*\mu$.

There are two main steps in our proof of the cone Gysin sequence \eqref{cGysinseq}.  The first step which will be described in Sec. \ref{relcone} is to introduce the relative cone cohomology of $(E, \psi_E)$ with respect to $(E^0, \psi_{E^0})$ which we label by  $\conecoh{}{}{E,E^0}$.  This can be considered as the cone analogue of the relative de Rham cohomology $H(E,E^0)$.   
Similar to its de Rham counterpart, the relative cone cohomology also sits inside a long exact sequence, but of cone cohomologies,
\begin{align}\label{relseqEE}
\cdots\to \conecoh{j-1}{}{E^0,\psi_{E^0}}\to \conecoh{j}{}{E,E^0} \to \conecoh{j}{}{E,\psi_E} \to \conecoh{j}{}{E^0,\psi_{E^0}}\to \cdots
\end{align}

As may be expected, the cone cohomology $\conecoh{j}{}{E^0, \psi_{E^0}}$ can be identified with $\conecoh{j}{}{X, \psi_X}$ by the restriction of $E^0$ to the unit subbundle.   Furthermore, since $E$ is homotopically equivalent to $M$, the cone Leray-Hirsch Theorem \ref{ConeLerayHirsch} also allows us to identify $\conecoh{j}{}{E, \psi_E}\cong \conecoh{j}{}{M, \psi_M}$.  More specifically, since $\pi^*: H^j(M)\to H^j(E)$ is an isomorphism with the inverse being $s^*$, it follows from Corollary \ref{CorIsom} and the Five Lemma that $\pi^*_\mu:\conecoh{j}{}{M, \psi_M}\to\conecoh{j}{}{E, \psi_E}$ is also an isomorphism by the inverse cone pullback map $s^*_{-s^*\mu}$.  
Replacing  in \eqref{relseqEE} the cohomologies $\{\conecoh{j}{}{E^0, \psi_{E^0}}, \conecoh{j}{}{E, \psi_E}\}$ with their isomorphic counterparts $\{\conecoh{j}{}{X, \psi_X}, \conecoh{j}{}{M, \psi_M}\}$ results in the following: 
\[\cdots \to \conecoh{j-1}{}{X, \psi_X}\to \conecoh{j}{}{E,E^0} \to \conecoh{j}{}{M, \psi_M} \to \conecoh{j}{}{X, \psi_X}\to \cdots\]
Finally, to match up with the cone Gysin sequence \eqref{cGysinseq}, it remains only to identify the relative cone cohomology $\conecoh{j}{}{E,E^0}$ with $\conecoh{j-\kk}{}{M, \psi_M}$. This is the second main step of the proof.  
To do so, we will introduce the operation of integrating along the fibers for cone forms in Section \ref{coneinteg}.  This fiber integration operation is the key ingredient for writing down explicitly the isomorphism map between $\conecoh{j}{}{E,E^0}$ and $\conecoh{j-\kk}{}{M, \psi_M}$ as will be done in Section \ref{thom}.

\subsection{Relative Cone Complex and Cohomology}\label{relcone}

To define the relative cone cohomology $\conecoh{}{}{E,E^0}$, we will take a step back and first recall the relative de Rham complex, which actually is also an example of a mapping cone complex \cite[Sec. 6]{BT}.

\begin{definition}\label{PropMapCone}    
Let $\iota:N\hookrightarrow M$ be an embedding.  The cone complex of the induced map $\iota^*: \Omega^j(M)\to \Omega^j(N)$ is called the \textbf{relative de Rham complex} and denoted by $(\Omega^*(M,N), \di)$ with elements and differential given by
\begin{align}
\Omega^j(M, N)=\Om^j(M)\oplus \Om^{j-1}(N)\, , \qquad \di(\eta, \eta')= (d\eta, \iota^*\eta - d\eta')\,.
\end{align}  
\end{definition}
The obvious short exact sequence $0\to \Omega^{j-1}(N)\to \Om^j(M, N)\to \Omega^j(M)\to 0$ implies the following long exact sequence for the relative de Rham cohomology:
\begin{align}\label{relativeseq}
\cdots\to H^{j-1}(M)\xrightarrow{\iota^*} H^{j-1}(N)\to H^j(M,N)\to H^j(M)\xrightarrow{\iota^*}H^j(N)\to\cdots.
\end{align}
\begin{remark}
We note that the grading convention for $\Omega^j(M,N)$ as a cone form space is different from that in \eqref{conedef} when setting $\ell=0$ for a grading preserving map.  The convention here is chosen to align with the standard definition used in the literature for the relative complex and cohomology. 
Because of this, the degrees of the cohomologies in the long exact sequence of \eqref{relativeseq} also do not match those in \eqref{coneseq}.
\end{remark}

Now consider two pairs, $(M, N)$ and $(P, Q)$, with each pair consisting of a smooth manifold and an embedded submanifold within it.  Suppose there is a smooth map $h:M\to P$  such that $h(N)\subseteq Q$.  Since both $N$ and $Q$ are embedded submanifolds, the restricted map, $h|_N:N\to Q$, is also a smooth map.  (For notational simplicity, we will just write $h$ to denote the restricted map $h|_N$.)  We therefore have a pullback map on the relative forms $h^*:\Omega^j(P,Q)\to\Omega^j(M,N)$ where $h^*(\eta, \eta')=(h^*\eta,h^*\eta')$. It is not hard to see that it is a chain map with respect to the relative differential $\di(\eta, \eta')= ( d\eta,\iota^*\eta - d \eta')$.

This relative pullback map allows us to write down a Mayer-Vietoris for the relative cohomology.  Suppose $\{U,V\}$ gives an open cover of $M$ and $\{R\subseteq U,S\subseteq V\}$ be the induced open cover of $N$.  Then, by the same argument as in the proof of the cone Mayer-Vietoris sequence of Theorem \ref{CMV}, there is also a long exact sequence on the relative de Rham cohomology:
\begin{equation}\label{EqRelativeMV}
    \cdots\xrightarrow{\widehat\delta} H^j(M,N)\to H^j(U,R)\oplus H^j(V,S)\to H^j(U\cap V,R\cap S)\xrightarrow{\widehat\delta}\cdots
\end{equation}
where the connecting homomorphism $\widehat\delta$ here is defined with respect to $\di$ instead of $\dC$ as in \eqref{deltadef}.
  
Having reviewed the relative de Rham cohomology, we now turn to defining a relative version of the cone cohomology.  For a pair $(M, N)$, where $\iota:N\hookrightarrow M$ is a smooth embedding, and given a closed $\ell$-form $\psi_M\in \Om^\ell(M)$, then $\psi_N=\iota^* \psi_M \in \Om^\ell(N)$ represents the natural, associated closed $\ell$-form on $N$.   We thus have two cone complexes $(\cone{}{}{M, \psi_M}, \dC)$ and $(\cone{}{}{N, \psi_N}, \dC)$.  Further, the pullback map $\iota^*$ acts as a chain map between these two cone complexes.  We define the relative version of the cone complex as follows:
\begin{definition}
Let $(M, \psi_M)$ be a smooth manifold with a closed $\ell$-form.  Let  $\iota:(N, \psi_N)\hookrightarrow (M, \psi_M)$ be an embedding with $\psi_N=\iota^*\psi_M$. 
The \textbf{relative mapping cone complex} $(\cone{*}{}{M, N}, \di)$ is defined to be
$$
\cone{j}{}{M,N} = \cone{j}{}{M, \psi_M} \oplus \cone{j-1}{}{N, \psi_N}
$$
with differential $\di(C,C') = (\dC C, \iota^* C - \dC C')$ where $C\in \cone{j}{}{M, \psi_M}$ and $C'\in \cone{j-1}{}{N, \psi_N}$.
\end{definition}
Just as in the relative de Rham case, we have the relative short exact sequence of cone complexes, 
\begin{align*}
0\to \cone{j-1}{}{N, \psi_N}\to \cone{j}{}{M,N}\to  \cone{j}{}{M, \psi_M}\to 0
\end{align*}
which leads to the following long exact sequence of relative cone cohomology:
\begin{align}\label{relconeseq}
\cdots\xrightarrow{\iota^*} \conecoh{j-1}{}{N, \psi_N}\to \conecoh{j}{}{M,N} \to \conecoh{j}{}{M, \psi_M} \xrightarrow{\iota^*}\conecoh{j}{}{N, \psi_N} \to\cdots
\end{align}
Replacing $(M, N)$ with $(E, E^0)$ in \eqref{relconeseq} results in the long exact sequence of \eqref{relseqEE}.

As will be useful later, there is also a Mayer-Vietoris sequence for the relative cone cohomology:
\begin{align}\label{rCMVseq}
\cdots\xrightarrow{\widehat\delta} \conecoh{j}{}{M,N}\to \conecoh{j}{}{U,R}\oplus \conecoh{j}{}{V,S}\to \conecoh{j}{}{U\cap V, R\cap S}\xrightarrow{\widehat\delta}\cdots
\end{align}
where $\{U,V\}$ and $\{R\subseteq U,S\subseteq V\}$ are open covers of $M$ and $N$, respectively, and the specified $\ell$-form
on each subspace is taken to be the restriction of $\{\psi_M, \psi_N\}$, or more precisely, the pullback of the inclusion map.  Also, we note that $\widehat\delta$ here is defined with respect to $\di$ acting on relative cone forms in contrast to the map $\delta$ in \eqref{deltadef} defined with respect to $\dC$ acting on cone forms.

\subsection{Cone Integration Along Fibers}\label{coneinteg}

We here describe in detail the isomorphism maps that relate $\conecoh{j}{}{E,E^0}$ with $\conecoh{j-\kk}{}{M, \psi_M}$.  This will require introducing an integration operation of the cone forms along the fiber of the bundle.  

To begin, we equip $E$ with a Riemannian metric so that we can consider the closed unit disk bundle $D(E)=\{(x,v)\in E:|v|\leq 1\}$ over $M$ and the unit sphere bundle $S(E)=\del D(E)=\{(x,v)\in E:|v|= 1\}$ over $M$.  We will denote the closed unit $\kk$-disk by $D$ and the $(\kk-1)$-dimensional sphere by $S$. 

Let us first recall the operation of integration along the $D$- and $S$-fibers for differential forms on $E$.  (For simplicity, we assume $M$ has no boundary.) For $\alpha \in \Om^j(E)$, we define the integration along the $D$-fiber, $\pi^D_*:\Om^j(E)\to \Om^{j-q}(M)$, as first restricting $\alpha$ to the disk bundle $D(E)\subseteq E$ and then integrating along the $D$-fibers.  In particular, the integration operation $\pi^D_*$ is uniquely characterized by the condition
\begin{align}\label{Dinteg}
\int_{D(E)} \pi^* \gamma \w \alpha = \int_M \gamma \w \pi^D_*\alpha\,, \qquad \forall \,\gamma \in \Om_c^{m+q-j}(M)\,,
\end{align}
where $\Om_c^{*}(M)$ denotes the space of compactly-supported forms on $M$.  Locally, in a coordinate chart where $(x^1, \ldots, x^m, y^1, \ldots, y^q)$ are coordinates of $E$ and $\pi(x, y)=x$, we can express $\alpha$ as a linear combination
\begin{align*}
\alpha = f_I(x, y)\, dx^I \w dy^1 \w \ldots \w dy^q + \ldots 
\end{align*}
where the unwritten terms are those that have wedge products $dy^{i_1}\w \ldots \w dy^{i_r}$ with $r<q$.  Then, the integration along $D$ is explicitly given by  
\begin{align*}
\pi^D_* \alpha =   dx^I \left(\int_D f_I(x, y)\, dy^1\! \ldots dy^q\right)\,.
\end{align*}

Similarly, we can integrate $\beta \in \Om^j(E^0)$ along the $S$-fiber, $\pi^S_*:\Om^j(E^0)\to \Om^{j-(q-1)}(M)$ by restricting $\beta$ to $S(E)\subseteq E$ and then integrating along the $S$-fibers characterized by 
\begin{align}\label{Sinteg}
\int_{S(E)} \pi^* \gamma \w \beta = \int_M \gamma \w \pi^S_*\beta\,, \qquad \forall \,\gamma \in \Om_c^{m+q-j-1}(M)\,,
\end{align}

Let us note some basic properties that follow directly from the defining conditions  \eqref{Dinteg}-\eqref{Sinteg}. First, for any $\eta \in \Om^k(M)$, we have 
\begin{align}
\pi^D_*\left((\pi^*\eta)\wedge\alpha\right)&=\eta \wedge\pi^D_*(\alpha) \,,\label{pDrel}\\
\pi^S_*\left((\pi^*\eta)\wedge\beta\right)&=\eta \wedge\pi^S_*(\beta)\,. \label{pSrel}
\end{align}
Second, since $\partial S=\emptyset$, it follows from Stokes' theorem that $\pi^S_*$ commutes with $d$, i.e.
\begin{align}\label{piScommute}
d\pi^S_*=\pi^S_*d\,.
\end{align}
The commutativity however does not apply for $\pi^D_*$ since $\partial D(E) = S(E)$.  Instead, we have for $\alpha \in \Om^j(E)$,
\begin{equation}\label{EqS-DCommute}
    \pi^D_* d\alpha-d\pi^D_* \alpha= (-1)^{m+\kk-j-1} \pi^S_*\left(\alpha|_{E^0}\right)\,.
\end{equation}
This follows since for any $\gamma \in \Om_c^{m+q-j-1}(M)$, 
\begin{align*}
\int_M \gamma \w \pi^D_* d\alpha &= \int_{D(E)} \pi^*\gamma \w d\alpha\\
&=(-1)^{m+q-j-1}\left(\int_{D(E)} d(\pi^*\gamma \w \alpha) \right)  + (-1)^{m+q-j}\int_{D(E)} d(\pi^*\gamma) \w \alpha\\
&=(-1)^{m+q-j-1}\left(\int_{S(E)} \pi^*\gamma \w \left(\alpha|_{E^0}\right) \right) + (-1)^{m+q-j}\int_M d\gamma \w \pi^D_*\alpha\\
&=(-1)^{m+q-j-1}\left(\int_M \gamma \w \pi^S_*\left(\alpha|_{E^0}\right) \right) + \int_M \gamma \w d \pi^D_*\alpha
\end{align*}
having noted that replacing $\alpha\to \alpha|_{E^0}$ within the first integral of the third line leaves the integral unchanged.

We now extend the integration over the disk- and sphere-fiber to cone forms.    
\begin{definition}[Cone Integration Along Fibers]\label{cintfiber} For a real rank $\kk$ oriented vector bundle $\pi: (E, \psi_E)\rightarrow (M, \psi_M)$ such that $\pi^*\psi_M = \psi_E + d\mu$,  we define the integration of a cone form $A+\theta_E B\in \cone{j}{}{E,\psi_E}$ over the unit disk fiber, $\widehat{\pi}_*^D: \cone{j}{}{E,\psi_E}\to \cone{j-\kk}{}{M, \psi_M}$, by
\begin{align}\label{hatDdef}
        \widehat{\pi}_*^D(A+\theta_{E}B) = \pi_*^D(A-\mu\wedge B) + \theta_M\pi_*^D(B)\,.
\end{align}
Similarly, for a cone form $A'+\theta_{E^0} B'\in \cone{j}{}{E^0,\psi_{E^0}}$ where $E^0$ is the complement of the zero section and $\psi_{E^0}=\iota^*\psi_{E}$ where $\iota: E^0\mapsto E$ is the inclusion,  we define the integration over the unit sphere fiber $\widehat{\pi}_*^S: \cone{j}{}{E^0,\psi_{E^0}}\to \cone{j-\kk+1}{}{M, \psi_M}$ by
\begin{align}\label{hatSdef}
        \widehat{\pi}_*^S(A'+\theta_{E^0}B') = \pi_*^S(A'- \mu' \wedge B') + \theta_M\pi_*^S(B')\,,
    \end{align}
where $\mu'\in \Om^{\ell-1}(E^0)$ is the pullback $\mu'=\iota^*\mu$ such that $\pi^*\psi_M=\psi_{E^0} + d\mu'$.     
\end{definition}
By the above definitions, $\widehat\pi^D_*$ and $\widehat\pi^S_*$ enjoy similar properties as those of their counterparts, $\pi^D_*$ and $\pi^S_*$, in \eqref{pDrel}-\eqref{EqS-DCommute}.
\begin{proposition}
    $\widehat{\pi}^S_*$ is a chain map, i.e. $\dC\widehat \pi^S_*=\widehat \pi^S_* \dC$, and also satisfies the relation  
\begin{align}\label{hatSrel}
\widehat\pi^S_*\left(\pi^*_{\mu'}(\eta +\theta_M \xi)\wedge \beta\right)=(\eta +\theta_M \xi)\wedge (\pi^S_*\beta)\,,
\end{align}
    where $\eta +\theta_M \xi \in\cone{j}{}{M,\psi_M}$, $\beta\in\Om^k(E^0)$, and the wedge product  $\wedge:\cone{j}{}{E^0}\otimes \Omega^k(E^0)\to \cone{j+k}{}{E^0}$ is that described in \eqref{weleft}.
\end{proposition}
\begin{proof} To show that $\widehat \pi^S_*$ is a chain map, let $A'+\theta_{E^0} B'\in \cone{j}{}{E^0, \psi_{E^0}}$. We have
\[\begin{split}
    \dC\widehat{\pi}_*^S(A'+\theta_{E^0}B') &= \dC\left(\pi_*^S(A'-\mu' \wedge B')+\theta_M\pi_*^S(B') \right)\\
    &= \pi_*^S\left(dA' - d\mu' \wedge B' -(-1)^{\ell-1} \mu' \wedge dB'\right) + \psi_M\wedge\pi_*^SB' +(-1)^{\ell-1}\theta_M\pi_*^S(dB') \\
    &= \pi_*^S\left(dA' + (\psi_{E^0}-\pi^*\psi_M)\wedge B'  - (-1)^{\ell-1}\mu' \wedge dB'\right) \\
    &\qquad\qquad +\psi_M\wedge \pi_*^S B' +(-1)^{\ell-1} \theta_M\pi_*^S(dB') \\
    &=  \pi_*^S\left(dA' + \psi_{E^0}\wedge B' -(-1)^{\ell-1} \mu' \wedge dB'\right) +(-1)^{\ell-1} \theta_M\pi_*^S(dB') \\
    &= \widehat{\pi}_*^S\left(dA' + \psi_{E^0}\wedge B' + \theta_{E^0}(-1)^{\ell-1}dB'\right) \\
    &= \widehat{\pi}_*^S \dC (A'+\theta_{E^0}B')
\end{split}\]
And for the proof of \eqref{hatSrel}, with $\eta+\theta_M \xi \in \cone{j}{}{M}$ and $\beta\in \Omega^k(E^0)$, we find
\[\begin{split}
    \widehat\pi^S_*(\pi^*_{\mu'}(\eta+\theta_M \xi)\wedge \beta) &= \widehat\pi^S_*\left((\pi^*\eta)\wedge \beta+\mu'\wedge \pi^* \xi\wedge \beta+\theta_{E^0}(\pi^* \xi)\wedge \beta \right) \\
    & = \pi^S_*\left((\pi^*\eta)\wedge \beta\right)+\theta_{M}\pi_*^S\left((\pi^* \xi)\wedge \beta\right)\\
    & = \eta\wedge (\pi^S_*\beta)+\theta_{M} \left(\xi\wedge (\pi_*^S \beta)\right)\\
    &=(\eta+\theta_M \xi)\wedge(\pi^S_*\beta)\,.
\end{split}\]
\end{proof}
\begin{proposition}
    $\widehat\pi^D_*$ satisfies the relation for $A+\theta_E B \in \cone{j}{}{E, \psi_E}$,  
    \begin{align}\label{tpiD} 
    \widehat \pi^D_* \dC (A+\theta_E B)-\dC\widehat \pi^D_*  (A+\theta_E B)= (-1)^{m+\kk-j-1} \widehat\pi^S_* (A+\theta_E B)|_{E^0}\,,
    \end{align}
   where the restriction $(A+\theta_E B)|_{E^0} = A|_{E^0} + \theta_{E^0} B|_{E^0}$, and also 
\begin{align}\label{projDrel}
\widehat\pi^D_*\left(\pi^*_\mu(\eta +\theta_M \xi)\wedge \alpha\right)=(\eta +\theta_M \xi)\wedge \pi^D_*\alpha
\end{align}
  for any $\eta +\theta_M \xi \in \cone{k}{}{M, \psi_M}$ and $\alpha\in \Om^j(E)$.
\end{proposition}
\begin{proof}
    The proof of \eqref{projDrel} is identical to that for \eqref{hatSrel} above. Concerning  \eqref{tpiD}, let $C=A+\theta_{E} B\in \cone{j}{}{E, \psi_E}$.  We have
    \[\begin{split}
        \dC\widehat\pi^D_*(C) =&d\pi^D_*(A-\mu\wedge B)+\psi_M\wedge \pi^D_* B+(-1)^{\ell-1}\theta_M d\pi^D_*B\\
        =&\pi^D_*(dA-d\mu\wedge B+(-1)^\ell\mu\wedge dB)+(-1)^{m+\kk-j}\pi^S_*(A-\mu\wedge B)|_{E^0}\\
        &\quad+\psi_M \wedge \pi^D_* B+(-1)^{\ell-1}\theta_M(\pi^D_* dB+(-1)^{m+\kk-j+\ell-1}\pi^S_* B|_{E^0})\\
        =&\pi^D_*(dA+\psi_E\wedge B-(-1)^{\ell-1}\mu\wedge dB)+(-1)^{\ell-1}\theta_M \pi^D_*d B
        %\\
        %&\quad
        +(-1)^{m+\kk-j}\widehat\pi^S_*(A+\theta_{E}B)|_{E^0}\\
        =&\widehat\pi^D_*\dC C-(-1)^{m+\kk-j-1} \widehat\pi^S_*C|_{E^0}
    \end{split}\]
having noted that $B\in\Omega^{j-\ell+1}(E)$ and also used \eqref{EqS-DCommute} to obtain the second and third line.
\end{proof}

\begin{remark}
    When $\ell$ is even, the wedge product between two cone forms is well-defined. In this case, the fiber integration of cone forms has additionally the following properties:
    \begin{align*}
        \widehat\pi^D_*\left(\pi^*_\mu(\eta +\theta_M \xi )\wedge C\right)=(\eta +\theta_M \xi )\wedge\widehat\pi^D_*(C)\,, \\
        \widehat\pi^S_*\left(\pi^*_{\mu'}(\eta +\theta_M \xi)\wedge C'\right)=(\eta +\theta_M \xi )\wedge\widehat\pi^S_*(C')\,,
    \end{align*}
    where $\eta +\theta_M \xi \in \cone{k}{}{M, \psi_M}$, $C\in \cone{j}{}{E, \psi_E}$, and $C'\in \cone{j}{}{E^0, \psi_{E^0}}$.  The derivations for both equations are similar.  Hence, we will only prove the relation in the $\pi_*^D$ case.  Let  $\eta +\theta_M \xi \in \cone{k}{}{M, \psi_M}$ and $C=A+\theta_{E} B\in \cone{j}{}{E, \psi_E}$.  Then,
\[\begin{split}
\widehat\pi^D_*\left(\pi^*_\mu(\eta + \theta_M \xi)\wedge C\right) & = \widehat\pi^D_*\left((\pi^*\eta+\mu\wedge \pi^* \xi+\theta_{E}\pi^* \xi)\wedge (A+\theta_{E} B)\right) \\
    &= \widehat\pi^D_*\left[\pi^*\eta\wedge A+\mu\wedge \pi^* \xi\wedge A
    +\theta_{E}\left(\pi^* \xi\wedge A+(-1)^k(\pi^* \eta+\mu\wedge\pi^* \xi)\wedge B\right)\right]\\
    &= \eta\wedge \pi^D_* A-\eta\wedge \pi^D_*(\mu\wedge B)\\
    &\qquad +\theta_M\left(\xi\wedge \pi^D_*A+(-1)^k\eta\wedge\pi^D_*B-\xi\wedge\pi^D_*(\mu\wedge B)\right)   \\
    &= \eta\wedge\pi^D_*(A-\mu\wedge B)+\theta_M\left(\xi\wedge \pi^D_*(A-\mu\wedge B)+(-1)^k\eta\wedge\pi^D_*B\right)\\
    &= (\eta+\theta_M \xi)\wedge \left(\pi^D_*(A-\mu\wedge B)+\theta_M\pi^D_* B\right)\\
    &=(\eta + \theta_M \xi)\wedge\widehat\pi^D_*(C)\,
\end{split}\]
having used the fact that $\mu\in \Omega^{\ell-1}(E)$ is an odd form when $\ell$ is even. 
\end{remark}

\subsection{Thom Isomorphism and the Proof of the Cone Gysin Sequence}\label{thom}

We now use the operation of integrating out the fiber to construct the isomorphism between the cone cohomologies $\conecoh{j}{}{E,E^0}$ and $\conecoh{j-\kk}{}{M, \psi_M}$.  Recall $(\cone{j}{}{E,E^0}, d_\iota)$ is the relative cone complex from the inclusion map $\iota: (E^0, \psi_{E^0}) \to (E, \psi_E)$.  We define the following two maps:
\begin{definition}
Define $\widehat\pi_*:\cone{j}{}{E,E^0}\to \cone{j-\kk}{}{M, \psi_M}$ by
\[\widehat{\pi}_*(C,C') = \widehat{\pi}_*^D(C)+(-1)^{m+\kk-j-1}\widehat{\pi}_*^S(C')\]
where $C\in \cone{j}{}{E,\psi_E}$ and $C'\in \cone{j-1}{}{E^0,\psi_{E^0}}$.
\end{definition}
\begin{definition}[Cone Thom Isomorphism]\label{cThomdef}
Define $\widehat{\mathcal{T}}:\cone{j-\kk}{}{M, \psi_M}\to \cone{j}{}{E,E^0}$ by
\[\widehat{\mathcal{T}}(\eta +\theta_M \xi)=(-1)^m\left(\pi^*_\mu\left((\eta +\theta_M \xi)\wedge \euler\right)\,,(-1)^{j-\kk+1}\pi^*_{\mu'}(\eta +\theta_M \xi)\wedge\Psi\right)\,,\]
where $\eta +\theta_M \xi \in \cone{j-q}{}{M, \psi_M}$, $\Psi\in \Omega^{\kk-1}(E^0)$ is the global angular form which has the properties 
\[\pi^S_*(\Psi)=1\,,\qquad d\Psi =-\pi^* \euler\,,\]
with $\euler$ being a closed differential form representing the Euler class, $e(E)\in H^\kk(M)$.  (See \cite{BT} for more details on the global angular form.)
\end{definition}  
\begin{lemma}\label{piTid}
Both $\widehat\pi_*$ and $\widehat{\mathcal{T}}$ are chain maps, and moreover, they satisfy $\widehat\pi_*\circ\widehat{\mathcal{T}}=\iden_{\cone{}{}{M, \psi_M}}$.
\end{lemma}
\begin{proof}
We check the chain map properties explicitly.  For $\widehat\pi_*$, we verify $\widehat\pi_*\di = \dC \widehat\pi_*$ acting on $(C, C')\in \cone{j}{}{E,E^0}$:
\[\begin{split}
    \widehat\pi_*(\di(C,C'))&= \widehat\pi_*(\dC C,\iota^*C- \dC C')\\
    &=\widehat\pi^D_*\dC C+(-1)^{m+\kk -j}\widehat\pi^S_*(\iota^*C-\dC C')\\
    &=\widehat\pi^D_* \dC C -(-1)^{m+\kk-j-1}\widehat\pi^S_*\iota^*C+(-1)^{m+\kk-j-1}\widehat\pi^S_*\dC C'\\
    &=\dC(\widehat\pi^D_*C)+(-1)^{m+\kk-j-1}\dC(\widehat\pi^S_*C')\\
    &=\dC\widehat\pi_*(C,C')
\end{split}\]
having applied \eqref{tpiD} to the third line.
For $\widehat{\mathcal{T}}$, we verify $\di \widehat{\mathcal{T}}=\widehat{\mathcal{T}} \dC$ acting on $\eta+\theta_M \xi \in \cone{j-q}{}{M, \psi_M}$:
\[\begin{split}
    \di\widehat{\mathcal{T}}((\eta + \theta_M \xi))&=(-1)^m\di \left(\pi^*_\mu\left((\eta +\theta_M \xi)\wedge \euler\right)\,,(-1)^{j-\kk+1}\pi^*_{\mu'}(\eta +\theta_M \xi)\wedge\Psi\right)\\
 &=(-1)^m\left(\pi^*_\mu(\dC(\eta + \theta_M \xi)\wedge \euler), \pi^*_{\mu'}\left((\eta + \theta_M \xi)\wedge\euler\right) +(-1)^{j-\kk}\pi^*_{\mu'}\dC(\eta + \theta_M \xi)\wedge\Psi\right.\\
&\qquad\qquad\qquad\qquad\qquad\qquad\qquad\qquad\qquad\qquad\qquad\qquad\qquad \: \left.+\pi^*_{\mu'}(\eta + \theta_M \xi)\wedge d\Psi\right)\\   &=(-1)^m\left(\pi^*_\mu(\dC(\eta + \theta_M \xi)\wedge \euler), (-1)^{j-\kk}\pi^*_{\mu'}\dC(\eta + \theta_M \xi)\wedge\Psi\right)\\
    &=\widehat{\mathcal{T}}(\dC(\eta + \theta_M \xi))\,
\end{split}\]
having used the commutativity property of $\dC$ with the cone pullback maps $\{\pi^*_\mu, \pi^*_{\mu'}\}$ and the Leibniz product property \eqref{prodright} in obtaining the second equality.  

Finally, we check that $\widehat\pi_* \circ \widehat{\mathcal{T}} = \iden $ on $\eta+\theta_M \xi \in \cone{j-q}{}{M, \psi_M}$:
\[\begin{split}
   \widehat\pi_* \widehat{\mathcal{T}}(\eta+\theta_M \xi)&= (-1)^m \widehat\pi_* \left(\pi^*_\mu((\eta +\theta_M \xi)\wedge \euler)\,,(-1)^{j-\kk+1}\pi^*_{\mu'}(\eta +\theta_M \xi)\wedge\Psi\right)\\
   &=(-1)^m\widehat\pi^D_*\left(\pi^*_\mu((\eta+\theta_M \xi)\wedge\euler)\right)+\widehat\pi_*^S\left(\pi^*_{\mu'}(\eta +\theta_M \xi)\wedge\Psi\right)\\
    &=0+(\eta+\theta_M \xi)\wedge\widehat\pi^S_*(\Psi)\\
    &=\eta +\theta_M \xi\,
\end{split}\]
having used \eqref{hatSrel} and \eqref{projDrel} to obtain the third line and also noting that $\widehat\pi^S_*(\Psi)= \widehat\pi^S_*(\Psi+\theta_{E^0}0)=\pi^S_*(\Psi) = 1$.
\end{proof}
Being chain maps, both $\{\widehat\pi_*, \widehat{\mathcal{T}}\}$ are well-defined on cohomology.  To keep the notation simple, we will also use the same symbols to denote the corresponding cohomology maps:
\begin{align*}
\widehat\pi_*: \conecoh{j}{}{E,E^0} \to \conecoh{j-\kk}{}{M, \psi_M}\,, \qquad \widehat{\mathcal{T}}: \conecoh{j-\kk}{}{M, \psi_M} \to \conecoh{j}{}{E,E^0}\,.
\end{align*}
\begin{rem}
There is a de Rham analogue for each of the above two maps on cone cohomology (denoted without a hat):
\begin{align*}
\pi_*: H^j(E,E^0) &\to H^{j-\kk}(M)\,,\quad \quad\qquad\quad\qquad~~ \mathcal{T}: H^{j-\kk}(M) \to H^j(E,E^0)\,.\\
[(\eta,\eta')] &\mapsto [\pi_*^D\eta+(-1)^{m+\kk-j-1}\pi_*^S\eta'] \qquad\quad~~\, [\eta] \mapsto (-1)^m[\left(\pi^*\!\left(\eta \wedge \euler\right),(-1)^{j-\kk+1}\pi^*\!\eta \wedge\Psi\right)]
\end{align*}
In fact, $\mathcal{T}$ is the Thom map which is well-known to be an isomorphism.  
\end{rem}
We will show that the cone analogue of the Thom map, $\widehat{\mathcal{T}}$, acting on cone cohomology is also an isomorphism.  
\begin{theorem}[Cone Thom Isomorphism]
Let $M$ be a manifold with a finite good cover, $E$ a real vector bundle $\pi: E\to M$ of rank $\kk\geq 2$, and $E^0$ be the bundle $E$ with the zero section removed.  For closed forms -- $\psi_E\in \Om^\ell(E), \psi_{E^0}\in \Om^\ell(E^0), \psi_M\in \Om^\ell(M)$ -- related by $\pi^*\psi_M = \psi_E + d\mu$ and $\psi_{E^0}=\iota^*\psi_E$ and $\mu' = \iota^*\mu$ where $\iota: E^0 \hookrightarrow E$ is the inclusion map,  the mapping cone Thom map
\[\widehat{\mathcal{T}}: \conecoh{j-\kk}{}{M, \psi_M} \to \conecoh{j}{}{E,E^0}\]
is an isomorphism.
\end{theorem}
\begin{proof}
We will make use of the property in Lemma \ref{piTid} that $\widehat\pi_*\circ \widehat{\mathcal{T}}=\iden$ as applied to the cohomologies which are finite-dimensional.   Hence, we can demonstrate the isomorphism of $\widehat{\mathcal{T}}$ by proving that its inverse map, $\widehat\pi_*: \conecoh{j}{}{E,E^0} \to \conecoh{j-\kk}{}{M, \psi_M}$, is an isomorphism.

We will prove the isomorphism $\widehat\pi_*$ in two steps. (1) We will show that $\widehat\pi_*$ is an isomorphism when $E\cong M\times \R^\kk$, i.e. a trivial bundle.  (2)  We will use the Mayer-Vietoris method applied to a finite cover on $M$ to prove that $\widehat\pi_*$ is also an isomorphism for a non-trivial bundle $E$.

\noindent {\bf (1) $E\cong M\times \R^\kk$ is a trivial bundle.}  

Due to the relation between the specified closed forms, $\pi^*\psi_M=\psi_E+d\mu$ on $E$ and  $\pi^*\psi_M=\psi_{E^0}+d\mu'$ on $E^0$, we can apply the cone product formula \eqref{conepf} to obtain 
\begin{align}\label{cpf1}
\pi^*_\mu: \conecoh{j}{}{M, \psi_M}&\rightarrow\conecoh{j}{}{E,\psi_E} \cong \conecoh{j}{}{M, \psi_M}\,,\\
\pi^*_{\mu'}: \conecoh{j}{}{M, \psi_M}&\rightarrow\conecoh{j}{}{E^0\!, \psi_{E^0}}\cong \conecoh{j}{}{M, \psi_M}\!\oplus\! \left(\conecoh{j-\kk+1}{}{M, \psi_M}\!\otimes\! H^{\kk-1}(\R^\kk\!\setminus\!\{0\})\right).\label{cpf2}
\end{align}
The maps $(E^0, \psi_{E^0})\xhookrightarrow{\iota} (E, \psi_E) \xrightarrow{\pi_\mu} (M, \psi_M)$, imply the relation  $\pi^*_{\mu'}=\iota^*\circ\pi^*_\mu$ on cohomology. From \eqref{cpf1}-\eqref{cpf2},  
$\pi^*_\mu$ is an isomorphism and $\pi^*_{\mu'}$ is injective.  It follows that the induced inclusion map $\iota^*=\pi^*_{\mu'}\circ(\pi^*_\mu)^{-1}$ is injective.  Hence, the long relative exact sequence
\[\cdots\to \conecoh{j-1}{}{E,E^0} \to \conecoh{j-1}{}{E, \psi_E} \xrightarrow{\iota^*} \conecoh{j-1}{}{E^0,\psi_{E^0}}\to \conecoh{j}{}{E,E^0} \to\cdots\,\]
can be broken up into short exact sequences of the form
\[0\to \conecoh{j-1}{}{E,\psi_E} \xrightarrow{\iota^*} \conecoh{j-1}{}{E^0,\psi_{E^0}}\to \conecoh{j}{}{E,E^0} \to 0\,\]
which implies,
\[
    \conecoh{j}{}{E,E^0}\cong \frac{\conecoh{j-1}{}{E^0,\psi_{E^0}}}{\conecoh{j-1}{}{E,\psi_E}}\cong \frac{\conecoh{j-1}{}{M,\psi_M}\oplus \conecoh{j-\kk}{}{M,\psi_M}}{\conecoh{j-1}{}{M,\psi_M}} \cong \conecoh{j-\kk}{}{M,\psi_M}\,.
\]
With $M$ having a finite good cover, both  $\conecoh{j}{}{E,E^0}$ and $\conecoh{j-\kk}{}{M, \psi_M}$ are finite-dimensional vector spaces.  Further, because $\widehat\pi_*\circ \widehat{\mathcal{T}}=\iden$ on cohomology, $\widehat\pi_*$ must be a surjective map.  Altogether, we find $\widehat\pi_*:\conecoh{j}{}{E,E^0}\to\conecoh{j-\kk}{}{M, \psi_M}$ is a linear surjective map between vector spaces of the same finite dimension.  Hence, $\widehat\pi_*$ must be an isomorphism.

\noindent {\bf (2) $E$ is a non-trivial bundle.}  
 
Suppose first that $M$ has an open cover consisting of two open subsets $\{U,V\}$ 
such that $\widehat\pi_*$ is an isomorphism of cohomologies on each $U,V$, and $U\cap V$.  
Note that $\{E|_U:=\pi^{-1}(U),E|_V:=\pi^{-1}(V)\}$ and $\{E^0|_U:=\pi^{-1}(U)\cap E^0,E^0|_V:=\pi^{-1}(V)\cap E^0\}$ are open covers of $E$ and $E^0$, respectively. From  \eqref{rCMVseq}, we have the following cone Mayer-Vietoris sequence:
\[\cdots\xrightarrow{\widehat\delta}\conecoh{j}{}{E,E^0}\rightarrow \conecoh{j}{}{E|_U,E^0|_U}\oplus \conecoh{j}{}{E|_V,E^0|_V}\rightarrow \conecoh{j}{}{E|_{U\cap V},E^0|_{U\cap V}}\xrightarrow{\widehat\delta}\cdots\,.\]
Consider the following diagram: 
\footnotesize
\[\begin{tikzcd}
\!\!\cdots\longrightarrow \conecoh{j}{}{E,E^0}\!\!\arrow[r]\arrow[d,"\widehat\pi_*"] & \!\!\conecoh{j}{}{E|_U,E^0|_U}\oplus \conecoh{j}{}{E|_V,E^0|_V}\!\!\arrow[r]\arrow[d,"\widehat\pi_*\oplus \widehat\pi_*"] &\!\! \conecoh{j}{}{E|_{U\cap V},E^0|_{U\cap V}}\arrow[r, "\widehat\delta"]\arrow[d,"\widehat\pi_*"]\!\! &\!\! \conecoh{j+1}{}{E,E^0}\arrow[d,"\widehat\pi_*"]\longrightarrow\cdots\!\!
    \\
\!\!\cdots\longrightarrow \conecoh{j-\kk}{}{M}\arrow[r]\!\! &\!\! \conecoh{j-\kk}{}{U}\oplus \conecoh{j-\kk}{}{V}\arrow[r] \!\!&\!\! \conecoh{j-\kk}{}{U\cap V}\arrow[r,"\delta"]\!\! &\!\! \conecoh{j+1-\kk}{}{M}\longrightarrow\cdots\!\!
\end{tikzcd}\]
\normalsize
with the two middle vertical maps being isomorphisms.  If we can show that the above diagram commutes, then we can apply the Five Lemma and conclude that $\widehat\pi_*:\conecoh{*}{}{E,E^0}\to\conecoh{*-\kk}{}{M}$  is also an isomorphism on $M=U\cup V$.  The commutativity of the first two squares are straightforward since both $\widehat\pi^D_*$ and $\widehat\pi^S_*$ in the definition of $\widehat\pi_*$ are defined locally, and they commute with respect to the restriction maps. The only non-trivial check of commutativity involves the connecting homomorphisms -- $\widehat\delta$ and  $\delta$ -- which we will work out. 

Let $\{\rho_U,\rho_V\}$ be a partition of unity of $M$ subordinate to the open cover $\{U,V\}$. Then, the pullback $\{\pi^*\rho_U,\pi^*\rho_V\}$ is a partition of unity of $E$ subordinate to $\{E|_U,E|_V\}$.  (A similar pullback to $E^0$ gives a partition of unity subordinate to $\{E^0|_U,E^0|_V\}$.)  Using the definition of $\delta$ (see, for example, \eqref{deltadef}), we find on $U\subseteq M$ and for $(C,C')\in \conecoh{j}{}{E|_{U\cap V},E^0|_{U\cap V}}$ that
\[\begin{split}
\widehat\pi_*\left(\widehat\delta (C,C')\right) &=\widehat\pi_*\di((\pi^*\rho_V)C,(\pi^*\rho_V)C')\\
    &=\widehat\pi_*\left(\dC\left[(\pi^*\rho_{V})C\right],(\pi^*\rho_V)C-\dC\left[(\pi^*\rho_V)C'\right]\right)\\
    &=\widehat\pi^D_*\left(\dC\left[(\pi^* \rho_V)C\right]\right)-(-1)^{m+\kk-j-1}\widehat\pi^S_*\left((\pi^*\rho_V)C\right)-(-1)^{m+\kk-j} \widehat\pi^S_*\left(\dC\left[(\pi^*\rho_V)C'\right]\right)\\
    &=\dC\pi^D_*\left[(\pi^*\rho_V)C\right]+(-1)^{m+\kk-j-1}\dC\widehat\pi^S_*\left[(\pi^*\rho_V)C'\right]\\
    &=\dC\left[\rho_V \left(\widehat\pi^D_*C+(-1)^{m+\kk-j-1} \widehat\pi^S_*C'\right)\right]\\
    &=\delta\left(\widehat\pi_*(C,C')\right)\,.
\end{split}\]
The commutativity holds similarly if calculated on $V\subseteq M$. Therefore, the above diagram commutes and $\widehat\pi_*$ is an isomorphism on $M=U\cup V$.

Lastly, by a standard induction argument on the cardinality of a good cover (see, for example, \cite[Sec. 5]{BT}) we can conclude that $\widehat\pi_*$ is an isomorphism on any $M$ having a finite good cover.
\end{proof}

Finally, we combine all the statements together to complete the proof of the cone Gysin sequence.  Starting from the relative cone long exact sequence, we have the following identifications
\small
\[\begin{tikzcd}
	\cdots \longrightarrow \conecoh{j-1}{}{E^0,\psi_{E^0}} && \conecoh{j}{}{E,E^0} && \conecoh{j}{}{E, \psi_E} & \conecoh{j}{}{E^0,\psi_{E^0}} \longrightarrow \cdots \\
	&& \conecoh{j-\kk}{}{M, \psi_M} && \conecoh{j}{}{M, \psi_M}
	\arrow["{C'\mapsto (0,C')}", from=1-1, to=1-3]
	\arrow["{(C,C')\mapsto C}", from=1-3, to=1-5]
	\arrow["{\widehat\pi_*}"', shift right, harpoon', from=1-3, to=2-3]
	\arrow["{\iota^*}", from=1-5, to=1-6]
	\arrow["{s^*_{-s^*\mu}}"', shift right, harpoon', from=1-5, to=2-5]
	\arrow["{\widehat{\mathcal{T}}}"', shift right, harpoon', from=2-3, to=1-3]
	\arrow["{\pi^*_\mu}"', shift right, harpoon', from=2-5, to=1-5]
\end{tikzcd}\]
\normalsize
Note that
\begin{align*}
    \widehat\pi_*:\conecoh{j}{}{E,E^0}&\to \conecoh{j-\kk}{}{M, \psi_M}\\
    (0,C')&\mapsto(-1)^{m+j-\kk+1}\widehat\pi^S_*(C')
\end{align*}
and
\begin{align*}
    \conecoh{j-\kk}{}{M, \psi_M} &\xrightarrow{\;\widehat{\mathcal{T}}\;} \qquad\qquad\qquad\qquad \conecoh{j}{}{E,E^0}\qquad\qquad&&\longrightarrow \qquad\quad \conecoh{j}{}{M, \psi_M}\\
    (\eta+\theta_M \xi)\quad&\longmapsto\!\left(\pi^*_\mu\left((\eta\!+\!\theta_M \xi)\wedge \euler\right),(-1)^{j-\kk+1}\pi^*_{\mu'}(\eta\!+\!\theta_M \xi)\wedge\Psi\right)\!\!\!\!\!\!&&\longmapsto {s^*_{-s^*\mu}}\left(\pi^*_\mu\left((\eta+\theta_M\xi)\wedge \euler\right)\right)\\
    &   &&\qquad\quad\;=(\eta+\theta_M\xi)\wedge\euler\,.
\end{align*}
\normalsize
Under these identifications and noting that the sign of the maps do not affect the exactness of the sequence, and so we may omit the $(-1)^{m+j-\kk+1}$ factor, we obtain the Gysin sequence.

\begin{theorem}[Cone Gysin Sequence]  For a sphere bundle $S^{\kk-1}\hookrightarrow (X,\psi_X)\xrightarrow{\pi}(M, \psi_M)$ for $q\geq 2$ with structure group in $SO(\kk)$ and the closed $\ell$-forms, $\{\psi_M, \psi_X\}$, related by $\pi^*\psi_M=\psi_\EE + d\mu$ for some $\mu\in \Om^{\ell-1}(X)$, we have the following long exact sequence:
\begin{align*}
\cdots 
\xrightarrow{e(\EE)\w} \conecoh{j-1}{}{M,\psi_M}\xrightarrow{\pi^*_\mu}\conecoh{j-1}{}{\EE,\psi_\EE}\xrightarrow{\widehat\pi^S_*} \conecoh{j-\kk}{}{M,\psi_M}\xrightarrow{e(\EE)\w} \conecoh{j}{}{M,\psi_M}\xrightarrow{\pi^*_\mu}\cdots
\end{align*}
where $e(X)$ is the Euler class, $\pi^*_\mu$ is the cone pullback map with respect to $\mu$, and $\widehat\pi^S_*$ is the cone integration along the fiber.
\end{theorem}

\begin{exple}
    If the Euler class vanishes, the above cone Gysin sequence reduces to
    \[\conecoh{j}{}{E^0, \psi_{E^0}}\cong \conecoh{j}{}{M, \psi_M}\oplus \conecoh{j-\kk+1}{}{M,\psi_M}\cong \bigoplus_{i=0}^j \conecoh{i}{}{M, \psi_M}\otimes H^{j-i}(S^{\kk-1})\]
   agreeing with the cone Leray-Hirsch theorem. In particular, this holds for an even sphere bundle, i.e. $\kk$ is odd.
\end{exple}

\begin{exple}\label{exple:Hopf}
    Let $S^{\kk-1}\hookrightarrow X\xrightarrow{\pi} M$ with structure group in $SO(\kk)$, $\psi_M=e(X)$, and $\psi_X=\pi^*e(X)$. Since the form $e(X)$ is exact as a cone form, the cone Gysin sequence splits into
    \begin{align*}
0
%\longrightarrow \conecoh{j-\kk}{}{M, \psi_M}
\to \conecoh{j}{}{M,e(X)}\xrightarrow{\pi^*_\mu}\conecoh{j}{}{\EE,\psi_\EE}\xrightarrow{\widehat\pi^S_*} \conecoh{j-\kk+1}{}{M,e(X)}\to 0\,.
\end{align*}
Thus 
\begin{align*}
    \conecoh{j}{}{\EE,\psi_\EE}&\cong \conecoh{j}{}{M,e(X)}\oplus\conecoh{j-\kk+1}{}{M,e(X)}\\
    &\cong H^j(X)\oplus H^{j-\kk+1}(X)\,,
\end{align*}
where the second isomorphism follows from the Gysin sequence and the cone exact sequence. Note that this agrees with the fact that $\psi_X=\pi^*e(X)$ is exact on $X$.

A more specific example of this type is the Hopf fibration: The $3$-sphere $S^3$ can be regarded as a subset of $\C^2\cong \R^4$ by
    \[S^3= \{(z,w)\in\C^2:|z|^2+|w|^2=1\}\]
    and $2$-sphere can be regarded as a subset of $\C\times \R$ by
    \[S^2=\{(z,x)\in\C\times \R: |z|^2+x^2=1\}\,.\]
    The Hopf fibration is defined by $\pi:S^3\to S^2$ by $(z,w)\mapsto (2z\overline{w},|z|^2-|w|^2)$ whose fiber is $S^1$. The Euler class of the bundle is a generator of $H^2(S^2)$.
\end{exple}

\section{Cone Wang Sequence}\label{SecWang}

The Gysin sequence concerns the de Rham cohomology of a fiber bundle with a sphere as the fiber.  If instead, we consider the case where the base space is a sphere, then the de Rham cohomology of such a fiber bundle can be computed by what is known as the Wang sequence \cite{Wang49}. 
Explicitly, let $\pi:E\to S^\kk$ be an $F$-fiber bundle over a sphere $S^\kk$ for $\kk\geq 1$. Then the Wang long exact sequence takes the form 
\[\cdots\to H^j(E)\to H^j(F)\to H^{j-\kk+1}(F)\to H^{j+1}(E)\to \cdots\,.\]
In this section, we will show that with suitably chosen closed forms on the fiber bundle $E$ and the fiber space $F$, we can obtain a cone analog of the above Wang sequence. 

Let us first point out that in contrast to the Gysin case, equipping the total space $E$ with a closed form that is the pullback of a de Rham class from the base space $S^\kk$ is not so interesting. This is because $H^*(S^\kk)$ has only two generators, namely the unit constant and the volume form. However, the fiber space $F$ may now have many de Rham classes. So, in this section, we shall consider equipping $E$ with a closed form $\psi\in \Omega^\ell(E)$ that is related to a de Rham class $[\psi_F]\in H^\ell(F)$ from the fiber.

Specifically, we will study the case where the de Rham class on $E$, $[\psi]$, becomes $[\psi_F]$ when restricted to the fiber subspace $\pi^{-1}(a)$ for any $a\in M$.  But unlike the projection map $\pi:E\to M$, there is no canonical inclusion map of the fiber $F\hookrightarrow E$ without specifying a local trivialization for the bundle.  To alleviate this issue, we will instead consider fiber bundles with some additional structures.

A motivation for the special type of fiber bundles that we will consider are symplectic fibrations equipped with a compatible symplectic form.
Recall that a symplectic fibration $(F,\omega_F)\hookrightarrow E\xrightarrow{\pi} M$ is a fiber bundle with the fiber being a symplectic space and the structure group being $\symp(F,\omega_F)$. More specifically, for a local chart, $\Ual\subseteq M$, let  $\Pal:  \pi^{-1}(\Ual)\to \Ual\times F$ be a trivialization and $\pp_\alpha: \Ual\times F \longrightarrow F$ be the projection onto the fiber.  For $a\in \Ual$, let $\iota_{\alpha,a}: \pi^{-1}(a)\hookrightarrow \pi^{-1}(\Ual)$ be the inclusion of the fiber $\pi^{-1}(a)$.  We define the map
\[\Pal(a) = \pp_\alpha \circ \Pal \circ \iota_{\alpha, a}:~ \pi^{-1}(a) ~\longrightarrow ~F\]  
which effectively is the restriction of the trivialization $\Pal$ to  $\pi^{-1}(a)$ followed by a projection to the fiber $F$.  Now, if $a\in \Ual\cap \Ube$ where $\Ube\subseteq M$ is another local chart with a trivialization $\Pbe$, then we can relate the two local trivializations by the transition function
\[ \varphi_{\alpha\beta}(a) = \Pbe(a) \circ \Pal^{-1}(a) :~ F \longrightarrow F\]
Assuming that it is an element of the structure group, i.e. $\varphi_{\alpha\beta}(a)\in \symp(F,\omega_F)$,  we can then define the symplectic structure on each fiber $\pi^{-1}(a)$, denoted by $\om_a$ to be the pullback of $\om_F$ by either $\Pal^*(a)$ or $\Pbe^*(a)$.  This is well-defined, i.e. independent of the choice of the local chart, since
\begin{align*}
\om_a%= \om_{\Ual}(a) 
&= \Pal^*(a)\,\om_F  \\
&=  \Pal^*(a) \varphi^*_{\alpha\beta}(a)\, \om_F\\
&= \Pal^*(a) (\Pbe(a) \circ \Pal^{-1}(a))^*  \om_F =\Pbe^*(a)\,\om_F%= \om_{\Ube}(a)
\end{align*}
Furthermore, if the entire fiber bundle $(E, \om)$ is also symplectic, then $\om$ is said to be compatible with the fibration if $\om|_{\pi^{-1}(a)} = \om_a$.  

We generalize the notion of symplectic fibrations to manifolds equipped with a specified closed form of arbitrary degree as follows.
\begin{definition}\label{def:bundlewithform}
    Let $F$ be a smooth manifold equipped with a closed $\ell$-form, $\psi_F\in \Om^\ell(F)$.  An \textit{$(F,\psi_F)$-bundle over a smooth manifold $M$} is specified by the data $(E, F, M, \pi, \psi, \psi_F)$ and satisfies the following properties:
    \vspace{-.25cm}
    \begin{itemize}
        \item[(1)] $\pi:E\to M$ is an $F$-bundle whose structure group reduces to 
        \[\operatorname{Diff}(F,\psi_F):=\big\{\varphi\in\operatorname{Diff}(F):\varphi^*\psi_F=\psi_F\big\}\,;\]
        \item[(2)] For any $a\in M$, each fiber $\pi^{-1}(a)$ is equipped with a natural closed $\ell$-form, $\psi_a\in \Omega^\ell(\pi^{-1}(a))$, induced by $\psi_F$ and the bundle structure;
        \item[(3)] A closed form $\psi\in \Om^\ell(E)$ such that for any inclusion $\iota_a:\pi^{-1}(a)\hookrightarrow E$, $\iota_a^*\psi=\psi_a$.
    \end{itemize}
\end{definition}

In the setting of cone cohomology, it suffices to consider a relaxed version of the above definition.

\begin{definition}\label{def:bundlewithclass}
    Let $F$ be a smooth manifold equipped with a de Rham class $[\psi_F]\in H^\ell(F)$.   An \textit{$(F,[\psi_F])$-bundle over a smooth manifold $M$} is specified by the data $(E, F, M, \pi, \psi, [\psi_F])$ and satisfies the following properties:
    \vspace{-.25cm}
    \begin{itemize}
        \item[(1)] $\pi:E\to M$ is an $F$-bundle whose structure group reduces to
        \[\operatorname{Diff}(F,[\psi_F]):=\big\{\varphi\in\operatorname{Diff}(F):\varphi^*[\psi_F]=[\psi_F]\big\}\,;\]
        \item[(2)] For any $a\in M$, each fiber $\pi^{-1}(a)$ is equipped with a natural $[\psi_a]\in H^\ell(\pi^{-1}(a))$ induced by $[\psi_F]$ and the bundle structure;
        \item[(3)] A closed form  $\psi\in \Om^\ell(E)$ such that for any inclusion $\iota_a:\pi^{-1}(a)\hookrightarrow E$, $[\iota_a^*\psi]=[\psi_a]$.
    \end{itemize}
\end{definition}
\begin{rem}\label{rem:bundlewithform}
    Given a manifold $F$ with a form $\psi_F$ and a Lie group $G$ acting on $F$ by $\psi_F$-preserving diffeomorphisms, one may construct an $F$-bundle $E$ satisfying the condition (1) of Definition \ref{def:bundlewithform}, and hence (2), as follows: Let $G\hookrightarrow P\xrightarrow{\pi^P} B$ be a principal $G$-bundle. Define $E=P\times_G F:=(P\times F)/G$ and
    \begin{align*}
        \pi:P\times_G F&\to \ \ B\\
        [x,y] \ \ &\mapsto \pi^P(x)\,.
    \end{align*}

    To see this, we consider the action of $G$ as a homomorphism $\Gamma:G\to \Diff(F,\psi_F)$. Since the structure group of $P$ is $G$, there is a trivialization with transition functions $\varphi^P_{\alpha\beta}(x)\in G$ for all $x\in U_{\alpha\beta}$. Then the transition functions of $E$ are $\varphi_{\alpha\beta}(x):=\Gamma(\varphi^P_{\alpha\beta}(x))\in \Diff(F,\psi_F)$.

    However, such a construction does not confirm the existence of a global form $\psi$ on $E$ satisfying the condition (3). This is because although the forms $p_\alpha^*\psi_F$ and $p_\beta^*\psi_F$ on $U_\alpha$ and $U_\beta$ can be glued point by point via $\varphi_{\alpha\beta}$, they may not agree on the open set $U_{\alpha\beta}\times F=(U_\alpha\cap U_\beta)\times F$. More precisely, we have
    \begin{align*}
        \Phi_{\alpha\beta}^*[p_{\alpha\beta}^*\psi_F]=[p_{\alpha\beta}^*\psi_F]+\sum_{i=1}^\ell[\tau_i]\wedge[p_{\alpha\beta}^*\eta_{\ell-i}]\,,
    \end{align*}
    where $\eta_i$ is a pullback of a closed $i$-form on $U_{\alpha\beta}$ under the projection $U_{\alpha\beta}\times F\to U_{\alpha\beta}$, $\eta_{\ell-i}$ is a closed $(\ell-i)$-form on $F$, and $p_{\alpha\beta}:U_{\alpha\beta}\times F\to F$ is the projection map.
    
    In the symplectic case, if the action of $G$ is Hamiltonian, then, by Weinstein \cite{Wein78}, there is a closed $2$-form on $E$ satisfying (3). Note that this form need not be non-degenerate.

    Given a de Rham class $[\psi_F]$ on $F$, an $F$-bundle $E$ satisfying the condition (1) of Definition \ref{def:bundlewithclass} can be constructed analogously.
\end{rem}

We will address the case where the base space $M$ is not a sphere in the next section. In this section, we will focus our consideration to $(F,\psi_F)$-bundles over a sphere $S^\kk$, and in particular,  we shall obtain a cone generalization of the Wang sequence.
%for base $S^\kk$ for any $\kk\geq 1$.  
Our derivation will be motivated by the proof of the de Rham Wang sequence.  
Thus, we will begin in the next subsection, Section \ref{WMV}, by detailing a Mayer-Vietoris proof of the de Rham Wang sequence for base $S^\kk$, for any $\kk\geq 1$.  (Note that the Wang sequence for $\kk\geq 2$ is typically proved by the Leray Serre spectral sequence.) 
In Section \ref{CWMV}, we will then use the Mayer-Vietoris method to derive the cone version of the Wang sequence of a sphere base $S^\kk$ for any $q\geq 1$.  

%%%%%%%%%%%%%%%%%%%%%%%%%%%%%%%%%

\subsection{Wang Sequence via Mayer-Vietoris %\texorpdfstring{$S^\kk$}{TEXT}
}\label{WMV}

Let $F\hookrightarrow E\xrightarrow{\pi} S^\kk$ be an $F$-bundle over the sphere $S^\kk=\{x\in\R^{\kk+1}\, \big|\: \|x\|=1\}$.     We will cover the base sphere standardly by two open sets, $\Ua=S^\kk\setminus\{S\}$ and $\Ub=S^\kk\setminus\{N\}$, where the north and south poles correspond to $N=(0,\ldots,0,1)$ and $S=(0,\ldots,0,-1)$.  We shall denote the intersection of the two sets by $\Uab=\Ua\cap \Ub$.  The open cover on $S^\kk$ provides an open cover of $E$ given by $\{\Val\}_{\alpha=1,2}$. 
We define the natural inclusion maps:
\begin{align*}
\sigma_\alpha: \Vab\to \Val\,, \qquad {\text{and}}\qquad \iota_\alpha: \Val \to E\,, \qquad {\text{for~}}\alpha=1,2.
%\iota_1 &:\Va \to E\,,  &&\sigma_1:\Vab\to \Va\,,\\
%\iota_2 &:\Vb \to E\,,    &&\sigma_2:\Vab\to \Vb\,,
%\iota_{12} &: \Vab \to E\,.  &&
\end{align*}
With $E=\Va \cup \Vb$, we have the following de Rham Mayer-Vietoris sequence:
\begin{equation}\label{MVWangS1}
    \cdots\to H^j(E)\xrightarrow{\begin{pmatrix}
        \iota_1^*\\ \iota_2^*
    \end{pmatrix}} H^j(\Va)\oplus H^j(\Vb)\xrightarrow{\begin{pmatrix}
        \sigma_1^* & -\sigma_2^*
    \end{pmatrix}} H^j(\Vab)\xrightarrow{\delta} H^{j+1}(E)\to\cdots\,
\end{equation}
where $\delta:H^j(\Vab)\to H^{j+1}(E)$ denotes the connecting homomorphism.  
Since each $\Ual$ for $\alpha=1,2$ is a contractible open ball $B^\kk$, the corresponding bundle $\Val$ is trivial and $\Val \cong B^\kk \times F$.  Likewise, $\Vab$, which can be thought of as the restriction of the trivial bundle $\Va$ or $\Vb$, must itself be trivial.  Therefore, $\Vab\cong S^{\kk-1} \times F$.  We thus have the following:
\begin{align}\label{Liso}
H^j(\Val)\cong H^j(F)\,, \qquad\qquad  H^j(\Vab)\cong H^j(F)\oplus H^{j-\kk+1}(F)\,,   
\end{align}
and under these identifications, the above Mayer-Vietoris sequence becomes
\begin{equation}\label{MVWangIden}
\begin{tikzcd}
\cdots & H^j(E) & \begin{array}{c} H^j(F)\\\oplus\\H^j(F) \end{array} & \begin{array}{c} H^j(F)\\\oplus\\H^{j-\kk+1}(F) \end{array} & H^{j+1}(E) & \cdots\,.
	   \arrow[from=1-1, to=1-2]
	   \arrow["{}", from=1-2, to=1-3]
	   \arrow["{}", from=1-3, to=1-4]
	   \arrow["{}", from=1-4, to=1-5]
	   \arrow[from=1-5, to=1-6]
\end{tikzcd}
%    \cdots\to H^j(E)\to H^j(F)\oplus H^j(F)\to H^j(F)\oplus H^{j-\kk+1}(F)\to H^{j+1}(E)\to\cdots \,.
\end{equation}
Our aim is to show that \eqref{MVWangIden} implies the Wang sequence   
\begin{align*}
\begin{tikzcd}
\cdots & H^j(E) &  H^j(F) & H^{j-\kk+1}(F)  & H^{j+1}(E) & \cdots\,.
	   \arrow[from=1-1, to=1-2]
	   \arrow["{}", from=1-2, to=1-3]
	   \arrow["{}", from=1-3, to=1-4]
	   \arrow["{}", from=1-4, to=1-5]
	   \arrow[from=1-5, to=1-6]
\end{tikzcd}
\end{align*}
which effectively removes two $H^j(F)$ elements in \eqref{MVWangIden}.  To do so, we will make use of a property given in Lemma \ref{RedSeq} in the Appendix; that is, given an exact sequence of the form
\[\begin{tikzcd}
\cdots & A & \begin{array}{c} B\\\oplus\\C \end{array} & \begin{array}{c} D\\\oplus\\E \end{array} & F & \cdots
	   \arrow[from=1-1, to=1-2]
	   \arrow["{d_1}", from=1-2, to=1-3]
	   \arrow["{d_2}", from=1-3, to=1-4]
	   \arrow["{d_3}", from=1-4, to=1-5]
	   \arrow[from=1-5, to=1-6]
\end{tikzcd}\]
such that (1) the map $d_2\big|_{B}$ is an isomorphism onto $D$, and either, (2a) the map $d_2\big|_{B}$ onto $E$ is a zero map, or (2b) the map $d_2\big|_{C}$ onto $D$ is a zero map,
then there is an exact sequence
\[\begin{tikzcd}
	   \cdots & A & C & E & F & \cdots
	   \arrow[from=1-1, to=1-2]
	   \arrow["{d'_1}", from=1-2, to=1-3]
	   \arrow["{d'_2}", from=1-3, to=1-4]
	   \arrow["{d'_3}", from=1-4, to=1-5]
	   \arrow[from=1-5, to=1-6]
\end{tikzcd}\]
with $B$ and $D$ removed (see Lemma \ref{RedSeq} for details and proof).  Below, we will explicitly write out the isomorphism maps of the exact sequence \eqref{MVWangIden} and show that the criteria of Lemma \ref{RedSeq} are satisfied and result in the Wang sequence.    

Let us first clarify the two isomorphisms in \eqref{Liso}.  For the isomorphism $H^j(\Val)\cong H^j(F)$ for $\alpha=1,2$,  we can relate $\Val$ and $F$ by the following maps:
\begin{align}\label{VFmaps}
\begin{tikzcd}
	{\pi^{-1}(U_\alpha)} & {U_\alpha\times F} & F 
	\arrow["\Phi_\alpha", shift left, from=1-1, to=1-2]
	\arrow["\Phi^{-1}_{\alpha}", shift left, from=1-2, to=1-1]
	\arrow["p_\alpha", shift left, from=1-2, to=1-3]
	\arrow["s_{\alpha,1}", shift left, from=1-3, to=1-2]
\end{tikzcd}
\end{align}
where for $\alpha=1,2$,  
\begin{align*}
\Pal:\Val \to \Ual\times F\, \qquad \text{and}\qquad p_\alpha:\Ual \times F ~\to ~F
\end{align*}
are the local trivialization maps and projection maps onto the fiber $F$.
The $s_{\alpha,1}$ map acts as a section map from $F \to \Ual \times F$.  Specifically, we define the map $s_{\alpha,x}$, for $x=1$ or $x=-1$, as
\begin{align*}
s_{\alpha,\pm 1}\,: \,F ~~&\to ~~~~~~~\Ual \times F  \\
  y\; ~~&\mapsto ~\left((\pm1,0,\ldots, 0), y\right)
\end{align*}
with $\Ual \subseteq S^\kk=\{x\in\R^{\kk+1}: \|x\|=1\}$.
For the other isomorphism in \eqref{Liso}, $H^j(\Vab)\cong H^j(F)\oplus H^{j-\kk+1}(F)$, since $\Vab\subseteq \Va$, we can first map by $\Phi_1|_{\Vab}: \Vab \to \Uab \times F$. This gives the following sequence:
\begin{align}\label{Wangm}
\begin{tikzcd}
	\cdots && { H^j(\pi^{-1}(U_1))\oplus H^j(\pi^{-1}(U_2))} &&& {H^j(\pi^{-1}(U_{12}))} && \cdots \\ \\
	&& {H^j(F)\oplus H^j(F)} &&& {H^j(U_{12}\times F)} &&
	\arrow["\begin{array}{c} \begin{pmatrix}\iota_1^*\\ \iota_2^*\end{pmatrix}\end{array}", from=1-1, to=1-3]
	\arrow["{\begin{pmatrix}
	    \sigma_1^* & - \sigma_2^*
	\end{pmatrix}}", from=1-3, to=1-6]
	\arrow["\begin{array}{c} \begin{pmatrix}(\Phi_1^{-1}s_{1,1})^* & 0 \\ 0 & (\Phi_2^{-1}s_{2,1})^* \end{pmatrix} \end{array}"', shift right=2, from=1-3, to=3-3]
	\arrow["\delta", from=1-6, to=1-8]
	\arrow["{\left(\Phi_1^{-1}|_{U_{12}\times F}\right)^*}"', shift right=2, from=1-6, to=3-6]
	\arrow["\begin{array}{c} \begin{pmatrix}(p_1\Phi_1)^* & 0\\ 0 &(p_2\Phi_2)^*\end{pmatrix} \end{array}"', shift right=2, from=3-3, to=1-3]
	\arrow["{\left(\Phi_1|_{\pi^{-1}(U_{12})}\right)^*}"', shift right=2, from=3-6, to=1-6]
\end{tikzcd}
\end{align}
where the vertical arrows are isomorphisms.

Now it follows from applying the K\"unneth formula to $\Uab\times F$, that $H^j(\Uab \times F)\cong H^j(S^{\kk-1} \times F)\cong H^j(F)\oplus H^{j-\kk+1}(F)$.  To write out these maps, we will discuss separately below the two cases: (1) $\kk=1$ and (2) $\kk \geq 2$.

\smallskip

\noindent {\bf Case (1) $\kk=1$}
 
For $S^1\subseteq \R^2= \C$, $\Uab \simeq S^0=\{1, -1\}$.  Therefore, $\Vab \simeq S^0 \times F =\left( \{1\} \times F \right)\cup \left(\{-1\} \times F\right)=F\coprod F$.  Let $p_{12}: U_{12}\times F\to F$ be the projection map,
\begin{align*}
s_{12,\pm 1}\,: \,F ~~&\to ~~~~\Uab \times F\,~\qquad &\text{and}~\qquad \widehat{p_{12}}\,: \, \Uab\times F ~&\to F \coprod F \,.\\
  y\; ~~&\mapsto ~\left(\pm1, y\right) & (x,y)\; &\mapsto \begin{cases}
      (1,y) &\Re(x)>0\\
      (-1,y) &\Re(x)<0
  \end{cases}
\end{align*}
We have the maps
\[\begin{tikzcd}
	\pi^{-1}(U_{12})~~ && ~~{U_{12}\times F} ~~ && ~~ {F\coprod F}
	\arrow["{\Phi_1|_{\pi^{-1}(U_{12})}}", shift left, from=1-1, to=1-3]
	\arrow["{\Phi^{-1}_1|_{U_{12}\times F}}", shift left, from=1-3, to=1-1]\arrow["{\widehat{p_{12}}}", shift left, from=1-3, to=1-5]
	\arrow["{(s_{12,1}\ ,\ \,s_{12,-1})}", shift left, from=1-5, to=1-3]
\end{tikzcd}\]
leading to the isomorphic maps on cohomology:
\begin{align}\label{Wangm1}
\begin{tikzcd}
	H^j(\pi^{-1}(U_{12})) && H^j(\Uab \times F) && H^j(F)\oplus H^j(F)
	\arrow["(\Phi_1^{-1}|_{U_{12}\times F})^*"', shift right, from=1-1, to=1-3]
	\arrow["(\Phi_1|_{\pi^{-1}(U_{12})})^*"', shift right, from=1-3, to=1-1]
    \arrow["\begin{array}{c} \begin{pmatrix}s^*_{12,1}\\ s^*_{12,-1}\end{pmatrix}  \end{array}"', shift right, from=1-3, to=1-5]
	\arrow["\widehat{p_{12}}^*"', shift right, from=1-5, to=1-3]
\end{tikzcd}
\end{align}
Note that $\widehat{p_{12}}^*$ can be described as a $1\times 2$ matrix by $\begin{pmatrix}
    \rho'_+ p_{12}^* & \rho'_- p_{12}^*
\end{pmatrix}$ where $\rho'_+$ and $\rho'_-$ are characteristic functions with respect to $\{x\in U_{12}: \Re(x)>0\} \times F$ and $\{x\in U_{12}: \Re(x)<0\} \times F$. Denote $\rho'_+\circ \Phi_1|_{\Vab}$ and $\rho'_-\circ \Phi_1|_{\Vab}$ by $\rho_+$ and $\rho_-$. With \eqref{Wangm} and \eqref{Wangm1}, we obtain
\begin{align}\label{Wangm2}
\begin{tikzcd}
\cdots & H^j(E) & \begin{array}{c} H^j(F)\\\oplus\\H^j(F) \end{array} & \begin{array}{c} H^j(F)\\\oplus\\H^j(F) \end{array} & H^{j+1}(E) & \cdots
	   \arrow[from=1-1, to=1-2]
	   \arrow["{d_1}", from=1-2, to=1-3]
	   \arrow["{d_2}", from=1-3, to=1-4]
	   \arrow["{d_3}", from=1-4, to=1-5]
	   \arrow[from=1-5, to=1-6]
\end{tikzcd}
\end{align}
where 
\begin{align*}
d_1& = \begin{pmatrix}(\iota_1 \,\Phi_1^{-1}s_{1,1})^*\\(\iota_2\,\Phi_2^{-1}s_{2,1})^*\end{pmatrix}\\
d_2 & = \begin{pmatrix} \left(\Phi_1^{-1}|_{U_{12}\times F} \ s_{12,1}\right)^* \\  \left(\Phi_1^{-1}|_{U_{12}\times F}\  s_{12,-1}\right)^*\end{pmatrix}\begin{pmatrix} \left(p_1 \Phi_1 \sigma_1\right)^*&  -\left(p_2 \Phi_2 \sigma_2\right)^*  \end{pmatrix}=\begin{pmatrix}\mathbb{1}  & -\varphi_{12}^*(1,0) \\ \mathbb{1}  & -\varphi_{12}^*(-1,0)\end{pmatrix}\\
d_3&=\delta  \begin{pmatrix}\rho_+(p_{12}\, \Phi_1|_{\Vab})^*  & \rho_-(p_{12}\, \Phi_1|_{\Vab})^*\end{pmatrix}
\end{align*}
and the transition map $\Pab=\Pb\circ\Pa^{-1}$ defines $\varphi_{12}(x)$ by
\begin{align*}
\Pab= \Pb\circ\Pa^{-1}: \,\Uab \times F ~&\longrightarrow ~~\Uab \times F\\
 (x, y)~~ &\longmapsto ~(x, \varphi_{12}(x)y) 
\end{align*}
To match the conditions of Lemma \ref{RedSeq}, we perform a change of basis transformation on the first $H^j(F) \oplus H^j(F)$ vector space in \eqref{Wangm2} by the transformation matrix $S=\begin{pmatrix} \mathbb{1} & \mathbb{1} \\  0 & \left(\varphi_{12}^*(1)\right)^{-1} \end{pmatrix}$. This affects $\{d_1,d_2\}$ as follows:
\begin{align*}
d_1 &\longrightarrow {\tilde d}_1=S^{-1} d_1 = \begin{pmatrix} \mathbb{1} & -\varphi_{12}^*(1) \\ 0 & \varphi_{12}^*(1) \end{pmatrix} \begin{pmatrix}(\iota_1 \,\Phi_1^{-1}s_{1,1})^*\\(\iota_2\,\Phi_2^{-1}s_{2,1})^*\end{pmatrix}
=\begin{pmatrix}%(\iota_1 \,\Phi_1^{-1}s_{1,1})^*-\varphi_{12}^*(1)(\iota_2\,\Phi_2^{-1}s_{2,1})^*
0\\ (\iota_1 \,\Phi_1^{-1}s_{1,1})^* %\varphi_{12}^*(1)(\iota_2\,\Phi_2^{-1}s_{2,1})^*
\end{pmatrix}\\
d_2  &\longrightarrow {\tilde d}_2 = d_2\, S = \begin{pmatrix}\mathbb{1} & -\varphi_{12}^*(1) \\ \mathbb{1} & -\varphi_{12}^*(-1)\end{pmatrix}\begin{pmatrix} \mathbb{1} & \mathbb{1} \\  0 & \left(\varphi_{12}^*(1)\right)^{-1} \end{pmatrix} 
= \begin{pmatrix}\mathbb{1} & 0 \\ \mathbb{1} & \mathbb{1}-\varphi_{12}^*(-1)\left(\varphi_{12}^*(1)\right)^{-1}\end{pmatrix}
\end{align*}
In the transformed basis, the ${\tilde d}_2$ map satisfies conditions $(1)$ and $(2b)$ of Lemma \ref{RedSeq}.   Applying the lemma, we obtain the Wang  sequence
\small
\begin{align*}
\begin{tikzcd}
 \cdots& H^j(E)&&&  H^j(F) && H^{j}(F)  &&& H^{j+1}(E) & \cdots
	   \arrow[from=1-1, to=1-2]
	   \arrow["{\left(\iota_1 \,\Phi_1^{-1}s_{1,1} \right)^*}", from=1-2, to=1-5]
	   \arrow["{\mathbb{1}-f^*
	   %\left(\varphi_{12}^{-1}(1,0)\varphi_{12}(-1,0)\right)^*
	   }", from=1-5, to=1-7]
	   \arrow["{\delta (\rho_- (p_{12}\, \Phi_1|_{\Vab})^*)}", from=1-7, to=1-10]
	   \arrow[from=1-10, to=1-11]
\end{tikzcd}
\end{align*}
\normalsize
where $f=\varphi_{12}^{-1}(1)\varphi_{12}(-1)$ represents the monodromy action on the fiber space $F$. The map $\delta (\rho_- (p_{12}\, \Phi_1|_{\Vab})^*)$ can be described roughly as a scalar multiple of $\pi^*[dV_1]\wedge$ where $dV_1$ is the angular form on $S^1$. For a closed form $\eta\in \Om^j(F)$, the form $\rho_-(p_{12}\, \Phi_1|_{\Vab})^*\eta$ can be written as
\begin{align*}
    \frac{1}{2\pi}\left((\pi|_{\pi^{-1}(U_1)})^*\tau_1(p_{12}\, \Phi_1|_{\Vab})^*\eta-(\pi|_{\pi^{-1}(U_2}))^*\tau_2 (p_{12}\, \Phi_1|_{\Vab})^*\eta\right)
\end{align*}
where $\tau_1:U_1\to\R; e^{i\tau}\mapsto \tau\in(-\pi/2,3\pi/2)$ and $\tau_2:U_2\to\R; e^{i\tau}\mapsto \tau\in(-3\pi/2,\pi/2)$ are angular functions on $U_1$ and $U_2$, respectively. Here, for $\alpha=1,2$, $(\pi|_{\pi^{-1}(U_\alpha)})^*\tau_\alpha(p_{12}\, \Phi_1|_{\Vab})^*\eta$ is defined on $\pi^{-1}U_\alpha$. So $\delta$ maps $[\eta]$ to $\frac{1}{2\pi}[\pi^* dV_1\wedge (p_{12}\, \Phi_1|_{\Vab})^*\eta]$.

As a check, note that when the bundle $\pi:E=S^1\times F\to S^1$ is trivial, we may pick a trivialization with $\Phi_\alpha$ being the identity. In this case, $f=\iden_F$, $\mathbb{1}-f^*=0$ and the sequence splits into short exact sequences
\begin{align*}
\begin{tikzcd}
	0 & {H^{j-1}(F)} & {H^j(E)} & {H^j(F)} & 0\,.
	\arrow[from=1-1, to=1-2]
	\arrow[from=1-2, to=1-3]
	\arrow["{\iota^*}", from=1-3, to=1-4]
	\arrow[from=1-4, to=1-5]
\end{tikzcd}
\end{align*}
Here, $\iota$ denotes the inclusion $F\hookrightarrow E$ at $x=1$. Hence, $H^j(E)\cong H^j(F)\oplus H^{j-1}(F)$ agreeing with the K\"unneth formula. Moreover, the map $H^{j-1}(F)\to H^j(E)$ is exactly $\frac{1}{2\pi}\pi^*[dV_1]\wedge\pi_F^*$ where $\pi_F:E\to F$ is the projection onto $F$.

\noindent {\bf Case (2) $\kk\geq 2$.}  

For $\kk \geq 2$, the intersection $\Uab$ is a connected space and can be homotopically identified with the equator $\mathcal{E} \simeq S^{\kk-1}$ of $S^\kk$.  We can relate $S^{\kk-1}\times F$ with $\Uab \times F$ explicitly by the maps
\[\begin{tikzcd}
	{U_{12}\times F} & {S^{\kk-1}\times F}	
	\arrow["r", shift left, from=1-1, to=1-2]
	\arrow["\iota_{\mathcal{E}}", shift left, from=1-2, to=1-1]
\end{tikzcd}\]
where $r$ is a retraction map, mapping $\Uab$ to the equator $S^{\kk-1}$, and $\iota_{\mathcal{E}}$ is an inclusion map, with $S^{\kk-1}$ included as the equator in $\Uab\subseteq S^\kk$. These maps imply the isomorphisms on cohomology:
\begin{align}\label{Wangm4}
\begin{tikzcd}
	H^j(\Uab \times F) && H^j(S^{\kk-1}\times F)
	\arrow["\iota_{\mathcal{E}}^*"', shift right, from=1-1, to=1-3]
	\arrow["r^*"', shift right, from=1-3, to=1-1]
\end{tikzcd}
\end{align}
Moreover, defining the projection, $p_{\mathcal{E}}: S^{\kk-1} \times F \to F$, we have by the K\"unneth relation
\begin{align}\label{Wangm4.5}
	 H^j(F)\oplus H^{j-\kk+1}(F)~ &\longrightarrow ~~~~H^j(S^{\kk-1}\times F)\\
	 (\,\,[\eta]\,\,, \,[\xi]\,\,)\qquad\qquad  &\longmapsto ~(p_{\mathcal{E}})^*[\eta]+ [dV_{\kk-1}] \wedge(p_{\mathcal{E}})^*[\xi]\nonumber
\end{align}
where $dV_{\kk-1}\in H^{\kk-1}(S^{\kk-1}\times F)$ represents the volume form on $S^{\kk-1}$ pulled back to $S^{\kk-1}\times F$.   We will also define the inverse map of \eqref{Wangm4.5} by $\kappa^{-1}=\begin{pmatrix}
    \kappa_1\\ \kappa_2
\end{pmatrix}$.  This gives us
\begin{align}\label{Wangm5}
\begin{tikzcd}
	H^j(S^{\kk-1}\times F)&& H^j(F)\oplus H^{j-\kk+1}(F)
	\arrow["\begin{pmatrix}\kappa_1\\ \kappa_2\end{pmatrix}"', shift right, from=1-1, to=1-3]
	\arrow["\begin{pmatrix}p_{F}^*& \text{[}dV_{\kk-1}\text{]}\wedge\, p_{\mathcal{E}}^*\end{pmatrix}"', shift right, from=1-3, to=1-1]
\end{tikzcd}
\end{align}  
Combining \eqref{Wangm}, \eqref{Wangm4}, and \eqref{Wangm5} results in  the sequence
\begin{align*}
\begin{tikzcd}
\cdots & H^j(E) & \begin{array}{c} H^j(F)\\\oplus\\H^j(F) \end{array} & \begin{array}{c} H^j(F)\\\oplus\\H^{j-\kk+1}(F) \end{array} & H^{j+1}(E) & \cdots
	   \arrow[from=1-1, to=1-2]
	   \arrow["{d_1}", from=1-2, to=1-3]
	   \arrow["{d_2}", from=1-3, to=1-4]
	   \arrow["{d_3}", from=1-4, to=1-5]
	   \arrow[from=1-5, to=1-6]
\end{tikzcd}
\end{align*}
where 
\begin{align*}
d_1& = \begin{pmatrix}(\iota_1 \,\Phi_1^{-1}s_{1,1})^*\\(\iota_2\,\Phi_2^{-1}s_{2,1})^*\end{pmatrix}\\
d_2 & = \begin{pmatrix} \kappa_1\left(\Phi_1^{-1}|_{U_{12}\times F} \,\iota_{\mathcal{E}} \right)^* \\  \kappa_2\left(\Phi_1^{-1}|_{U_{12}\times F}\,\iota_{\mathcal{E}}  \right)^*\end{pmatrix}\begin{pmatrix} \left(p_1 \Phi_1 \sigma_1\right)^*&  -\left(p_2 \Phi_2 \sigma_2\right)^*  \end{pmatrix}=\begin{pmatrix}\mathbb{1}  & - \,\kappa_1\left( p_2 \Phi_2 \sigma_2   \Phi_1^{-1}|_{U_{12}\times F}\,\iota_{\mathcal{E}} \right)^* \\ 0 & -\,\kappa_2\left( p_2 \Phi_2 \sigma_2   \Phi_1^{-1}|_{U_{12}\times F}\,\iota_{\mathcal{E}} \right)^*\end{pmatrix}\\
d_3&=\delta  \left(\Phi^*_1|_{\Vab}\right)r^*\begin{pmatrix}p_{\mathcal{E}}^*  & [dV_{\kk-1}]\wedge\, p_{\mathcal{E}}^*\end{pmatrix}
\end{align*}
This $d_2$ map satisfies the conditions $(1)$ and $(2a)$ of Lemma \ref{RedSeq}.   Applying the lemma gives the Wang  sequence
\small
\begin{align*}
\begin{tikzcd}
 \cdots & H^j(E)&&  H^j(F) && H^{j-\kk+1}(F)  &&&& H^{j+1}(E) & \cdots
	   \arrow[from=1-1, to=1-2]
	   \arrow["{\left(\iota_2\,\Phi_2^{-1}s_{2,1}\right)^*}", from=1-2, to=1-4]
	   \arrow["\kappa_2\left( p_{12} \Pab\, \iota_{\mathcal{E}} \right)^*", from=1-4, to=1-6]
	   \arrow["{\delta  \left(\Phi^*_1|_{\Vab}\right)r^*( \text{[}dV_{\kk-1}\text{]}\wedge\, p_{\mathcal{E}}^*)}", from=1-6, to=1-10]
	   \arrow[from=1-10, to=1-11]
\end{tikzcd}
\end{align*}
\normalsize
where  $p_{12}: \Uab \times F \to F$ is the projection and $\Pab=\Pb\Pa^{-1}:\Uab \times F \to \Uab \times F$  is the transition map. Similar to the case of $\kk=1$, the map $\delta  \left(\Phi^*_1|_{\Vab}\right)r^*( dV_{\kk-1}\wedge\, p_{\mathcal{E}}^*)$ can be described roughly as a scalar multiple of $[\pi^*dV_q]\wedge$. To see this, we represent the volume forms under the spherical coordinate,
\begin{align*}
    dV_{\kk-1}&=\sin^{\kk-2}\phi_1 \sin^{\kk-3}\phi_2\cdots\sin\phi_{\kk-2}\,d\phi_1\wedge d\phi_2\wedge\cdots\wedge d\phi_{\kk-2} \wedge d\tau\\
    dV_{\kk}&=\sin^{\kk-1}\phi_0 \sin^{\kk-2}\phi_1\cdots\sin\phi_{\kk-2}\,d\phi_0\wedge d\phi_1\wedge\cdots\wedge d\phi_{\kk-2} \wedge d\tau\\
    &= \sin^{\kk-1}\phi_0 \,d\phi_0\wedge dV_{\kk-1}\,.
\end{align*}
On $U_1$, we have  
\begin{align*}
    dV_q= d\left(\left(\int_0^{\phi_0}\sin^{\kk-1}t\, dt\right)\,dV_{\kk-1}\right)\,.
\end{align*} 
Similarly, on $U_2$, we have
\begin{align*}
    dV_q= d\left(\left(\int_0^{\phi_0}\sin^{\kk-1}t\, dt-c\right)\, dV_{\kk-1}\right)\,,
\end{align*}
where $c=\int_0^{\pi}\sin^{\kk-1}t\, dt$.  Since on $U_{12}$,
\begin{align*}
    \frac{1}{c}\left(\left(\int_0^{\phi_0}\sin^{\kk-1}t\, dt\right)\, dV_{\kk-1}-\left(\int_0^{\phi_0}\sin^{\kk-1}t\, dt-c\right)\, dV_{\kk-1}\right)=dV_{\kk-1}\,,
\end{align*}
we can conclude that $\delta  \left(\Phi^*_1|_{\Vab}\right)r^*[ dV_{\kk-1}\wedge\, p_{\mathcal{E}}^*]=\pi^*[dV_q]$.

As a check, note that when the bundle $E$ is trivial, one may pick a trivialization with $\varphi_{12}(x)=\iden_{F}$ for all $x\in \Uab$, i.e. the gluing map is trivial. This implies the map $\kappa_2\left( p_{12} \Pab\, \iota_{\mathcal{E}}\right)^*=0$ and the sequence reproduces the K\"unneth formula, $H^j(E)\cong H^j(F)\oplus H^{j-\kk}(F)$.

\subsection{Cone Wang Sequence} \label{CWMV}

Consider now $F$ equipped with a closed $\ell$-form $\psiF$ such that the transition map $\varphi_{12}(x):F\to F$ preserves the class $[\psi_F]$ for all $x\in U_{12}$ and $E$ equipped with a closed $\ell$-form $\psi$ satisfying $[\psi|_{\pi^{-1}(x)}]$ equal to the induced class $[\psi_x]$ for all fiber $\pi^{-1}(x)$. So $(E,\psi)$ is an $(F,[\psiF])$-bundle over $S^\kk$. We will derive a long exact sequence for cone cohomology that is analogous to the Wang sequence for the de Rham cohomology.  In the discussion below, we will continue to use the same notation and definitions introduced in the previous subsection.  

The starting point is the cone Mayer-Vietoris sequence of Theorem \ref{CMV}.  With $E=\Va \cup \Vb$, and $\psial=\iota_\alpha^*\psi$ and $\psiab=\sigma_\alpha^*\psial$, for $\alpha=1,2$, being the restriction of $\psi$ to $\Val$ and $\Vab$, respectively, we have the sequence
\small
\begin{equation}\label{CMVS1}
    \cdots\to \conecohF{j}{}{E}{\psi}\xrightarrow{\begin{pmatrix}
        \iota_1^*\\ \iota_2^*
    \end{pmatrix}} \conecohF{j}{}{\Va}{\psia}\oplus\conecohF{j}{}{\Vb}{\psib}\xrightarrow{\begin{pmatrix}
        \sigma_1^* &-\sigma_2^*
    \end{pmatrix}} \conecohF{j}{}{\Vab}{\psiab}\xrightarrow{\delta} %\conecohF{j+1}{}{E}{\psi}\to
    \cdots\,
\end{equation}
\normalsize
where here $\delta:\conecohF{j}{}{\Vab}{\psiab}\to \conecohF{j+1}{}{E}{\psi}$ denotes the connecting homomorphism.

From the above assumption, for each point $x\in U_\alpha$, $(\iota_\alpha\iota_{\alpha,x})^*[\psi]=[\psi_x]=(p_\alpha \Phi_\alpha \iota_{\alpha,x})^*[\psi_F]$ where $\iota_{\alpha,x}:\pi^{-1}(x)\hookrightarrow \pi^{-1}(U_\alpha)$ is the inclusion map. Since $U_\alpha$ is contractible, $\iota_{\alpha,x}^*$ is an isomorphism on the cohomology groups. Thus $[\psi_\alpha]=\iota_\alpha^*[\psi]=(p_\alpha\Phi_\alpha)^*[\psi_F]$. Let $\psi'_\alpha:=(\Phi^{-1}_{\alpha})^*\psi_\alpha$. Hence, $[\psi'_\alpha]=(\Phi_\alpha^{-1})^*[\psi_\alpha]=p_\alpha^*[\psi_F]$. So there is a $(\ell-1)$-form $\mu'_\alpha$ on $U_\alpha\times F$ such that $p_\alpha^*\psi_F=\psi_\alpha'+d\mu'_\alpha$. Let $\mu_\alpha'':=\Phi_\alpha^*\mu_\alpha'$ and $\mu_\alpha:=-s_{\alpha,1}^*\mu_\alpha'$. So
\begin{align*}
\left(\Pal^{-1}s_{\alpha,1}\right)^*\psial = \psiF + d \mu_\alpha\,, \qquad\qquad
\left(\ppal\Pal\right)^*\psiF = \psial + d \mu''_\alpha\,,\quad\quad -\left(\Pal^{-1}s_{\alpha,1}\right)^*\mu''_\alpha = \mu_\alpha\,.
\end{align*} 
Similar to the de Rham case in \eqref{Liso},  we have the isomorphisms  
\begin{align}\label{Liso1}
\conecohF{j}{}{\Val}{\psial} &\cong \conecohF{j}{}{F}{\psiF}\\
\conecohF{j}{}{\Vab}{\psiab} &\cong \conecohF{j}{}{F}{\psiF}\oplus \conecohF{j-\kk+1}{}{F}{\psiF}\label{Liso2}
\end{align}
That \eqref{Liso1} is an isomorphism follows directly from Corollary \ref{CorIsom}, which shows that when a class-preserving map induces an isomorphism between two de Rham cohomologies, it also induces an isomorphism between the corresponding cone cohomologies.  The second isomorphism \eqref{Liso2} is an application of Corollary \ref{CorIsom} together with the cone product formula, Theorem \ref{kun}, since $\Vab \simeq S^{\kk-1} \times F$.  Below, we write out explicitly the map for each isomorphism.

For \eqref{Liso1}, we have the cone version of the maps in \eqref{VFmaps} and the resulting isomorphisms on cone cohomologies: 
\begin{align}\label{cmaps}
\begin{tikzcd}
	(\pi^{-1}(U_\alpha), \psial) & (U_\alpha\times F, \psi'_\alpha) & (F, \psiF) 
	\arrow["\Phi_\alpha", shift left, from=1-1, to=1-2]
	\arrow["\Phi^{-1}_{\alpha}", shift left, from=1-2, to=1-1]
	\arrow["\left(p_\alpha\right)_{\mu'_\alpha}", shift left, from=1-2, to=1-3]
	\arrow["\left(s_{\alpha,1}\right)_{\mu_\alpha}", shift left, from=1-3, to=1-2]
\end{tikzcd}
\end{align}

\begin{align}\label{CMVS2}
\begin{tikzcd}
	\conecohF{j}{}{\Val}{\psial} && \conecohF{j}{}{F}{\psiF}\,.
	\arrow["\left(\Pal^{-1}s_{\alpha,1}\right)^*_{\mu_\alpha}"', shift right, from=1-1, to=1-3]
	\arrow["\left(\ppal\Pal\right)^*_{\mu''_\alpha}"', shift right, from=1-3, to=1-1]
\end{tikzcd}
\end{align}

Now for \eqref{Liso2}, the maps take somewhat different forms when (1) $\kk=1$ and (2) $\kk \geq 2$.  We will consider the two cases separately below.   

\noindent {\bf Case (1) $\kk=1$.}

When the base is $S^1 \subseteq \mathbb{R}^2=\C$, $U_{12}\times F \simeq S^0 \times F =\left( \{1\} \times F \right)\cup \left(\{-1\} \times F\right)=F\coprod F$ consists of two components.  We have the maps
\begin{align}\label{cmaps1}
\begin{tikzcd}
	(\pi^{-1}(\Uab), \psiab) && ~~(\Uab\times F, \psi'_{12})~~~ && ~~~\left( F\coprod F,\widehat{\psiF}\right):=(F, \psiF)\coprod (F, \psiF)
	\arrow["\Phi_1|_{\pi^{-1}(U_{12})}", shift left, from=1-1, to=1-3]
	\arrow["\Phi_1^{-1}|_{U_{12}\times F}", shift left, from=1-3, to=1-1]
	\arrow["(\widehat{p_{12}})_{\mu'_{12}}", shift left, from=1-3, to=1-5]
	\arrow["\begin{pmatrix}\left(s_{12,1}\right)_{\mu_1} & \left(s_{12,-1}\right)_{\nu_1} \end{pmatrix} ", shift left, from=1-5, to=1-3]
\end{tikzcd}
\end{align}
where $\psiab' = \left(\Phi_1^{-1}|_{U_{12}\times F}\right)^*\!\psiab\,$, $(\widehat{p_{12}})^*\widehat{\psiF}=\rho'_+ p_{12}^*\psi_F+\rho'_- p_{12}^*\psi_F=p_{12}^*\psi_F=\psiab' + d\mu'_{12}$ with $\mu'_{12}:=(\Phi_1\sigma_1\Phi^{-1}|_{U_{12}})^*\mu_1'\in \Om^{\ell-1}(\Uab\times F)$, the restriction of $\mu'_1$ on $U_{12}\times F$. Here for $\alpha=1,2$, $\nu_\alpha:=-s_{\alpha,-1}^*\mu_{\alpha}'$. Note that $s_{12,1}^*\mu_{12}'=-\mu_1, s_{12,-1}^*\mu_{12}'=-\nu_1$,
\begin{align}
 \left( s_{12,1}\right)^*\psiab' = \psiF + d\mu_1\, , \qquad \text{and}\qquad \left(  s_{12,-1}\right)^*\psiab'=\psiF + d\nu_1 \,.
\end{align}
This results in the following cone pullback isomorphisms:
\begin{align}\label{CMVS5}
\begin{tikzcd}
	\conecohF{j}{}{\Vab}{\psiab}\qquad\quad &&&& \quad\qquad\conecohF{j}{}{F}{\psi_F}\oplus \conecohF{j}{}{F}{\psi_F}\
	\arrow[" \begin{pmatrix} \left(\Phi_1^{-1}|_{U_{12}\times F} \ s_{12,1}\right)_{\mu_1}^* \\  \left(\Phi_1^{-1}|_{U_{12}\times F}\  s_{12,-1}\right)_{\nu_1}^*\end{pmatrix}"', shift right, from=1-1, to=1-5]
	\arrow["\begin{pmatrix}\rho_+(p_{12}\, \Phi_1|_{\Vab})_{\mu''_{12}}^*  & \rho_-(p_{12}\, \Phi_1|_{\Vab})_{\mu''_{12}}^*\end{pmatrix}"', shift right, from=1-5, to=1-1]
\end{tikzcd}
\end{align}
where $\mu''_{12}:= \left(\Phi_1|_{\Vab}\right)^* \mu'_{12}=\sigma_1^*\mu_1''\in \Om^{\ell-1}(\Vab)$.
Combining \eqref{CMVS1},\eqref{CMVS2}, and \eqref{CMVS5}, we have the long exact sequence
\begin{align}\label{CWang1}
\begin{tikzcd}
\cdots & \conecohF{j}{}{E}{\psi} & \begin{array}{c} \conecohF{j}{}{F}{\psiF}\\\oplus\\ \conecohF{j}{}{F}{\psiF} \end{array} & \begin{array}{c} \conecohF{j}{}{F}{\psiF}\\\oplus\\ \conecohF{j}{}{F}{\psiF} \end{array}& \conecohF{j+1}{}{E}{\psi} & \cdots
	   \arrow[from=1-1, to=1-2]
	   \arrow["{d_1}", from=1-2, to=1-3]
	   \arrow["{d_2}", from=1-3, to=1-4]
	   \arrow["{d_3}", from=1-4, to=1-5]
	   \arrow[from=1-5, to=1-6]
\end{tikzcd}
\end{align}
where 
\begin{align*}
d_1& = \begin{pmatrix}(\iota_1 \,\Phi_1^{-1}s_{1,1})_{\mu_1}^*\\(\iota_2\,\Phi_2^{-1}s_{2,1})_{\mu_2}^*\end{pmatrix}\\
d_2 & = 
\begin{pmatrix} \left(\Phi_1^{-1}|_{U_{12}\times F} \ s_{12,1}\right)_{\mu_1}^* \\  \left(\Phi_1^{-1}|_{U_{12}\times F}\  s_{12,-1}\right)_{\nu_1}^*\end{pmatrix}
\begin{pmatrix}  \sigma_1^*\left(p_1 \Phi_1\right)_{\mu''_1}^*&  -\sigma_2^*\left(p_2 \Phi_2 \right)_{\mu''_2}^*  \end{pmatrix}
=\begin{pmatrix}\mathbb{1}  & -\left(\varphi_{12}^*(1)\right)_{\mu_1-(\varphi_{12}(1))^*\mu_2} \\ \mathbb{1}  & -\left(\varphi_{12}^*(-1)\right)_{\nu_1-(\varphi_{12}(-1))^*\nu_2}\end{pmatrix}\\
d_3&=\delta  \begin{pmatrix}\rho_+(p_{12}\, \Phi_1|_{\Vab})_{\mu''_{12}}^*  & \rho_-(p_{12}\, \Phi_1|_{\Vab})_{\mu''_{12}}^*\end{pmatrix}\,.
\end{align*}
Again, to match the conditions of Lemma \ref{RedSeq}, we perform a change of basis transformation on the first $\conecohF{j}{}{F}{\psiF}\oplus \conecohF{j}{}{F}{\psiF} $ vector space in \eqref{CWang1} by the transformation matrix 
\begin{align}
    S=\begin{pmatrix} \mathbb{1} & \mathbb{1} \\  0 & \left[\left(\varphi_{12}(1)\right)^*_{\mu_1-(\varphi_{12}(1))^*\mu_2}\right]^{-1} \end{pmatrix}=\begin{pmatrix} \mathbb{1} & \mathbb{1} \\  0 & \left(\varphi_{12}^{-1}(1)\right)^*_{\mu_2-(\varphi^{-1}_{12}(1))^*\mu_1} \end{pmatrix}\,.
\end{align}
This transforms $\{d_1,d_2\}$ to $\{{\tilde d}_1, {\tilde d}_2\}$ as follows:
\begin{align*}
%d_1 &\longrightarrow 
{\tilde d}_1=S^{-1} d_1 &= \begin{pmatrix} \mathbb{1} & -\left(\varphi_{12}(1)\right)^*_{\mu_1-(\varphi_{12}(1))^*\mu_2} \\ 0 & \left(\varphi_{12}(1)\right)^*_{\mu_1-(\varphi_{12}(1))^*\mu_2} \end{pmatrix} \begin{pmatrix}(\iota_1 \,\Phi_1^{-1}s_{1,1})_{\mu_1}^*\\(\iota_2\,\Phi_2^{-1}s_{2,1})_{\mu_2}^*\end{pmatrix}
\\
&=\begin{pmatrix}0%(\iota_1 \,\Phi_1^{-1}s_{1,1})_{\mu_1}^*-(\iota_2\,\Phi_2^{-1}s_{2,1}\varphi_{12}(1))_{\mu_1}^*
\\ (\iota_1 \,\Phi_1^{-1}s_{1,1})_{\mu_1}^* %(\iota_2\,\Phi_2^{-1}s_{2,1}\varphi_{12}(1))_{\mu_1}^*
\end{pmatrix}\\
%d_2  &\longrightarrow 
{\tilde d}_2 = d_2\, S \quad &= \begin{pmatrix}\mathbb{1}  & -\left(\varphi_{12}(1)\right)^*_{\mu_1-(\varphi_{12}(1))^*\mu_2} \\ \mathbb{1}  & -\left(\varphi_{12}(-1)\right)^*_{\nu_1-(\varphi_{12}(-1))^*\nu_2}\end{pmatrix}
\begin{pmatrix} \mathbb{1} & \mathbb{1} \\  0 & \left(\varphi_{12}^{-1}(1)\right)^*_{\mu_2-(\varphi^{-1}_{12}(1))^*\mu_1} \end{pmatrix} \\
&= \begin{pmatrix}\mathbb{1} & 0 \\ \mathbb{1} & \mathbb{1}-\left(\varphi_{12}^{-1}(1)\varphi_{12}(-1)\right)^*_{\nu_1-(\varphi_{12}(-1))^*\nu_2+(\varphi_{12}(-1))^*\mu_2-\left(\varphi^{-1}_{12}(1)\varphi_{12}(-1)\right)^*\mu_1}\end{pmatrix}\\
&= \begin{pmatrix}\mathbb{1} & 0 \\ \mathbb{1} & \mathbb{1}-\, f^*_{\nu_1-f^*\mu_1-(\varphi_{12}(-1))^*(\nu_2-\mu_2)}\end{pmatrix}
\end{align*}
where $f=\varphi_{12}^{-1}(1)\varphi_{12}(-1)$ represents the monodromy action on the fiber space $F$. We may check the relation
\begin{align*}
    f^*\psi_F=\psi_F+d(\nu_1-f^*\mu_1-(\varphi_{12}^{-1}(1))^*(\nu_2-\mu_2))\,.
\end{align*}
From $(\Phi_\alpha^{-1}s_{\alpha,1})^*\psi_\alpha=\psi_F+d\mu_\alpha,(\Phi_\alpha^{-1}s_{\alpha,-1})^*\psi_\alpha=\psi_F+d\nu_\alpha$, and $\psi_\alpha'=p_\alpha^*\psi_F+d\mu'_\alpha$, we can conclude that
\begin{align*}
    (\varphi_{12}(1))^*(\psi_F+d\mu_2)=\psi_F+d\mu_1\qquad\text{and}\qquad (\varphi_{12}(-1))^*(\psi_F+d\nu_2)=\psi_F+d\nu_1
\end{align*}
Therefore
\begin{align*}
    f^*\psi_F+df^*\mu_1&=(\varphi_{12}(-1))^*(\psi_F+d\mu_2) \\
    &=(\varphi_{12}(-1))^*(\psi_F+d\nu_2-d\nu_2+d\mu_2)\\
    &=\psi_F+d\nu_1-(\varphi_{12}(-1))^*(d\nu_2-d\mu_2)\,.
\end{align*}
This proves the desired relation.

The map ${\tilde d}_2$ above satisfies conditions $(1)$ and $(2b)$ of Lemma \ref{RedSeq}.   Applying the lemma, we obtain the cone Wang  sequence for $\kk=1$:
\begin{theorem}[Cone Wang Sequence for base $S^1$]
 Let $(E,\psi)$ be an $(F,[\psi_F])$-bundle over $S^1$. There is a long exact sequence
\begin{align*}
\begin{tikzcd} 
\!\!\cdots & \conecohF{j}{}{E}{\psi}&  \conecohF{j}{}{F}{\psi_F} & \conecohF{j}{}{F}{\psi_F}  & \conecohF{j+1}{}{E}{\psi} & \cdots
 %& \,\!
	   \arrow[from=1-1, to=1-2]
	   \arrow["\mathbb{d}_1", from=1-2, to=1-3]
	   \arrow["\mathbb{d}_2", from=1-3, to=1-4]
	   \arrow["\mathbb{d}_3", from=1-4, to=1-5]
	   \arrow[from=1-5, to=1-6]
\end{tikzcd}
\end{align*}
where the homomorphisms are
\begin{align}
    \mathbb{d}_1&=(\iota_1 \,\Phi_1^{-1}s_{1,1})_{\mu_1}^*\nonumber\\
    \mathbb{d}_2&=\mathbb{1}-\, f^*_{\nu_1-f^*\mu_1-(\varphi_{12}(-1))^*(\nu_2-\mu_2)}\label{CWSq1}\\
    \mathbb{d}_3&=\delta (\rho_-(p_{12}\, \Phi_1|_{\Vab})_{\mu''_{12}}^*)\,.\nonumber
\end{align}
Here $f=\varphi_{12}^{-1}(1)\varphi_{12}(-1)$ represents the monodromy action on the fiber space $F$. 
\end{theorem}

\noindent {\bf Case (2) $\kk\geq 2$.}  

Now for $\kk\geq 2$, we have 
\begin{align}\label{cmaps2}
\begin{tikzcd}
	(\pi^{-1}(\Uab), \psiab) && (\Uab\times F, \psi'_{12})
	\arrow["\Phi_1|_{\pi^{-1}(U_{12})}", shift left, from=1-1, to=1-3]
	\arrow["\Phi_1^{-1}|_{U_{12}\times F}", shift left, from=1-3, to=1-1]
\end{tikzcd}
\end{align}
where $\psi'_{12} = \left(\Phi_1^{-1}|_{U_{12}\times F}\right)^* \psiab$ and by the cone product formula, 
\begin{align}\label{cmaps3}
	 \conecohF{j}{}{F}{\psiF}\oplus \conecohF{j-\kk+1}{}{F}{\psiF} &\rightarrow ~~~~\conecohF{j}{}{U_{12}\times F}{\psi'_{12}}\\
	 (\,\,[C_j]\,\,, \,[C_{j-\kk+1}]\,\,)\qquad\qquad  &\mapsto ~(p_{12})_{\mu_{12}'}^*[C_j]+ r^*[dV_{\kk-1}] \wedge(p_{12})_{\mu_{12}'}^*[C_{j-\kk+1}]\nonumber
\end{align}
where  $p_{12}: U_{12}\times F \to F$ is the projection to the fiber component and $\mu_{12}'$ is the restriction of $\mu'_1$ onto $U_{12}\times F$. Note that $(\Phi_1|_{\Vab})^*\mu_{12}'=\mu_{12}''$ the restriction of $\mu_1''$ onto $\pi^{-1}(U_{12})$. 
We will denote the inverse cone pullback map of \eqref{cmaps3} by $\khat^{-1}=\left(\khata, \khatb\right)$.  Hence, we have the following cone pullback isomorphisms:
\small
\begin{align}\label{CMVS8}
\begin{tikzcd}
	\conecohF{j}{}{\Vab}{\psiab}\quad &&&&&&&& \quad\conecohF{j}{}{F}{\psi_F}\oplus \conecohF{j-\kk+1}{}{F}{\psi_F}\,.
	\arrow[" \begin{pmatrix} \khata\left(\Phi_1^{-1}|_{U_{12}\times F} \right)^* \\  \khatb\left(\Phi_1^{-1}|_{U_{12}\times F}  \right)^*\end{pmatrix}"', shift right, from=1-1, to=1-9]
	\arrow["\begin{pmatrix} \left(p_{12}\, \Phi_1|_{\Vab} \right)^*_{\mu_{12}''}&  \left(\Phi_1|_{\Vab} \right)^*\left(r^*\text{[}dV_{\kk-1}\text{]}\wedge\,(p_{12})^*_{\mu_{12}'}\right) \end{pmatrix}"', shift right, from=1-9, to=1-1]
\end{tikzcd}
\end{align}
\normalsize
Combining \eqref{CMVS8} with \eqref{CMVS1} and \eqref{CMVS2}, we obtain 

\begin{align}\label{CMVS10}
\begin{tikzcd}
\cdots & \conecohF{j}{}{E}{\psi} & \begin{array}{c} \conecohF{j}{}{F}{\psiF}\\\oplus\\ \conecohF{j}{}{F}{\psiF} \end{array} & \begin{array}{c} \conecohF{j}{}{F}{\psiF}\\\oplus\\ \conecohF{j-\kk+1}{}{F}{\psiF} \end{array}& \conecohF{j+1}{}{E}{\psi} & \cdots
	   \arrow[from=1-1, to=1-2]
	   \arrow["{d_1}", from=1-2, to=1-3]
	   \arrow["{d_2}", from=1-3, to=1-4]
	   \arrow["{d_3}", from=1-4, to=1-5]
	   \arrow[from=1-5, to=1-6]
\end{tikzcd}
\end{align}
where 
\begin{align*}
d_1& = \begin{pmatrix}(\iota_1 \,\Phi_1^{-1}s_{1,1})_{\mu_1}^*\\(\iota_2\,\Phi_2^{-1}s_{2,1})_{\mu_2}^*\end{pmatrix}\\
d_2 & = 
\begin{pmatrix} \khata\left(\Phi_1^{-1}|_{U_{12}\times F} \right)^* \\  \khatb\left(\Phi_1^{-1}|_{U_{12}\times F}\right)^*\end{pmatrix}
\begin{pmatrix} \sigma_1^*\left(p_1 \Phi_1 \right)_{\mu''_1}^*&  -\sigma_2^*\left(p_2 \Phi_2 \right)_{\mu''_2}^*  \end{pmatrix}
=\begin{pmatrix}\mathbb{1}  & - \khata\left( p_{12} \Phi_{12} \right)^*_{(\sigma_2 \Phi_1^{-1}|_{U_{12}\times F})^*\mu''_2} \\ 0 & -\khatb\left( p_{12} \Phi_{12} \right)^*_{(\sigma_2 \Phi_1^{-1}|_{U_{12}\times F})^*\mu''_2}\end{pmatrix}\\
d_3&=\delta \begin{pmatrix} \left(p_{12}\, \Phi_1|_{\Vab} \right)^*_{\mu_{12}''}&  \left(\Phi_1|_{\Vab} \right)^*\left(r^*\text{[}dV_{\kk-1}\text{]}\wedge\,(p_{12})^*_{\mu_{12}'}\right) \end{pmatrix}
\end{align*}
Now this $d_2$ map satisfies the conditions $(1)$ and $(2a)$ of Lemma \ref{RedSeq}.   Applying the lemma gives the cone Wang sequence for $\kk\geq 2$:
\begin{theorem}[Cone Wang Sequence for base $S^{\kk}$ with $\kk\geq 2$]
Let  $(E,\psi)$ be an $(F,[\psi_F])$-bundle over $S^\kk$ for $\kk\geq 2$. Then there is a long exact sequence
\begin{align*}
\begin{tikzcd}
% \,\!\!\!& 
\!\!\cdots & \conecohF{j}{}{E}{\psi}&  \conecohF{j}{}{F}{\psi_F} & \conecohF{j-\kk+1}{}{F}{\psi_F}  & \conecohF{j+1}{}{E}{\psi} & \cdots
 %& \,\!
	   \arrow[from=1-1, to=1-2]
	   \arrow["\mathbb{d}_1", from=1-2, to=1-3]
	   \arrow["\mathbb{d}_2", from=1-3, to=1-4]
	   \arrow["\mathbb{d}_3", from=1-4, to=1-5]
	   \arrow[from=1-5, to=1-6]
\end{tikzcd}
\end{align*}
where the homomorphisms are
\begin{align}
    \mathbb{d}_1&=\left(\iota_2\,\Phi_2^{-1}s_{2,1}\right)_{\mu_2}^*\nonumber\\
    \mathbb{d}_2&=\khatb\left( p_{12} \Phi_{12} \right)^*_{(\sigma_2 \Phi_1^{-1}|_{U_{12}\times F})^*\mu''_2} \label{CWSq2}\\
    \mathbb{d}_3&=\delta\left(\Phi_1|_{\Vab} \right)^*\left(r^*[dV_{\kk-1}]\wedge\,(p_{12})^*_{\mu_{12}'}\right)\,. \nonumber
\end{align}
Here, $p_{12}: \Uab \times F \to F$ is the projection and $\Pab=\left\{\Pb\Pa^{-1}:\Uab \times F \to \Uab \times F\right\}$  is the transition map. 
\end{theorem}

\subsection{Examples}\label{SecWangEx}

We now utilize the cone Wang sequence to compute the cone cohomology groups of certain $(F,[\psi_F])$-bundles.

%%%%%%%%%%%%%%%%%%%
\subsubsection{Trivial Bundles}

We will firstly explore the case of trivial bundle $\pi:E=S^\kk\times F\to S^\kk$. In this case, $\Phi_1$ and $\Phi_2$ can be chosen to be the identity maps. Thus, for $q=1$, the monodromy $f=\varphi_{12}^{-1}(1)\varphi_{12}(-1)=\iden_F$. By the K\"unneth formula, a class $[\psi]\in H^\ell(E)$ can be represented as $\pi_F^*[\psi_F]+\pi^*[dV_\kk]\wedge\pi_F^*[\eta_F]$ where $\pi_F:E\to F$ is the projection map and $dV_\kk$ is the angular form on $S^\kk$. 
Recall that in the discussion of the cone cohomology groups of a product space like $E$ in Section \ref{SubSecKun}, we have an explicit product formula in \eqref{conepf} for only the cases where $[\psi]$ is either $\pi_F^*[\psi_F]$ or $\pi^*[dV_\kk]$. 
It turns out that the cone Wang sequence can be employed to compute the cone cohomology groups with respect to any $\psi=\pi_F^*\psi_F+\pi^*dV_\kk\wedge\pi_F^*\eta_F$. This is because the notion of $(F,[\psi_F])$-bundle is flexible enough to include these cases. In fact, for such $\psi$, $(E,\psi)$ is an $(F,\psi_F)$-bundle.

Note also that, as we will see, although the bundle is trivial, the role of the form $\psi$ in the cone Wang sequence could make the map $\conecohF{j}{}{F}{\psi_F}\to \conecohF{j-\kk+1}{}{F}{\psi_F}$ non-zero.

\noindent {\bf Case (1) $\kk=1$.} 

The volume form $dV_1$ can be written as an angular form $d\tau$. For $\alpha=1,2$, 
\begin{align*}
    \psi_\alpha=p_\alpha^*\psi_F+d\pi|_{U_\alpha}^*\tau_\alpha p_\alpha^*\eta_F
\end{align*}
on $U_\alpha \times F$ where $\tau_1:U_1\to\R; e^{i\tau}\mapsto \tau\in(-\pi/2,3\pi/2)$ and $\tau_2:U_2\to\R; e^{i\tau}\mapsto \tau\in(-3\pi/2,\pi/2)$ are angular functions on $U_1$ and $U_2$, respectively. So we pick $\mu_\alpha'=-\pi|_{U_\alpha}^*\tau_\alpha p_\alpha^*\eta_F$. It follows that $\mu_1=\mu_2=0,\nu_1=\pi \eta_F$, and $\nu_2=-\pi \eta_F$. Therefore 
\begin{align*}
    \mathbb{1}-\, f^*_{\nu_1-f^*\mu_1-(\varphi_{12}(-1))^*(\nu_2-\mu_2)}=\mathbb{1}-(\iden_F)^*_{2\pi \eta_F}:[A+\theta B]\mapsto [-2\pi \,\eta_F\wedge B]\,.
\end{align*}
Thus the cone Wang sequence is
\begin{align}\label{eq:cWangTrivialS1}
\begin{tikzcd}
% \,\!\!\!\!\!& 
 \cdots \conecohF{j}{}{E}{\psi}&  \conecohF{j}{}{F}{\psiF} &&& \conecohF{j}{}{F}{\psiF}  &\conecohF{j+1}{}{E}{\psi} \cdots
 %& \,\!\!\!
%	   \arrow[from=1-1, to=1-2]
	   \arrow[from=1-1, to=1-2]
	   \arrow["\text{[}A+\theta B\text{]}\mapsto \text{[}-2\pi \,\eta_F\wedge B\text{]}", from=1-2, to=1-5]
	   \arrow[from=1-5, to=1-6]
%	   \arrow[from=1-7, to=1-8]
\end{tikzcd}
\end{align}

\noindent {\bf Case (2) $\kk\geq 2$.} 

On $U_1$,
\begin{align*}
    \psi_1=p_1^*\psi_F+d\pi|_{U_1}^*\left(\left(\int_0^{\phi_0}\sin^{\kk-1}t\, dt\right)\, r^*dV_{\kk-1} \right)\wedge p_1^*\eta_F\,,
\end{align*}
and on $U_2$,
\begin{align*}
    \psi_2=p_2^*\psi_F+d\pi|_{U_2}^*\left(\left(\int_0^{\phi_0}\sin^{\kk-1}t\, dt-c\right)\, r^*dV_{\kk-1} \right)\wedge p_2^*\eta_F\,,
\end{align*}
where $c=\int_0^{\pi}\sin^{\kk-1}t\, dt$. So we pick
\begin{align*}
    \mu_1'&=\pi|_{U_1}^*\left(\left(\int_0^{\phi_0}\sin^{\kk-1}t\, dt\right)\, r^*dV_{\kk-1} \right)\wedge p_1^*\eta_F\,,\\
    \mu_2'&=\pi|_{U_2}^*\left(\left(\int_0^{\phi_0}\sin^{\kk-1}t\, dt-c\right)\, r^*dV_{\kk-1} \right)\wedge p_2^*\eta_F.
\end{align*} Therefore 
\begin{align*}
    \khatb\left( p_{12} \Phi_{12} \right)^*_{(\sigma_2 \Phi_1^{-1}|_{U_{12}\times F})^*\mu''_2}:[A+\theta B]\mapsto [-c\eta_F\wedge B]\,.
\end{align*}
Thus the cone Wang sequence is
\begin{align}\label{eq:cWangTrivialSq}
\begin{tikzcd}
% \,\!\!\!\!\!& 
 \cdots \conecohF{j}{}{E}{\psi}&  \conecohF{j}{}{F}{\psiF} &&& \conecohF{j-\kk+1}{}{F}{\psiF}  &\conecohF{j+1}{}{E}{\psi} \cdots
 %& \,\!\!\!
%	   \arrow[from=1-1, to=1-2]
	   \arrow[from=1-1, to=1-2]
	   \arrow["\text{[}A+\theta B\text{]}\mapsto \text{[}-c \,\eta_F\wedge B\text{]}", from=1-2, to=1-5]
	   \arrow[from=1-5, to=1-6]
%	   \arrow[from=1-7, to=1-8]
\end{tikzcd}
\end{align}
Note that the above computation assumes $\ell\geq \kk$ implicitly. When $\ell<\kk$, the map $\conecohF{j}{}{F}{\psiF} \to \conecohF{j-\kk+1}{}{F}{\psiF}$ is obviously zero. Hence, the resulting cone Wang sequence coincides with \eqref{eq:cWangTrivialSq}.

Notice that \eqref{eq:cWangTrivialS1} and \eqref{eq:cWangTrivialSq} are the same and we may ignore the scalar multiples of the maps. Thus for any $\kk\geq 1$ the cone Wang sequence for the trivial bundle $E=S^\kk\times F$ with $\psi=\pi_F^*\psi_F+\pi^* dV_\kk\wedge\pi_F^*\eta_F$ is
\begin{align*}
\begin{tikzcd}
% \,\!\!\!\!\!& 
 \cdots \conecohF{j}{}{E}{\psi}&  \conecohF{j}{}{F}{\psiF} &&& \conecohF{j-\kk+1}{}{F}{\psiF}  &\conecohF{j+1}{}{E}{\psi} \cdots
 %& \,\!\!\!
%	   \arrow[from=1-1, to=1-2]
	   \arrow[from=1-1, to=1-2]
	   \arrow["\text{[}A+\theta B\text{]}\mapsto \text{[}\eta_F\wedge B\text{]}", from=1-2, to=1-5]
	   \arrow[from=1-5, to=1-6]
%	   \arrow[from=1-7, to=1-8]
\end{tikzcd}
\end{align*}

We give some particular examples below.

\begin{exple} 
    Let $\pi:E=S^\kk\times F\to S^\kk$ be equipped with $\psi=\pi_F^*\psi_F$. In this case, the map $[A+\theta B]\mapsto [\eta_F\wedge B]$ vanishes. We can conclude by the cone Wang sequence that
        \begin{align*}
            \conecohF{j}{}{E}{\psi}\cong \conecohF{j}{}{F}{\psi_F}\oplus \conecohF{j-\kk}{}{F}{\psi_F}
        \end{align*}
        agreeing with the cone product formula.
        \end{exple}
\begin{exple}
Let $\pi:E=S^\kk\times F\to S^\kk$ be equipped with an $\ell$-form $\psi= \pi^* dV_\kk\wedge \pi_F^*\eta_F$ where $\eta_F\in \Omega^{\ell-\kk}(F)$. This makes $(E,\psi)$ an $(F,0)$-bundle. In this case, the map $\conecohF{j}{}{F}{0}\to \conecohF{j-\kk+1}{}{F}{0}$ is
\begin{align*}
    H^j(F)\oplus H^{j-\ell+1}(F)\xrightarrow{([A], [B])\mapsto ([\eta_F\wedge B],0)}H^{j-\kk+1}(F)\oplus H^{j-\kk-\ell+2}(F)\,.
\end{align*}
We can conclude by the cone Wang sequence that
        \begin{align}\label{eq:SqxFwithWedgeForm}
            \conecohF{j}{}{E}{\psi}\cong\,& H^j(F)\oplus\ker([\eta_F]\wedge: H^{j-\ell+1}(F)\to H^{j-\kk+1}(F)) \nonumber\\
            &\quad\oplus H^{j-\kk-\ell+1}(F)\oplus\coker([\eta_F]\wedge: H^{j-\ell}(F)\to H^{j-\kk}(F))\,.
        \end{align}
According to Section \ref{SubSecKun}, we can compute the dimension of $\conecohF{j}{}{E}{\psi}$ directly. From \eqref{dimim},
\begin{align*}
        \dim &\left(\img \left([\psi]\wedge:H^j(E)\to H^{j+\ell}(E)\right)\right)\\ 
        &\ \ \ =\sum_{i=0}^j\big(b_i(S^\kk)-k_i(S^\kk)\big)\big(b_{j-i}(F)-k_{j-i}(F)\big)\\
        &\ \ \ =b_{j}(F)-k_{j}(F)\,,
\end{align*}
where $b_j$ denotes the $j$-th Betti number, $k_j(S^\kk)=\dim\left(\ker([dV_\kk]\wedge:H^j(S^\kk)\to H^{j+\kk}(S^\kk))\right)$, and $k_j(F)=\dim\left(\ker([\eta_F]\wedge:H^j(F)\to H^{j+\ell-\kk}(F))\right)$. Thus 
\begin{align*}
    \dim \conecohF{j}{}{E}{\psi}=&b_{j-\ell+1}(F)+b_{j-\kk-\ell+1}(F)-(b_{j-\ell+1}(F)-k_{j-\ell+1}(F))\\
    & \ \ \ +b_j(F)+b_{j-\kk}(F)-(b_{j-\ell}(F)-k_{j-\ell}(F))\\
    =&b_{j}(F)+b_{j-\kk-\ell+1}(F)+b_{j-\kk}(F)-b_{j-\ell}(F)+k_{j-\ell}(F)+k_{j-\ell+1}(F)
\end{align*}
agreeing with \eqref{eq:SqxFwithWedgeForm}.

More specifically, consider $\kk=1$ and $F=T^2$. Denote the generators of $H^1(T^2)$ by $[dx],[dy]$ and let $\eta_F=dx$. So $\psi=d\tau\wedge dx$ where $d\tau$ is the angular form on $S^1$. Note that
        \begin{align*}
            \conecohF{j}{}{T^2}{0}=\begin{cases}
                \R & j=0\\
                \langle [dx], [dy], \theta \rangle & j=1\\
                \langle [dx\wedge dy], [\theta dx], [\theta dy]\rangle & j=2\\
                \langle [\theta dx\wedge dy] \rangle & j=3\,.
            \end{cases}
        \end{align*}
        The only two generators not lying in the kernel of $[A+\theta B]\mapsto [dx\wedge B]$ are $\theta$ and $\theta dy$. Thus, the map is of rank $0,1,1,0$ at $j=0,1,2,3$, respectively. We can conclude by the cone Wang sequence that
        \begin{align*}
            \conecohF{j}{}{T^3}{d\tau\wedge dx}\cong \begin{cases}
                \R & j=0,4\\
                \R^3 & j=1,3\\
                \R^4 & j=2\,.
            \end{cases}
        \end{align*}     
\end{exple}

\begin{exple}
    Let $\pi:E=S^\kk\times F\to S^\kk$ be equipped with an $(\ell=q)$-form $\psi=\pi_F^*\psi_F+\pi^* dV_\kk$ where $\psi_F\in \Omega^{\kk}(F)$. This makes $(E,\psi)$ an $(F,\psi_F)$-bundle. In this case, the cone Wang sequence is
    \begin{align*}
\begin{tikzcd}
% \,\!\!\!\!\!& 
 \cdots \conecohF{j}{}{E}{\psi}&  \conecohF{j}{}{F}{\psiF} &&& \conecohF{j-\kk+1}{}{F}{\psiF}  &\conecohF{j+1}{}{E}{\psi} \cdots
 %& \,\!\!\!
%	   \arrow[from=1-1, to=1-2]
	   \arrow[from=1-1, to=1-2]
	   \arrow["\text{[}A+\theta B\text{]}\mapsto \text{[} B\text{]}", from=1-2, to=1-5]
	   \arrow[from=1-5, to=1-6]
%	   \arrow[from=1-7, to=1-8]
\end{tikzcd}
\end{align*}

Consider a special case where $\kk$ is odd. Since $\psi_F\wedge\psi_F=0$, we know that for all $j$,
   \begin{align*}
       \im([\psi_F]\wedge:H^{j-\kk}(F)\to H^j(F))\subseteq \ker([\psi_F]\wedge:H^{j}(F)\to H^{j+\kk}(F))\,.
   \end{align*}
   It is not hard to see that the image of $[A+\theta B]\mapsto [B]$ is isomorphic to the quotient
   \begin{align*}
       \dfrac{\ker([\psi_F]\wedge:H^{j}(F)\to H^{j+\kk}(F))}{\im([\psi_F]\wedge:H^{j-\kk}(F)\to H^j(F))}\,.
   \end{align*}
   We can conclude the dimension of $\conecohF{j}{}{E}{\psi}$ from the cone Wang sequence,
   \begin{align*}
       \dim \conecohF{j}{}{E}{\psi}=b_j(F)+b_{j-2\kk+1}(F)\,.
   \end{align*}
   Note that this can be computed directly as explained in Section \ref{SubSecKun}.
   
Consider another specific case: $\kk=2$ and $F=T^2$ with a closed $2$-form $\psi_F=dx\wedge dy$. So $E=S^2\times T^2$ is the product space equipped with a form $dx\wedge dy+dV_2$. Here $dx\wedge dy$ and $dV_2$ represent the pullback of the forms. Note that
        \begin{align*}
            \conecohF{j}{}{T^2}{dx\wedge dy}=\begin{cases}
                \R & j=0\\
                \langle [dx], [dy] \rangle & j=1\\
                \langle [\theta dx], [\theta dy]\rangle & j=2\\
                \langle [\theta dx\wedge dy] \rangle & j=3\,.
            \end{cases}
        \end{align*}
The map $\conecohF{j}{}{F}{dx\wedge dy}\to \conecohF{j-\kk+1}{}{F}{dx\wedge dy};[A+\theta B]\mapsto [B]$ is of rank $0,0,2,0,0$ for $j=0,1,\cdots,4$. By the cone Wang sequence, we can conclude that \begin{align*}
            \conecohF{j}{}{E}{\psi}\cong\begin{cases}
                \R & j=0,2,3,5\\
                \R^2 & j=1,4\,.
            \end{cases}
        \end{align*}
\end{exple}

%%%%%%%%%%%%%%%%%%
\subsubsection{Mapping Tori}
%\noindent{\textbf{II. \ Mapping Tori}}

Next, we consider a class of bundles over $S^1$ called the \textit{mapping tori}. A mapping torus $E=M_f$ with respect to a diffeomorphism $f:F\to F$ is defined to be
        \begin{align*}
            E=\frac{[0,2\pi]\times F}{(2\pi,x)\sim (0,f(x))}
        \end{align*}
        with a projection map $(\tau,x)\mapsto e^{i\tau}\in S^1$. It is an $F$-bundle over $S^1$ with a monodromy $f$. A trivialization of $E$ can be given by
        \begin{align}
            \Phi_1:\pi^{-1}(U_1)&\to U_1\times F &\text{and}&& \Phi_2:\pi^{-1}(U_2)&\to U_2\times F\,.\label{maptori}\\
            (\tau,x)&\mapsto\begin{cases}
                (e^{i\tau},x) & \tau\in[0,3\pi/2)\\
                (e^{i\tau},f(x)) & \tau\in(3\pi/2,2\pi]
            \end{cases} & & &(\tau,x)&\mapsto\begin{cases}
                (e^{i\tau},x) & \tau\in[0,\pi/2)\\
                (e^{i\tau},f(x)) & \tau\in(\pi/2,2\pi]\nonumber
            \end{cases}
        \end{align}
        Thus,
        \begin{align*}
            \varphi_{12}(e^{i\tau})=\begin{cases}
            \iden_F & \tau\in(-\pi/2,\pi/2)\\
            f & \tau\in (\pi/2,3\pi/2)
        \end{cases}\,.
        \end{align*}
        Notice that $\varphi_{12}^{-1}(1)\varphi_{12}(-1)=f$ is exactly the monodromy.
        
        Suppose $F$ is equipped with an $\ell$-form $\psi_F$. If the monodromy $f$ preserves the form $\psi_F$, one would obtain, by gluing, a form $\psi$ on $E$ such that the restriction onto each fiber is equal to $\psi_F$ and thus $(E,\psi)$ is an $(F,\psi_F)$-bundle. In a looser sense, we assume $f$ preserves the class $[\psi_F]$. The exactness of the Wang sequence implies that there must be a closed form $\psi\in \Om^\ell(E)$ such that 
        \begin{align*}
            &H^\ell(E) \xrightarrow{(\iota_1\Phi_1^{-1}s_{1,1})^*} H^\ell(F) \xrightarrow{\mathbb{1}-f^*} H^\ell(F)\\
            &\ \ \ [\psi] \ \  \xmapsto{\textcolor{white}{(\iota_1\Phi_1^{-1}s_{1,1})^*}}\ [\psi_F]\ \ \xmapsto{\textcolor{white}{\mathbb{1}-f^*}}\ \ \ 0
        \end{align*}
        By applying $(\varphi_{21}(1))^*=(\varphi_{12}^{-1}(1))^*$ to the equation $(\iota_1\Phi_1^{-1}s_{1,1})^*[\psi]=[\psi_F]$, we get $(\iota_2\Phi_2^{-1}s_{2,1})^*[\psi]=[\psi_F]$. For $\alpha=1,2$, from $(\iota_\alpha\Phi_\alpha^{-1}s_{\alpha,1})^*[\psi]=[\psi_F]$, we obtain 
        \begin{align}\label{eq:mappingtorusform}
            (\iota_\alpha\Phi_\alpha^{-1})^*[\psi]=p_\alpha^*[\psi_F]\,.
        \end{align}
        For each $a\in S^1$, $[\psi_a]=(p_\alpha\Phi_\alpha\iota_{\alpha,a})^*[\psi_F]$, where $\alpha=1,2$ is such that $a\in U_\alpha$, is a well-defined class on $\pi^{-1}(a)$. It follows from \eqref{eq:mappingtorusform} that
        \begin{align*}
            [\psi_a]=(p_\alpha\Phi_\alpha\iota_{\alpha,a})^*[\psi_F]=(\iota_\alpha\Phi_\alpha^{-1}\Phi_\alpha\iota_{\alpha,a})^*[\psi]=\iota_a^*[\psi]\,.
        \end{align*}
        Therefore $(E,\psi)$ is an $(F,[\psi_F])$-bundle over $S^1$. The map $\conecohF{j}{}{F}{\psi_F}\to \conecohF{j}{}{F}{\psi_F}$ in the cone Wang sequence is $\mathbb{1}-f^*_{\nu_1-f^*\nu_2+f^*\mu_2-f^*\mu_1}$.

Here are some examples:
\begin{exple}
    Let $F=T^2=\{(x,y):x,y\in[0,2\pi]/_{0\sim 2\pi}\}$ and $f(x,y)=(-y,x)$. The form $ dx\wedge dy\in \Om(F)$ is preserved by $f$. By the Wang sequence, the de Rham cohomology groups of $E=M_f$ can be described as follows:
    \begin{align*}
        H^j(E)=\begin{cases}
            \langle 1 \rangle & j=0\\
            \langle [d\tau] \rangle & j=1\\
            \langle [dx\wedge dy]\rangle & j=2\\
            \langle [d\tau\wedge dx\wedge dy] \rangle & j=3\,.
        \end{cases}
    \end{align*}
    Consider $\psi=dx\wedge dy$. So $(E,\psi)$ is an $(F,\psi_F=dx\wedge dy)$-bundle. Note that we may compute the cone cohomology groups of $(E,\psi)$ directly but here we utilize the cone Wang sequence to compute them. The forms $\mu_1,\mu_2,\nu_1,\nu_2$ can be chosen to be $0$. Therefore $\mathbb{1}-f^*_{\nu_1-f^*\nu_2+f^*\mu_2-f^*\mu_1}=\mathbb{1}-f^*_{0}$ which maps the generators of $\conecohF{}{}{F}{\psi_F}$ as follows:
    \begin{align*}
        1\mapsto 0\,,\quad \begin{cases}
            [dx] \mapsto [dx+dy]\\
            [dy] \mapsto [dy-dx]
        \end{cases}\,,
        \quad \begin{cases}
            [\theta dx] \mapsto [\theta( dx+ dy)]\\
            [\theta dy] \mapsto [\theta( dy- dx)]
        \end{cases}\,, \quad [\theta dx\wedge dy] \mapsto 0\,.
    \end{align*}
    Thus it is of rank $0, 2, 2, 0$ for $j=0,1,2,3$, respectively. We can conclude by the cone Wang sequence that
    \begin{align*}
        \conecohF{j}{}{E}{\psi}\cong \begin{cases}
            \R & j=0,1,3,4\\
            0 & j=2\,.
        \end{cases}
    \end{align*}
\end{exple}

\begin{exple}
    Let $F=T^2=\{(x,y):x,y\in[0,2\pi]/_{0\sim 2\pi}\}$ and $f(x,y)=(x+y,y)$. The forms $dy, dx\wedge dy\in \Om^*(F)$ are preserved by $f$. By the Wang sequence, the de Rham cohomology groups of $E=M_f$ can be described as follows:
    \begin{align*}
        H^j(E)=\begin{cases}
            \langle 1 \rangle & j=0\\
            \langle [d\tau], [dy] \rangle & j=1\\
            \langle [d\tau \wedge \alpha], [\alpha\wedge dy]\rangle & j=2\\
            \langle [d\tau\wedge \alpha\wedge dy] \rangle & j=3\,.
        \end{cases}
    \end{align*}
where $\alpha= dx + (\tau/2\pi) dy$ is a global one-form on $E$.    Consider $\psi=\alpha\wedge dy+d\tau\wedge \alpha$. So $(E,\psi)$ is an $(F,\psi_F=dx\wedge dy)$-bundle. Note that we may compute the cone cohomology groups of $(E,\psi)$ directly but here we utilize the cone Wang sequence to compute them. 
%Pick $\mu_1'=\tau_1 dx$ and $\mu_2'=\tau_2 dx$. Thus, $\mu_1=\mu_2=0, \nu_1=\pi dx$, and $\nu_2=-\pi dx$. 
Under the trivialization $\Phi_i$ for $i=1,2$ in \eqref{maptori},  we have
\begin{align*}
\left(\Phi_i^{-1}\right)^* \alpha = dx + \dfrac{\tau_i}{2\pi}dy \,,
\end{align*}
and 
\begin{align*}
\psi'_i
=dx\w dy+ d\tau_i\w\left(dx+\frac{\tau_i}{2\pi}dy\right)\,.
\end{align*}
With $p_i^*\psi_F=\psi'_i+d\mu'_i$, we can choose $\mu'_i=-\tau_i dx - \dfrac{\tau_i^2}{4\pi} dy$ and obtain
\begin{align*}
\mu_1=\mu_2=0\,, \qquad \nu_1 = \pi dx + (\pi/4) dy\,,\qquad \nu_2 = -\pi dx + (\pi/4) dy\,.
\end{align*}
Therefore, $\mathbb{1}-f^*_{\nu_1-f^*\nu_2+f^*\mu_2-f^*\mu_1}=\mathbb{1}-f^*_{2\pi dx+\pi dy}$ which maps the generators of $\conecohF{}{}{F}{\psi_F}$ as follows:
    \begin{align*}
        1\mapsto 0\,,\quad \begin{cases}
            [dx] \mapsto  - [dy]\\
            [dy] \mapsto 0
        \end{cases}\,,
        \quad \begin{cases}
            [\theta dx] \mapsto -[\pi dx\wedge dy + \theta dy]=-[\theta dy]\\
            [\theta dy] \mapsto -[2\pi dx\wedge dy]=0
        \end{cases}\,, \quad [\theta dx\wedge dy] \mapsto 0\,.
    \end{align*}
    Thus, it is of rank $0, 1, 1, 0$ for $j=0,1,2,3$, respectively. We can conclude by the cone Wang sequence that
    \begin{align*}
        \conecohF{j}{}{E}{\psi}\cong \begin{cases}
            \R & j=0,4\\
            \R^2 & j=1,2,3\,.
        \end{cases}
    \end{align*}
\end{exple}
    %\end{enumerate}

%%%%%%%%%%%%%%%%%%%%%%%%%%%%%%
\subsubsection{Fiber Product with a Principal Bundle}
%\noindent{\textbf{III. \ Fiber Product with a Principal Bundle}}

Lastly, we explore bundles of the type described in  Remark \ref{rem:bundlewithform}: $E=P\times_G F$ where $G$ is a Lie group acting on $(F,\psi_F)$ by $[\psi_F]$-preserving diffeomorphisms and $G\hookrightarrow P\xrightarrow{\pi^P} B$ is a principal $G$-bundle. Here, %the base manifold $B$ will be a sphere. In fact, 
we will focus on a particular principal bundle, namely the Hopf fibration, $S^1\hookrightarrow S^3\xrightarrow{\pi^P} S^2$,
which was also previously considered in Example \ref{exple:Hopf}.

Before giving a concrete example of $E=P\times_{S^1} F$, we describe the Hopf fibration in more detail:
\begin{align*}
    \pi^P:P= \ \ \ \  S^3\ \ \ \ &\to \ \ \ \ \ \ \ \ \ S^2\\
    (z,w)\ \ \ &\mapsto (2z\overline{w},|z|^2-|w|^2)\,.
\end{align*}
It is an $S^1$-principal bundle with an action of $S^1$ on $S^3$ defined by
\begin{align*}
    e^{i\beta}(z,w)=(e^{i\beta}z,e^{i\beta}w)\,.
\end{align*}
By writing $z=re^{i\lambda}$ and $w=\sqrt{1-r^2}e^{i(\lambda-\tau)}$ where $0\leq r\leq 1$ and $\lambda,\tau\in \R$, the map $\pi^P$ is
\begin{align*}
    \pi^P(re^{i\lambda},\sqrt{1-r^2} e^{i(\lambda-\tau)})=(2r\sqrt{1-r^2}e^{i\tau},2r^2-1)\,.
\end{align*}
Choose a trivialization with respect to $\{U_1,U_2\}$ as follows:
\begin{align*}
    \Phi^P_1:(re^{i\lambda},\sqrt{1-r^2} e^{i(\lambda-\tau)})&\mapsto(2r\sqrt{1-r^2}e^{i\tau},2r^2-1,e^{i\lambda})&&  \text{for~}0<r\leq 1,\\
    \Phi^P_2:(re^{i\lambda},\sqrt{1-r^2} e^{i(\lambda-\tau)})&\mapsto(2r\sqrt{1-r^2}e^{i\tau},2r^2-1,e^{i(\lambda-\tau)})&&  \text{for~}0\leq r< 1\,.
\end{align*}
Thus
\begin{align*}
    \Phi_{12}^P(2r\sqrt{1-r^2}e^{i\tau},2r^2-1,e^{i\lambda})=(2r\sqrt{1-r^2}e^{i\tau},2r^2-1,e^{i(\lambda-\tau)})\,.
\end{align*}
Substitute $s=2r^2-1$, we get
\begin{align*}
    \Phi_{12}^P(\sqrt{1-s^2}e^{i\tau},s,e^{i\lambda})=(\sqrt{1-s^2}e^{i\tau},s,e^{i(\lambda-\tau)})\,.
\end{align*}
On the equator $\mathcal{E}$, this map can be described as
\begin{align*}
    \Phi^P_{12} \iota_{\mathcal{E}}^P:\ \ \   S^1\times S^1\ \  &\to \ \ S^1\times S^1\\
    (e^{i\tau}, e^{i\lambda}) \ \ &\mapsto (e^{i\tau}, e^{i(\lambda-\tau)})\,.
\end{align*}
Notice that $\kappa_2(p_{12}^P\Phi^P_{12} \iota_{\mathcal{E}}^P)^*$ maps $1\mapsto 0$ and $d\lambda\mapsto -1$. The Wang sequence implies, as expected,
\begin{align*}
    H^j(S^3)\cong \begin{cases}
        \R & j=0,3\\
        0 &\text{otherwise}\,.
    \end{cases}
\end{align*}
In Section \ref{SecGysin}, we showed that $\conecohF{}{}{S^3}{(\pi^P)^*dV_2}$ can be computed by the cone Gysin sequence. Here, we utilize the cone Wang sequence to compute it. The total space $(S^3,(\pi^P)^*dV_2)$ is an $(S^1,0)$ bundle over $S^2$. Pick $(\mu_1^P)'=(-1 + \cos\phi)d\tau$ and $(\mu_2^P)'=(1+\cos\phi)d\tau$. The homomorphism
\begin{align*}
 \conecohF{j}{}{S^1}{0} \xrightarrow{\khatb\left( p_{12} \Phi^P_{12} \right)^*_{(\sigma_2 (\Phi_1^P)^{-1}|_{U_{12}\times F})^*(\mu^P_2)''}} \conecohF{j-1}{}{S^1}{0}
\end{align*}
maps
\begin{align*}
    1\mapsto 0\,,\quad
    \begin{cases}
        [d\lambda] \mapsto -1\\
        \ [\theta] \, \mapsto 2
    \end{cases}\,,\quad [\theta d\lambda]\mapsto [2d\lambda+\theta]\,,
\end{align*}
which is of rank $0,1,1$ for $j=0,1,2$. Therefore,
\begin{align*}
    \conecohF{j}{}{S^3}{(\pi^P)^*dV_2}\cong \begin{cases}
        \R &j=0,1,3,4\\
        0 &\text{otherwise}\,.
    \end{cases}
\end{align*}

Now, let $F$ be equipped with a closed $\ell$-form $\psi_F$ and $S^1$ acts on $F$ by $[\psi_F]$-preserving diffeomorphisms. As explained in Remark \ref{rem:bundlewithform}, the fiber product $E=P\times_{S^1} F$ is an $F$-bundle with transition function $\varphi_{12}=\Gamma\circ \varphi^P_{12}$ where $\Gamma:S^1\to \Diff(F,[\psi_F])$ represents the action of $S^1$ on $F$. If $[\psi_F]$ lies in the kernel of $\kappa_2(p_{12}\Phi_{12}\iota_{\mathcal{E}})^*$, i.e.
\begin{align*}
    \Phi_{12}^*[p_{12}^*\psi_F]=[p_{12}^*\psi_F]\,,
\end{align*}
then, from the Wang sequence, there is $[\psi]\in H^\ell(E)$ such that $\left(\iota_2\,\Phi_2^{-1}s_{2,1}\right)^*[\psi]=[\psi_F]$. Similar to the case of mapping torus, this implies $\iota_a^*[\psi]=[\psi_a]$ for all $a\in S^2$.

The following is an explicit example of such bundles.
\begin{exple}
    Let $F=T^3=\{(w,x,y):w,x,y\in[0,2\pi]/_{0\sim 2\pi}\}$ and $\psi_F=dx\wedge dy$. Define an $S^1$-action on $T^3$ by
\begin{align*}
    e^{i\beta}(w,x,y)=(w+\beta,x,y)\,.
\end{align*}
    This action preserves $\{dw, dx, dy\}$, and so acts trivially on de Rham cohomology $H(F)$. The transition map is
    \begin{align*}
        \Phi_{12}(\sqrt{1-s^2}e^{i\tau},s,w,x,y)=(\sqrt{1-s^2}e^{i\tau},s,w-\tau,x,y)\,.
    \end{align*}
    The homomorphism $\kappa_2(p_{12}\Phi_{12}\iota_{\mathcal{E}})^*$ maps
        \begin{align*}
        1\mapsto 0\,,\quad \begin{cases}
            [dw] \mapsto -1\\
            [dx] \mapsto  0\\
            [dy] \mapsto 0
        \end{cases}\,,
        \quad \begin{cases}
            [dw\wedge dx] \mapsto -[dx]\\
            [dw\wedge dy] \mapsto -[dy]\\
            [dx\wedge dy] \mapsto 0
        \end{cases}\,, \quad [dw\wedge dx\wedge dy] \mapsto -[dx\wedge dy]\,.
    \end{align*}
    Thus, there is a $\psi$ on $E=P\times_{S^1} T^3$ making $(E,\psi)$ an $(F,[\psi_F])$-bundle. In fact, $dx\wedge dy$ can be glued on the level of form. So we choose $\psi$ such that $(E,\psi)$ is an $(F,\psi_F)$-bundle. Notice that although the action of $S^1$ preserves $[dw]$, it can not be glued to get a class on $E$. Also note that the de Rham cohomology of $E$ can be represented as follows:
    \begin{align*}
        H^j(E)=\begin{cases}
            \langle 1 \rangle & j=0\\
            \langle [dx], [dy] \rangle & j=1\\
            \langle [dx \wedge dy]\rangle & j=2\\
            \langle [dV_2 \wedge dw]\rangle & j=3\\
            \langle [dV_2\wedge dw\wedge dx], [dV_2\wedge dw\wedge dy] \rangle & j=4\\
            \langle [dV_2\wedge dw\wedge dx\wedge dy] \rangle & j=5\,.
        \end{cases}
    \end{align*}
    We may compute $\conecohF{j}{}{E}{\psi}$ by the cone exact sequence. Here we use the cone Wang sequence to compute them. From the construction, we pick $\mu'_1,\mu'_2$ to be $0$. So the homomorphism
    \begin{align*}
 \conecohF{j}{}{T^3}{dx\wedge dy} \xrightarrow{\khatb\left( p_{12} \Phi_{12} \right)^*_{(\sigma_2 \Phi_1^{-1}|_{U_{12}\times F})^*\mu''_2}} \conecohF{j-1}{}{T^3}{dx\wedge dy}
\end{align*}
    maps
    \begin{align*}
        &1\mapsto 0\,,\quad \begin{cases}
            [dw] \mapsto -1\\
            [dx] \mapsto  0\\
            [dy] \mapsto 0
        \end{cases}\,,
        \quad \begin{cases}
            [dw\wedge dx] \mapsto -[dx]\\
            [dw\wedge dy] \mapsto -[dy]\\
            \ \ \, [\theta dx] \ \ \ \mapsto 0\\
            \ \ \, [\theta dy] \ \ \ \mapsto 0
        \end{cases}\,, \\
        &\begin{cases}
            [\theta dw\wedge dx] \mapsto [\theta dx]\\
            [\theta dw\wedge dy] \mapsto  [\theta dy]\\
            [\theta dx\wedge dy] \mapsto 0
        \end{cases}\ \ , \quad[\theta dw\wedge dx\wedge dy] \mapsto [\theta dx\wedge dy]\,.
    \end{align*}
    For $j=0,1,\cdots, 4$, it is of rank $0,1,2,2,1$, respectively, and hence,
    \begin{align*}
        \conecohF{j}{}{E}{dx\wedge dy}\cong \begin{cases}
        \R & j=0,6\\
        \R^2 & j=1,2,3,4,5\,.
    \end{cases}
    \end{align*}
\end{exple}

%%%%%%%%%%%%%%%%%%%%%%%%

\section{Mapping Cone Double Complexes and Their Spectral Sequences}\label{SecLeray}

In this section, we shall give a prescription for calculating the cone cohomology of a fiber bundle, or more generally, a fibration, with respect to a specified closed form.  Standardly, the de Rham cohomology of a fibration can be computed by means of the Leray-Serre spectral sequence.  For instance, for a smooth bundle $F\hookrightarrow E\xrightarrow{\pi} M$, let $\mathfrak{U}=\{U_\alpha\}_{\alpha\in J}$ be a good cover of $M$ where $J$ is a countable ordered set.  Then  $\pi^{-1}\mathfrak{U}$ gives an open cover of $E$.  The Leray-Serre spectral sequence is  the spectral sequence of the \v{C}ech-de Rham double complex with respect to the open cover $\pi^{-1}\mathfrak{U}$ and converges to the de Rham cohomology of $E$.  And as special cases, the Leray-Serre spectral sequence results in the Gysin sequence when the fiber $F=S^{\kk-1}$ and the Wang sequence when the base $M=S^\kk$. (For a reference, see \cite[Sec. 14]{BT}.)

To have an analogous spectral sequence method for computing the cone cohomology of fibrations would require us to write down double complexes whose spectral sequences converge not to the de Rham cohomology but to a mapping cone cohomology.  In Sec.~\ref{MapConeDouble}, we will demonstrate how such double complexes can be constructed by extending the mapping cone construction to double complexes.   We will then in Sec.~\ref{ConeLS} apply this mapping cone construction for double complexes to the Leray-Serre setting.  The resulting mapping cone Leray-Serre spectral sequence will then converge to the mapping cone cohomology of the fibration.

\subsection{Mapping Cone of a Double Complex}\label{MapConeDouble}

We shall show that the mapping cone construction can be straightforwardly applied to any double complex with a product structure satisfying Leibniz rules.  The mapping cone of a double complex is a double complex, which we will refer to as the \textit{cone} double complex, whose spectral sequence converges to the mapping cone cohomology.  We will motivate the construction of the cone double complex first in the well-studied \v{C}ech-de Rham double complex setting.  There are actually two natural ways to apply the mapping cone construction to the \v{C}ech-de Rham double complex: we can replace either the de Rham component of the double complex with a mapping cone (Sec. \ref{FirstConeCechDeRham}) or the \v{C}ech component with its corresponding mapping cone (Sec. \ref{SecondConeCechDeRham}).  We will verify that the resulting spectral sequence for both cases converge to the same mapping cone cohomology.  These are in fact special cases of the general mapping cone construction for double complexes with a product structure which we will present in Sec. \ref{AppDouble}.

To set up our notations, let us first provide here a quick review of the \v{C}ech-de Rham double complex.  For the most part, we adopt the definitions and terminologies used in Bott-Tu \cite{BT}.

Let $\mathscr{F}$ be a presheaf of abelian groups on a smooth manifold $M$ with a countable cover $\mathfrak{U}=\{U_\alpha\}_{\alpha\in J}$, not necessarily a good cover. For $\alpha_0,\ldots,\alpha_j\in J$, we denote the intersection $U_{\alpha_0}\cap\ldots\cap U_{\alpha_j}$ by $U_{\alpha_0\ldots \alpha_j}$ and the inclusion $U_{\alpha_0\ldots\alpha_i\ldots \alpha_j}\hookrightarrow U_{\alpha_0\ldots \hat\alpha_{i}\ldots\alpha_j}$ by $\partial_i$. This gives us a sequence of inclusions
\[\begin{tikzcd}
	M~&~ {\coprod_{\alpha_0}U_{\alpha_0}}\:&~ {\coprod _{\alpha_0<\alpha_1}U_{\alpha_0\alpha_1}} \:&~ {\coprod_{\alpha_0<\alpha_1<\alpha_2}U_{\alpha_0\alpha_1\alpha_2}}~ &~ \cdots
	\arrow[from=1-2, to=1-1]
	\arrow["{\partial_0}"', shift right, from=1-3, to=1-2]
	\arrow["{\partial_1}", shift left, from=1-3, to=1-2]
	\arrow[shift right=2, from=1-4, to=1-3]
	\arrow[shift left=2, from=1-4, to=1-3]
	\arrow[from=1-4, to=1-3]
	\arrow[shift right=3, from=1-5, to=1-4]
	\arrow[shift left=3, from=1-5, to=1-4]
	\arrow[shift right, from=1-5, to=1-4]
	\arrow[shift left, from=1-5, to=1-4]
\end{tikzcd}\]
which induces a sequence of group homomorphisms
\[\begin{tikzcd}
	{\mathscr{F}(M)} & {\prod_{\alpha_0}\mathscr{F}(U_{\alpha_0})} & {\prod _{\alpha_0<\alpha_1}\mathscr{F}(U_{\alpha_0\alpha_1})} & {\prod_{\alpha_0<\alpha_1<\alpha_2}\mathscr{F}(U_{\alpha_0\alpha_1\alpha_2})} & \cdots
	\arrow["\mathtt{r}",from=1-1, to=1-2]
	\arrow[shift right, from=1-2, to=1-3]
	\arrow[shift left, from=1-2, to=1-3]
	\arrow[shift right=2, from=1-3, to=1-4]
	\arrow[shift left=2, from=1-3, to=1-4]
	\arrow[from=1-3, to=1-4]
	\arrow[shift right=3, from=1-4, to=1-5]
	\arrow[shift left=3, from=1-4, to=1-5]
	\arrow[shift right, from=1-4, to=1-5]
	\arrow[shift left, from=1-4, to=1-5]
\end{tikzcd}\]
where $\mathtt{r}$ is the restriction map. The sequence leads to the \textit{\v{C}ech complex of the cover $\mathfrak{U}$ with values in $\mathscr{F}$}, denoted by  $(\cech{\bullet}{\mathfrak{U}}{\mathscr{F}},\delta)$, which consists of the elements 
\[\cech{j}{\mathfrak{U}}{\mathscr{F}}=\prod_{\alpha_0<\ldots<\alpha_j} \mathscr{F}(U_{\alpha_0\ldots\alpha_j})\,,\]
for $j=0, 1, 2, \ldots\,,$ and the differential $\delta$ defined when acting on $\eta\in \cech{j}{\mathfrak{U}}{\mathscr{F}}$ to be
\[\left(\delta\eta\right)_{\alpha_0\ldots\alpha_{j+1}}=\sum_{i=0}^{j+1}(-1)^i\eta_{\alpha_0\ldots \hat\alpha_i\ldots \alpha_{j+1}}\,.\]
The cohomology induced by this cochain complex is called the \textit{\v{C}ech cohomology of the cover $\mathfrak{U}$ with values in $\mathscr{F}$} and  denoted by $\check{H}^\bullet(\mathfrak{U},\mathscr{F})$. The collection $\{\check{H}^\bullet(\mathfrak{U},\mathscr{F})\}_\mathfrak{U}$ forms a direct system of groups. Its direct limit is called the \textit{\v{C}ech cohomology of $M$ with values in $\mathscr{F}$} and denoted by $\check{H}^\bullet(M,\mathscr{F})$. In particular, $\check{H}^\bullet(M,\R)$ is the \v{C}ech cohomology of $M$ with values in the constant presheaf $\R$.

Each presheaf of differential forms $\Omega^k$ gives rise to a \v{C}ech complex. Moreover, the de Rham differential $d:\Omega^k\to \Omega^{k+1}$ defines a chain map, i.e. $d\delta=\delta d$. Thus, the elements 
\[K^{j,k}=\cech{j}{\mathfrak{U}}{\Omega^k}=\prod_{\alpha_0<\ldots <\alpha_j}\Omega^k(U_{\alpha_0\ldots \alpha_j})\,,\]
equipped with the horizontal differential $\delta:K^{j,k}\to K^{j+1,k}$ and the vertical differential $d:K^{j,k}\to K^{j,k+1}$ form the double complex $(K^{j,k}, \,\delta, (-1)^jd)$ called the \v{C}ech-de Rham double complex.  The total differential of this double complex is  
\begin{align*}
D:= D'+D''  \quad \text{with}~ D' = \delta~\text{and}~D''=(-1)^jd\:~\text{acting on}~K^{j,k}\,,
\end{align*} 
where the $(-1)^j$ factor is needed so that $D^2 = D'D''+D''D' =0$.  In the following, we will denote elements in $K^{j,k}$ with two subscripts, i.e. $\eta_{j,k}\in K^{j,k} =\cech{j}{\mathfrak{U}}{\Omega^k}$.

Each horizontal sequence when augmented by $\Omega^k(M)$,
\begin{equation}
    \begin{tikzcd}\label{EqGenMV}
	0 & {\Omega^k(M)} & {\prod_{\alpha_0}\Omega^k(U_{\alpha_0})} & {\prod _{\alpha_0<\alpha_1}\Omega^k(U_{\alpha_0\alpha_1})} & \cdots
	\arrow[from=1-1, to=1-2]
	\arrow["\mathtt{r}",from=1-2, to=1-3]
	\arrow["\delta", from=1-3, to=1-4]
	\arrow["\delta",from=1-4, to=1-5]
\end{tikzcd}
\end{equation}
is exact by the Mayer-Vietoris argument. Thus, the spectral sequence of $K$ starting with the horizontal direction degenerates at the second page and the cohomology of the total complex $H^\bullet_D(K)$ is isomorphic to the de Rham cohomology $H^\bullet(M)$.

On the other hand, assuming $\mathfrak{U}$ is a good cover, we can conclude by the Poincar\'e Lemma that the spectral sequence of $K$ starting with the vertical direction degenerates at the second page and also that the cohomology of the total complex $H^\bullet_D(K)$ is isomorphic to $\check{H}^\bullet(M,\R)$. This leads to the well-known result, $H^\bullet(M)\cong \check{H}^\bullet(M,\R)$.

In our consideration of the mapping cone, a global $d$-closed form $\psi\in\Om^\ell(M)$, representing an element of the de Rham cohomology class $[\psi] \in H^\ell(M)$, plays a central role.  By the isomorphism with \v{C}ech cohomology, this implies a map from $[\psi]\to [\bar\psi]\in \check{H}^\ell(M,\R)$.  In fact, we have a  stronger statement. 
\begin{lemma}\label{psids}
For a good cover $\mathfrak{U}$ of $M$, let $\psi\in \Om^\ell(M)$ be $d$-closed and define $D=\delta + (-1)^j d$ acting on $\cech{j}{\mathfrak{U}}{\Omega^k}$.  There exist elements $\{\psi_{0,\ell}\,, \psi_{1,\ell-1}\,, \ldots\,, \psi_{\ell,0}\}$ for $\psi_{j,k}\in \cech{j}{\mathfrak{U}}{\Omega^k}$ that are cohomologically equivalent in $H^\ell_D(K)$, i.e.
\begin{align}\label{psidequiv}
[\psi_{0,\ell}]_D=[\psi_{1,\ell-1}]_D=\ldots=[\psi_{\ell,0}]_D  \in H^\ell_D(\cech{*}{\mathfrak{U}}{\Omega^*})\,,
\end{align}
where $\psi_{0,\ell} = \mathtt{r}(\psi) \in \cech{0}{\mathfrak{U}}{\Omega^\ell}$ for $\mathtt{r}: \Om^{\ell}(M) \to \prod_{\alpha_0}\Omega^\ell(U_{\alpha_0})$ being the restriction map and there exists a $\delta$-closed element $\bar\psi\in \cech{\ell}{\mathfrak{U}}{\R}$ such that $\iota(\bar\psi)=\psi_{\ell,0}$ for the inclusion map $\iota: \cech{\ell}{\mathfrak{U}}{\mathbb{R}} \to \cech{\ell}{\mathfrak{U}}{\Omega^0}$.
\end{lemma}

\begin{proof}
The $\ell=0$ case trivially holds, and hence, we can assume $\ell\geq 1$ in the following.  Starting with any arbitrary $d$-closed form $\psi\in\Omega^\ell(M)$, let $\mathtt{r}(\psi)=\psi_{0,\ell}\in\cech{0}{\mathfrak{U}}{\Omega^\ell}$ be the restriction.  Then, $\delta\psi_{0,\ell}=\delta \mathtt{r}\psi=0$ and $d\psi_{0,\ell}=\mathtt{r}d \psi=0$, implying $D\psi_{0,\ell}=0$ and $[\psi_{0,\ell}]\in H^\ell_D(K)$.

Now, since $\psi_{0,\ell}$ is $d$-closed, by the Poincar\'e lemma, we can write $\psi_{0,\ell}=-d\psi_{0,\ell-1}$ for some $\psi_{0,\ell-1}\in\cech{0}{\mathfrak{U}}{\Omega^{\ell-1}}$.  Define $\psi_{1,\ell-1}:=\delta\psi_{0,\ell-1}$.   Clearly,
\begin{align*}
\delta \psi_{1,\ell-1} &= \delta^2 \psi_{0,\ell-1} =0 \\
d \psi_{1,\ell-1} &= d\delta \psi_{0,\ell-1} = \delta d \psi_{0,\ell-1} =-\delta \psi_{0,\ell} =0
\end{align*}
which imply $D \psi_{1,\ell-1} =0$. Moreover, comparing $\psi_{1,\ell-1}$ with $\psi_{0,\ell}$, we have 
\begin{align*}
\psi_{1,\ell-1}-\psi_{0,\ell}= \delta \psi_{0,\ell-1}+d\psi_{0,\ell-1}= D\psi_{0,\ell-1}\,,
\end{align*}
implying $[\psi_{1,\ell-1}]=[\psi_{0,\ell}]\in H_D^\ell(K)$.

We can now iterate this procedure.  Generally, we shall define $\psi_{j+1,\ell-j-1}$ from $\psi_{j,\ell-j}$, for each $j=0, 1, \ldots, \ell-1$.  Since $d \psi_{j,\ell-j} =0$, we can find at each step a $\psi_{j,\ell-j-1}\in\cech{j}{\mathfrak{U}}{\Omega^{\ell-j-1}}$ such that  $\psi_{j,\ell-j} = (-1)^{j+1} d \psi_{j,\ell-j-1}$.  This then gives the recursive definition:
\begin{align}\label{descentdef}
\psi_{j+1,\ell-j-1}:=\delta\psi_{j,\ell-j-1}\,, \quad \text{such~that~}\quad d \psi_{j,\ell-j-1}= (-1)^{j+1} \psi_{j,\ell-j}\,,
\end{align}
for $j=0, 1, \ldots, \ell-1$.
Similar to the $j=0$ case above, it is straightforward to check that $D  \psi_{j+1,\ell-j-1} =0$, and also
\begin{align*}
\psi_{j+1,\ell-j-1} - \psi_{j,\ell-j} = \delta\psi_{j,\ell-j-1} +(-1)^j d \psi_{j,\ell-j-1} = D \psi_{j,\ell-j-1}\,,
\end{align*}
implying $[\psi_{j+1,\ell-j-1}]=[\psi_{j,\ell-j}]\in H_D^\ell(K)$.  This establishes the existence of elements and equivalence of cohomology class in \eqref{psidequiv}.

Lastly, for $\psi_{\ell,0}\in \cech{\ell}{\mathfrak{U}}{\Omega^0}$ as defined from the procedure above, since $d\psi_{\ell,0}=0$, $\psi_{\ell,0}$ must be a constant over each $U_{\alpha_0\ldots\alpha_\ell}$.  It therefore defines a $\bar\psi\in \cech{\ell}{\mathfrak{U}}{\R}$ such that the inclusion $\iota(\bar\psi)=\psi_{\ell,0}$.  Additionally, since $\delta\bar\psi=0$ which means $[\bar\psi]\in \check{H}^\ell(\mathfrak{U},\R)$, the isomorphism $H^\ell(M) \to \check{H}^\ell(\mathfrak{U},\R)$ is precisely given by the map $[\psi]\mapsto [\bar\psi]$.
\end{proof}

Finally, let us recall there is a product structure on the \v{C}ech-de Rham complex: 
\begin{align*}
\smile~:\,\cech{j}{\mathfrak{U}}{\Omega^k}\otimes\cech{p}{\mathfrak{U}}{\Omega^q}\longrightarrow \cech{j+p}{\mathfrak{U}}{\Omega^{k+q}}
\end{align*}
where for $\beta \in \cech{j}{\mathfrak{U}}{\Omega^k}$ and $\gamma\in \cech{p}{\mathfrak{U}}{\Omega^q}$, 
\begin{align*}
(\beta\smile \gamma)(U_{\alpha_0\ldots \alpha_{j+p}})=(-1)^{kp}\beta(U_{\alpha_0\ldots \alpha_j})\wedge\gamma(U_{\alpha_j\ldots \alpha_{j+p}})
\end{align*}
where both forms on the right-hand-side are restricted to $U_{\alpha_0\ldots \alpha_{j+p}}$ and $\alpha_0<\ldots<\alpha_{j+p}$.  Importantly,  the product satisfies the Leibniz product rules with respect to all three differential operators: $D'=\delta$, $D''$, and $D$.  Specifically, 
\begin{align*}
    \delta(\beta\smile \gamma) &=\delta\beta\smile\gamma+(-1)^{\deg \beta} \beta\smile \delta\gamma\\
    D''(\beta\smile \gamma) &=D''\beta\smile\gamma+(-1)^{\deg \beta} \beta\smile D''\gamma\\
    D(\beta\smile \gamma) &=D\beta\smile\gamma+(-1)^{\deg \beta} \beta\smile D\gamma
\end{align*}
where $\deg \beta = j+k$ represents the total degree of $\beta\in \cech{j}{\mathfrak{U}}{\Omega^k}$. This induces a product structure on each page of the corresponding spectral sequence satisfying
\[d_{\rr}[\beta\smile \gamma]=d_\rr[\beta]\smile [\gamma]+(-1)^{\deg \beta}[\beta]\smile d_{\rr}[\gamma]\,.\]

\subsubsection{First Cone \v{C}ech-de Rham Double Complex}\label{FirstConeCechDeRham}
In this subsection, we define a first cone version of the \v{C}ech-de Rham double complex.

Consider how to construct a mapping cone of the \v{C}ech-de Rham double complex with respect to $\psi\in \Om^\ell(M)$, a specified closed form on $M$. Perhaps the simplest thing to do is to replace the de Rham forms of the double complex with mapping cone forms in the following way:  
\begin{align*}
K^{j,k}=\cech{j}{\mathfrak{U}}{\Omega^k}=\!\!\!\!\prod_{\alpha_0<\ldots <\alpha_j}\!\!\!\Omega^k(U_{\alpha_0\ldots \alpha_j})\quad \longrightarrow\quad  
\CK^{j,k}:=\cech{j}{\mathfrak{U}}{\mathcal{C}^k}=\!\!\!\!\prod_{\alpha_0<\ldots<\alpha_j}\!\!\!\cone{k}{}{U_{\alpha_0\ldots\alpha_j}, \psi_{\alpha_0\ldots\alpha_j}}\,,
\end{align*}
where the notation $\psi_{\alpha_0\ldots\alpha_j}:=\psi|_{U_{\alpha_0\ldots\alpha_j}}$ is the restriction of $\psi$ to the open set $U_{\alpha_0\ldots\alpha_j}$.  

To see that this makes sense, we note first that the cone form space, $\coneF{*}{}{U}{\psi_U}=\Omega^*(U)\oplus \Omega^{*-\ell+1}(U)$, constitute a presheaf on $M$ just like for $\Om^*(U)$.  Here, the restriction $\coneF{k}{}{U}{\psi_U}\to \coneF{k}{}{V}{\psi_V}$ for $V\subset U$ is given by the cone pullback map $\iota_{VU}^*$ of the inclusion map $\iota_{VU}:V\hookrightarrow U$.  To simplify notation, we will often below write $\cone{k}{}{U}$ for $\coneF{k}{}{U}{\psi_U}$, with the closed form $\psi_U$ implied.  

We note also that the  exactness of (\ref{EqGenMV}) implies the exactness of
\begin{equation}\label{EqGenConeMV}
\begin{tikzcd}
	0 & {\cone{k}{}{M}} & {\prod_{\alpha_0}\cone{k}{}{U_{\alpha_0}}} & {\prod _{\alpha_0<\alpha_1}\cone{k}{}{U_{\alpha_0\alpha_1}}} & \cdots
	\arrow[from=1-1, to=1-2]
	\arrow["\mathtt{r}",from=1-2, to=1-3]
	\arrow["\delta", from=1-3, to=1-4]
	\arrow["\delta",from=1-4, to=1-5]
\end{tikzcd}\end{equation}
Now the cone differential $d_{\mathcal{C}}$ acts on each $\cone{k}{}{U_{\alpha_0\ldots\alpha_j}}$, and hence, it has an implied action on each $\cech{j}{\mathfrak{U}}{\mathcal{C}^k}=\prod_{\alpha_0<\ldots<\alpha_j}\cone{k}{}{U_{\alpha_0\ldots\alpha_j}}$ which we will also denote by $d_{\mathcal{C}}$.   
Since $d_{\mathcal{C}}$ commutes with restriction maps, it must also commute with $\delta$.  This gives us all the ingredients to define a mapping cone double complex.

\begin{definition}
On $(M, \psi)$, with $\psi\in\Omega^\ell(M)$ being a closed form, 
we define the  \textit{cone \v{C}ech-de Rham double complex with respect to $(\psi, d)$} to be $(\CK^{j,k}(\psi, d), \delta, \dC)$, where

\begin{align*}
\CK^{j,k}(\psi, d):=\cech{j}{\mathfrak{U}}{\mathcal{C}^k}=\prod_{\alpha_0<\ldots<\alpha_j}\cone{k}{}{U_{\alpha_0\ldots\alpha_j}, \psi_{\alpha_0\ldots\alpha_j}}=\prod_{\alpha_0<\ldots<\alpha_j}\Omega^k(U_{\alpha_0\ldots\alpha_j})\oplus \Omega^{k-\ell+1}(U_{\alpha_0\ldots\alpha_j})
\end{align*}
and the total differential is given by $D_{\mathcal{C}}:=\delta+(-1)^jd_{\mathcal{C}}$.
\end{definition}
 
Each element of $\cech{j}{\mathfrak{U}}{\mathcal{C}^k}$ can be represented by a collection of $A_{{\alpha_0\ldots\alpha_j}, k}+\theta_{\alpha_0\ldots\alpha_j}B_{{\alpha_0\ldots\alpha_j}, k_\ell}$ where $d\,\theta_{\alpha_0\ldots\alpha_j}=\psi_{\alpha_0\ldots\alpha_j}$. When the context is clear, we will drop most subscripts and simply write  $A_{j,k}+ \theta B_{j,k_\ell}$ to denote $A_{{\alpha_0\ldots\alpha_j}, k}+\theta_{\alpha_0\ldots\alpha_j}B_{{\alpha_0\ldots\alpha_j}, k_\ell}\,$.

The double complex $\CK(\psi, d)$ gives rise to two spectral sequences converging to $H^\bullet_{D_{\mathcal{C}}}(\CK)$.  We denote the first spectral sequence by $\{E_{\mathcal{C},\rr}^{j,k}, d_{\mathcal{C},\rr}\}$ where 
\[d_{\mathcal{C},\rr}: E_{\mathcal{C},\rr}^{j,k}\to E_{\mathcal{C},\rr}^{j+\rr,k-\rr+1}\,,\]
and the second spectral sequence, labelled with a prime, by $\{E'^{j,k}_{\mathcal{C},\rr}, d'_{\mathcal{C},\rr} \}$ where
\[d'_{\mathcal{C},\rr}: E'^{j,k}_{\mathcal{C},\rr}\to E'^{j-\rr+1,k+\rr}_{\mathcal{C},\rr}\,.\]

For the second spectral sequence, the exactness of $\delta$ implies
\[E'^{j,k}_{\mathcal{C},1}=\begin{cases}
    \cone{k}{}{M} & j=0\\
    0 & \text{otherwise}\,.
\end{cases}\]
It then follows that for all $\rr\geq 2$,
\[E'^{j,k}_{\mathcal{C},\rr}=\begin{cases}
    \conecoh{k}{}{M} & j=0\\
    0 & \text{otherwise}\,.
\end{cases}\]
Hence, its limit is $H^\bullet_{D_{\mathcal{C}}}(\CK)\cong \conecoh{\bullet}{}{M}$. 

The first spectral sequence must also have the same limit, i.e. converges to $\conecoh{\bullet}{}{M}$.

\begin{proposition}
Let $M$ be connected and $\mathfrak{U}$ be a good cover of $M$. For the cone \v{C}ech-de Rham double complex, $(\CK^{j,k}(\psi, d), \delta, \dC)$, the spectral sequence $\{E_{\mathcal{C},\rr}^{j,k}, d_{\mathcal{C},\rr}\}$ where 
\[d_{\mathcal{C},\rr}: E_{\mathcal{C},\rr}^{j,k}\to E_{\mathcal{C},\rr}^{j+\rr,k-\rr+1}\,,\]
converges to $H^\bullet_{D_{\mathcal{C}}}(\CK)\cong \conecoh{\bullet}{}{M}$.
\end{proposition}

\begin{proof}
The computation differs whether $\ell =1$ or $\ell \geq 2$.   

We consider first the case $\ell\geq 2$.  It follows from \eqref{hconeU2} that the first page of the first spectral sequence is
\[
E^{j,k}_{\mathcal{C},1}=\begin{cases}
    \cech{j}{\mathfrak{U}}{H^0\mathcal{C}}\cong\cech{j}{\mathfrak{U}}{\R} & k=0\\
    \cech{j}{\mathfrak{U}}{H^{\ell-1}\mathcal{C}}\cong\cech{j}{\mathfrak{U}}{\R} & k=\ell-1\\
    0 & \text{otherwise}
\end{cases}\\
\]
where $\R$ denotes the constant presheaf with value $\R$ over $M$. Note that $H\mathcal{C}^0$ and $H\mathcal{C}^{\ell-1}$ are locally constant on $\mathfrak{U}$ with value in $\R$. In order to conclude that $\cech{j}{\mathfrak{U}}{H^0\mathcal{C}}\cong\cech{j}{\mathfrak{U}}{H^{\ell-1}\mathcal{C}}\cong\cech{j}{\mathfrak{U}}{\R}$, we need to check that they are in fact constant. Since $\ell\geq 2$, the presheaf $\mathcal{C}^0$ is just the presheaf of smooth functions $\Omega^0$. $H^0\mathcal{C}$ is then the presheaf of locally constant real-valued functions, which on a good cover, is a constant presheaf. 
Now an element of $\conecoh{\ell-1}{}{U_{\alpha_0\ldots\alpha_j}}$ can be described as a constant multiple of $\lambda_{\alpha_0\ldots\alpha_j}+\theta_{\alpha_0\ldots\alpha_j}$ where $\lambda_{\alpha_0\ldots\alpha_j}$ is an $(\ell-1)$-form on $U_{\alpha_0\ldots\alpha_j}$ such that $d\lambda_{\alpha_0\ldots\alpha_j}=-\psi_{\alpha_0\ldots\alpha_j}$. Different choices of $\lambda_{\alpha_0\ldots\alpha_j}$ on the intersection varies by a $d$-exact form that is also $\dC$ exact.   Thus, we can represent an element of $H^{\ell-1}\mathcal{C}(U_{\alpha_0\ldots\alpha_j})$ as a constant in $\R$ and its restriction is the identity map on cohomology, making $H^{\ell-1}\mathcal{C}$ also a constant presheaf.

It is not hard to see that under this identification, the differential $d_{\mathcal{C},1}$ agrees with the \v{C}ech differential. Hence, the second page is
\[
E^{j,k}_{\mathcal{C},2}=\begin{cases}
    \check{H}^{j}(\mathfrak{U},\R)\cong H^j(M) & k=0,\ell-1\\
    0 & \text{otherwise}\,.
\end{cases}
\]

From above, the only non-trivial $d_{\mathcal{C},\rr}$ for $\rr\geq 2$ is $d_{\mathcal{C},\ell}: E_{\mathcal{C},\ell}^{j,\ell-1}\cong E_{\mathcal{C},2}^{j,\ell-1}\cong\check{H}^{j}(\mathfrak{U},\R)\to E_{\mathcal{C},\ell}^{j+\ell,0}\cong E_{\mathcal{C},2}^{j+\ell,0}\cong\check{H}^{j+\ell}(\mathfrak{U},\R)$. We claim that under the identification $\check{H}^{j}(\mathfrak{U},\R)\cong H^j(M)$, these maps are, up to signs, given by $[\beta]\mapsto [\psi\wedge \beta]$.

For the maps $d_{\mathcal{C},\ell}:E_{\mathcal{C},\ell}^{j,\ell-1}\cong \check{H}^{j}(\mathfrak{U},\R)\cong H^j(M)\to E_{\mathcal{C},\ell}^{j+\ell,0}\cong \check{H}^{j+\ell}(\mathfrak{U},\R)\cong H^{j+\ell}(M)$. 
Note that the $\ell$-th page is the same as the second page. The generator $[\mathbf{1}]$ of $E_{\mathcal{C},\ell}^{0,\ell-1}\cong \check{H}^0(\mathfrak{U},\R)\cong\R$ can be represented by $\mathbf{1}=\psi_{0,\ell-1}+\theta$.  This is because it follows from \eqref{descentdef} that $d(\psi_{0,\ell-1}+\theta)=d\psi_{0,\ell-1}+\psi_{0,\ell}=0$ and $\delta(\psi_{0,\ell-1}+\theta)=\psi_{1,\ell-1}=d\psi_{1,\ell-2}$ is $d$-exact. By the usual diagram chasing argument, $d_{\mathcal{C},\ell}[\psi_{0,\ell-1}+\theta]=[\delta \psi_{\ell-1,0}]=[\psi_{\ell,0}]\cong [\psi]_d\in H^{\ell}(M)$. Under the identification $d_{\mathcal{C},\ell}: H^0(M)\to H^{\ell}(M)$, we have $d_{\mathcal{C},\ell}[\mathbf{1}]\cong[\psi]_d$.

%%%%%%%%%%%%%%
Since a natural product does not necessarily exist on the cone complex in general, there is not a natural product structure on the cone \v{C}ech-de Rham double complex. However, we can define the following product $\smile:\cech{j}{\mathfrak{U}}{\mathcal{C}^k}\otimes\cech{p}{\mathfrak{U}}{\Omega^q}\to \cech{j+p}{\mathfrak{U}}{\mathcal{C}^{k+q}}$;
\[
\left(C\smile \beta\right)(U_{\alpha_0\ldots \alpha_{j+p}})=(-1)^{kp}C(U_{\alpha_0\ldots \alpha_j})\wedge\beta(U_{\alpha_j\ldots \alpha_{j+p}})\,.
\]
Again, we have
\[\begin{split}
    \delta(C\smile \beta) &=\delta C\smile\beta+(-1)^{\deg C} C\smile \delta\beta\\
    D_{\mathcal{C}}''(C\smile \beta) &=D_{\mathcal{C}}''C\smile\beta+(-1)^{\deg C} C\smile D''\beta\\
    D_{\mathcal{C}}(C\smile \beta) &=D_{\mathcal{C}}C\smile\beta+(-1)^{\deg C} C\smile D\beta
\end{split}
\]
where $D_{\mathcal{C}}''=(-1)^j d_{\mathcal{C}}$ on $\cech{j}{\mathfrak{U}}{\mathcal{C}^k}$ and $\deg C = j+k$. This induces $\smile:E^{j,k}_{\mathcal{C},\rr}\otimes E^{p,q}_\rr\to E^{j+p,k+q}_{\mathcal{C},\rr}$ satisfying
\[d_{\mathcal{C},\rr}[C\smile \beta]=d_{\mathcal{C},\rr}[C]\smile [\beta]+(-1)^{\deg C}[C]\smile d_\rr[\beta]\,.\]
%%%%%%%%%%%%%%%%%%%%%%%%%

For each $[\beta']\in E_{\mathcal{C},2}^{j,0}=E_2^{j,0}\cong H^j(M)$, the product $[\beta]:=[\mathbf{1}]\smile [\beta']$, where $\mathbf{1}=[\psi_{0,\ell-1}+\theta]\in E_{\mathcal{C},\ell}^{0,\ell-1}=E_{\mathcal{C},2}^{0,\ell-1}$, lies in $E_{\mathcal{C},2}^{j,\ell-1}\cong H^j(M)$. Such a map $[\beta']\mapsto [\beta]$ is injective and hence an isomorphism.

Now treating $[\mathbf{1}]\smile[\beta'] =[\beta]\in E_{\mathcal{C},2}^{j,\ell-1}=E_{\mathcal{C},\ell}^{j,\ell-1}$ with $[\beta']\in E_{\mathcal{C},2}^{j,0}=E_{\mathcal{C},\ell}^{j,0}$ and noting that $d_{\ell}[\beta']=0$, we have
\begin{align*}
d_{\mathcal{C},\ell}[\beta]= d_{\mathcal{C},\ell}[\mathbf{1}] \smile [\beta'] + (-1)^{\ell-1}[\mathbf{1}] \smile d_\ell[\beta']=[\psi_{\ell,0}]\smile [\beta']\,.
\end{align*}
Therefore, under the identification, $d_{\mathcal{C},\ell}$ represents the map $[\psi]\wedge:[\beta]_d\mapsto [\psi\wedge\beta]_d$. It follows that for $\rr\geq \ell+1$,
\[E^{j,k}_{\mathcal{C},\rr}=\begin{cases}
    \ker([\psi]\wedge:H^j(M)\to H^{j+\ell}(M)) & k=\ell-1\\
    \coker([\psi]\wedge:H^{j-\ell}(M)\to H^{j}(M)) & k=0\\
    0 & \text{otherwise}\,.
\end{cases}\]
Therefore,
\[\begin{split}
    \conecoh{n}{}{M}&\cong H^n_{D_{\mathcal{C}}}(\CK)\\
    &\cong E_{\mathcal{C},\infty}^{n-\ell+1,\ell-1}\oplus E_{\mathcal{C},\infty}^{n,0}\\
    &\cong \ker([\psi]\wedge:H^{n-\ell+1}(M)\to H^{n+1}(M))\oplus \coker([\psi]\wedge:H^{n-\ell}(M)\to H^{n}(M))\,.
\end{split}\]
Thus, we have rediscovered (\ref{coneformula}) using the spectral sequence and the
\v{C}ech cohomology. In fact, we may reconstruct the cone exact sequence from this spectral sequence.

From above, there is an exact sequence
\[\begin{tikzcd}
	0 & {\ker [\psi]\wedge} & {H^{n-\ell+1}(M)} && {H^{n+1}(M)} & {\coker [\psi]\wedge} & 0 \\
	& {E_{\mathcal{C},\infty}^{n-\ell+1,\ell-1}} & {E_{\mathcal{C},2}^{n-\ell+1,\ell-1}} && {E_{\mathcal{C},2}^{n+1,0}} & {E_{\mathcal{C},\infty}^{n+1,0}}
	\arrow[from=1-1, to=1-2]
	\arrow[from=1-2, to=1-3]
	\arrow["{\parallel}"{description}, draw=none, from=1-2, to=2-2]
	\arrow["{[\psi]\wedge}", from=1-3, to=1-5]
	\arrow["{\parallel}"{description}, draw=none, from=1-3, to=2-3]
	\arrow[from=1-5, to=1-6]
	\arrow["{\parallel}"{description}, draw=none, from=1-5, to=2-5]
	\arrow[from=1-6, to=1-7]
	\arrow["{\parallel}"{description}, draw=none, from=1-6, to=2-6]
\end{tikzcd}\]
and by the filtration structure of the total cohomology 
\[
E_{\mathcal{C},\infty}^{n,0}\underbrace{\subseteq\conecoh{n}{}{M}}_{E_{\mathcal{C},\infty}^{n-\ell+1,\ell-1}}\,,
\]
there is a short exact sequence
\[0\to E_{\mathcal{C},\infty}^{n,0}\to \conecoh{n}{}{M}\to E_{\mathcal{C},\infty}^{n-\ell+1,\ell-1}\to 0\,.\]
These exact sequences form a diagram:
\[\begin{tikzcd}
	{} \\
	& {\conecoh{n}{}{M}} &&&& 0 \\
	0 & {E_{\mathcal{C},\infty}^{n-\ell+1,\ell-1}} & {H^{n-\ell+1}(M)} && {H^{n+1}(M)} & {E_{\mathcal{C},\infty}^{n+1,0}} & 0 \\
	& 0 &&&& {\conecoh{n+1}{}{M}} \\
	&&&&&& {}
	\arrow[dashed, from=1-1, to=2-2]
	\arrow[from=2-2, to=3-2]
	\arrow[dashed, from=2-2, to=3-3]
	\arrow[from=2-6, to=3-6]
	\arrow[from=3-1, to=3-2]
	\arrow[from=3-2, to=3-3]
	\arrow[from=3-2, to=4-2]
	\arrow["{[\psi]\wedge}", from=3-3, to=3-5]
	\arrow[from=3-5, to=3-6]
	\arrow[dashed, from=3-5, to=4-6]
	\arrow[from=3-6, to=3-7]
	\arrow[from=3-6, to=4-6]
	\arrow[dashed, from=4-6, to=5-7]
\end{tikzcd}\]
By cutting the corners (see Lemma \ref{PropCutCorner}), we obtain a long exact sequence
\[\cdots\to H^n(M)\to \conecoh{n}{}{M}\to H^{n-\ell+1}(M)\xrightarrow{[\psi]\wedge} H^{n+1}(M)\to \conecoh{n+1}{}{M}\to\cdots\]
which is exactly the cone exact sequence.

We now turn to the $\ell=1$ case. It follows from \eqref{hconeU1} that 
\begin{align}\label{ECell1}
E^{j,k}_{\mathcal{C},1}=\begin{cases}
    \cech{j}{\mathfrak{U}}{H^0\mathcal{C}}\cong\cech{j}{\mathfrak{U}}{\R^2}\cong\cech{j}{\mathfrak{U}}{\R}\oplus \cech{j}{\mathfrak{U}}{\R} & k=0\\
    0 & \text{otherwise}\,.
\end{cases}
\end{align}
Here, $H^0\mathcal{C}$ is a rank-two, locally constant sheaf and the isomorphisms are vector space isomorphisms.    

To consider $\cech{j}{\mathfrak{U}}{H^{0}\mathcal{C}}$ in more detail, we note that an element of $\conecoh{0}{}{U_{\alpha_0\ldots\alpha_j}}$ can be represented as  
\[a+ \left(\psi_{0,0}+\theta\right) \smile b \]
where $a,b\in \cech{j}{\mathfrak{U}}{\R}$ are constants in $U_{\alpha_0\ldots\alpha_j}$ and $\psi_{0,0} \in \cech{0}{\mathfrak{U}}{\Om^0}$ satisfies $d\psi_{0,0} = -\psi_{0,1}$ and $\delta \psi_{0,0} = \psi_{1,0}$ from \eqref{descentdef}.   
It is also clear from \eqref{ECell1} that $d_{\mathcal{C},1}$, which is the differential $\delta$ acting on $E_{\mathcal{C},1}^{j,k}$, is the only non-trivial $d_{\mathcal{C},\rr}$. %Although $E_1^{j,k}$ is the direct sum of two copies of $\cech{j}{\mathfrak{U}}{\R}$, the differential $d_{\mathcal{C},1}$ is not the direct sum of the \v{C}ech differential, but instead, it is the cone differential of the \v{C}ech complex. 
Applying $\delta$ to elements in $\cech{j}{\mathfrak{U}}{H^{0}\mathcal{C}}$, we find
\begin{align*}
\delta\left(a+ \left(\psi_{0,0}+ \theta\right)\smile b\right)
=\delta a+ \left(\delta\psi_{0,0} \smile b\right) + \left(\psi_{0,0}+\theta\right)\smile  \delta b 
= \left(\delta a + \psi_{1,0} \smile b\right) + \left(\psi_{0,0}+\theta\right) \smile \delta b
\end{align*}
Under the identification $\cech{j}{\mathfrak{U}}{H^0\mathcal{C}}
%\cong\cech{j}{\mathfrak{U}}{\R^2}
\cong\cech{j}{\mathfrak{U}}{\R}\oplus \cech{j}{\mathfrak{U}}{\R}$, this agrees with the $\bar\psi$-cone differential of the \v{C}ech complex $a+\theta b\mapsto \delta a+\bar\psi\smile b +\theta \delta b$.

Since $\Omega^\bullet(M)$ and $\cech{\bullet}{\mathfrak{U}}{\R}$ are quasi-isomorphic under the map $\eta\mapsto\overline{\eta}$, it can be shown by a statement similar to Proposition \ref{cdgaf} that their respective cone complexes are also quasi-isomorphic. Thus, the second page of the spectral sequence is
\begin{align*}
E^{j,k}_{\mathcal{C},2}&=\begin{cases}
    \conecoh{j}{}{M} & k=0\\
    0 & \text{otherwise}\,.
\end{cases}
\end{align*}
With $d_{\mathcal{C},\rr}$ all trivial for $\rr\geq 2$, we can conclude that the first spectral sequence converges to $\conecoh{\bullet}{}{M}$ which agrees with the limit of the second spectral sequence.
\end{proof}

%%%%%%%%%%%%%%%%%%%%%%%%%%%%%%%%%%
\subsubsection{Second Cone \v{C}ech-de Rham Double Complex}\label{SecondConeCechDeRham}
Throughout this subsection, we will assume that $\mathfrak{U}$ is a countable good cover of a smooth, connected manifold $M$.

The first cone \v{C}ech-de Rham double complex $(\CK^{j,k}(\psi, d)=\cech{j}{\mathfrak{U}}{\mathcal{C}^k}, \delta, \dC)$ %$(\cech{j}{\mathfrak{U}}{\mathcal{C}^k},d_{\mathcal{C}},\delta)$ 
is constructed by taking the mapping cone of the de Rham portion of the \v{C}ech-de Rham double complex. 
Visually, we shift the original double complex in the vertical direction and then direct sum it with the original double complex. Algebraically, there should not be any inherent difference from shifting the double complex horizontally.  
This suggests considering the cone pair
\begin{align*}
\cone{j}{}{\mathfrak{U},\Omega^k}:=\cech{j}{\mathfrak{U}}{\Omega^k}\oplus\cech{j-\ell+1}{\mathfrak{U}}{\Omega^{k}}\,.
\end{align*}
On this cone space, we define the cone differential $\delta_{\mathcal{C}}$ as follows.  We utilize an element $\bar\psi\in \cech{\ell}{\mathfrak{U}}{\R}$ which as explained in Lemma \ref{psids} is cohomologous to the closed form $\psi\in \Om^\ell(M)$, i.e. $[\psi]=[\bar\psi] \in H^\ell_D(\cech{*}{\mathfrak{U}}{\Omega^*})$.  
By inclusion, we also treat $\bar\psi$ as an element in $\cech{\ell}{\mathfrak{U}}{\Omega^0}$.  This defines the map
\begin{align*}
    \bar\psi\smile:\cech{j}{\mathfrak{U}}{\Omega^k}&\to \cech{j+\ell}{\mathfrak{U}}{\Omega^k}\\
    \beta\quad&\mapsto \quad \bar\psi\smile\beta
\end{align*}
for all $k\geq 0$. Then, writing $A_{j,k}+\ctheta B_{j_\ell,k}\in \cone{j}{}{\mathfrak{U},\Omega^k}$ where $\ctheta$ is a formal $(\ell-1,0)$-form that is $d$-closed and has the property  $\delta_{\mathcal{C}}\ctheta=\bar\psi$, we define $\delta_{\mathcal{C}}:\cone{j}{}{\mathfrak{U},\Omega^k}\to \cone{j+1}{}{\mathfrak{U},\Omega^{k}}$ by
\begin{align*}
\delta_{\mathcal{C}}(A_{j,k}+\ctheta B_{j_\ell,k}):= \delta A_{j,k}+\bar\psi\smile B_{j_\ell,k}+(-1)^{\ell-1}\ctheta \delta B_{j_\ell,k},
\end{align*}
Now, the exterior derivative $d:\cone{j}{}{\mathfrak{U},\Omega^k}\to \cone{j}{}{\mathfrak{U},\Omega^{k+1}}$ acts just as the direct sum of the de Rham differential on each open neighborhood, i.e.
\[d(A_{j,k}+\ctheta B_{j_\ell,k})=d A_{j,k}+\ctheta d B_{j_\ell,k}.\]
Hence, we have that
\[\begin{split}
    d\delta_{\mathcal{C}}(A_{j,k}+\ctheta B_{j_\ell,k}) &=d(\delta A_{j,k}+\bar\psi\smile B_{j_\ell,k}+(-1)^{\ell-1}\ctheta \delta B_{j_\ell,k})\\
    &=\delta dA_{j,k}+\bar\psi\smile d B_{j_\ell,k}+(-1)^{\ell-1}\ctheta \delta d B_{j_\ell,k}\\
    &=\delta_{\mathcal{C}} d(A_{j,k} + \ctheta B_{j_\ell,k})
\end{split}\]
Therefore, $\CKb^{j,k}:=\cone{j}{}{\mathfrak{U},\Omega^k}$ with the differential pair $(\delta_{\mathcal{C}}, d)$ forms a double complex with total differential which we shall denote by $D_{\CC}=\delta_{\mathcal{C}}+(-1)^j d$. 

\begin{definition}
On $(M, \psi)$, with $\psi\in\Omega^\ell(M)$ being a closed form, let $\bar\psi\in \cech{\ell}{\mathfrak{U}}{\R}$ be such that under the isomorphism $H^\ell(M) \cong \check{H}^\ell(M, \mathbb{R})$, $[\psi]\mapsto [\bar\psi]$.  We define the  \textit{cone \v{C}ech-de Rham double complex with respect to $(\bar\psi, \delta)$} to be $(\CKb^{j,k}, \delta_{\mathcal{C}},(-1)^jd)$, where
\begin{align*}
\CK^{j,k}(\bar\psi, \delta):=\cone{j}{}{\mathfrak{U},\Omega^k}=\cech{j}{\mathfrak{U}}{\Omega^k}\oplus\cech{j-\ell+1}{\mathfrak{U}}{\Omega^{k}}
\end{align*}
and the total differential is given by $D_{\CC}:=\delta_{\mathcal{C}}+(-1)^jd$.
\end{definition}

\begin{rem}
We note that given a closed form $\psi$, the choice $\bar\psi$ is not unique. However, as will be shown below, the choice of $\bar\psi$ does not affect the resulting cohomology. 
\end{rem}

Note that we may include $\cone{j}{}{\mathfrak{U},\R}$ into $\cone{j}{}{\mathfrak{U},\Omega^0}$ through the direct sum of $\iota: \cech{j}{\mathfrak{U}}{\R}\to \cech{j}{\mathfrak{U}}{\Omega^0}$. We also denote it by $\iota$.

Analogous to (\ref{coneformula}), we have that 
\[\begin{split}
   \conecoh{j}{}{\mathfrak{U},\Omega^k}\cong \ker &([\psi_{\ell,0}]_{\delta}\smile:\check{H}_\delta^{j-\ell+1}(\mathfrak{U},\Omega^k)\to \check{H}_\delta^{j+1}(\mathfrak{U},\Omega^k))\\
    &\oplus \operatorname{coker}([\psi_{\ell,0}]_{\delta}\smile:\check{H}_\delta^{j-\ell}(\mathfrak{U},\Omega^k)\to \check{H}_\delta^j(\mathfrak{U},\Omega^k))\,.
\end{split}
\]
Since the sequence (\ref{EqGenMV}) is exact, the only non-trivial $\check{H}_\delta^j(\mathfrak{U},\Omega^k)$ is $\check{H}_\delta^0(\mathfrak{U},\Omega^k)\cong \Omega^k(M)$. Since we only consider $\ell\geq 1$, we have that $[\psi_{\ell,0}]_{\delta}=0\in \check{H}_\delta^\ell(\mathfrak{U},\Omega^0)$. The above formula implies that for $\ell=1$,
\[\conecoh{j}{}{\mathfrak{U},\Omega^k}\cong \begin{cases}
    \Omega^k(M)\oplus \Omega^k(M) & j=0\\
    0 & \text{otherwise}\, ,
\end{cases}\]
and for $\ell\geq 2$,
\[\conecoh{j}{}{\mathfrak{U},\Omega^k}\cong \begin{cases}
    \Omega^k(M) & j=0, \ell-1\\
    0 & \text{otherwise}\, .
\end{cases}\]

The double complex $\CK(\bar\psi, \delta)$ gives rise to two spectral sequences converging to the cohomology of the total complex $H^\bullet_{D_{\CC}}(\CK)$.  We denote the first spectral sequence by $\{E_{{\CC},\rr}^{j,k}, d_{{\CC},\rr}\}$ where 
\[d_{\CC,\rr}: E_{\CC,\rr}^{j,k}\to E_{\CC,\rr}^{j+\rr,k-\rr+1}\,,\]
and the second spectral sequence (labelled with an additional prime) by $\{E'^{j,k}_{\CC,\rr}, d'_{\CC,\rr} \}$ where
\[d'_{\CC,\rr}: E'^{j,k}_{\CC,\rr}\to E'^{j-\rr+1,k+\rr}_{\CC,\rr}\,.\]
Similar to the previous version, we want to show that these spectral sequences converge to the cone cohomology $\conecoh{\bullet}{}{M, \psi}$.

The exactness of
\[0\to \cech{j}{\mathfrak{U}}{\R}\xrightarrow{\iota} \cech{j}{\mathfrak{U}}{\Omega^0}\xrightarrow{d} \cech{j}{\mathfrak{U}}{\Omega^1}\xrightarrow{d} \cech{j}{\mathfrak{U}}{\Omega^2}\to\cdots\]
implies the exactness of
\[0\to \cone{j}{}{\mathfrak{U},\R}\xrightarrow{\iota} \cone{j}{}{\mathfrak{U},\Omega^0}\xrightarrow{d} \cone{j}{}{\mathfrak{U},\Omega^1}\xrightarrow{d} \cone{j}{}{\mathfrak{U},\Omega^2}\to\cdots\,.\]
Thus, the first page of the first spectral sequence is
\[E^{j,k}_{\CC,1}=\begin{cases}
    \cone{j}{}{\mathfrak{U},\R} & k=0\\
    0 & \text{otherwise}\,.
\end{cases}\]
It then follows that for all $\rr\geq 2$,
\[E^{j,k}_{\CC,\rr}=\begin{cases}
    \conecoh{j}{}{\mathfrak{U},\R}\cong\conecoh{j}{}{M, \psi} & k=0\\
    0 & \text{otherwise}\,,
\end{cases}\]
where the isomorphism can be shown by using a statement similar to Proposition \ref{cdgaf} and the fact that $\Omega^\bullet(M)$ and $\cech{\bullet}{\mathfrak{U}}{\R}$ are quasi-isomorphic. Hence, its limit is $H^\bullet_{D_{\CC}}(\CK)\cong \conecoh{\bullet}{}{M, \psi}$.

Consider now the second spectral sequence. We first assume $\ell\geq 2$. In this case, the first two pages of the second spectral sequence are
\[\begin{split}
    E'^{j,k}_{\CC,1}&\cong\begin{cases}
    \Omega^k(M) & j=0,\ell-1\\
    0 & \text{otherwise}\,,
\end{cases}\\
E'^{j,k}_{\CC,2}&\cong\begin{cases}
    H^k(M) & j=0,\ell-1\\
    0 & \text{otherwise}\,.
\end{cases}
\end{split}\]
For $\rr\geq 2$, the only non-trivial $d_{\CC,\rr}'$ is 
\[d'_{\CC,\ell}:E'^{\ell-1,k}_{\CC,\ell}\cong H^k(M)\to E'^{0,k+\ell}_{\CC,\ell}\cong H^{k+\ell}(M)\, .\]
We shall show that under the identifications, this differential is $[\psi]\wedge$.

Although there is no natural product structure on this double complex, we can still define $\cone{j}{}{\mathfrak{U},\Omega^k}\otimes\cech{p}{\mathfrak{U}}{\Omega^q}\to \cone{j+p}{}{\mathfrak{U},\Omega^{k+q}}$;
\[(A+\ctheta B)\smile\beta =A\smile\beta+\ctheta(B \smile \beta).\]
This induces $\smile:E_{\CC,\rr}'^{j,k}\otimes E_\rr'^{p,q}\to E_{\CC,\rr}'^{j+p,k+q}$ satisfying
\[d'_{\CC,\rr}[ (A+\ctheta B) \smile \beta]=d'_{\CC,\rr} [A+\ctheta B] \smile [\beta]+(-1)^{j+k} [A+\ctheta B] \smile d'_\rr[\beta] \,,\]
where $j+k = \deg(A+\ctheta B)$ and $(E_\rr'^{j,k}, d'_\rr)$ is the (primed)  spectral sequence induced by the \v{C}ech-de Rham double complex.

The generator $[\mathbf{1}]$ of $E'^{\ell-1,0}_{\CC,\ell}\cong H^0(M)\cong \R$ can be represented by $\mathbf{1}=-\psi_{\ell-1,0}+\ctheta$. Note that by \eqref{descentdef}, we have
\[\delta_{\mathcal{C}}(-\psi_{\ell-1,0}+\ctheta)=-\delta\psi_{\ell-1,0}+\psi_{\ell,0}+(-1)^{\ell-1}\ctheta(1-1)=0\,,\]
and
\[d(-\psi_{\ell-1,0}+\ctheta)=-d\psi_{\ell-1,0}=(-1)^{\ell-1}\psi_{\ell-1,1}.\]
By diagram chasing, $d'_{\CC,\ell}[-\psi_{\ell-1,0}+\ctheta]=[-d \psi_{0,\ell-1}]=[\psi_{0,\ell}]\cong [\psi]_d\in H^{\ell}(M)$. Under the identification $d'_{\CC,\ell}: H^0(M)\to H^{\ell}(M)$, we have $d'_{\CC,\ell}[\mathbf{1}]=[\psi]$.

The space $E'^{\ell-1,k}_{\CC,\ell}=E'^{\ell-1,k}_{\CC,2}$ can be identified with $H^k(M)$ by the map
\[[\beta']\in H^k(M)\mapsto [\beta]:=[\mathbf{1}] \smile [\beta'] \in E'^{\ell-1,k}_{\CC,2}\,.\]
Since $d'_{\ell}[\beta']=0$, we have
\[d'_{\CC,\ell}[\beta]=d'_{\CC,\ell}[\mathbf{1}]\smile [\beta'] + (-1)^{\ell-1}[\mathbf{1}] \smile d'_\ell[\beta'] =[\psi_{0,\ell}] \smile [\beta']\,.\]
Therefore, under the identifications, $d'_{\CC,\ell}$ is the map $[\psi]\wedge:[\beta]\mapsto [\psi\wedge\beta]$. It follows that for $\rr\geq \ell+1$,
\[E'^{j,k}_{\CC,\rr}=\begin{cases}
    \ker([\psi]\wedge:H^k(M)\to H^{k+\ell}(M)) & j=\ell-1\\
    \coker([\psi]\wedge:H^{k-\ell}(M)\to H^{k}(M)) & j=0\\
    0 & \text{otherwise}\,.
\end{cases}\]
The convergence of the spectral sequence implies
\[\begin{split}
\conecoh{n}{}{M, \psi}& \cong H^n_{D_{\CC}}(\CK)\\
&\cong E'^{\ell-1,n-\ell+1}_{\CC,\infty}\oplus  E'^{0,n}_{\CC,\infty}\\
    &\cong \ker([\psi]\wedge:H^{n-\ell+1}(M)\to H^{n+1}(M))\oplus \coker([\psi]\wedge:H^{n-\ell}(M)\to H^{n}(M))\,.
\end{split}\]

Now, assume $\ell=1$. In this case, the first page of the second spectral sequence is
\[E'^{j,k}_{\CC,1}\cong\begin{cases}
    \Omega^k(M)\oplus \Omega^k(M) & j=0\\
    0 & \text{otherwise}\,.
\end{cases}\]
However, under the identifications, the differential
\[d'_{\CC,1}:E'^{j,k}_{\CC,1}\cong \Omega^k(M)\oplus \Omega^k(M)\to E'^{j,k+1}_{\CC,1}\cong \Omega^{k+1}(M)\oplus \Omega^{k+1}(M)\]
is not the direct sum of $d$. To see this we need to establish an explicit isomorphism. Let $\beta,\gamma\in\cech{0}{\mathfrak{U}}{\Omega^k}$ be such that $0=\delta_{\mathcal{C}}(\beta+\ctheta \gamma)=\delta \beta+\psi_{1,0}\smile \gamma+\ctheta \delta \gamma$. That is,
\[0=\delta \beta+\psi_{1,0}\smile \gamma=\delta(\beta+ \psi_{0,0}\smile \gamma) \quad\text{and}\quad 0=\delta \gamma\,.\] 
The exactness of (\ref{EqGenMV}) implies $\beta+ \psi_{0,0}\smile \gamma=\mathtt{r}\hat{\beta}$ and $\gamma=\mathtt{r}\hat{\gamma}$ for some $\hat{\beta},\hat{\gamma}\in \Omega^k(M)$. It is not hard to see that
\begin{align*}
\Omega^k(M)\oplus\Omega^k(M)\ni (\hat{\beta},\hat{\gamma})\longmapsto \mathtt{r}\hat{\beta} +(-\psi_{0,0}+\ctheta)\smile \mathtt{r}\hat{\gamma}
\in \ker (\delta_{\mathcal{C}}:\cone{0}{}{\mathfrak{U},\Omega^k}\to \cone{1}{}{\mathfrak{U},\Omega^k})
\end{align*}
is the desired isomorphism. The differential $d$ maps $\mathtt{r}\hat{\beta} +(-\psi_{0,0}+\ctheta)\smile \mathtt{r}\hat{\gamma}$ to
\begin{align*}
\mathtt{r}(d\hat{\beta}+\psi\wedge \hat{\gamma})+(-\psi_{0,0}+\ctheta)\smile  \mathtt{r}d\hat{\gamma}
\end{align*}
which is identified with $\Omega^{k+1}(M)\oplus\Omega^{k+1}(M)\ni(d\hat{\beta}+\psi\wedge \hat{\gamma}, d\hat{\gamma})=d_{\mathcal{C}}(\hat{\beta}+\theta\hat{\gamma})\in \cone{k+1}{}{M}$. Therefore, $d_{\CC,1}'$ is in fact the cone differential $d_{\mathcal{C}}$. Since for $\rr\geq 2$, the differential $d_{\CC,\rr}'$ vanishes, we have
\[E'^{j,k}_{\CC,\rr}\cong\begin{cases}
    \conecoh{k}{}{M} & j=0\\
    0 & \text{otherwise}\,.
\end{cases}\]
Thus, the spectral sequence converges to the cone cohomology of $(M, \psi)$.

\subsubsection{General Algebraic Construction of the Mapping Cone of a Double Complex}\label{AppDouble}

We can generalize the above constructions of mapping cones of the \v{C}ech-de Rham double complex    
to construct mapping cones of any double complex that possesses a product structure satisfying the Leibniz product rule.  
Below, we shall describe this general construction which is entirely algebraic in nature.

Let $(K^{j,k},\da:K^{j,k}\to K^{j+1,k},\db:K^{j,k}\to K^{j,k+1})$ be a double complex where the differentials $(\da, \db)$ square to zero and anti-commute, i.e. $\da^2=\db^2=0$ and $\da \db+\db\da=0$.  (Though we keep the same notation, the differentials in this subsection should be thought as general symbols and do not refer to the \v{C}ech differential and the exterior derivative.)  We denote its total complex by $(T^n, D)$ where 
\begin{align*}
T^n=\bigoplus_{n=j+k} K^{j,k}\,,\qquad D=\da+\db\,.
\end{align*}
The anti-commutativity of the differential pair ensures $D^2=0$.  If the pair instead commute, then we can replace $\db\to (-1)^j \db$ in $D$ as in Section \ref{FirstConeCechDeRham}-\ref{SecondConeCechDeRham}.   

We assume $K$ is equipped with a product $\times: K^{j,k}\otimes K^{p,q}\to K^{j+p,k+q}$ that satisfies for $\Delta=\da, \db, D$ the Leibniz rule
\begin{align}\label{DLeibniz}
\Delta (\alpha\times\beta)= \Delta \alpha\times \beta+(-1)^{|\alpha|} \alpha\times \Delta \beta\,,
\end{align}
where $|\alpha|$ denotes the total degree of $\alpha$, i.e. $|\alpha|=j+k$ for $\alpha\in K^{j,k}$.  Now suppose $\psi\in K^{\lla,\llb}$ with total degree denoted by $\ell=\lla+\llb$ and is also a $D$-closed element, i.e. $\da \psi = \db \psi = 0$.  We define the operator $L:K^{j,k}\to K^{j+\lla,k+ \llb}$ by  $L(\alpha) = \psi\times \alpha$. It follows from \eqref{DLeibniz} that $L$ commutes with $\Delta = \da, \db, D$ up to a sign, i.e. $\Delta L=(-1)^{\ell} L\Delta$, and therefore, $L$ is a chain (or negative-chain) map. 

We define a mapping cone double complex with respect to $\psi$.
\begin{definition} 
Let $K=(K^{j,k}, \da, \db)$ be a double complex equipped with a product $\times: K^{j,k}\otimes K^{r,s}\to K^{j+r,k+s}$ satisfying the Leibniz rule \eqref{DLeibniz} with respect to $\da, \db$ and $D=\da + \db$.  Given a $D$-closed element $\psi\in K^{\lla, \llb}$, i.e. $\da \psi = \db \psi =0$, we define the following:
\begin{enumerate}
\item $(\mathcal{C}K^{j,k}(\psi, d), \da, \dbC)$, \textit{the mapping cone double complex of $K$ with respect to $(\psi, d)$},  as consisting of the elements
\begin{align*}
\mathcal{C}K^{j,k}(\psi, d)=K^{j,k}\oplus K^{j-\lla,k-\llb+1}\,,
\end{align*}
and the differentials 
\begin{align*}
\da: \:\mathcal{C}K^{j,k}(\psi, d) ~& \longrightarrow ~~~~ \mathcal{C}K^{j+1,k}(\psi, d) ~~~, ~~ && \dbC: \:\mathcal{C}K^{j,k}(\psi, d)~ \longrightarrow ~ \qquad\mathcal{C}K^{j,k+1}(\psi, d)\qquad\quad~,\\
 ~A + \theta B ~~~ &\longmapsto ~\da A+ (-1)^{\ell-1}\theta \da B  && \qquad A+\theta B\qquad\longmapsto~ \db A+\psi\times B+(-1)^{\ell-1} \theta \db B
\end{align*}
where $\theta$ is a formal element in $K^{\lla, \llb-1}$ satisfying $\da\, \theta =0$ and $\dbC\, \theta = \db\,\theta =\psi$.  
\item $(\mathcal{C}K^{j,k}(\psi, \delta), \daC, \db)$, \textit{the mapping cone double complex of $K$ with respect to $(\psi, \delta)$},  as consisting of the elements
\[\mathcal{C}K^{j,k}(\psi, \delta):=K^{j,k}\oplus K^{j-\lla+1,k-\llb}\,, \]
and the differentials 
\begin{align*}
\daC: ~\mathcal{C}K^{j,k}(\psi, \delta) ~ & \longrightarrow \qquad \mathcal{C}K^{j+1,k}(\psi, \delta) \qquad\qquad ,   && \db:~\mathcal{C}K^{j,k}(\psi, \delta)\, \longrightarrow \quad \mathcal{C}K^{j,k+1}(\psi, \delta)\quad,\\
 A + \ctheta B~~ ~ &\longmapsto \:\da A+ \psi \times B+ (-1)^{\ell-1}\ctheta \da B  &&  \qquad A+\ctheta B~~~~\longmapsto \: \db A+(-1)^{\ell-1} \ctheta \db B
\end{align*}
where $\ctheta$ is a formal element in $K^{\lla-1, \llb}$ satisfying $\db\, \ctheta =0$ and $\daC\, \ctheta = \da\,\ctheta =\psi$.  
\end{enumerate}
\end{definition} 
It is straightforward to verify that $\da \dbC + \dbC \da =0$, and also $\daC \db + \db \daC =0$, as expected for a double complex.  For the above two mapping cone double complexes, we can write out their total chain complex.  This total mapping cone chain complex has elements 
\begin{align*}
\mathcal{C}^n(T,\psi):=T^{n}\oplus T^{n-\lla-\llb+1} = \bigoplus_{n=j+k}K^{j,k}\quad  \oplus \bigoplus_{n-\lla-\llb+1 = j' + k'} K^{j',k'}
\end{align*}
and we note that
\begin{align*}
\mathcal{C}^n(T,\psi) = \bigoplus_{n=j+k} \mathcal{C}K^{j,k}(\psi, d)= \bigoplus_{n=j+k} \mathcal{C}K^{j,k}(\psi, \delta)
\end{align*}
The total cone differential can similarly be written either as $\DC = \da + \dbC$  or $\DC= \daC + \db$. Clearly, $\DC\DC =0$.  
Hence, we have a single total mapping cone complex.
\begin{definition}
Let $K=(K^{j,k}, \da, \db)$ be a double complex with properties as above.  Let $\psi\in K^{\lla,\llb}$ satisfy $\da \psi = \db \psi =0$.  We define the \textit{total mapping cone complex} to be $(\mathcal{C}^n(T, \psi), \DC)$ with
\begin{align*}
&\mathcal{C}^n(T, \psi):=T^{n}\oplus T^{n-\ell+1}\,, &&%\text{with}  
\quad D_{\mathcal{C}}:\quad \mathcal{C}^n(T, \psi) \quad \longrightarrow \qquad\qquad\mathcal{C}^{n+1}(T, \psi)\quad\qquad\qquad\qquad.\\
& && \qquad\qquad\:\CA+\Theta \CB \quad~\longmapsto \quad D \CA+\psi\times \CB+(-1)^{\ell-1} \Theta D \CB
\end{align*}
where $D=\da + \db$, $\ell=\lla+\llb$, and $\Theta \in T^{\ell-1}$ is a formal element such that $\DC \Theta = \psi$.  
\end{definition}
Notice that $(\mathcal{C}^n(T, \psi), \DC)$ is just the mapping cone complex of $T$ with respect to $\psi$.  Its cohomology $H\mathcal{C}(T,\psi)$ is only dependent on the class $[\psi]\in H_D^\ell(T)$.  Indeed, we have the following theorem:
\begin{theorem}
    Let $(K^{j,k}, \da, \db)$ be a double complex such that for each $n\in \mathbb{Z}$, $K^{j,k}$ with $j+k=n$ is non-zero for only finitely many $(j,k)$ pairs.   Let $\psi\in K^{\lla,\llb}$ be a $D$-closed element.  Then the spectral sequence $\{E^{j,k}_{\mathcal{C},\rr}, d_{\mathcal{C},\rr}:E^{j,k}_{\mathcal{C},\rr}\to E^{j+\rr,k-\rr+1}_{\mathcal{C},\rr} \}$ associated with either mapping cone  double complex $\mathcal{C}K(\psi, d)$ or $\mathcal{C}K(\psi, \delta)$ converges to the cohomology of the total mapping cone complex  $H\mathcal{C}(T,\psi)$.
\end{theorem}     
 
Now, we can ask whether there is a relation between the $\rr$-th page of the mapping cone spectral sequence $\{E^{j,k}_{\mathcal{C},\rr}, d_{\mathcal{C},\rr}\}$ and the $\rr$-th page of the original one which we denote by the standard notation $\{E_\rr^{j,k},d_\rr\}$. To simplify the discussion, we will just describe the $\mathcal{C}K(\psi, d)$ case as that for the $\mathcal{C}K(\psi, \delta)$ double complex case is similar.  

From the construction of the mapping cone complex, for each pair $(j,k)$, there is a short exact sequence
\[0\to K^{j,k}\xrightarrow{\bar\pi} \mathcal{C} K^{j,k}\xrightarrow{\underline{\pi}} K^{j-\lla,k-\llb+1}\to 0\]
which induces a long exact sequence of the first pages
\[\cdots\to E_{1}^{j,k}\xrightarrow{\bar\pi} E_{\mathcal{C},1}^{j,k}\xrightarrow{\underline{\pi}} E_1^{j-\lla,k-\llb+1}\xrightarrow{\psi\times } E_1^{j,k+1}\to\cdots\,. \]
Eventually, there is a long exact sequence of the total complexes
\[\cdots\to H^{j+k}(T)\xrightarrow{\bar\pi} H^{j+k}{\mathcal{C}}(T, \psi)\xrightarrow{\underline{\pi}} H^{j+k-\lla-\llb+1}(T)\xrightarrow{\psi\times } H^{j+k+1}(T)\to\cdots\,.\]
It turns out that there is a similar sequence for any higher  $\rr$-th page.  
We note that for $\rr> 1$, an element $[A+\theta B]_r\in E^{j,k}_{\mathcal{C},\rr}$ can be represented by a sum of elements $(A+\theta B) + (A_1 + \theta B_1) + \ldots + (A_{\rr-1} + \theta B_{\rr-1})$, where $A_i+\theta B_i\in \mathcal{C}K^{j+i,k-i}$ for $i= 1,\dots,\rr-1$, and satisfying
\footnotesize
\[
\begin{cases}
    \quad\quad\: \dbC(A+\theta B) = ~0\\
    \quad\quad\, ~\;\da(A+\theta B)=-\dbC(A_1+\theta B_1)\\
    \quad \;~~\da(A_1+\theta B_1)=-\dbC(A_2+\theta B_2)\\
    \qquad\qquad\qquad\qquad\!\vdots\\
    \da(A_{\rr-2}+\theta B_{\rr-2})=-\dbC(A_{\rr-1}+\theta B_{\rr-1})
\end{cases}
\iff~
\begin{cases}
    ~~~~\db A=-\psi\times B \,, &%\text{and } 
    ~~~\,\db B=0\\
    ~~~~\da A=-\db A_1-\psi\times B_1\,, &%\text{and } 
    ~~~\:\da B=-\db B_1\\
    ~~\;\da A_1=-\db A_2-\psi\times B_2\,, &%\text{and } 
    ~~\;\da B_1=-\db B_2\\
    \quad\,\qquad\vdots&\qquad\quad\,\vdots\\
    \da A_{\rr-2}=-\db A_{\rr-1}-\psi\times B_{\rr-1}\,, &%\text{and }
    \da B_{\rr-2}=-\db B_{\rr-1}\\
\end{cases}\]
\normalsize
The differential $d_{\mathcal{C},\rr}$ is then given by $d_{\mathcal{C},\rr}[A+\theta B]_\rr=[\da( A_{\rr-1}+\theta B_{\rr-1})]_\rr$.  (See, for instance, \cite[Section 14]{BT}.) This leads to the sequence
\[\cdots\to E_{\rr}^{j,k}\xrightarrow{\bar\pi} E_{\mathcal{C},\rr}^{j,k}\xrightarrow{\underline{\pi}} E_\rr^{j-\lla,k-\llb+1}\xrightarrow{\psi\times } E_\rr^{j,k+1}\to\cdots \]
This sequence is in general not exact and only a chain complex. To prove its existence, we observe first that on the first page, the maps $\bar\pi,\underline{\pi},$ and $\psi\times$ commute (or anti-commute) with $d_1=\da$. Thus, there are induced maps $\bar\pi,\underline{\pi},$ and $\psi\times$ on the second pages. This gives us the sequence for the second page. Inductively, the same argument implies the sequence for all pages.

\begin{exple}
    Recall the double complex $(\Omega^{p,q},\partial,\bar\partial)$ of a complex manifold $M$. Its total complex is the complexified de Rham complex. The wedge product $\wedge$ satisfies Leibniz rule. Its spectral sequence is called the \textit{Fr\"olicher spectral sequence} (also known as Hodge-de Rham spectral sequence) which converges to the complexified de Rham cohomology. Let $\psi\in\Omega^{\lla,\llb}$ be $d$-closed. Then the above theorem says that the spectral sequence of the $\psi$-cone of the double complex $\Omega^{p,q}$ converges to complexified cone cohomology $\conecohF{*}{}{M}{\psi, \C}$.
\end{exple}

%%%%%%%%%%%%%%%%%%%%%

%%%%%%%%%%%%%%%%%%%%%%%%%%
%%%%%%%%%%%%%%%%%%%%%%%%%%

\subsection{Cone Leray-Serre Spectral Sequence}\label{ConeLS}

Consider now the setting of the Leray-Serre spectral sequence.  Let $F\hookrightarrow E\xrightarrow{\pi} M$ be a smooth $F$-bundle over $M$ and $\mathfrak{U}$ a countable good cover on $M$. Note that $\pi^{-1}\mathfrak{U}=\{\pi^{-1}U\}_{U\in\mathfrak{U}}$ is a countable cover of $E$ but is not necessarily a good cover.  The \v{C}ech-de Rham double complex associated to $\pi^{-1}\mathfrak{U}$ on $E$ is
\[K^{j,k}=
\cech{j}{\pi^{-1}\mathfrak{U}}{\Omega^k}=\prod_{\alpha_0<\ldots <\alpha_j}\Omega^k(\pi^{-1} U_{\alpha_0\ldots \alpha_j})\,.\]
The cohomology of its total complex is isomorphic to the de Rham cohomology of $E$. The Leray-Serre spectral sequence $\{E_\rr\}$ is the spectral sequence of $K$ starting with the vertical direction mapping by the exterior derivative $d$. Thus,
\[E_1^{j,k}=\prod_{\alpha_0<\ldots <\alpha_j}H_d^k(\pi^{-1} U_{\alpha_0\ldots \alpha_j})=\cech{j}{\mathfrak{U}}{\mathscr{H}^k}\,,\]
where $\mathscr{H}^k$ is the locally constant presheaf $\mathscr{H}^k(U)= H^k(\pi^{-1}U)$ on $\mathfrak{U}$. The second page of the Leray-Serre spectral sequence is given by
\[E^{j,k}_2=\check{H}_\delta^j(\mathfrak{U},\mathscr{H}^k)\,,\]
where $\delta$ again denotes the \v{C}ech differential.  Moreover, if $M$ is simply connected and $H^k(F)$ is finite-dimensional, then $\mathscr{H}^k$ is the constant presheaf $\R^{b_k(F)}$ and
\[E_2^{j,k}= \check{H}_\delta^j(\mathfrak{U},\R^{b_k(F)})\cong \check{H}_\delta^j(\mathfrak{U},\R)\otimes H^k(F)\cong H^j(M)\otimes H^k(F)\,.\]

Although we shall assume $E$ to be an $F$-bundle, the above statements for the Leray-Serre spectral sequence continue to hold as long as each $\pi^{-1}U$ is of the same homotopy type as $F$ so that $\mathscr{H}^k$ is locally constant, satisfying $H^k(\pi^{-1}U)\cong H^k(F)$. In particular, it applies when $E$ satisfies the smooth homotopy lifting property, i.e. $E$ is a smooth fibration. In our case, the manifolds in question carry an additional data, namely the specified closed forms. We have already defined a notion of fiber bundles with specified closed forms in Section \ref{SecWang}.  We will begin in Section \ref{homotopy} by introducing notions of homotopy and fibrations taking account of the specified closed forms.  Having established the general context in which we study the fibrations, we will calculate the cone cohomology of $E$ with a specified form in Section \ref{SubsecFirstLeraySerre}-\ref{SubsecSecondLeraySerre}.

%%%%%%%%%%%%%%%%%%%%%%%%%%%%%%%%%

\subsubsection{\texorpdfstring{$Z^\ell$}{TEXT}-Homotopy and \texorpdfstring{$Z^\ell$}{TEXT}-Fibrations}\label{homotopy}
Let  $Z^\ell= \ker d\cap \Omega^\ell$ denote the space of closed $\ell$-forms. Throughout this subsection, $E, F$, and $M$ are equipped with closed $\ell$-forms $\psi_E,\psi_F$, and $\psi_M$, respectively. Following \cite[Sec. 6.3]{TT}, we give below a notion of homotopy for manifolds with a specified closed $\ell$-form.
\begin{definition}
    Let $(M,\psi_M)$ and $(N,\psi_N)$ be smooth manifolds with a specified closed $\ell$-form. Let $f_0, f_1:(M,\psi_M)\to(N,\psi_N)$ be two smooth maps such that $f_0^*\psi_N=f_1^*\psi_N=\psi_M$. Denote by $I$ the unit interval $[0,1]$.  A \textit{$Z^\ell$-homotopy} is a smooth map $H:M\times I\to N$ such that
    \begin{align*}
        \begin{cases}
            H(a,0)=f_0(a), ~H(a,1)=f_1(a)\,, &\forall a\in M\,\text{~and}\\
            H^*\psi_N=\varrho_M^*\psi_M\,,&
        \end{cases}
    \end{align*}
where $\varrho_M:M\times I\to M$ is the projection map. In this case, we write $f_0\sim_{Z^\ell} f_1$. 
        
    If there are two maps, $f:M\to N$ and $g:N\to M$, such that
    \begin{align*}
        \begin{cases}
            f^*\psi_N=\psi_M, ~g^*\psi_M=\psi_N, &\text{~~and}\\
            f\circ g\sim_{Z^\ell}\iden_N, ~g\circ f\sim_{Z^\ell} \iden_M\,,&
        \end{cases}
    \end{align*}
   then we say $(M,\psi_M)$ and $(N,\psi_N)$ are of the same $Z^\ell$-homotopy type, and write $(M,\psi_M)\simeq_{Z^\ell} (N,\psi_N)$.
\end{definition}
In order for the definition of $Z^\ell$-homotopy type to make sense, we need the following proposition:
\begin{proposition}{~}
\vspace{-.25cm}
    \begin{enumerate}
        \item[(1)] $\sim_{Z^\ell}$ is an equivalence relation.
        \item[(2)] Let $(M,\psi_M),(N,\psi_N),$ and $(L,\psi_L)$ be smooth manifolds with distinguished closed $\ell$-forms. $P:M\times I\to N$ and $Q:N\times I\to L$ be $Z^\ell$-homotopy. Then, $R:M\times I\to L$ defined by
        \[R(a,\tau)=Q(P(a,\tau),\tau)\text{ for } a\in M,\tau\in I\]
        is a $Z^\ell$-homotopy. This implies that if $f_0, f_1:(M,\psi_M)\to(N,\psi_N)$ and $g_0, g_1:(N,\psi_N)\to(L,\psi_L)$ are such that $f_0\sim_{Z^\ell} f_1$ and $g_0\sim_{Z^\ell} g_1$, then $g_0\circ f_0\sim_{Z^\ell} g_1\circ f_1$.
        \item[(3)] $\simeq_{Z^\ell}$ is an equivalence relation.
    \end{enumerate}
\end{proposition}
\begin{proof}{~}
\vspace{-.25cm}
    \begin{itemize}
        \item[(1)] The only non-trivial part is transitivity. Let $f,g,h:(M,\psi_M)\to (N,\psi_N)$ and $P:M\times I\to N,Q:M\times I\to N$ be $Z^\ell$-homotopy from $f$ to $g$ and from $g$ to $h$ respectively. Let $\varphi:[0,1]\to [0,2]$ be a smooth increasing function such that $\varphi(0)=0,\varphi(1)=2$, and $\varphi(\tau)=1$ on a neighborhood $(1/2-\epsilon,1/2+\epsilon)$ of $\frac{1}{2}$. It is well-known that $R:M\times I\to N$ defines by
        \[R(a,\tau)=\begin{cases}
            P(a,\varphi(\tau)) &  \tau\in[0,1/2]\\
            Q(a,\varphi(\tau)-1) &  \tau\in[1/2,1]
        \end{cases}\]
        is a smooth homotopy from $f$ to $h$. It remains to check that $R^*\psi_N=\varrho_M^*\psi_M$. Let $\iota_1:[0,1/2)\to I$ and $\iota_2:(1/2,1]\to I$ be inclusions. We have
        \[\begin{split}
            (\iden_M\times\iota_1)^* R^*\psi_N &= (P\circ(\iden_M\times(\varphi\circ\iota_1)))^*\psi_N\\
            &=(\iden_M\times(\varphi\circ\iota_1))^*\varrho_M^*\psi_M\\
            &=(\iden_M\times\iota_1)^*\varrho_M^*\psi_M\,.
        \end{split}\]
        Similarly, $(\iden_M\times\iota_2)^*R^*\psi_N=(\iden_M\times \iota_2)^*\varrho_M^*\psi_M$. Now let $\iota_3:(1/2-\epsilon,1/2+\epsilon)\to I$. We have
        \[(\iden_M\times \iota_3)^* R^*\psi_N=(\iden_M\times \iota_3)^*(g\circ \varrho_M)^*\psi_N=(\iden_M\times \iota_3)^*\varrho_M^*\psi_M\,.\]
        These imply $R^*\psi_N=\varrho_M^*\psi_M$.
        \item[(2)] This follows from
        \[\begin{split}
            R^*\psi_L &=(P')^* Q^*\psi_L\\
            &=(P')^*\varrho_N^*\psi_N\\
            &=P^*\psi_N\\
            &=\varrho_M^*\psi_M
        \end{split}\]
        where $P'(a,\tau)=(P(a,\tau),\tau)$.
        \item[(3)] This immediately follows from (1) and (2).
    \end{itemize}
    This completes the proof.
\end{proof}
By the same proof as given in \cite{TT}, we have the following proposition:
\begin{proposition}
    A $Z^\ell$-homotopy $H$ from $(M,\psi_M)$ to $(N,\psi_N)$ gives rise to a chain homotopy between cone pullbacks $f^*$ and $g^*$. This is given by
    \[A_j+\theta_N B_{j_\ell}\in \cone{j}{}{N}\mapsto  \mathbf{H}(A_j)+(-1)^{\ell-1}\theta_M \mathbf{H}(B_{j_\ell})\in\cone{j-1}{}{M}\]
    where $\mathbf{H}:\Omega^k(N)\to \Omega^{k-1}(M); \alpha\mapsto \int_0^1(\iota_{\partial_\tau}H^*\alpha )d\tau$ and $\iota_X$ denotes the interior product with respect to $X\in\mathfrak{X}(M)$. It follows that the induced maps $f^*:\conecoh{j}{}{N}\to \conecoh{j}{}{M}$ and $g^*:\conecoh{j}{}{N}\to \conecoh{j}{}{M}$ are equal.
\end{proposition}
\begin{corollary}
    If $(M,\psi_M)$ and $(N,\psi_N)$ are of the same $Z^\ell$-homotopy type, then their cone cohomology groups are isomorphic.
\end{corollary}

Next we define a notion of fibration with specified closed forms.
\begin{definition}\label{Zellfibration}
    Let $E$ be equipped with a closed $\ell$-form $\psi_E$ and $M$ be a smooth manifold. A submersion $\pi:E\to M$ is a \textit{$Z^\ell$-fibration} if it satisfies the following: For any manifold $X$, with or without boundary, equipped with a closed $\ell$-form $\psi_X$, a map $g_0: X\to E$ satisfying $g_0^*\psi_E=\psi_X$, and a smooth homotopy $G:X\times I\to M$ such that $G(x,0)=\pi\circ g_0(x)$, there is a $Z^\ell$-homotopy $\bar G:X\times I\to  E$ such that $\pi\circ \bar G=G$ and $\bar G(x,0)=g_0(x)$. Moreover if $g_1:X\to E$ is such that $g_1^*\psi_E=\psi_X$, $G(x,1)=\pi\circ g_1(x)$, and $g_0\sim_{Z^\ell} g_1$, then such $\bar G$ can be chosen to have $\bar G(x,1)=g_1(x)$.
\end{definition}
Since $\pi$ is a submersion, each $F_a:=\pi^{-1}(a)$ is a properly embedded submanifold of $E$ equipped with a closed $\ell$-form $\psi_a:=\iota^*_a\psi_E$ where $\iota_a: F_a\hookrightarrow E$ is the inclusion.
\begin{lemma}
    \label{LemHomotopyFiber}
    Let $\pi:(E,\psi_E)\to M$ be a $Z^\ell$-fibration. If $M$ is connected, then for any $a,b\in M$,  $(F_a,\psi_a)$ and $(F_b,\psi_b)$ are of the same $Z^\ell$-homotopy type.
\end{lemma}
\begin{proof}
    Let $\gamma: I\to M$ be a smooth path from $a$ to $b$ in $M$. Define $G: F_a\times I\to M$ by $G(x,\tau)=\gamma(\tau)$. We have the following diagram:
    \[\begin{tikzcd}
	x & {F_a} && E \\
	{(x,0)} & {F_a\times I} && M \\
	& {(x,\tau)} && {\gamma(\tau)}
	\arrow[maps to, from=1-1, to=2-1]
	\arrow["{\iota_a}", hook, from=1-2, to=1-4]
	\arrow[hook, from=1-2, to=2-2]
	\arrow["\pi", from=1-4, to=2-4]
	\arrow["{\exists\bar G}"', dashed, from=2-2, to=1-4]
	\arrow["G"', from=2-2, to=2-4]
	\arrow[maps to, from=3-2, to=3-4]
\end{tikzcd}\]
    where $\bar G$ is a $Z^\ell$-homotopy lift of $G$. The image of the restriction of $\bar G$ on $F_a\times\{1\}$ lies in $F_b$. There is a smooth map $g_1:F_a\to F_b$ such that $\iota_b\circ g_1=\bar G\circ\iota_1$ where $\iota_1:F_a\to F_a\times I$ is the inclusion $x\mapsto (x,1)$. Observe that
    \[g_1^*\psi_b=g_1^*\iota_b^*\psi_E=\iota_1^*\bar G^*\psi_E=\iota_1^*\varrho_{F_a}^*\psi_a=\psi_a\,.\]

    Also note that $\iota_a\circ \varrho_{F_a}$ is $Z^\ell$-homotopic to $\bar G$ via $\widehat{G}:F_a\times I\times I\to E$ defined by $\widehat{G}=\bar G\circ \phi$ where $\phi:F_a\times I\times I\to F_a\times I; (x,\tau,\xi)\mapsto (x,\tau\xi)$. Since $\varrho_{F_a}\circ\phi=\varrho_{F_a}\circ\varrho_{F_a\times I}$ where $\varrho_{F_a\times I}(x,\tau,\xi)=(x,\tau)$, we have
    \[\widehat{G}^*\psi_E=\phi^*\circ\bar G^*\psi_E=\phi^*\circ \varrho_{F_a}^*\psi_a=\varrho_{F_a\times I}^*(\varrho_{F_a}^*\psi_a)\,.\]
    
    Next let $\alpha: I\to M$ be a smooth path from $a$ to $b$ which is smoothly homotopic to $\gamma$ via $P:I\times I\to M$.  Analogous to $G,\bar G$,  and $g_1$, there are $H,\bar H$ and $h_1$ associated to $\alpha$. We want to show that $g_1$ and $h_1$ are $Z^\ell$-homotopic. First note that $\bar H$ is $Z^\ell$-homotopic to $\bar G$ since both are $Z^\ell$-homotopic to $\iota_a\circ \varrho_{F_a}$.

    To distinguish between two intervals, we denote the second interval by $I'$. Define $R:F_a\times I\times I'\to M$  by $R(x,\tau,\xi)=P(\tau,\xi)$. Notice that $\pi\circ \bar G(x,\tau)=\gamma(\tau)=R(x,\tau,0)$ and $\pi\circ \bar H(x,\tau)=\alpha(\tau)=R(x,\tau,1)$. Both $\bar G, \bar H$ satisfy $\bar G^*\psi_E=\varrho_{F_a}^*\psi_a=\bar H^*\psi_E$. By definition of $Z^\ell$-fibration, there is a $Z^\ell$-homotopy $\bar R$ such that $\pi\circ\bar R=R, \bar R(x,\tau,0)=\bar G(x,\tau)$, and $\bar R(x,\tau,1)=\bar H(x,\tau)$.
    \[\begin{tikzcd}
	{(x,\tau)} & {F_a\times I} && E \\
	{(x,\tau,0)} & {F_a\times I\times I'} && M \\
	& {(x,\tau,\xi)} && {P(\tau,\xi)}
	\arrow[maps to, from=1-1, to=2-1]
	\arrow["{\bar G}", from=1-2, to=1-4]
	\arrow[hook, from=1-2, to=2-2]
	\arrow["\pi", from=1-4, to=2-4]
	\arrow["{\exists\bar R}"', dashed, from=2-2, to=1-4]
	\arrow["R"', from=2-2, to=2-4]
	\arrow[maps to, from=3-2, to=3-4]
    \end{tikzcd}\]
    Note that since $R(x,1,\xi)=P(1,\xi)=b$, the map $\bar R$ sends $(x,1,\xi)$ into $F_b$. Consider $\bar r: F_a\times I'\to F_b; \bar r(x,\xi)=\bar R(x,1,\xi)$. So $\iota_b\circ \bar r=\bar R\circ \iota_{F_a\times I'}$ where $\iota_{F_a\times I'}:F_a\times I'\to F_a\times I\times I'; (x,\xi)\mapsto (x,1,\xi)$. Note that $\bar r(x,0)=\bar G(x,1)=g_1(x), \bar r(x,1)=\bar H(x,1)=h_1(x)$, and
    \[\begin{split}
        \bar r^*\psi_b &= (\iota_b\circ \bar r)^* \psi_E\\
        &=(\bar R\circ\iota_{F_a\times I'})^* \psi_E\\
        &=\iota_{F_a\times I'}^* \varrho_{F_a\times I}^* \varrho_{F_a}^*\psi_a\\
        &=(\varrho_{F_a}')^*\psi_a
    \end{split}\]
    where $\varrho_{F_a}':F_a\times I'\to F_a$ is the projection. Thus, $\bar r$ is a $Z^\ell$-homotopy from $g_1$ to $h_1$.
    
    Let $\varphi:[0,1]\to [0,1]$ be a smooth increasing function such that $\varphi(0)=0,\varphi(1)=1$, and $\varphi(\tau)=0$ and $\varphi(\tau)=1$ on neighborhoods of $0$ and $1$, respectively. Replace $\gamma$ by its reparametrization $\gamma\circ\varphi$. Note that this does not affect the induced map $g_1:F_a\to F_b$. Now $\gamma^{-1}\gamma$ is a smooth path homotopic to the constant path $a$. Let $k_1:F_b\to F_a$ be the induced map of $\gamma^{-1}$. So $k_1\circ g_1:F_a\to F_a$ is the map induced by $\gamma^{-1}\gamma$. From above, we can conclude that $k_1\circ g_1$ is $Z^\ell$-homotopic to $\iden_{F_a}$, the induced map of the constant path $a$. Also, $g_1\circ k_1$ is $Z^\ell$-homotopic to $\iden_{F_b}$. This completes the proof.
\end{proof}
\begin{rem}
    If $(F,\psi_F)\simeq_{Z^\ell} (F_a,\psi_a)$, we call such $\pi:E\to M$ a \textit{$Z^\ell$-fibration with generic fiber $(F,\psi_F)$.} 
\end{rem}

\begin{proposition}\label{PropFibrationHomotopy}
    Let $\pi:(E,\psi_E)\to M$ be a $Z^\ell$-fibration. If $M$ is connected, then for any contractible open set $U$ of $M$, the inverse image $\pi^{-1}U$ with the restriction form $\psi_U=\iota_U^*\psi_E$ has the same $Z^\ell$-homotopy type as $(F_a,\psi_a)$ for any $a\in U$. Here, $\iota_U:\pi^{-1}U\to E$ is the inclusion map.
\end{proposition}
\begin{proof}
    Note that the restriction $\pi_U:(\pi^{-1}U,\psi_U)\to U$ is again a $Z^\ell$-fibration. Denote the inclusion of the fiber $F_a$ into $\pi^{-1}U$ by $\iota$. So $\iota^*\psi_U=\psi_a$. Let $R: U\times I\to U$ be a deformation retract of $U$ to a point $a$. Note that this need not be a strong one. There is a $Z^\ell$-homotopy $\bar R:\pi^{-1}U\times I\to \pi^{-1} U$ such that $\pi_U\circ \bar R=R\circ(\pi_U\times\iden_I)$ and $\bar R(x,0)=x$.
    \[\begin{tikzcd}
	{\pi^{-1}U} &&& {\pi^{-1}U} \\
	{\pi^{-1}U\times I} & {U\times I} && U
	\arrow["\iden_{\pi^{-1}U}", from=1-1, to=1-4]
	\arrow[hook, from=1-1, to=2-1]
	\arrow["{\pi_U}", from=1-4, to=2-4]
	\arrow["{\exists \bar R}"{description}, dashed, from=2-1, to=1-4]
	\arrow["{\pi_U\times\iden_I}"', from=2-1, to=2-2]
	\arrow["R"', from=2-2, to=2-4]
\end{tikzcd}\]
For $\tau\in I$, let $r_\tau:\pi^{-1}U\to\pi^{-1}U$ be such that $r_\tau(x)=\bar R(x,\tau)$. Note that $r_0=\iden_{\pi^{-1}U}$ and the image of $r_1$ lies in $F_a$. Hence, $r_1$ is factored through $\iota$, i.e. there is $r_1':\pi^{-1}U\to F_a$ such that $\iota\circ r_1'=r_1$. Note that it is not hard to see that $(r_1')^*\psi_a=\psi_U$. Thus $\bar R$ is a $Z^\ell$-homotopy from $\iden_{\pi^{-1}U}$ to $\iota\circ r_1'$.

It remains to show that $r_1'\circ \iota$ is $Z^\ell$-homotopic to $\iden_{F_a}$. We have the following commutative diagram:
\[\begin{tikzcd}
	{F_a} & {\pi^{-1}U} &&& \pi^{-1}U \\
	{F_a\times I} & {\pi^{-1}U\times I} && {U\times I} & U
	\arrow["\iota", hook, from=1-1, to=1-2]
	\arrow[hook, from=1-1, to=2-1]
	\arrow["\iden_{\pi^{-1}U}", from=1-2, to=1-5]
	\arrow["{\pi_U}", from=1-5, to=2-5]
	\arrow[dashed, from=2-1, to=1-5]
	\arrow["\iota\times \iden_I"', hook, from=2-1, to=2-2]
	\arrow["{\overline{R}}"', dashed, from=2-2, to=1-5]
	\arrow["\pi_U\times \iden_I"', from=2-2, to=2-4]
	\arrow["R"', from=2-4, to=2-5]
\end{tikzcd}\]
The map $\overline{R}\circ (\iota\times\iden_I)$ is a $Z^\ell$-homotopy lift of a map $R\circ (\pi_U\times \iden_I)\circ(\iota\times\iden_I);(x,\tau)\mapsto R(a,\tau)$ and $\overline{R}\circ (\iota\times \iden_I)(x,1)=\overline{R}(x,1)=r_1'\circ \iota(x)$.

This means $r_a'\circ \iota: F_a\to F_a$ is a map induced by a loop $\gamma:I\to U;\tau\mapsto R(a,\tau)$ in $U$.  Since $U$ is contractible, this loop $\gamma$ is smoothly homotopic to the constant path $a$. Since $\iden_{F_a}$ is an obvious induced map of the constant path $a$, we can conclude from the proof of Lemma \ref{LemHomotopyFiber} that $r_a'\circ \iota$ is $Z^\ell$-homotopic to $\iden_{F_a}$. This completes the proof.
\end{proof}
\begin{rem}\label{RemFibration}
    The above proof also gives an explicit isomorphism from $\conecoh{j}{}{\pi^{-1}U}$ to $\conecoh{j}{}{F_a}$, namely $\iota^*$ where $\iota:F_a\hookrightarrow \pi^{-1}U$ is the inclusion.
\end{rem}

\begin{exple}
    Let $E=M\times F$, $\pi=\pi_M$ be the projection onto $M$, and $\psi_E=\pi^*_F\psi_F$. Then $(E,\pi,\psi_E)$ is a $Z^\ell$-fibration with generic fiber $(F,\psi_F)$.
\end{exple}
\begin{proof}
    Let $X$ be an arbitrary manifold equipped with a closed $\ell$-form $\psi_X$ and let $g_0:X\to E$ be such that $g_0^*\psi_E=\psi_X$ and there is a smooth homotopy $G:X\times I\to M$ satisfying $G(x,0)=\pi\circ g_0(x)$ for $x\in X$. Define $\bar G:X\times I\to E$ by $\bar G(x,\tau)=(G(x,\tau),\pi_F\circ g_0(x))$. Clearly, $\bar G$ is smooth, $\pi\circ \bar G=G$, and $\bar G(x,0)= g_0(x)$. Observe that
    \[\bar G^*\psi_E=\bar G^*\circ \pi_F^*\psi_F=\varrho_X^*\circ g_0^*\circ\pi_F^*\psi_F=\varrho_X^*\psi_X\,.\]
    Thus, $\bar G$ is a $Z^\ell$-homotopy.
    
    Moreover, suppose $g_1:X\to E$ is such that $g_1^*\psi_E=\psi_X$, $\pi\circ g_1(x)=G(x,1)$, and $g_0\sim_{Z^\ell} g_1$. Let $H:X\times I\to E$ be a $Z^\ell$-homotopy from $g_0$ to $g_1$. We may replace $\bar G$ by
    \[\bar G(x,\tau)=(G(x,\tau),\pi_F\circ H(x,\tau))\,.\]
    Clearly, $\bar G$ is smooth, $\pi\circ \bar G=G$, $\bar G(x,0)= g_0(x)$, and $\bar G(x,1)= g_1(x)$. Observe that
    \[\bar G^*\psi_E=\bar G^*\circ \pi_F^*\psi_F=H^*\circ\pi_F^*\psi_F=H^*\psi_E=\varrho_X^*\psi_X\,.\]
    Thus, $\bar G$ is a $Z^\ell$-homotopy. This completes the proof.
\end{proof}

%%%%%%%%%%%%%%%%%%%%%%%%%%%%%%%%%%%

\subsubsection{First Cone Leray-Serre Spectral Sequence}\label{SubsecFirstLeraySerre}
Again, let $F\hookrightarrow E\xrightarrow{\pi} M$ be a smooth $F$-bundle over $M$ and $\mathfrak{U}=\{U_\alpha\}_{\alpha\in J}$ be a countable good cover of $M$. Consider the (first) mapping cone Cech-de Rham double complex of $E$ with respect to $(\psi, d)$ and the open cover $\pi^{-1}\mathfrak{U}$;
\[\mathcal{C}K^{j,k}(\psi, d)=\cech{j}{\pi^{-1}\mathfrak{U}}{\mathcal{C}^k}=\prod_{\alpha_0<\ldots<\alpha_j}\Omega^k(\pi^{-1} U_{\alpha_0\ldots \alpha_j})\oplus \Omega^{k-\ell+1}(\pi^{-1} U_{\alpha_0\ldots \alpha_j}).\]
It gives rise to a spectral sequence $\{E_\rr^{j,k}, d_\rr:E_\rr^{j,k}\to E_\rr^{j+r,k-r+1}\}$ such that
\[E_1^{j,k}= \prod_{\alpha_0<\ldots <\alpha_j}\conecoh{k}{}{\pi^{-1} U_{\alpha_0\ldots \alpha_j}}=\cech{j}{\mathfrak{U}}{\mathscr{H}^k\mathscr{C}} \text{ and } E_2^{j,k}= \check{H}^j_\delta(\mathfrak{U},\mathscr{H}^k\mathscr{C})\]
where $\mathscr{H}^k\mathscr{C}$ is the presheaf $\mathscr{H}^k\mathscr{C}(U)= \conecoh{k}{}{\pi^{-1}U}$ on $M$. On the other hand, there is a spectral sequence degenerating at $\rr=2$ whose only non-trivial column is the zeroth column $E'^{0,k}_2=\conecoh{k}{}{E}$. Both spectral sequences converge to the cohomology of the total complex. Hence, $\{E_\rr\}$ converges to $\conecoh{\bullet}{}{E}$.

To get the desired Leray-Serre type spectral sequence, we will require that $\mathscr{H}^k\mathscr{C}$ be locally constant on a good cover $\mathfrak{U}$. This is true in the following cases.

\begin{lemma}
    For a connected smooth manifold $M$, the presheaf $\mathscr{H}^k\mathscr{C}$ is locally constant on a good cover $\mathfrak{U}$ if
    \vspace{-.25cm}
    \begin{enumerate}
        \item[(a)] $\pi:E\to M$ is an $(F,\psi_F)$-bundle, or
        \item[(b)] $\pi:E\to M$ is an $(F,[\psi_F])$-bundle, or
        \item[(c)] $\pi:E\to M$ is a $Z^\ell$-fibration with generic fiber $(F,\psi_F)$.

    \end{enumerate}
    \vspace{-.25cm}
\end{lemma}
\begin{proof}{~}
\vspace{-.25cm}
\begin{enumerate}
    \item[(c)] Suppose $\pi:E\to M$ is a $Z^\ell$-fibration. Let $U,V\in \mathfrak{U}$ be such that $U\cap V\neq \emptyset$. Let $a\in U\cap V$ and $\iota_a^U:F_a\hookrightarrow \pi^{-1}U, \iota_a^{U\cap V}:F_a\hookrightarrow \pi^{-1}(U\cap V), \iota:\pi^{-1}(U\cap V)\hookrightarrow \pi^{-1}U$ be inclusion maps. Here $F_a=\pi^{-1}(a)$ equipped with the restriction form $\psi_a$ of $\psi_E$. Note that $\iota_a^U=\iota\circ \iota_a^{U\cap V}$. From Proposition \ref{PropFibrationHomotopy} and Remark \ref{RemFibration}, $(\iota_a^U)^*:\conecoh{k}{}{\pi^{-1}U}\to \conecoh{k}{}{F_a}$ and $(\iota_a^{U\cap V})^*:\conecoh{k}{}{\pi^{-1}(U\cap V)}\to \conecoh{k}{}{F_a}$ are isomorphisms. It follows that $\iota^*=((\iota_a^{U\cap V})^*)^{-1}\circ(\iota_a^U)^*:\conecoh{k}{}{\pi^{-1}U}\to\conecoh{k}{}{\pi^{-1}(U\cap V)}$ is an isomorphism.
    \item[(b)] Suppose $\pi:E\to M$ is an $(F,[\psi_F])$-bundle. Let $U\in\mathfrak{U},a\in U, F_a=\pi^{-1}(a)$, and $\iota_a^U:F_a\hookrightarrow \pi^{-1}U, \iota_a: F_a\hookrightarrow E, \iota_U:\pi^{-1}U\to E$ be the inclusions. Since $U$ is contractible, there is a diffeomorphism $\Psi^U:\pi^{-1}U\to U\times F$. Let $\varrho^U_F:U\times F\to F$ be the projection map. By definition of $(F,[\psi_F])$-bundle, $(\iota_a^U)^*[\psi_U]=\iota_a^*[\psi_E]=[\psi_a]:=(\varrho_F^U\circ \Psi^U\circ \iota_a^U)^*[\psi_F]$ where $\varrho_F^U\circ \Psi^U\circ \iota_a^U:F_a\to F$ is a diffeomorphism. Denote the inverse of this diffeomorphism by $\phi_a^U$. The de Rham pullback $(\iota_a^U)^*:H^*(\pi^{-1}U)\to H^*(F_a)$ is an isomorphism whose inverse is $(\phi_a^U\circ\varrho_F^U\circ\Psi^U)^*$. By Corollary \ref{CorIsom}, the cone pullback $(\iota_a^U)^*_\mu$ is an isomorphism where $\mu$ is such that $(\iota_a^U)^*\psi_U=\psi_a+d\mu$.

    Let $V\in \mathfrak{U}$ be such that $a\in V$. Similarly, the cone pullback $(\iota_a^{U\cap V})^*_\mu$ is an isomorphism. Since $(\iota_a^U)^*_\mu=(\iota_a^{U\cap V})^*_\mu\circ \iota^*_0=(\iota_a^{U\cap V})^*_\mu\circ\iota^*$ where $\iota:\pi^{-1}(U\cap V)\hookrightarrow\pi^{-1}U$ is the inclusion, we can conclude that the cone pullback $\iota^*:\conecoh{k}{}{\pi^{-1}U}\to\conecoh{k}{}{\pi^{-1}(U\cap V)}$ is an isomorphism.
    \item[(a)] This is a special case of (b).
\end{enumerate}
This completes the proof.
\end{proof}
If $M$ is simply connected and $\conecoh{k}{}{F}$ is finite-dimensional, then $\mathscr{H}^k\mathscr{C}$ is the constant presheaf $\R^{\dim\conecoh{k}{}{F}}$. Therefore
\[E_2^{j,k}= \check{H}^j(\mathfrak{U},\R^{\dim\conecoh{k}{}{F}})\cong \check{H}^j(\mathfrak{U},\R)\otimes \conecoh{k}{}{F}\cong H^j(M)\otimes \conecoh{k}{}{F}.\]

To summarize,
\begin{theorem}[First Cone Leray-Serre Spectral Sequence]\label{ThmConeLeray1}
    Let $(E,\psi_E)$ and $(F,\psi_F)$ be smooth manifolds equipped with a closed $\ell$-form. Suppose $M$ is a connected smooth manifold such that
    \vspace{-.25cm}
    \begin{enumerate}
        \item[(a)] $\pi:E\to M$ is an $(F,\psi_F)$-bundle, or
        \item[(b)] $\pi:E\to M$ is an $(F,[\psi_F])$-bundle, or
        \item[(c)] $\pi:E\to M$ is a $Z^\ell$-fibration with generic fiber $(F,\psi_F)$.

    \end{enumerate}
    \vspace{-.25cm}
    For a good cover $\mathfrak{U}$ of $M$, there is a spectral sequence $\{E_\rr\}$ converging to $\conecoh{\bullet}{}{E}$ whose second page is
    \[E^{j,k}_2=\check{H}^j(\mathfrak{U},\mathscr{H}^k\mathscr{C})\,,\]
    where $\mathscr{H}^k\mathscr{C}$ is the locally constant presheaf $\mathscr{H}^k\mathscr{C}(U)=\conecoh{k}{}{\pi^{-1}U}$ on $\mathfrak{U}$. If $M$ is simply connected and $\conecoh{k}{}{F}$ is finite-dimensional, then
    \[E^{j,k}_2=H^j(M)\otimes\conecoh{k}{}{F}\,.\]
\end{theorem}
\begin{remark}
    This theorem works for a symplectic fibration equipped with a compatible symplectic form.
\end{remark}

We now return to the question discussed in Section \ref{SubSecKun} of computing the cone cohomology for a product manifold, $E=M\times N$, with $\psi_E=\pi_M^*\psi_M+\pi_N^*\psi_N$ where $\psi_M$ and $\psi_N$ are closed $\ell$-forms on $M$ and $N$, respectively.  Here, we regard this product manifold as an $(N,\psi_N)$-bundle over $M$.

Let us recall that the K\"unneth product formula for the de Rham cohomology can be proved using the Leray-Serre spectral sequence. Since $E$ has a global trivialization, the presheaf $\mathscr{H}^k$ is constant. So $E_2^{j,k}=H^j(M)\otimes H^k(N)$. The product map $H^r(M)\otimes H^{j-r}(N)\to H^j(M\times N)$ sends an element of $E_2^{r,j-r}$ to a global form on $M\times N$. By definition, all $d_{\rr}$ must vanish for $\rr\geq 2$. Thus, $H^j(M\times N)\cong\bigoplus_{r=0}^jH^r(M)\otimes H^{j-r}(N)$.

When $\ell\geq 2$, by a similar argument, the presheaf $\mathscr{H}^k\mathscr{C}$ is also constant. So there is a spectral sequence whose second page is $E^{j,k}_2=H^j(M)\otimes\conecohF{k}{}{N}{\psi_N}$. However, a similar product map for the cone case does not exist. This is again due to the fact that $\pi_N^*[\psi_N]=[\psi_E]$ may not hold. So we can not conclude that $d_{\mathcal{C},\rr}$ vanishes for $\rr\geq 2$. For example, $d_{\mathcal{C},\ell}\neq 0$ in the case that $N$ is a point which we previously explicitly computed.

To summarize, we can obtain the following statement:
\begin{corollary}
    Let $E=M\times N$ be a product of smooth manifolds with $\psi_E=\pi_M^*\psi_M+\pi_N^*\psi_N$ where $\psi_M$ and $\psi_N$ are closed $\ell$-forms on $M$ and $N$, respectively. When $M$ has a finite good cover and $\ell\geq 2$, there is a spectral sequence $\{E_\rr\}$ converging to $\conecoh{}{}{E, \psi_E}$ whose second page is given by
    \[E^{j,k}_2=H^j(M)\otimes\conecohF{k}{}{N}{\psi_N}\,.\]
\end{corollary}

\begin{remark}
In the above statement, though the $E_2$ page is independent of $\psi_M$, the higher differentials $d_\rr$ can depend on $[\psi_M]$.  
\end{remark}

\begin{remark}
In the case of the de Rham cohomology, either $M$ or $F$ can be viewed as the base space of $E=M\times F$ and its K\"unneth formula is symmetrical $H^j(E)\cong \bigoplus_{r=0}^jH^r(M)\otimes H^{j-r}(F)$. In contrast, the statement of the cone product formula in Theorem \ref{kun} forces $M$ to play the role of the base space of $E$.

The cone product formula for specified forms on the fibers can be stated as follows: Let $M$ be a contractible smooth manifold and $E=M\times F$. Equip $E$ and $F$ with closed forms $\psi_E$ and $\psi_F$ satisfying $\iota_a^*[\psi_E]=[\psi_F]$ for any inclusion $\iota_a:F\hookrightarrow E$ where $x\mapsto (a,x)$ for $a\in M$. Then $\conecoh{j}{}{E}\cong \conecoh{j}{}{F}\cong\bigoplus_{r=0}^jH^r(M)\otimes \conecoh{j-r}{}{F}$.

The assumption that $M$ is contractible and the K\"unneth formula imply that $\iota_a^*$ is an isomorphism. The above statement follows from the cone exact sequence and the Five Lemma. Equivalently, the statement can be shown by the above cone Leray-Serre spectral sequence. More generally, if $M$ is not contractible, we get a non-trivial spectral sequence.

Although this version of the cone product formula looks almost the same as Theorem \ref{kun}, it offers another perspective as the local version of the first cone Leray-Serre spectral sequence.
\end{remark}

The cone Wang sequence can be proved using the above spectral sequence in a similar manner to the proof of the de Rham Wang sequence using the Leray-Serre spectral sequence.   We leave out the details of the morphisms in the cone Wang sequence below as that has already been worked out in Section \ref{SecWang}.
\begin{corollary}
    Let $F$ be a smooth manifold equipped with a closed $\ell$-form $\psi_F$. For $\kk\geq 2$, an $(F,[\psi_F])$-bundle $(E,\psi_E)$ over $S^\kk$, there is a long exact sequence of the cone cohomology groups
    \[\cdots \to \conecoh{j}{}{E}\to\conecoh{j}{}{F}\to \conecoh{j-\kk+1}{}{F}\to \conecoh{j+1}{}{E}\to\cdots\,.\]
\end{corollary}

%This asymmetrical behavior of the cone cohomology can also be seen from the cone product formula.

%%%%%%%%%%%%%%%%%%%%%%%%%%%%%%%%%%%

\subsubsection{Second Cone Leray-Serre Spectral Sequence}\label{SubsecSecondLeraySerre}

The cone Gysin sequence does not follow from the above version of the cone Leray-Serre spectral sequence as it concerns a specified closed form related to the base space $M$ instead of the fiber $F$. Instead, we should consider a second type of cone Leray-Serre spectral sequence as we now describe. 

Let us assume $\pi: E\to M$ is a smooth Serre fibration over a connected manifold $M$ with generic fiber $F$ and $\mathfrak{U}$ is a good cover of $M$. Equip $E$ and $M$ with closed $\ell$-forms $\psi_E$ and $\psi_M=\psi$ such that $\pi^*[\psi_M]=[\psi_E]$. Since $\mathfrak{U}$ is a good cover, we can apply Lemma \ref{psids} to construct cohomologically equivalent elements $\psi_{0,\ell},\dots,\psi_{\ell,0}$,
and also $\bar\psi$, and consider their pullbacks to $E$.  On the other hand, the cover $\pi^{-1}\mathfrak{U}$ of $E$ is generally not a good cover, hence, we can not also apply Lemma \ref{psids} to $\psi_E$ directly.  

We consider the following double complex similar to that discussed in Section \ref{SecondConeCechDeRham}:
\[\mathcal{C}K^{j,k}(\psi, \delta):=\left(\cone{j}{}{\pi^{-1}\mathfrak{U},\Omega^k}:=\cech{j}{\pi^{-1}\mathfrak{U}}{\Omega^k}\oplus\cech{j-\ell+1}{\pi^{-1}\mathfrak{U}}{\Omega^{k}},\delta_{\mathcal{C}}, d\right)\]
where $\delta_{\mathcal{C}}$ is the cone differential with respect to $\pi^{*}\psi_{\ell,0}\in \cech{\ell}{\pi^{-1}\mathfrak{U}}{\Omega^0}$ and $d$ is the direct sum of the de Rham differential.

Again, since $[\pi^{*}\psi_{\ell,0}]_{\delta}=0\in \check{H}_\delta^\ell(\pi^{-1}\mathfrak{U},\Omega^0)$, the above formula implies that for $\ell=1$,
\[\conecoh{j}{}{\pi^{-1}\mathfrak{U},\Omega^k}\cong \begin{cases}
    \Omega^k(E)\oplus \Omega^k(E) & j=0\\
    0 & \text{otherwise}\, ,
\end{cases}\]
and for $\ell\geq 2$,
\[\conecoh{j}{}{\pi^{-1}\mathfrak{U},\Omega^k}\cong \begin{cases}
    \Omega^k(E) & j=0, \ell-1\\
    0 & \text{otherwise}\, .
\end{cases}\]

The above double complex $\mathcal{C}K(\psi, \delta)$ gives rise to two spectral sequences converging to the cohomology of the total complex $H^\bullet_{D_{\CC}}(\mathcal{C}K)$.  As before, we denote the first spectral sequence by $\{E_{\CC,\rr}^{j,k}, d_{\CC,\rr}\}$ where 
\[d_{\CC,\rr}: E_{\CC,\rr}^{j,k}\to E_{\CC,\rr}^{j+\rr,k-\rr+1}\,,\]
and the second spectral sequence (with an additional prime) by $\{E'^{j,k}_{\CC,\rr}, d'_{\CC,\rr} \}$ where
\[d'_{\CC,\rr}: E'^{j,k}_{\CC,\rr}\to E'^{j-\rr+1,k+\rr}_{\CC,\rr}\,.\]
In this case, it is no longer obvious that the first spectral sequence converges to the cone cohomology of $E$. On the other hand, the computation for the limit of the second spectral sequence still works. Hence, for $\ell\geq 2$, we have
\[\begin{split}
    H^n_{D_{\CC}}(\CK)
    &\cong E'^{\ell-1,n-\ell+1}_{\CC,\infty}\oplus  E'^{0,n}_{\CC,\infty}\\
    &\cong \ker([\psi_E]\wedge:H^{n-\ell+1}(E)\to H^{n+1}(E))\oplus \coker([\psi_E]\wedge:H^{n-\ell}(E)\to H^{n}(E))\\
    &\cong \conecoh{n}{}{E}\,.
\end{split}\]
Here, the last isomorphism comes from (\ref{coneformula}).  For $\ell=1$, we have only a single $j=0$ term and the identifications above gives
\begin{align*}
H^n_{D_{\CC}}(\CK)
\cong  E'^{0,n}_{\CC,\infty} 
\cong \conecoh{n}{}{E}\,.
\end{align*}
The first spectral sequence must also converge to the cone cohomology of $E$ and we call it the \textit{second cone Leray-Serre spectral sequence}.

Finally, we compute the first two pages of this spectral sequence. Since the differential $d_{\CC,0}$ is the direct sum of $d$, we have the first page
\[E^{j,k}_{\CC,1}=
    \cech{j}{\mathfrak{U}}{\mathscr{H}^k}\oplus \cech{j-\ell+1}{\mathfrak{U}}{\mathscr{H}^k}=\cone{j}{}{\mathfrak{U},\mathscr{H}^k}\]
where $\mathscr{H}^k$ is a locally constant presheaf $\mathscr{H}^k(U)=H^k(\pi^{-1}U)\cong H^k(F)$ on $M$. The differential $d_{\CC,1}$ is the cone differential $\delta_{\mathcal{C}}:\cone{j}{}{\mathfrak{U},\mathscr{H}^k}\to \cone{j+1}{}{\mathfrak{U},\mathscr{H}^k}$ which is $\delta:\cech{j}{\mathfrak{U}}{\mathscr{H}^k}\to \cech{j+1}{\mathfrak{U}}{\mathscr{H}^k}$ twisted by $[\pi^*\psi_{\ell,0}]_d\in \cech{\ell}{\mathfrak{U}}{\mathscr{H}^0}$. Thus, the second page of the spectral sequence is
\[E^{j,k}_{\CC,2}=\conecoh{j}{}{\mathfrak{U},\mathscr{H}^k}.\]

The formula simplifies when $M$ is simply connected. In this case, $\mathscr{H}^k$ is the constant presheaf $\R^{b_k(F)}$. It follows that
\[E^{j,k}_{\CC,1}\cong
    (\cech{j}{\mathfrak{U}}{\R}\otimes H^k(F))\oplus (\cech{j-\ell+1}{\mathfrak{U}}{\R}\otimes H^k(F))=\cone{j}{}{\mathfrak{U},\R}\otimes H^k(F)\]
with differential $d_{\CC,1}\cong\delta_{\mathcal{C}}\otimes \iden_{H^k(F)}$ where $\delta_{\mathcal{C}}$ here is the cone differential with respect to $\bar\psi$. Thus, the second page is
\[E^{j,k}_{\CC,2}\cong
   \conecoh{j}{}{\mathfrak{U},\R}\otimes H^k(F)\cong \conecoh{j}{}{M}\otimes H^k(F)\,.\]
   
To summarize, we have obtained the following result:
\begin{theorem}[Second Cone Leray-Serre Spectral Sequence]\label{ThmConeLeray2}
    Let $(M,\psi_M)$ be a smooth connected manifold with a closed $\ell$-form and $F$ be a smooth manifold. Suppose $\pi:E\to M$ is a smooth Serre fibration with generic fiber $F$ and $E$ is equipped with a closed $\ell$-form $\psi_E$ such that $\pi^*[\psi_M]=[\psi_E]$.
    
    For a good cover $\mathfrak{U}$ of $M$, there is a spectral sequence $\{E_\rr\}$ converging to $\conecoh{\bullet}{}{E}$ whose second page is
    \[E^{j,k}_2=\conecoh{j}{}{\mathfrak{U},\mathscr{H}^k}\,,\]
    where $\mathscr{H}^k$ is the locally constant presheaf $\mathscr{H}^k(U)=H^k(\pi^{-1}U)$ on $\mathfrak{U}$. If $M$ is simply connected and $H^k(F)$ is finite-dimensional, then
    \[E^{j,k}_2=\conecoh{j}{}{M}\otimes H^k(F)\,.\]
\end{theorem}

\begin{remark}
    The cone product formula in Theorem \ref{kun} can be proved using this spectral sequence. This is because $\pi_M^*[\psi_M]=[\psi_{M\times N}]$ allows for the existence of the cone product map. The derivation follows in the same manner as the proof of the usual de Rham K\"unneth formula from Leray-Serre spectral sequence.
\end{remark}
Lastly, the cone Gysin sequence also follows from this cone Leray-Serre spectral sequence.
\begin{corollary}
    Let $M$ be a connected smooth manifold equipped with a closed $\ell$-form $\psi_M$. Suppose $\kk\geq 2$ and $\pi:E\to M$ be an $S^{\kk-1}$-bundle over $M$ with structure group in $SO(\kk)$ and equipped with a closed $\ell$-form $\psi_E$ such that $\pi^*[\psi_M]=[\psi_E]$. Then there is a long exact sequence of the cone cohomology groups
    \[\cdots \to \conecoh{j-q}{}{M, \psi_M}\to\conecoh{j}{}{M, \psi_M}\to \conecoh{j}{}{E,\psi_E}\to \conecoh{j-\kk+1}{}{M,\psi_M}\to\cdots\,.\]
\end{corollary}

%%%%%%%%%%%%%%%%%%%%%%%%%%%%%%%%%%%%%%%%%%%%%%%%%%%%%%%%%%%%%%%%%%%%%%%%%%%%%%%%%%%%%%%%%%%%%%%%%%%%%%%%%%%%%%%%%%%%%%%%%%%%%%%%%%%%%%%%%%%%%%%%%%%

\begin{appendices}

\section{A Modified Cone Algebra for an Odd Closed Form}\label{AppOdd}
As described in Section \ref{SecPrelim},  a closed even form $\psi$ in a cdga $(A,d,\times)$ gives a cone cdga $(\mathcal{C} A,d_{\mathcal{C}},\times_{\mathcal{C}})$ where $\mathcal{C}A$ denotes the cone complex of $A$ with respect to $\psi$. Its product is defined by imposing the condition $\theta\wedge\theta=0$ which is a natural one because $\theta$ is a formal odd form. However, when $\psi$ has odd-degree, the same product fails to exist for the cone complex since $\theta$ is then a formal even form.  

Utilizing the fact that $\psi\wedge\psi=0$ when $\psi$ is of odd degree, a different cone cochain complex associated with $\psi$ was defined in \cite[Appendix C]{CTT}.  Let us recall that if we define $\wedge:\cone{j}{}{M}\otimes\cone{k}{}{M}$ as in the even case in \eqref{productdef}, then such a product fails the Leibniz rule \eqref{oddLeibniz}:
\[d_{\mathcal{C}}C_j\wedge C_k+(-1)^j C_j\wedge d_{\mathcal{C}}C_k=d_{\mathcal{C}}(C_j\wedge C_k)+2\theta(\psi\wedge B_{j_\ell}\wedge B_{k_\ell})\,.\]
One way to fix this is by making $\theta(\psi\wedge B_{j_\ell}\wedge B_{k_\ell})$ a zero element. To do so, define
\[\begin{split}
    \widehat{\mathcal{C}}^{j}(M)&:=\Omega^j(M)\oplus\coker(\psi\wedge:\Omega^{j-2\ell+1}(M)\to \Omega^{j-\ell+1}(M))\\
    &=\cone{j}{}{M}/\img(\psi\wedge:\Omega^{j-2\ell+1}(M)\to \Omega^{j-\ell+1}(M)) \\
    \text{with } d_{\widehat{\mathcal{C}}}(A_j+\theta B_{j_\ell})&:=d A_j+\psi\wedge B_{j_\ell}+\theta dB_{j_\ell}.
\end{split}\]
Note that $d_{\widehat{\mathcal{C}}}$ is well-defined because 
\[d_{\mathcal{C}}(\theta (\psi\wedge B_{j-2\ell+1}))=\psi\wedge\psi\wedge B_{j-2\ell+1}-\theta(\psi \wedge dB_{j-2\ell+1})=-\theta(\psi\wedge dB_{j-2\ell+1})\]
is again zero in $\widehat{\mathcal{C}}^{j+1}(M)$. Clearly, we also have $d_{\widehat{\mathcal{C}}}^2=0$. %For simplicity we denote it by $d$. 
It is not hard to see that $\wedge$ is well-defined on this quotient and now satisfies the Leibniz rule with respect to $d_{\widehat{\mathcal{C}}}$.  Hence,  $(\widehat{\mathcal{C}}^\bullet(M),d_{\widehat{\mathcal{C}}},\wedge)$ is a cdga. 

However, due to the quotient, the cohomology of $(\widehat{\mathcal{C}}^\bullet(M),d_{\widehat{\mathcal{C}}})$ is different from the cone cohomology studied in this paper.  
This can be easily seen from a simple calculation on $M=\R$ and choosing $\psi$ to be the closed one-form $dx$.   
The zeroth cohomology of $(\widehat{\mathcal{C}}^\bullet(\R),d_{\widehat{\mathcal{C}}})$ is as follows:
\[\begin{split}
    \ker d_{\widehat{\mathcal{C}}}  \cap \widehat{\mathcal{C}}^0(\R)&=\{(f,g)\in\Omega^0(\R)\oplus\Omega^0(\R):df+g\,dx+\theta\, dg=\theta(h\, dx)\text{ where }h\in\Omega^0(\R)\}\\
     &=\{(f,g)\in\Omega^0(\R)\oplus\Omega^0(\R):f'(x)=-g, \, g'(x)=h(x) \text{ where }h\in\Omega^0(\R)\}\\
    &\cong\Omega^0(\R)\oplus\R
\end{split}\]
where we have noted that there is no restriction on $g$, and also, $f$ is the antiderivative of $-g$ which is defined up to a constant.   Of note, $H^0\widehat{\mathcal{C}}(\R)$ is infinite-dimensional.  The cone cohomology on the other hand is always finite-dimensional when $M$ has a finite good cover, and for comparison, $H^0\mathcal{C}(\R, dx)=\R^2$.

%%%%%%%%%%%%%%%%%%%%%%%%%

\section{Some Useful Algebraic Results }\label{AppAlgFacts}

Consider the diagram with two exact sequences that overlap,
\begin{equation}\label{ccdiagram}
\begin{tikzcd}
	& A \\
	& B \\
	0 & C & D & E \\
	& 0
	\arrow["f", from=1-2, to=2-2]
	\arrow["g", from=2-2, to=3-2]
	\arrow["hg", dashed, from=2-2, to=3-3]
	\arrow[from=3-1, to=3-2]
	\arrow["h", from=3-2, to=3-3]
	\arrow[from=3-2, to=4-2]
	\arrow["k", from=3-3, to=3-4]
\end{tikzcd}
\end{equation}
It is straightforward to show that the corner cutting map, $hg:B\to D$, in the diagram above fits into a new exact sequence.
\begin{lemma}[Cutting the Corner]  
\label{PropCutCorner}
Given the diagram \eqref{ccdiagram}
such that the row and the column are exact. Then the combined sequence
\[A\xrightarrow{f} B\xrightarrow{hg} D\xrightarrow{k} E\]
is exact.
\end{lemma}

The following lemma is a substitute of the Five Lemma when the middle map is not defined.
\begin{lemma}\label{5LemSub}
    Let 
    \[\begin{tikzcd}
	   \cdots \arrow[r]& A^j \arrow[r, "d^j_A"]\arrow[d,"\alpha^j"]& B^j \arrow[r, "d_B^j"]\arrow[d,"\beta^j"]& C^j \arrow[r,"d_C^j"]& A^{j+1} \arrow[r,"d_A^{j+1}"]\arrow[d,"\alpha^{j+1}"]& B^{j+1} \arrow[r]\arrow[d,"\beta^{j+1}"]& \cdots\\
       \cdots \arrow[r]& D^j \arrow[r, "d^j_D"]& E^j \arrow[r, "d_E^j"]& F^j \arrow[r,"d_F^j"]& D^{j+1} \arrow[r,"d_D^{j+1}"]& E^{j+1} \arrow[r]& \cdots\\
    \end{tikzcd}\]
     be a commutative diagram of vector spaces whose rows are exact. Suppose $\alpha^j$ and $\beta^j$ are isomorphisms for all $j$. Then the restriction of $\alpha^j$ is an isomorphism from $\ker d_A^j$ to $\ker d_D^j$ and hence $C^j$ and $F^j$ are of the same dimension.
\end{lemma}

The following lemma can be used to replace spaces with their subspaces in an exact sequence.
\begin{lemma}\label{RedSeq}
    Let 
    \[\begin{tikzcd}
	   \cdots & A & \begin{array}{c} B\\\oplus\\C \end{array} & \begin{array}{c} D\\\oplus\\E \end{array} & F & \cdots
	   \arrow[from=1-1, to=1-2]
	   \arrow["{d_1}", from=1-2, to=1-3]
	   \arrow["{d_2}", from=1-3, to=1-4]
	   \arrow["{d_3}", from=1-4, to=1-5]
	   \arrow[from=1-5, to=1-6]
    \end{tikzcd}\]
be an exact sequence. Let $\iota_B:B\to B\oplus C$, and similarly, $\iota_C,\iota_D,\iota_E$ denote the inclusion maps, and $\pi_B: B\oplus C\to B$, and similarly, $\pi_C,\pi_D,\pi_E$ denote the projection maps. Suppose 
\begin{itemize}
\item[(1)] $\pi_D\circ d_2\circ \iota_B:B\to D$ is an isomorphism, and either \\ 
\item[(2a)] $\left(\pi_E\circ d_2\circ \iota_B: B\to E\right)=0$, or
\item[(2b)] $\left(\pi_D\circ d_2\circ \iota_C:C\to D\right)=0\,$.

\end{itemize}
Then, the following sequence is exact:
     \[\begin{tikzcd}
	   \cdots & A & C & E & F & \cdots
	   \arrow[from=1-1, to=1-2]
	   \arrow["{d'_1}", from=1-2, to=1-3]
	   \arrow["{d'_2}", from=1-3, to=1-4]
	   \arrow["{d'_3}", from=1-4, to=1-5]
	   \arrow[from=1-5, to=1-6]
    \end{tikzcd}\]
     where $d_1'=\pi_C\circ d_1,d_2'= \pi_E\circ d_2\circ\iota_C,$ and $d_3'=d_3\circ\iota_E$. 
\end{lemma}
\begin{proof}[Proof of Lemma \ref{RedSeq}]
We will give the proof in the case where conditions (1) and (2b) are satisfied.  The proof for the case when (1) and (2a) are satisfied is similar.

We need to show that $\ker d_1=\ker d_1', \img d_1'=\ker d_2', \img d_2'=\ker d_3'$, and $\img d_3'= \img d_3$. To check that the new sequence is a cochain complex, it is enough to show that $d_2'\circ d_1'=0$ and $d_3'\circ d_2'=0$.

Let $\alpha\in A$. Write $d_1\alpha=\beta+\gamma$ where $\beta\in B$ and $\gamma\in C$. Since $d_2(\beta+\gamma)=d_2\circ d_1\alpha=0$, it follows that $0=\pi_D\circ d_2 \gamma=-\pi_D\circ d_2 \beta$. By assumption, $\beta$ must be zero. Thus, $d_2'\circ d_1'\alpha=\pi_E\circ d_2 \gamma=\pi_E\circ d_2\circ d_1 \alpha=0$.

Let $\gamma\in C$. Write $d_2\gamma=\delta+\varepsilon$ where $\delta\in D$ and $\varepsilon\in E$. By assumption, $\delta$ must be zero. Hence, $d_3'\circ d_2'\gamma=d_3\circ d_2\gamma=0$.
    
Now we have $\ker d_1\subseteq \ker d_1', \img d_1'\subseteq \ker d_2', \img d_2'\subseteq \ker d_3'$, and $\img d_3'\subseteq \img d_3$.

Let $\alpha\in A$ be such that $d_1' \alpha=0$. This implies $d_1\alpha\in B$. Since $(\pi_D\circ d_2\circ\iota_B)\circ d_1\alpha=0$, we can conclude that $d_1 \alpha=0$. So $\alpha\in \ker d_1$.

Let $\gamma\in C$ be such that $d_2'\gamma=0$. By condition (2b), this implies $d_2\gamma=0$.   Hence, there exists some $\alpha\in A$ such that $\gamma=d_1 \alpha = d_1' \alpha\in\img d_1'$.

Let $\varepsilon\in E$ be such that $d_3'\varepsilon=0$. There is $\beta\in B,\gamma\in C$ such that $\varepsilon=d_2(\beta+\gamma)$. By condition (2b), we have $d_2\gamma=\varepsilon'\in E$. Since $\pi_D\circ d_2\circ\iota_B\beta=\pi_D(\varepsilon-\varepsilon')=0$, we can conclude that $\beta=0$. Thus, $\varepsilon=d_2\gamma=d_2' \gamma$.

Finally, let $d_3(\delta+\varepsilon)\in\img d_3$. There is $\beta\in B$ such that $\delta=\pi_D\circ d_2\circ\iota_B\beta$. Write $d_2\beta=\delta+\varepsilon'$. It follows that $d_3(\varepsilon+\delta)=d_3'(\varepsilon-\varepsilon')\in \img d_3'$ which completes the proof.
\end{proof}

\end{appendices}

\printbibliography[
heading=bibintoc,
title={References}
]

\makeatletter

\bigskip

\bigskip

  \begin{tabular}{@{}l@{}}%
    Department of Mathematics, University of California, Irvine\\
    Irvine, CA 92697, USA\\
    \textit{E-mail address}:
    \href{mailto:plertpin@uci.edu}{\texttt{plertpin@uci.edu}}\\
\end{tabular}
\par\medskip
  \begin{tabular}{@{}l@{}}%
    Department of Mathematics, University of California, Irvine\\
    Irvine, CA 92697, USA\\
%    and Orange, CA 92866, USA\\
    \textit{E-mail address}:
    \href{mailto:morrison.danielj@gmail.com}{\texttt{morrison.danielj@gmail.com}}\\
%    \href{mailto:dmorris2@uci.edu}{\texttt{dmorris2@uci.edu}}\\
\end{tabular}
\par\medskip
  \begin{tabular}{@{}l@{}}%
    Department of Mathematics and National Center for Theoretical Sciences, Math Division\\
    National Taiwan University\\
    Taipei 10617, Taiwan\\
    \textit{E-mail address}:
    \href{mailto:cjtsai@ntu.edu.tw}{\texttt{cjtsai@ntu.edu.tw}}\\
\end{tabular}
\par\medskip
  \begin{tabular}{@{}l@{}}%
    Department of Mathematics, University of California, Irvine\\
    Irvine, CA 92697, USA\\
    \textit{E-mail address}:
    \href{mailto:lstseng@uci.edu}{\texttt{lstseng@uci.edu}}\\
\end{tabular}
\par\medskip
  \begin{tabular}{@{}l@{}}%
    Yau Mathematical Sciences Center, Tsinghua University\\
    Beijing 100084, China\\
    \textit{E-mail address}:
    \href{mailto:styau@tsinghua.edu.cn}{\texttt{styau@tsinghua.edu.cn}}
\end{tabular}
\makeatother

\end{document}